\documentclass[11pt]{article}
\usepackage{cmap}
\usepackage[T1]{fontenc}
\usepackage{lmodern}
\usepackage{amsmath,amssymb,amsthm}
\usepackage{array}
\usepackage{booktabs}
\usepackage{graphicx}
\usepackage{tikz-cd}
\usetikzlibrary{arrows.meta,calc,decorations.markings,decorations.pathmorphing}
\usepackage[margin=1.15in]{geometry}
\usepackage{microtype}
\usepackage{needspace}
\usepackage[section]{placeins}
\usepackage[font=small,labelfont=bf,labelsep=period]{caption}
\usepackage[dvipsnames]{xcolor}
\usepackage[
  backend=biber,
  style=alphabetic,
  sorting=nyt,
  maxbibnames=99,
  maxalphanames=4,
  natbib=true
]{biblatex}
\appto{\bibsetup}{\emergencystretch=1em}
\usepackage{aliascnt}
\usepackage{hyperref}
\usepackage[nameinlink,noabbrev,capitalise]{cleveref}
\graphicspath{{figures/}}
\numberwithin{equation}{section}

\newtheorem{theorem}{Theorem}[section]
\newaliascnt{proposition}{theorem}
\newtheorem{proposition}[proposition]{Proposition}
\aliascntresetthe{proposition}
\newaliascnt{lemma}{theorem}
\newtheorem{lemma}[lemma]{Lemma}
\aliascntresetthe{lemma}
\newaliascnt{corollary}{theorem}
\newtheorem{corollary}[corollary]{Corollary}
\aliascntresetthe{corollary}
\newaliascnt{conjecture}{theorem}

\aliascntresetthe{conjecture}
\theoremstyle{definition}
\newaliascnt{definition}{theorem}
\newtheorem{definition}[definition]{Definition}
\aliascntresetthe{definition}
\newaliascnt{assumption}{theorem}

\aliascntresetthe{assumption}
\newaliascnt{example}{theorem}
\newtheorem{example}[example]{Example}
\aliascntresetthe{example}
\theoremstyle{remark}
\newaliascnt{remark}{theorem}
\newtheorem{remark}[remark]{Remark}
\aliascntresetthe{remark}
\crefname{theorem}{\mbox{Theorem}}{\mbox{Theorems}}
\Crefname{theorem}{\mbox{Theorem}}{\mbox{Theorems}}
\crefname{proposition}{\mbox{Proposition}}{\mbox{Propositions}}
\Crefname{proposition}{\mbox{Proposition}}{\mbox{Propositions}}
\crefname{lemma}{\mbox{Lemma}}{\mbox{Lemmas}}
\Crefname{lemma}{\mbox{Lemma}}{\mbox{Lemmas}}
\crefname{corollary}{\mbox{Corollary}}{\mbox{Corollaries}}
\Crefname{corollary}{\mbox{Corollary}}{\mbox{Corollaries}}
\crefname{conjecture}{\mbox{Conjecture}}{\mbox{Conjectures}}
\Crefname{conjecture}{\mbox{Conjecture}}{\mbox{Conjectures}}
\crefname{definition}{\mbox{Definition}}{\mbox{Definitions}}
\Crefname{definition}{\mbox{Definition}}{\mbox{Definitions}}
\crefname{assumption}{\mbox{Assumption}}{\mbox{Assumptions}}
\Crefname{assumption}{\mbox{Assumption}}{\mbox{Assumptions}}
\crefname{example}{\mbox{Example}}{\mbox{Examples}}
\Crefname{example}{\mbox{Example}}{\mbox{Examples}}
\crefname{remark}{\mbox{Remark}}{\mbox{Remarks}}
\Crefname{remark}{\mbox{Remark}}{\mbox{Remarks}}
\crefname{section}{\mbox{Section}}{\mbox{Sections}}
\Crefname{section}{\mbox{Section}}{\mbox{Sections}}
\crefname{appendix}{\mbox{Appendix}}{\mbox{Appendices}}
\Crefname{appendix}{\mbox{Appendix}}{\mbox{Appendices}}
\crefname{figure}{\mbox{Figure}}{\mbox{Figures}}
\Crefname{figure}{\mbox{Figure}}{\mbox{Figures}}
\crefname{table}{\mbox{Table}}{\mbox{Tables}}
\Crefname{table}{\mbox{Table}}{\mbox{Tables}}

\usepackage{enumitem}
\setlist[enumerate]{leftmargin=*,itemsep=3pt,topsep=4pt}
\newcommand{\R}{\mathbb R}

\newcommand{\Z}{\mathbb Z}
\newcommand{\T}{\mathbb T}
\newcommand{\HH}{\mathcal H}
\newcommand{\E}{\mathcal E}
\newcommand{\BE}{\mathrm{BE}}
\newcommand{\RCD}{\mathrm{RCD}}

\newcommand{\Hess}{\operatorname{Hess}}
\newcommand{\tr}{\operatorname{tr}}
\newcommand{\Lip}{\operatorname{Lip}}
\newcommand{\diam}{\operatorname{diam}}

\newcommand{\Tor}{\operatorname{Tor}}
\newcommand{\rank}{\operatorname{rank}}
\newcommand{\Isom}{\operatorname{Isom}}

\newcommand{\dGH}{d_{\mathrm{GH}}}
\newcommand{\vol}{\operatorname{vol}}
\newcommand{\Ric}{\operatorname{Ric}}

\newcommand{\qsup}{\operatorname*{q\text{-}sup}}
\def\Xint#1{\mathchoice{\XXint\displaystyle\textstyle{#1}}{\XXint\textstyle\scriptstyle{#1}}{\XXint\scriptstyle\scriptscriptstyle{#1}}{\XXint\scriptscriptstyle\scriptscriptstyle{#1}}\!\int}
\def\XXint#1#2#3{{\setbox0=\hbox{$#1{#2#3}{\int}$}\vcenter{\hbox{$#2#3$}}\kern-.5\wd0}}
\def\fint{\Xint-}
\title{First Betti Numbers and Nilpotent Structures\\ of Tamed Spaces with Kato Curvature Bounds}
\author{%
Shaosai Huang\thanks{Kspectra Research Inc., 4789 Yonge Street, Toronto, Ontario, M2N 0G3,
Canada.\newline Email: \texttt{arthur.foxie.huang@kspectra.ai}.}}
\date{December 22, 2026}
\hypersetup{colorlinks=true,linkcolor=MidnightBlue,citecolor=OliveGreen,urlcolor=BrickRed,
 pdftitle={First Betti Numbers and Nilpotent Structures of Tamed Spaces with Kato Curvature Bounds},pdfauthor={Shaosai Huang},
 pdfsubject={Bounds on the first Betti number drop, torus bundles and nilpotent fundamental groups under measure-valued Kato curvature bounds},
 pdfkeywords={collapse, tamed Dirichlet spaces, Kato class, first Betti number, torus bundles, virtually nilpotent groups, Alexandrov spaces},pdflang={en-US}}
\begin{document}
\maketitle
\begin{abstract}
We consider a sequence of tamed spaces $(Z_i,d_i,\mu_i,\kappa_i)$ with the Sobolev-to-Lipschitz property, dimension bounded by $n$ and Ricci curvature bounded below by $K\mu_i-\kappa_i$, where $K\le0$ is fixed and the Kato constants of $\kappa_i$ tend to zero at a fixed scale. If the probability normalizations of these spaces converge in the measured Gromov--Hausdorff sense, their limit $B$ is an $\RCD(K,n)$ space whose essential dimension is $m\le n$, and the first Betti number drops by at most $n-m$. At maximal drop, if the metric injectivity radius of $B$ has a positive lower bound, then the $Z_i$ are eventually homeomorphic to principal $\T^{n-m}$-bundles over $B$ and have finite covers that are equivariantly homeomorphic to products. For a single space with a small Kato constant at the scale of its diameter, the fundamental group is virtually nilpotent of Hirsch rank at most $n$, and at rank $n$ the space is homeomorphic to an infranilmanifold, without any extra regularity assumption. For $b_1=n$ this gives torus stability up to homeomorphism. For Alexandrov spaces of curvature at least $-1$ whose Bochner defect is small in this sense, a cover of bounded degree is a fibre bundle over a nilmanifold whose dimension is the Hirsch rank, and the fibres are Perelman's spaces with multiple conical singularities. The time change underlying these results needs no finite measure: on complete noncompact tamed spaces with $K=0$ and a small elliptic Kato constant, the first Betti number is at most $n-1$, with equality only for flat models, and at most $n-3$ when $\kappa\ne0$. The results apply to closed manifolds whose Ricci curvature below $K$ tends to zero in normalized $L^p$ norm for some $p>n/2$, and to collapsing torus bundles whose Ricci curvature below $K$ is concentrated on a hypersurface.
\end{abstract}
\tableofcontents
\section{Introduction}\label{sec:intro}

Tamed spaces, introduced in \cite{ERS22}, extend uniform Ricci curvature lower bounds to distribution-valued bounds on nonsmooth metric measure spaces. We consider the measure-valued case, using the calculus developed in \cite{Braun24}: a tamed space $(Z,d,\mu,\kappa)$ (\cref{def:tamed-source}) is a compact metric measure space $(Z,d,\mu)$ with the Sobolev-to-Lipschitz property, whose Cheeger energy on $L^2(Z,\mu)$ is a Dirichlet form satisfying Bochner's inequality with dimension $n$ and lower bound $K\mu-\kappa$. Here $\kappa$ is a nonnegative measure in the Kato class (\cref{def:kato}). On a closed Riemannian manifold $(M,g)$ with heat kernel $p_s$, one can take $\kappa$ to be the part of the Ricci curvature below $K$ times the volume measure; its Kato constant, which for $K=0$ is that of \cite{CMT24}, is
\begin{equation*}
 k_t(\kappa)=\sup_{x\in M}\int_0^t\!\!\int_Mp_s(x,y)\,d\kappa(y)\,ds,
\end{equation*}
the largest amount of $\kappa$ seen by the heat flow from a point up to time $t$.

Tamed spaces with $\kappa=0$ are the Riemannian curvature-dimension ($\RCD$) spaces \cite{EKS15},
and tamed spaces with a small Kato constant are their natural generalization: a time change
turns them into $\RCD$ spaces with the same topology (\cref{prop:corrected-rcd}). The class is
genuinely larger: \cref{sec:examples} contains tamed spaces with no constant lower bound in the
Bakry--\'Emery sense (\cref{prop:seam}), and sequences of closed manifolds whose Ricci curvature is
not uniformly bounded below (\cref{cor:lp}) or not almost nonnegative (\cref{prop:ricci-nets}).

This raises the question of how the symmetries of such spaces, namely the actions of their fundamental groups
on their universal covers, interact with their topology and with their deformations, in particular
collapse. We treat it in two classical settings, first the fibres and then the bundles: a single tamed
space whose Kato constant is small at the scale of its diameter is an infranilmanifold at maximal Hirsch
rank, and in a collapsing sequence at maximal drop of the first Betti number, the spaces are torus
bundles over the limit.

The first instance of this interaction is the behaviour of the first Betti number $b_1$, the rank of the abelianized
fundamental group, under a lower Ricci bound. A closed connected Riemannian $n$-manifold $(M,g)$ with
nonnegative Ricci curvature has $b_1(M)\le n$, with equality precisely for flat tori \cite{Boc46}. The
bound persists when $\diam(M)^2\Ric_M\ge-\varepsilon(n)g$ \cite{Gro81,Gal83}, and equality then forces
$M$ to be homeomorphic \cite{Col97}, in fact diffeomorphic \cite{CC97}, to a torus. Both statements
extend to a small normalized $L^p$ norm of the negative part of the Ricci curvature, $p>n/2$
\cite{Gal88,CMTtorus}, and to compact $\RCD(K,n)$ spaces of diameter $D$ with $KD^2$ close to zero,
where torus rigidity holds up to bi-H\"older homeomorphism \cite{MMP22}.

Beyond the first Betti number, a lower Ricci bound close to zero at the scale of the diameter controls the
fundamental group, which has a nilpotent subgroup of bounded index \cite{KW}, also on $\RCD$ spaces
\cite{DSZZ}. The Hirsch rank of a virtually nilpotent group is the number of infinite cyclic factors in
a polycyclic series of a finite-index subgroup. It takes the place of $b_1$: at its maximal value $n$ the
space is an infranilmanifold \cite{KW,ZZ24}. For a tamed space whose Kato constant is small at the
diameter scale, the time change and the Margulis lemma for $\RCD$ spaces \cite[Theorem~1.1]{DSZZ}
make the fundamental group virtually nilpotent (\cref{lem:small-margulis}).

\begin{theorem}[Maximal Rank]\label{thm:maximal-rank}
For every integer $n\ge2$ there is $\varepsilon_*>0$, depending only on $n$, with the following
property. Let $(Z,d,\mu,\kappa)$ be a tamed space with dimension parameter $n$, constant $K$ and
diameter $D$ such that $k_{D^2}(\kappa)+|K|D^2\le\varepsilon_*$. Then $\pi_1(Z)$ is virtually
nilpotent of Hirsch rank at most $n$, and if its Hirsch rank is $n$, then $Z$ is homeomorphic to an $n$-dimensional
infranilmanifold. In particular, if $b_1(Z)=n$, then $Z$ is homeomorphic to $\T^n$.
\end{theorem}

For $\RCD(K,N)$ spaces of small diameter whose
fundamental group has Hirsch rank $N$, \cref{thm:maximal-rank} is \cite[Theorem~A]{ZZ24}, and for manifolds it is
\cite[Corollary~7.1]{KW}. For $n\ge3$, after
the time change of \cref{prop:corrected-rcd}, the dimension parameter lies slightly above the rank
$n$, a gap for which rigidity is conjectured \cite[Conjecture~2.6]{ZZ24} and fails without further
structure once the gap is two \cite[Theorem~2.5]{ZZ24}. A volume comparison with the sharp
exponent $n$ (\cref{sec:volume}) closes the gap. By \cref{lem:manifold-tamed}, a closed Riemannian $n$-manifold of diameter
$D$, with $\kappa$ the negative part of its Ricci curvature times the volume measure, is such a
tamed space with $K=0$, and $k_{D^2}(\kappa)$ is the Kato constant of \cite{CMTtorus}. For $b_1=n$,
\cite{CMTtorus} gives Gromov--Hausdorff closeness to a flat torus, and a diffeomorphism under an
additional Dini-type condition; \cref{thm:maximal-rank} gives a homeomorphism without it.

Under a lower curvature bound in the sense of Alexandrov, the nilpotent structure of the fundamental
group in \cref{thm:maximal-rank} is realized by a fibre bundle at every Hirsch rank. For a compact
connected $n$-dimensional Alexandrov space of curvature at least $-1$ with Hausdorff measure, a
\emph{Bochner defect} is a measure $0\le\kappa\le(n-1)\HH^n$ for which the space is tamed with
$K=0$ (\cref{def:bochner-defect}). On a closed Riemannian manifold with $\sec\ge-1$, the
negative part of the Ricci curvature times the volume measure is a Bochner defect. MCS spaces are Perelman's spaces with multiple conical singularities
(\cref{tm:sec:morse}).

\begin{theorem}[Alexandrov Spaces with a Small Bochner Defect]\label{thm:alexandrov}
For every integer $n\ge2$ there is $q=q(n)$, and for every $D>0$ there is
$\varepsilon_{\mathrm A}=\varepsilon_{\mathrm A}(n,D)>0$, with the following property. Let $X$ be a
compact connected $n$-dimensional Alexandrov space of curvature at least $-1$, diameter at most $D$
and empty boundary, with a Bochner defect $\kappa$ such that
\begin{equation*}
 k_{D^2}(\kappa)\le\varepsilon_{\mathrm A}\qquad\text{or}\qquad
 D^2\kappa(X)/\HH^n(X)\le\varepsilon_{\mathrm A} .
\end{equation*}
Then $\pi_1(X)$ is virtually nilpotent; let $m$ be its Hirsch rank. If $m=n$, then $X$ is
homeomorphic to an $n$-dimensional infranilmanifold. If $m<n$:
\begin{enumerate}[label=\textup{(\roman*)},leftmargin=*,nosep]
\item There are a connected cover $X'\to X$ of degree at most $q$ and a locally
trivial fibre bundle $X'\to\mathsf L\backslash\mathsf N$, where $\mathsf N$ is a simply
connected nilpotent Lie group of dimension $m$ and $\mathsf L$ is a lattice in it. The fibres are
compact connected MCS spaces of dimension $n-m$ with finite fundamental group, and the fibre inclusion
and the projection give an exact sequence
$1\to\pi_1(\text{fibre})\to\pi_1(X')\to\mathsf L\to1$.
\item If $\pi_1(X)$ is torsion-free, there is a locally trivial fibre bundle
$X\to\pi_1(X)\backslash\mathsf N$, where $\pi_1(X)$ acts freely, properly and cocompactly by affine
transformations on a simply connected nilpotent Lie group $\mathsf N$ of dimension $m$. The
projection induces the identity on $\pi_1(X)$, and the fibres are compact, connected and simply
connected MCS spaces of dimension $n-m$.
\end{enumerate}
For $m=0$ the base is a point.
\end{theorem}

For spaces whose points are all regular and whose lower Ricci bound tends to zero,
\cref{thm:alexandrov} is \cite[Theorem~A]{Wan26}. Here the Kato constant enters only through the time change, and
Perelman's Morse theory for tight maps replaces the regularity assumption (\cref{app:tight}). On closed manifolds the bundles are smooth (\cref{cor:alexandrov-smooth}), and Ricci
curvature below $-1/2$ on arbitrarily fine nets is allowed (\cref{prop:ricci-nets}).

In the setting of collapsing geometry, an analogous inequality controls the drop of the first Betti number. If closed $n$-manifolds $M_i$ with a uniform Ricci curvature lower bound converge in the Gromov--Hausdorff (GH) sense to a Riemannian $m$-manifold $B$ with $m<n$, then 
\begin{equation} \label{eqn:b1drop}
b_1(M_i)-b_1(B)\le n-m\quad \text{for large}\ i,
\end{equation}
 and equality gives $M_i$ the structure of an $(n-m)$-torus bundle over $B$ \cite{HW26}. Intuitively, the above-mentioned torus theorems provide the fibres of the collapsing manifolds, and the fibre bundle structure parametrizes these tori by the base $B$. In fact, equality in \eqref{eqn:b1drop} is topologically rigid: the torus bundle is principal, and a finite cover of $M_i$ is diffeomorphic to the product of a finite cover of $B$ and $\T^{n-m}$ \cite{PWW26}.  More generally, if $X_i$ is a sequence of compact $\RCD(K,n)$ spaces converging in the measured Gromov--Hausdorff (mGH) sense \cite{Fuk87} to a limit $B$ with essential dimension $m<n$ \cite{MN19, BS20}, the inequality \eqref{eqn:b1drop} still holds for $X_i$ \cite{SRZ23}. Over a closed Riemannian manifold $B$, equality gives principal $(n-m)$-torus bundles and, on finite covers, product decompositions up to homeomorphism \cite{HP26}.
 
In the spirit of \cite{HW26, PWW26, HP26}, we study the counterpart for collapsing tamed spaces with
Kato constants tending to zero at a common scale.

Fix an integer $n\ge2$, a constant $K\le0$ and $T>0$. Let $(Z_i,d_i,\mu_i,\kappa_i)$ be tamed spaces with dimension parameter $n$ and constant $K$ (\cref{def:tamed-source}). Assume their Kato constants \eqref{eq:kato-norm} at scale $\sqrt T$ satisfy
\begin{equation}\label{eq:sequence-kato}
 k_T(\kappa_i)\longrightarrow0\qquad(i\to\infty).
\end{equation}
We assume measured Gromov--Hausdorff convergence to a compact connected base,
\begin{equation}\label{eq:sequence-mgh}
 \left(Z_i,d_i,\frac{\mu_i}{\mu_i(Z_i)}\right)
 \xrightarrow{\mathrm{mGH}}(B,d_B,\nu)\qquad(i\to\infty).
\end{equation}
For closed manifolds of bounded diameter, condition \eqref{eq:sequence-kato} is the setting of the measured compactness theory of \cite{CMT24}, which includes collapsed limits. We use essential dimension in the sense of \cite{BS20}. We write $\Tor H_1(Z;\Z)$ for the torsion subgroup of $H_1(Z;\Z)$ and
$\operatorname{inj}(B)$ for the metric injectivity radius defined in \cite[Definition~2.24]{HZ26}.

\Needspace{6\baselineskip}
\begin{theorem}[First Betti Number Drop and Torus Rigidity]\label{thm:main}
Assume \eqref{eq:sequence-kato} and \eqref{eq:sequence-mgh} with $n,K,T$ fixed as above. Then $(B,d_B,\nu)$ is $\RCD(K,n)$. Write $m$ for its essential dimension.
\begin{enumerate}[label=\textup{(\roman*)},leftmargin=*,nosep]
\item \emph{The bound.} Inequality~\eqref{eqn:b1drop} holds for $Z_i$ for all sufficiently large $i$.
\item \emph{The rigidity.} Suppose $m\ge1$, $\diam B\le D$ and $\operatorname{inj}(B)\ge\iota_0>0$. There is a threshold $\varepsilon=\varepsilon(n,m,K,T,D,\iota_0)>0$, uniform over all compact probability $\RCD(K,n)$ bases of essential dimension $m$ with these bounds. For every $i$ such that $k_T(\kappa_i)<\varepsilon$, $\dGH(Z_i,B)<\varepsilon\sqrt T$ and
\begin{equation}\label{eq:betti-equality}
 b_1(Z_i)-b_1(B)=k:=n-m,
\end{equation}
the space $Z_i$ admits a principal $\T^k$-bundle projection onto $B$. There are connected normal finite covers $Z_i'\to Z_i$ and $B_i'\to B$ with the same finite abelian deck group $\mathsf C_i$, which is a quotient of $\Tor H_1(B;\Z)$, and there is an equivariant homeomorphism
\begin{equation}\label{eq:main-product}
 Z_i'\cong B_i'\times\T^k,\qquad c(b,t)=(cb,t+\chi_i(c))
\end{equation}
for a homomorphism $\chi_i:\mathsf C_i\to\T^k$. The first projection descends to the stated bundle map. If \eqref{eq:betti-equality} holds eventually, the projections $Z_i\to B$ may be chosen to be $o(1)$-GH approximations.
\end{enumerate}
For a point base the rigidity conclusion holds with $m=0$ and the injectivity-radius condition omitted. In this case $Z_i$ is homeomorphic to $\T^n$.
\end{theorem}

\begin{remark}[A Dimensional Kato Threshold for the Bound]\label{rem:kato-threshold}
Part~(i) does not need the Kato constants to tend to zero: by \cref{thm:betti-bound}, it holds if $(Z_i,d_i)$ converge in GH distance to $B$ and $k_T(\kappa_i)\le 1/[6(n-2)]$ for all large $i$ when $n\ge3$, or $\sup_i k_T(\kappa_i)<\infty$ when $n=2$. Here $m$ is the essential dimension of a measured limit of the time-changed spaces. For $n\ge3$, bounded Kato constants alone allow an unbounded drop of the first Betti number (\cref{prop:handles}).
\end{remark}

In \cref{thm:main}(ii), the injectivity radius condition cannot be dropped, even when the base is a bi-Lipschitz sphere (\cref{ex:pillowcase}).

The basic smooth examples are closed manifolds whose Ricci curvature below $K$ is small in a normalized integral sense. For a Riemannian metric $g$, let $\lambda_{\min}(\Ric_g)$ be the smallest eigenvalue of its Ricci tensor, and put $\Ric_K^-=\max\{K-\lambda_{\min}(\Ric_g),0\}$.

\begin{corollary}[Ricci Curvature below $K$ Small in Normalized $L^p$]\label{cor:lp}
Let $n\ge2$, $p>n/2$ and $K\le0$, and let $(M_i,g_i)$ be closed connected Riemannian $n$-manifolds converging in Gromov--Hausdorff distance to a compact space $B$. If
\begin{equation}\label{eq:lp-excess}
 \delta_i:=\Bigl(\fint_{M_i}(\Ric_{K}^-)^p\,d\vol_{g_i}\Bigr)^{1/p}\longrightarrow0,
\end{equation}
with $\Ric_K^-$ computed for $g_i$, then $(M_i,d_{g_i},\vol_{g_i})$ with $\kappa_i=\Ric_K^-\vol_{g_i}$ are tamed spaces satisfying \eqref{eq:sequence-kato} for every $T>0$. After passage to a subsequence, the spaces with normalized volumes satisfy \eqref{eq:sequence-mgh}, and \cref{thm:main} applies along every such subsequence.
\end{corollary}

By \cref{lem:lp-kato}, condition \eqref{eq:lp-excess} gives $k_T(\kappa_i)=O(\delta_i)$ for every $T>0$, and \cref{cor:lp} is a parametrized counterpart of \cite{Gal88} and \cite{CMTtorus} in the collapsing setting.

We now discuss the proofs. The bound \eqref{eqn:b1drop} follows from existing RCD theory after a
time change, which multiplies lengths by $e^{w_i}$ and the
measure by $e^{2w_i}$, with $\|w_i\|_\infty\le4(\log2)k_T(\kappa_i)$. By \cref{prop:corrected-rcd}, the time-changed spaces are RCD with curvature bounds tending to $K$ and dimension parameters tending to $n$. Their bi-Lipschitz constants relative to $Z_i$ tend to one. The proof of \cref{prop:corrected-rcd} combines the time-change formulas of
\cite{HS22,CMT25,BRRT26} with the Bochner inequality on the full test domain (\cref{lem:full-core}), and upgrades
the Bakry--\'Emery conclusion of \cite[Theorem~3.6]{BRRT26} to an RCD bound
through the Sobolev-to-Lipschitz property. The result answers, for such spaces, a question
raised in \cite[Section~4]{BRRT26}, and drops the finite-measure assumption made there, as
\cite[Theorem~A]{CMT25} does for complete manifolds. The time change preserves the topology and the tangent-module rank, which is at most $n$ (\cref{rem:time-change-rank}), and under \eqref{eq:sequence-kato} it preserves the mGH limit. Hence the rank-sensitive estimate of \cite[Theorem~5]{SRZ23} gives the bound (\cref{thm:betti-bound}). On complete noncompact tamed spaces with $n\ge3$, $K=0$ and $(n-2)k_\infty(\kappa)<1$, for
the elliptic Kato constant $k_\infty$, the time change keeps a Bochner inequality of dimension $n$ with
a bounded drift (\cref{lem:drift-bochner}), which gives volume comparison with the exponent $n$ on all
covers (\cref{prop:noncompact-volume}). Counting deck transformations then gives $b_1\le n-1$, with
equality only for flat models \cite{Ye23}, and $b_1\le n-3$ if $\kappa\ne0$; with \cite{HKX}, it also bounds
$b_1$ plus the dimension of the space of harmonic functions of linear growth by $n+1$
(\cref{cor:noncompact}).

In dimensions $n>2$, the time change generally gives a dimension parameter $N>n$. For a nonconstant
$w$ on a smooth $n$-manifold $(M,g)$ and $g_w=e^{2w}g$, the time-changed measure
$e^{2w}\vol_g=e^{-(n-2)w}\vol_{g_w}$ is not a constant multiple of $\HH^n$, so the time-changed space is not
$\RCD(K',n)$ for any $K'$ \cite[Theorem~1.3]{BGHZ23}. The excess comes from the drift
$(n-2)\nabla w$, and removing the weight would require Hessian control of $w$, which a small Kato constant
does not give. Nevertheless, the effect of the drift on volume can be controlled, giving volume
comparison with the sharp exponent $n$ (\cref{sec:volume}).

The proofs of \cref{thm:maximal-rank,thm:alexandrov} pass to the limits of the universal covers of
spaces whose Kato constants tend to zero; after the time change, these covers are $\RCD$ spaces with almost
nonnegative Ricci curvature (\cref{lem:cover-limits}). At maximal Hirsch rank the limit is Euclidean,
the volume comparison with the sharp exponent makes the covers Reifenberg flat at all smaller scales,
and the singular fibration theorem of \cite{Hua26}, with a point as base, identifies the space.
\Cref{rem:general-bases} sketches how, through the time change, that theorem extends to
collapsing tamed spaces with Reifenberg local covers over general bases.

At maximal drop in \cref{thm:main}, the results of \cite{HP26} do not apply:
\cite[Theorem~1.2(v) and Corollary~9.1]{HP26} need the $b_1$ drop to equal the drop of the
dimension parameter, and their lemmas use the noncollapsed theory of $\RCD(K,n)$ spaces; after the
time change, the drop of the dimension parameter is $N-m>n-m$. The volume comparison with the sharp exponent shows that the $Z_i$
behave like noncollapsed $\RCD(K,n)$ spaces where it matters: for each
$\varepsilon>0$, the flatness modulus in dimension $n$ of their maximal abelian covers (\cref{def:base}) is
eventually at most $\varepsilon$ at a common radius, so that glued almost harmonic
maps are bi-H\"older charts (\cref{thm:canonical-chart}). The passage from maximal drop to uniform flatness has three steps:
\begin{enumerate}[label=\textup{(\arabic*)},leftmargin=*,nosep]
\item \emph{Full rank.} As the drop is at most the tangent-module rank minus $m$,
equality \eqref{eq:betti-equality} forces rank $n$ (\cref{cor:rank-saturation}).
\item \emph{Sharp exponent.} On the time-changed spaces, the drift $(n-2)\nabla w_i$, kept
as a first-order term, leaves a Bochner inequality of dimension exactly $n$ and changes
volume ratios by a factor $1+O(k_T(\kappa_i))$ (\cref{prop:entropy-volume}). Since $w_i\to0$ uniformly, this
passes to the $\mu_i$ (\cref{prop:sharp-volume}), which at full rank are constant multiples of $\HH^n$
(\cref{prop:measure-rigidity}).
\item \emph{From one scale to all scales.} On the covers, harmonic
coordinates give almost maximal volume at one scale, and the bounds with exponent $n$
carry it to all smaller scales (\cref{lem:volume-propagation}), which gives
the flatness (\cref{prop:uniform-reifenberg}).
\end{enumerate}

The other inputs of \cite{HP26} are transported from the time-changed spaces: harmonic
coordinates are the same for both metrics, and the chart criterion of \cite[Corollary~4.8]{HP23}
transfers to the original metric (\cref{thm:canonical-chart}). \Cref{sec:product}
then reruns the construction of \cite{HP26}, whose steps on the limit of the covers carry over because this
limit is exactly $\RCD(K,n)$.

The injectivity radius of the base enters only through \cite[Theorem~1.1]{HZ26}. Its positivity makes $B$ a closed smooth manifold with a H\"older continuous Riemannian metric. Hence the tangents of $B$ are Euclidean, which gives full rank (\cref{cor:rank-saturation}) and a free action of the limit group on the limit of the covers (\cref{lem:equality-cover}). Moreover, the maps are glued in smooth charts of $B$ in which distances are almost Euclidean (\cref{lem:target-model}). The lower bound $\iota_0$ is used once: bases with fixed bounds form a compact class, which makes the threshold uniform.

The paper is organized as follows. \Cref{sec:prelim} collects
definitions and analytic tools. \Cref{sec:gauges} proves
\cref{prop:corrected-rcd} and the bound \eqref{eqn:b1drop},
and \cref{sec:volume} the volume comparison and flatness outlined above.
\Cref{sec:small} proves \cref{thm:maximal-rank,thm:alexandrov}, using \cref{app:tight}, and
\cref{sec:product} constructs the charts and completes the proof of \cref{thm:main}. \Cref{sec:examples} proves
\cref{cor:lp} and collects the examples cited above. The bound \eqref{eqn:b1drop} needs only \cref{sec:prelim,sec:gauges}, on which \cref{sec:examples} also depends; \cref{sec:volume,sec:product} concern maximal drop, \cref{sec:small} uses \cref{lem:volume-propagation} and the point case of \cref{thm:main}, and \cref{sec:noncompact} uses \cref{prop:entropy-volume,prop:cover-transfer}.

\section{Preliminaries}\label{sec:prelim}

This section fixes the definitions and the tools used throughout: Dirichlet
forms and the Kato class (\cref{sec:setting}), tamed spaces and the
regularity of their heat semigroups (\cref{sec:tamed}), and Reifenberg flatness
and splitting maps (\cref{sec:splitting}).

\subsection{Dirichlet Forms and the Kato Class}\label{sec:setting}
We fix the notation for Dirichlet forms and define the Kato class.
Let $(Z,d,\mu)$ be a metric measure space whose closed balls are compact, with $\mu$ a
full-support Radon measure; we use its Sobolev space $W^{1,2}(Z)$ \cite[Section~2.1]{Gigli18}
and Cheeger energy \cite{Cheeger99}. The main case is a compact $Z$ with finite $\mu$.
Let $\mathcal E$ be a strongly local regular
Dirichlet form on $L^2(Z,\mu)$ with domain $\mathcal F=W^{1,2}(Z)$ and carr\'e du champ
$\Gamma$, so that $\mathcal E(f,g)=\int_Z\Gamma(f,g)\,d\mu$, and let $\mathcal F_{\mathrm{loc}}$
consist of the functions that agree on each bounded open set with an element of $\mathcal F$.
We write $\Gamma(f)=\Gamma(f,f)$
($|\nabla f|^2$ in the Riemannian case), $\Delta$ for the $L^2$-generator of $\mathcal E$,
with domain $\mathcal D(\Delta)$, and $\mathcal P_t=e^{t\Delta}$ for the heat semigroup.
Capacity, polar sets, quasi-everywhere statements and quasi-continuity refer to
$\mathcal E$ \cite[Section~2.1]{FOT11}. We write $\widetilde f$ for the quasi-continuous
representative of $f\in\mathcal F$, unique up to a polar set
\cite[Theorem~2.1.3 and Lemma~2.1.4]{FOT11}, and $\qsup_{x\in Z}f(x)$ for the least $c$
such that $f\le c$ quasi-everywhere.
For bounded $f,g,h\in\mathcal F$, the carr\'e du champ satisfies
\begin{equation}\label{eq:carre-du-champ}
 2\int_Z h\Gamma(f,g)\,d\mu
 =\mathcal E(f,hg)+\mathcal E(g,hf)-\mathcal E(fg,h),
\end{equation}
and $f\in\mathcal F$ lies in $\mathcal D(\Delta)$ exactly when some
$\Delta f\in L^2(\mu)$ satisfies
\begin{equation}\label{eq:dirichlet-form}
 \mathcal E(f,g)=-\int_Z(\Delta f)g\,d\mu\qquad(g\in\mathcal F).
\end{equation}
For $\alpha>0$ put $\mathcal E_\alpha(f,g)=\mathcal E(f,g)+\alpha\int_Zfg\,d\mu$.

A nonnegative Radon measure $\kappa$ is smooth if it charges no polar set; as closed balls
are compact, the nest condition of \cite{FOT11} is then automatic, and quasi-everywhere
identities between quasi-continuous representatives hold $\kappa$-almost everywhere.
The Revuz correspondence \cite[Theorems~5.1.3--5.1.4]{FOT11} assigns to
each smooth measure $\kappa$ a positive continuous additive functional (PCAF)
$A^\kappa=(A_t^\kappa)_{t\ge0}$ of the diffusion $\mathbf X=(\mathbf X_t)_{t\ge0}$ associated with
$\mathcal E$ \cite[Chapter~7]{FOT11}: along each path, $A_t^\kappa$ is the amount of
$\kappa$ collected up to time $t$. For example, $A_t^\mu=t$ up to the lifetime of $\mathbf X$, and $A_t^\kappa=\int_0^t\frac{d\kappa}{d\mu}(\mathbf X_s)\,ds$ if
$\kappa\ll\mu$ with bounded density, while a $\kappa$ singular with respect to $\mu$, such as a
surface measure, gives a local time. We write $\mathbb P_x$ and $\mathbb E_x$ for the
law and the expectation of $\mathbf X$ with $\mathbf X_0=x$, so that $x\mapsto\mathbb E_xf(\mathbf X_t)$ is a
quasi-continuous version of $\mathcal P_tf$ for bounded Borel $f$.
The PCAF $A^\kappa$ is tied to $\kappa$ by the Revuz formula
\begin{equation}\label{eq:revuz}
 \int_Z f\,d\kappa
 =\lim_{t\downarrow0}\frac1t\int_Z
 \mathbb E_x\!\left[\int_0^t f(\mathbf X_s)\,dA_s^\kappa\right]d\mu(x)
 \qquad(f\ge0\ \text{bounded Borel}).
\end{equation}

\begin{definition}[Kato Constant and Kato Class]\label{def:kato}
For a nonnegative smooth Radon measure $\kappa$, its Kato constant at
time $t>0$ is
\begin{equation}\label{eq:kato-norm}
 k_t(\kappa)=\qsup_{x\in Z}\mathbb E_x A_t^\kappa.
\end{equation}
The measure $\kappa$ belongs to the Kato class if $k_t(\kappa)\to0$
as $t\downarrow0$ \cite[Definition~2.21]{ERS22}.
\end{definition}

Since $A^\kappa$ is nondecreasing and additive, the Markov property shows
that $t\mapsto k_t(\kappa)$ is nondecreasing and
$k_{s+t}(\kappa)\le k_s(\kappa)+k_t(\kappa)$; hence
\begin{equation}\label{eq:kato-subadditive}
 k_t(\kappa)\le\lceil t/s\rceil\,k_s(\kappa)\qquad(s,t>0).
\end{equation}

The Kato-class condition supplies the trace and exponential-moment bounds.
In the next lemma, measures of finite energy integral are those of \cite[Section~2.2]{FOT11},
and $\sigma$ is infinitesimally form bounded if for every $\varepsilon>0$ there is
$C_\varepsilon$ with
$\int_Z|\widetilde u|^2\,d\sigma\le\varepsilon\,\mathcal E(u,u)+C_\varepsilon\|u\|_2^2$
for all $u\in\mathcal F$.
\begin{lemma}[Kato Trace Bound]\label{lem:kato-trace}
For a nonnegative measure $\sigma$ in the Kato class and $\alpha\ge0$, set
$R_\alpha\sigma(x)=\mathbb E_x\int_0^\infty e^{-\alpha t}\,dA_t^\sigma$ and
$\hat k_\alpha(\sigma)=\qsup_ZR_\alpha\sigma$. Then
$\hat k_\alpha(\sigma)\le k_s(\sigma)/(1-e^{-\alpha s})$ for $\alpha,s>0$,
$\hat k_0(\sigma)=k_\infty(\sigma):=\sup_{t>0}k_t(\sigma)$, and if $\hat k_\alpha(\sigma)<\infty$,
every $u\in\mathcal F$ satisfies
\begin{equation}\label{eq:kato-trace}
 \int_Z|\widetilde u|^2\,d\sigma
 \le \hat k_\alpha(\sigma)
           \bigl(\mathcal E(u,u)+\alpha\|u\|_2^2\bigr).
\end{equation}
Consequently $\sigma$ is infinitesimally form bounded, and its restrictions to bounded sets
have finite energy integral. If $\lambda>0$ and $\lambda k_s(\sigma)<1$, then
$\qsup_{x\in Z}\mathbb E_xe^{\lambda A_s^\sigma}\le(1-\lambda k_s(\sigma))^{-1}$. Every
finite multiple of $\sigma$ has finite exponential PCAF moments on every bounded time
interval.
\end{lemma}
\begin{proof}
Write $A=A^\sigma$. For $x$ outside a properly exceptional set, which quasi-suprema ignore,
the Markov property and the additivity of $A$ hold and
$\mathbb E_xA_t\le k_t(\sigma)$ for the times used below. Additivity and the Markov
property at time $js$ give $\mathbb E_x[A_{(j+1)s}-A_{js}]=\mathbb E_x\mathbb E_{\mathbf X_{js}}A_s\le k_s(\sigma)$;
bounding $e^{-\alpha t}$ by $e^{-\alpha js}$ on $[js,(j+1)s]$ and summing over $j\ge0$
gives the bound on $R_\alpha\sigma$. As $R_\alpha\sigma(x)=\alpha\int_0^\infty e^{-\alpha t}\mathbb E_xA_t\,dt$ increases to
$\sup_t\mathbb E_xA_t$ as $\alpha\downarrow0$, and rational $t$ suffice by monotonicity,
$\hat k_0(\sigma)=k_\infty(\sigma)$. By the Revuz correspondence
\cite[Theorems~5.1.3--5.1.4]{FOT11}, $R_\alpha\sigma$ is the $\alpha$-potential of $\sigma$ for
$\alpha>0$: $\int_Z\widetilde{(\alpha-\Delta)^{-1}h}\,d\sigma=\int_ZhR_\alpha\sigma\,d\mu$ for
bounded Borel $h\ge0$, so \eqref{eq:kato-trace} is \cite[Theorem~3.1]{SV96}; for $\alpha=0$, let
$\alpha\downarrow0$ and use $\hat k_\alpha(\sigma)\le\hat k_0(\sigma)$. With $s=1/\alpha$ in
both bounds, $\int_Z|\widetilde u|^2\,d\sigma$ is at most
$(1-e^{-1})^{-1}k_{1/\alpha}(\sigma)\,\mathcal E_\alpha(u,u)$, where $k_{1/\alpha}(\sigma)\to0$
as $\alpha\to\infty$ by the Kato-class condition; this is infinitesimal form boundedness. On a
bounded set, $\sigma$ is finite, so Cauchy--Schwarz in $L^2(\sigma)$ bounds the integral of
$|\widetilde u|$ over it by a multiple of $\mathcal E_\alpha(u,u)^{1/2}$; thus the restriction of
$\sigma$ to it has finite energy integral \cite[Section~2.2]{FOT11}.

The exponential-moment bound is Khasminskii's lemma. Put $a=k_s(\sigma)$. As $A$ is
continuous and nondecreasing, $A_s^j/j!=\int_0^s(A_s-A_t)^{j-1}/(j-1)!\,dA_t$, and the
Markov property at time $t$ gives $\mathbb E_x[A_s^j/j!]\le a^{j-1}\mathbb E_xA_s\le a^j$ by
induction on $j$; summing over $j$ gives $\mathbb E_xe^{\lambda A_s}\le(1-\lambda a)^{-1}$.
As the PCAF of $\lambda\sigma$ is $\lambda A$, the last assertion follows: for $s$ so small
that $\lambda a<1$, the Markov property at the times $s,2s,\dots$ gives
$\mathbb E_xe^{\lambda A_t}\le(1-\lambda a)^{-l}$ for $t\le ls$.
\end{proof}

For $\sigma$ as in \cref{lem:kato-trace}, $\alpha>0$ and $0\le\nu\le C\sigma$ with bounded
support, the finite-energy potential $U_\alpha\nu\in\mathcal F$ is therefore characterized by
\begin{equation}\label{eq:finite-energy-potential}
 \mathcal E_\alpha(U_\alpha\nu,h)
                =\int_Z\widetilde h\,d\nu\quad(h\in\mathcal F).
\end{equation}
Its quasi-continuous representative equals the PCAF potential
$R_\alpha\nu$ quasi-everywhere, by the finite-energy part of the
Revuz correspondence. A zero Kato constant at one positive time forces $A^\sigma=0$, by
additivity, and hence $\sigma=0$, by the uniqueness in this correspondence.

\subsection{Tamed Spaces}\label{sec:tamed}
This subsection defines tamed spaces, compares their curvature condition
with the Bakry--\'Emery condition of RCD spaces, and proves the regularity of
their heat semigroups.
For $\kappa$ in the Kato class and $K\le0$, put
$\rho=\kappa+|K|\mu$. For $c>0$, let $\Delta_{c\rho}$ be the
self-adjoint generator of the form
\begin{equation}\label{eq:perturbed-form}
 \mathcal E^{[-c\rho]}(f,g)
 =\mathcal E(f,g)-c\int_Z\widetilde f\,\widetilde g\,d\rho,
 \qquad \mathcal D(\mathcal E^{[-c\rho]})=\mathcal F,
\end{equation}
which is closed and lower semibounded by \cref{lem:kato-trace}.
For an integer $n\ge2$, the Bakry--\'Emery condition $\BE_2(K\mu-\kappa,n)$
means
\begin{equation}\label{eq:full-taming}
 \frac12\int_Z\Gamma(f)\Delta_{2\rho}\phi\,d\mu
 -\int_Z\phi\Gamma(f,\Delta f)\,d\mu
 \ge\frac1n\int_Z\phi(\Delta f)^2\,d\mu
\end{equation}
for $(f,\phi)$ in the full test domain: $f\in\mathcal D(\Delta)$, $\Delta f\in\mathcal F$,
$0\le\phi\in\mathcal D(\Delta_{2\rho})\cap L^\infty$ and $\Delta_{2\rho}\phi\in L^\infty$.

\begin{definition}[Tamed Metric Measure Space]\label{def:tamed-source}
A tamed metric measure space, or tamed space, of integer dimension
parameter $n\ge2$ and constant $K\le0$ (a special case of the tamed
spaces of \cite{ERS22}) is a compact connected length
space $(Z,d)$, equipped with a finite full-support measure $\mu$ and
a measure $\kappa$, satisfying the following conditions:
\begin{enumerate}[label=\textup{(\roman*)},leftmargin=*,nosep]
\item \emph{Cheeger energy.} The Cheeger energy is quadratic (that is,
$(Z,d,\mu)$ is infinitesimally Hilbertian) and induces a strongly
local regular Dirichlet form $\mathcal E$ on $L^2(Z,\mu)$, with domain
$\mathcal F=W^{1,2}(Z)$ and carr\'e du champ $\Gamma$.
\item \emph{Sobolev-to-Lipschitz property.} For $f\in\mathcal F$ and
$L\ge0$, if $\Gamma(f)\le L^2$ holds $\mu$-almost everywhere, then $f$ has an
$L$-Lipschitz representative.
\item \emph{Kato-class measure and curvature bound.} The measure $\kappa$ is
nonnegative, smooth, Radon and in the Kato class, and
$\BE_2(K\mu-\kappa,n)$ holds on the full test domain.
\end{enumerate}
\end{definition}

A \emph{complete tamed space} satisfies the same conditions, with $(Z,d)$ a connected length
space whose closed balls are compact and $\mu$ a full-support Radon measure. Tamed spaces are
compact unless called complete; the results of the rest of this section and of \cref{sec:time-change,sec:rcd-bound}
hold for complete tamed spaces, and \cref{sec:noncompact} applies them.

Replacing $(\mu,\kappa)$ by $(c\mu,c\kappa)$, $c>0$, scales the form by $c$ and
preserves its generator, carr\'e du champ and diffusion, and, by \eqref{eq:revuz}, the
PCAF. So the conditions of \cref{def:tamed-source} still hold and, with the form and
reference measure as superscripts,
\begin{equation}\label{eq:kato-normalisation}
 k_t^{(c\mu,c\mathcal E)}(c\kappa)
                  =k_t^{(\mu,\mathcal E)}(\kappa).
\end{equation}
For $r>0$, the Cheeger energy of $(Z,rd,\mu)$ is $r^{-2}$ times that of $(Z,d,\mu)$, so its
carr\'e du champ and generator are $r^{-2}\Gamma$ and $r^{-2}\Delta$, and its diffusion is
the original one run at speed $r^{-2}$. By \eqref{eq:revuz}, the Kato constant of
$r^{-2}\kappa$ at time $t$ is then $k_{t/r^2}(\kappa)$, so we also call $k_t(\kappa)$ the Kato
constant at scale $\sqrt t$. Conditions~(i) and~(ii) are scale invariant, and
\eqref{eq:full-taming} for $(Z,rd,\mu,r^{-2}\kappa)$ with constant $r^{-2}K$ is that for
$(Z,d,\mu,\kappa)$ multiplied by $r^{-4}$; so $(Z,rd,\mu,r^{-2}\kappa)$ is a tamed space with
dimension parameter $n$ and constant $r^{-2}K$.

Condition~(i) \cite[Section~2.3.4]{Gigli18} gives differentials an inner product. On any metric measure space, the differentials $df$, $f\in\mathcal F$, generate the cotangent module, an $L^\infty(\mu)$-module in which the pointwise norm $|df|$ is the minimal weak upper gradient of $f$ \cite{Gigli18}; the latter is defined through the metric speed $|\dot\gamma|_d$ of absolutely continuous curves $\gamma$ \cite{Amb90}. Under~(i), $|df|^2=\Gamma(f)$, which polarizes to $\langle df,dg\rangle=\Gamma(f,g)$. The tangent module is the dual of the cotangent module, with $\nabla f$ dual to $df$. Its rank \cite[Definition~1.4.3 and Proposition~1.4.5]{Gigli18} is at most $n$ under~(iii) \cite[Proposition~5.14]{Braun24}, and the tamed space is of rank $n$ if equality holds almost everywhere. Hessians and traces also refer to the tangent module \cite{Braun24}, and all of them are defined only $\mu$-almost everywhere.

Condition~(ii) ties the energy to the metric: the energy carries the curvature bound and is
kept by the time change of \cref{sec:gauges}, and the metric determines $b_1$. It holds on
closed Riemannian manifolds, where both come from one tensor, and cannot be dropped
(\cref{prop:wedge}). A space has the local Sobolev-to-Lipschitz property if every locally
Sobolev function $f$ on an open set $U$ with $\Gamma(f)\le L^2$ almost everywhere on $U$ has a
continuous representative that is $L$-Lipschitz along every minimizing geodesic in $U$.

Condition~(iii) asks only that $\kappa$ be in the Kato class, without a bounded density,
the strong Feller property or a Dini-type condition; in particular $\kappa$ may be singular with respect
to $\mu$ (\cref{prop:seam}).

Condition \eqref{eq:full-taming} is the condition $\BE_q$ of \cite[Definition~4.8]{Braun24} with $q=2$, whose
weight $|\nabla f|^{q-1}$ should read $|\nabla f|^{q-2}$ by homogeneity in $f$ and
\cite[Proposition~4.20]{Braun24}, restricted to bounded $\phi$ as in \cite[Definition~3.5]{ERS22} and
\cite[Definition~2.8]{BRRT26}. The results of \cite{Braun24} used here rest on that condition only
through \cite[Section~6]{ERS22}, which assumes it in this form. In the normalization of
\cite[Proposition~4.20 and (4.3)]{Braun24}, the carr\'e du champ of \cite{ERS22} is
$2\Gamma$ and its taming distribution is $-2\rho$, and the inequality of
\cite[Definition~3.5]{ERS22} divided by four is \eqref{eq:full-taming}.

We write $\RCD(K,N)$ also for $\RCD^*(K,N)$: for finite $N$
they coincide, by \cite{CM21} for finite measures and \cite{Li24}
for locally finite measures. Let $(Z,d,\mu)$, with $\mu$ a full-support Radon measure, be a
connected length space whose closed balls are compact and that
satisfies conditions~(i) and~(ii) of \cref{def:tamed-source}. For constants $K_0\in\R$ and
$N\in(0,\infty]$, the Bakry--\'Emery condition $\BE_2(K_0,N)$ is the
Bochner inequality
\begin{equation*}
 \frac12\int_Z\Gamma(f)\Delta\phi\,d\mu-\int_Z\phi\,\Gamma(f,\Delta f)\,d\mu
 \ge K_0\int_Z\phi\,\Gamma(f)\,d\mu+\frac1N\int_Z\phi(\Delta f)^2\,d\mu
\end{equation*}
for every $f\in\mathcal D(\Delta)$ with $\Delta f\in\mathcal F$ and every
nonnegative $\phi\in\mathcal D(\Delta)\cap L^\infty$ with
$\Delta\phi\in L^\infty$, where $1/N=0$ if $N=\infty$. For finite $N$ it is
$\BE(K_0,N)$ of \cite[Definition~4.7]{EKS15}, and on such a
space it implies $\RCD(K_0,N)$ \cite[Proposition~4.9 and Theorem~4.19]{EKS15}.
The remaining hypothesis of \cite[Assumption~4.2]{EKS15}, an integrability
condition on $\mu$, holds if $Z$ is compact, and in general it follows from \cite[Theorem~1.4]{Pic26},
as $\BE_2(K_0,N)$ implies $\BE_2(K_0,\infty)$.

The calculations use the bounded-Laplacian test class
\begin{equation}\label{eq:bounded-test-core}
 \mathcal T=\{f\in\mathcal D(\Delta)\cap L^\infty:
    \Gamma(f)\in L^\infty,\quad \Delta f\in\mathcal F\cap L^\infty\}.
\end{equation}
For $f\in\mathcal T$, \cite[Proposition~4.20]{Braun24} gives
$\Gamma(f)\in\mathcal F$ (see also \cite[Lemma~6.4]{ERS22}) and the tamed
self-improvement
\begin{equation}\label{eq:measure-bochner}
 \boldsymbol\Gamma_2(f)
 :=\tfrac12\boldsymbol\Delta\Gamma(f)-\Gamma(f,\Delta f)\mu
 \ge K\Gamma(f)\mu-\widetilde{\Gamma(f)}\kappa
                  +\tfrac1n(\Delta f)^2\mu,
\end{equation}
where $\boldsymbol\Delta$ is the measure-valued generator, the operator of
\cite[Section~4.2.2]{Braun24} without potential.
A local test function on an open set $U$ is a function on $U$ that
agrees near each point of $U$ with an element of the class $\mathcal T$
of \eqref{eq:bounded-test-core} for the form at hand; measure
inequalities for it are tested against nonnegative bounded Sobolev
functions with compact support in $U$.

\begin{lemma}[Regularity of the Heat Semigroup]\label{lem:original-heat}
On a complete tamed space, let
\begin{equation*}
 S_th(x)=\mathbb E_x[e^{2A_t^\rho}h(\mathbf X_t)],
\end{equation*}
with $\rho=\kappa+|K|\mu$.
For $t>0$ and bounded $h\in L^2(Z,\mu)$,
\begin{equation}\label{eq:original-reverse-poincare}
 \Gamma(\mathcal P_th)\le\frac{\|S_t\|_{\infty\to\infty}}{2t}
                       \|h\|_\infty^2.
\end{equation}
Thus $\mathcal P_th$ has a unique Lipschitz representative; for bounded Borel $h$, so does
$x\mapsto\mathbb E_xh(\mathbf X_t)$, up to a polar set, with Lipschitz constant at most
$(\|S_t\|_{\infty\to\infty}/2t)^{1/2}\|h\|_\infty$.
\end{lemma}
\begin{proof}
The argument is that of \cite[Theorem~3.6]{ERS22} and \cite[Section~4.2.1]{Braun24},
and we recall it in our normalization. The measure $\rho$ is in the Kato class, since
$A_t^\rho\le A_t^\kappa+|K|t$ gives $k_t(\rho)\le k_t(\kappa)+|K|t$. By \cref{lem:kato-trace},
every multiple of $\rho$ is therefore moderate \cite[Definition~2.13]{ERS22}, so that
$\|S_t\|_{\infty\to\infty}<\infty$, and, for a point $o$, the restrictions of $\rho$ to the open balls
$B_j(o)$, a quasi-open nest, have finite energy integral. By
\cite[Theorem~2.47 and Corollary~2.50]{ERS22}, $S_t$ is then the semigroup of the closure of a
form that agrees with
$\mathcal E^{[-2\rho]}$ of \eqref{eq:perturbed-form} on a subspace dense in $\mathcal F$; as
\eqref{eq:kato-trace} makes the two form norms equivalent, $S_t=e^{t\Delta_{2\rho}}$.

Fix a bounded admissible $\phi\ge0$ in \eqref{eq:full-taming}; each $S_s\phi$ is
admissible, and $\Delta_{2\rho}S_s\phi=S_s\Delta_{2\rho}\phi$. For $f\in\mathcal F$,
\eqref{eq:full-taming} applied to $\mathcal P_{t-s}f$ and $S_s\phi$ shows that
$s\mapsto\int_Z(S_s\phi)\,\Gamma(\mathcal P_{t-s}f)\,d\mu$ is continuous and nondecreasing
on $[0,t]$. Comparing its endpoints, using the symmetry of $S_t$ and the fact that bounded
positive resolvents of $\Delta_{2\rho}$ form a separating class, gives the gradient estimate
$\Gamma(\mathcal P_tf)\le S_t\Gamma(f)$. For bounded $h$ and $0<s<t$,
\eqref{eq:carre-du-champ}, \eqref{eq:dirichlet-form} and \eqref{eq:perturbed-form} give
\begin{equation*}
 \frac{d}{ds}\int_Z(S_s\phi)(\mathcal P_{t-s}h)^2\,d\mu
 =2\int_Z(S_s\phi)\,\Gamma(\mathcal P_{t-s}h)\,d\mu
  +2\int_Z\bigl(\widetilde{\mathcal P_{t-s}h}\bigr)^2\,\widetilde{S_s\phi}\,d\rho .
\end{equation*}
The last term is nonnegative, and, by the gradient estimate at time $s$ and the symmetry of
$S_s$, the first is at least $2\int_Z\phi\,\Gamma(\mathcal P_th)\,d\mu$. Integrating over
$(0,t)$ and using the same separating class gives
\begin{equation*}
 2t\,\Gamma(\mathcal P_th)\le S_t(h^2)-(\mathcal P_th)^2\le\|S_t\|_{\infty\to\infty}\|h\|_\infty^2
\end{equation*}
almost everywhere, which is \eqref{eq:original-reverse-poincare}. Finally,
$\mathcal P_th\in\mathcal F$ has bounded $\Gamma(\mathcal P_th)$, so the Sobolev-to-Lipschitz
property gives a Lipschitz representative, unique because $\mu$ has full support. For bounded
Borel $h$, apply this to $h\mathbf 1_{B_j}$ for balls $B_j$ exhausting $Z$: the representatives
are uniformly Lipschitz and, by monotone convergence on the positive and negative parts of $h$,
converge off a polar set to $x\mapsto\mathbb E_xh(\mathbf X_t)$.
\end{proof}

\subsection{Reifenberg Flatness and Splitting Maps}\label{sec:splitting}
Two notions give the manifold structure and the charts at maximal
drop: Reifenberg flatness, a purely metric condition, and splitting maps,
which need a carr\'e du champ. We state them for a general space $X$.
Below, $\dGH$ is the Gromov--Hausdorff distance and $\overline B_s(x)$ a
closed ball.

\begin{definition}[Reifenberg Flatness with Vanishing Constant]\label{def:base}
Let $U$ be an open subset of a length space $X$ and $m\ge1$. The flatness
modulus of $U$ in dimension $m$ is
\begin{equation}\label{eq:base-reifenberg}
 \omega_U(r):=\sup_{x\in U,\ 0<s\le r}
 \frac{\dGH\bigl(\overline B_s^X(x),\overline B_s^{\R^m}(0)\bigr)}{s}
 \qquad(r>0),
\end{equation}
and $U$ is Reifenberg flat with vanishing constant in
dimension $m$ if $\omega_U(r)\to0$ as $r\downarrow0$. A one-point space also
counts as Reifenberg flat with vanishing constant, in dimension $m=0$.
\end{definition}

A closed manifold with a continuous Riemannian metric satisfies this condition, by comparison on small
coordinate balls with the metric frozen at the centre, uniformly by compactness. At maximal
drop we use the vanishing modulus on the base $B$ (\cref{cor:rank-saturation}).

\begin{theorem}[Metric Reifenberg Theorem]\label{thm:reifenberg}
For every integer $n\ge1$ there is $\varepsilon_n>0$ with the following
property. Let $(X,d)$ be a complete length space, $x\in X$ and $r>0$, and
suppose that the flatness modulus of $B_r(x)$ in dimension $n$ satisfies
$\omega_{B_r(x)}(r)\le\varepsilon_n$. Then $B_{r/2}(x)$ is a topological $n$-manifold: each of its points has a
neighbourhood homeomorphic to an open subset of $\R^n$.
\end{theorem}

This is the local Reifenberg theorem \cite[Appendix~A]{CC97}
in the form of \cite[Theorem~2.6]{GV25}, with $\varepsilon_n\le\varepsilon(n)$ and
$M(n)\varepsilon_n<1$ for the constants there, applied at each $y\in B_{r/2}(x)$ after
rescaling $d$ by $2/r$. Here closed balls of a length space are the closures of open balls,
and the bi-H\"older map given by that theorem is a homeomorphism onto a neighbourhood of $y$.

Charts come from almost harmonic maps, which we quantify as follows on a
metric measure space $(X,d,\mu)$ with a carr\'e du champ $\Gamma$, such as the
spaces of \cref{sec:tamed} and their covers. A locally Sobolev function $f$ on
an open set $U\subset X$ is in the local weak
Laplacian domain if there is $g\in L^1_{\mathrm{loc}}(U)$ with
$\int\Gamma(f,\phi)\,d\mu=-\int g\phi\,d\mu$ for every Lipschitz $\phi$
with compact support in $U$; then $\Delta f=g$, and a map is in this
domain if its components are. The Gram matrix of a locally Sobolev map
$F=(F^1,\ldots,F^l)$ is
\begin{equation}\label{eq:gram}
 G_F=(\Gamma(F^a,F^b))_{a,b=1}^l,
\end{equation}
and $|DF|_{\mathrm{op}}$, the operator norm of its differential, is the
square root of the largest eigenvalue of $G_F$. The Gram error of an
$\R^l$-valued map $F$ on a ball is the mean of $|G_F-I_l|$ over it. For
$\vartheta>0$, a harmonic map $h:B_s(y)\to\R^l$ is a $\vartheta$-splitting
map, as in \cite[Section~2.1]{HP26}, if $|Dh|_{\mathrm{op}}\le2$ and its Gram error on $B_s(y)$ is at
most $\vartheta$. Harmonic maps of this kind are
constructed on the covers in \cref{lem:harmonic-transfer}.

\section{From Kato to RCD Bounds and the First Betti Number Drop}\label{sec:gauges}

A time change keeps the energy and changes the metric and the measure. With a continuous
weight $w$, chosen so that the terms with $\kappa$ cancel, it converts
\eqref{eq:full-taming} to the constant bound $\RCD(K-c_*,N)$, where both $c_*=4(\log2)a/T$
and $N-n$ are proportional to $a=k_T(\kappa)$, provided $a$ is small when $n>2$
(\cref{prop:corrected-rcd}). The bound on the first Betti number drop then follows from
\cite[Theorem~5]{SRZ23} (\cref{thm:betti-bound}). \Cref{sec:time-change} constructs the
weight and the time-changed space, \cref{sec:rcd-bound} proves the RCD bound, first for
test functions with bounded Laplacian and then on the full test domain, and
\cref{sec:betti-drop} passes to limits. The time change needs neither compactness nor finite
measure, and \cref{sec:noncompact} applies it to complete noncompact tamed spaces with a small
elliptic Kato constant.

\subsection{The Continuous Time Change}\label{sec:time-change}

We construct the weight of the time change (\cref{lem:gauge}) and identify
the time-changed space (\cref{lem:continuous-time-change}). The weight is
built from PCAF potentials, because a heat density, defined only up to
$\mu$-null sets in its second variable, cannot be integrated against an
arbitrary singular $\kappa$.
\begin{lemma}[A Continuous Weight for the Time Change]\label{lem:gauge}
Let $(Z,d,\mu,\kappa)$ be a complete tamed space, let $\alpha\ge0$, and let $\lambda>0$
satisfy $\lambda\hat k_\alpha(\kappa)<1$, with $R_\alpha$ and $\hat k_\alpha$ as in
\cref{lem:kato-trace}. Up to polar sets there is a unique bounded solution $v$ of
\begin{equation*}
 v=1+\lambda R_\alpha(v\kappa),
\end{equation*}
and $v$ has a uniformly continuous representative, which we use. Moreover
\begin{equation}\label{eq:gauge-bounds}
 1\le v\le\frac1{1-\lambda\hat k_\alpha(\kappa)},
 \qquad w:=\lambda^{-1}\log v\in C(Z)\cap\mathcal F_{\mathrm{loc}},
 \qquad 0\le w\le\frac{-\log(1-\lambda\hat k_\alpha(\kappa))}{\lambda}.
\end{equation}
The function $w$ satisfies
\begin{equation}\label{eq:gauge-equation}
 \begin{split}
 \boldsymbol\Delta w&=c_w\mu-\kappa-\lambda\Gamma(w)\mu,\\
 c_w&=\frac\alpha\lambda(1-e^{-\lambda w}),
       \qquad 0\le c_w\le\alpha\hat k_\alpha(\kappa),
 \end{split}
\end{equation}
where the first identity means that, for every bounded $\eta\in\mathcal F$ with bounded support,
\begin{equation}\label{eq:gauge-test}
 \mathcal E(w,\eta)
 =-\int_Zc_w\eta\,d\mu+\int_Z\widetilde\eta\,d\kappa
                        +\lambda\int_Z\eta\Gamma(w)\,d\mu ,
\end{equation}
and every $u\in\mathcal F$ satisfies
\begin{equation}\label{eq:gauge-multiplier-bound}
 \int_Zu^2\Gamma(w)\,d\mu\le\frac4{\lambda^2}\mathcal E(u,u)
 +\frac{2\alpha\hat k_\alpha(\kappa)}{\lambda}\|u\|_2^2 .
\end{equation}
If $T>0$ and $a=k_T(\kappa)>0$, the parameters
\begin{equation}\label{eq:gauge-parameters}
 \lambda=\frac1{2a},\qquad \alpha=\frac{2\log2}{T}
\end{equation}
give $\lambda\hat k_\alpha(\kappa)\le2/3$, $0\le w\le4(\log2)a$ and
$\alpha\hat k_\alpha(\kappa)\le c_*:=4(\log2)a/T$; we call this $w$ the weight at time $T$.
\end{lemma}
\begin{proof}
For bounded Borel $h\ge0$, the PCAF of $h\kappa$ is $\int_0^th(\mathbf X_s)\,dA^\kappa_s$ by the Revuz
correspondence, so $R_\alpha(h\kappa)$ lies between $0$ and $\hat k_\alpha(\kappa)\sup h$ quasi-everywhere. Extended linearly to
bounded Borel $h$, the map $h\mapsto R_\alpha(h\kappa)$ is positive with norm at most
$\hat k_\alpha(\kappa)$ modulo polar sets. Hence $v\mapsto1+\lambda R_\alpha(v\kappa)$ is a
contraction on bounded nearly Borel functions modulo polar sets, with the quasi-supremum norm;
its iterates from $1$ increase to the unique bounded fixed point, and
$1\le v\le(1-\lambda\hat k_\alpha(\kappa))^{-1}$.

For the continuity, let $h$ be bounded Borel and $\varepsilon>0$. With the integral split at time
$\varepsilon$, the Markov property gives, quasi-everywhere,
\begin{equation*}
 \bigl|R_\alpha(h\kappa)-e^{-\alpha\varepsilon}\,\mathbb E_\cdot\bigl[R_\alpha(h\kappa)(\mathbf X_\varepsilon)\bigr]\bigr|
 \le k_\varepsilon(\kappa)\sup|h|\longrightarrow0 .
\end{equation*}
The second function does not change if $R_\alpha(h\kappa)$ is
changed on a properly exceptional set, so $R_\alpha(h\kappa)$ may be taken bounded and Borel; then the
second function has a Lipschitz representative by \cref{lem:original-heat}. The
representatives for $\varepsilon$ and $\varepsilon'$ differ by at most $(k_\varepsilon(\kappa)+k_{\varepsilon'}(\kappa))\sup|h|$
quasi-everywhere, hence everywhere by continuity and full support, so as $\varepsilon\downarrow0$ they converge uniformly to
a uniformly continuous representative of $R_\alpha(h\kappa)$. The iterates converge uniformly, so
$v$ has a uniformly continuous representative, and so does $w$, with the bounds
\eqref{eq:gauge-bounds}.

For the local regularity, let $h\ge0$ be bounded and continuous, and let $u_j$ be the potential
\eqref{eq:finite-energy-potential}, with parameter $\alpha+1/j$, of the restriction of $h\kappa$
to the ball of radius $j$ about a fixed point. By the Revuz correspondence and monotone
convergence, $u_j$ increases quasi-everywhere to $u=R_\alpha(h\kappa)\le
C_h:=\hat k_\alpha(\kappa)\sup h$. For a Lipschitz function $\chi$ with bounded support,
\eqref{eq:finite-energy-potential} tested with $\chi^2u_j$ gives
\begin{equation*}
 \mathcal E(\chi u_j,\chi u_j)=\mathcal E(u_j,\chi^2u_j)+\int_Zu_j^2\Gamma(\chi)\,d\mu
 \le C_h\int_Z\chi^2h\,d\kappa+C_h^2\mathcal E(\chi,\chi) .
\end{equation*}
So $\chi u_j$ converges weakly in $\mathcal F$ to $\chi u$, and suitable convex combinations of the tails
converge strongly and, along a subsequence, quasi-everywhere \cite[Section~2.1]{FOT11}. Hence
$u\in\mathcal F_{\mathrm{loc}}$, and letting $j\to\infty$ in \eqref{eq:finite-energy-potential}
gives $\mathcal E(u,\eta)+\alpha\int_Zu\eta\,d\mu=\int_Z\widetilde\eta h\,d\kappa$ for bounded
$\eta\in\mathcal F$ with bounded support. For $h=v$ this is
$\mathcal E(v,\eta)+\alpha\int_Z(v-1)\eta\,d\mu=\lambda\int_Z\widetilde\eta v\,d\kappa$. Testing
this with $\eta/v$ and using the chain rule gives \eqref{eq:gauge-test}, with these quasi-continuous
representatives; moreover, $c_w\le\frac\alpha\lambda(1-e^{-\lambda\sup w})\le\alpha\hat k_\alpha(\kappa)$.

For \eqref{eq:gauge-multiplier-bound}, let $u\in\mathcal F$ be bounded with bounded support.
By \eqref{eq:gauge-test} with $\eta=u^2$, dropping the term with $\kappa$,
\begin{equation*}
 \lambda\int_Zu^2\Gamma(w)\,d\mu\le\alpha\hat k_\alpha(\kappa)\|u\|_2^2+
 2\Bigl(\int_Zu^2\Gamma(w)\,d\mu\Bigr)^{1/2}\mathcal E(u,u)^{1/2},
\end{equation*}
and Young's inequality gives \eqref{eq:gauge-multiplier-bound}; truncation, bounded-support
approximation and Fatou's lemma extend it to $\mathcal F$. Finally, for the parameters
\eqref{eq:gauge-parameters}, $e^{-\alpha T}=1/4$, and \cref{lem:kato-trace} with $s=T$ gives
$\hat k_\alpha(\kappa)\le4a/3$, so $\lambda\hat k_\alpha(\kappa)\le2/3$; then $w\le2a\log3\le4(\log2)a$
and $\alpha\hat k_\alpha(\kappa)\le\frac83(\log2)a/T$.
\end{proof}

Continuity of the weight identifies the new metric and energy. In
\eqref{eq:continuous-time-change} the infimum is over absolutely continuous
curves $\gamma:[0,1]\to Z$ from $x$ to $y$, with metric speed $|\dot\gamma|_d$.
\begin{lemma}[Continuous Time Change]\label{lem:continuous-time-change}
Let $(Z,d,\mu)$, with $\mu$ a full-support Radon measure, be an infinitesimally Hilbertian length
space whose closed balls are compact and which has the Sobolev-to-Lipschitz property, and let
$w\in C(Z)\cap\mathcal F_{\mathrm{loc}}$ be bounded and uniformly continuous, with
$\int_Zu^2\Gamma(w)\,d\mu\le C(\mathcal E(u,u)+\|u\|_2^2)$ for $u\in\mathcal F$. Define the time
change with
weight $w$ by
\begin{equation}\label{eq:continuous-time-change}
 d_w(x,y)=\inf_{\gamma:x\to y}\int_0^1
                 e^{w(\gamma(t))}|\dot\gamma(t)|_d\,dt,
       \qquad \mu_w=e^{2w}\mu.
\end{equation}
Then the time-changed space $(Z,d_w,\mu_w)$ is a length space whose closed balls are compact,
has the same Sobolev space and the same Cheeger energy, and has the
Sobolev-to-Lipschitz property. Moreover, with $\Gamma_w$ and $\Delta_w$
the carr\'e du champ and the generator of $(Z,d_w,\mu_w)$,
\begin{equation}\label{eq:time-change-identities}
 \Gamma_w=e^{-2w}\Gamma,\qquad
 \mathcal D(\Delta_w)=\mathcal D(\Delta),\qquad \Delta_w=e^{-2w}\Delta,
 \qquad e^{\inf w}d\le d_w\le e^{\sup w}d,
\end{equation}
and $d_w(x,y)/d(x,y)\to e^{w(x)}$ as $y\to x$, uniformly in $x\in Z$. The two forms have
the same polar sets, and their classes $\mathcal T$ of \eqref{eq:bounded-test-core} coincide.
\end{lemma}
\begin{proof}
The distance bounds are immediate, and uniform continuity of $w$ gives the limit of
$d_w/d$: short $d$-geodesics and the near-minimizing curves for $d_w$, whose $d$-length is at most
$2e^{2\|w\|_\infty}d(x,y)$, stay near $x$, where $e^w$ is almost constant. Hence the two
metrics have the same absolutely continuous curves, with
$|\dot\gamma|_{d_w}=e^{w\circ\gamma}|\dot\gamma|_d$ almost everywhere. The two metrics are comparable, and so are
the two measures, so both structures have the same test plans \cite{Gigli18}; hence the minimal $2$-weak upper
gradients satisfy $|D_wf|=e^{-w}|Df|$. Integrating against $e^{2w}\mu$ identifies the
energies, and the weak definition \eqref{eq:dirichlet-form} of the generator gives \eqref{eq:time-change-identities}.

For the Sobolev-to-Lipschitz property, let $\Gamma_w(f)\le1$. Then
$\Gamma(f)\le e^{2w}$, and $f$ has an $L_{\max}$-Lipschitz representative for $d$, with
$L_{\max}=e^{\sup w}$. Fix $x\in Z$ and $r>0$, and put
\begin{equation*}
 L_r=\sup_{B_r(x)}e^w,\qquad b(z)=L_r(r-d(x,z))_+,\qquad
 g=\max\{-b,\min\{f-f(x),b\}\}.
\end{equation*}
By locality, $\Gamma(g)\le L_r^2$: where
$g=f-f(x)$, which happens only in $B_r(x)$, this follows from $\Gamma(f)\le e^{2w}\le L_r^2$, and elsewhere from $\Gamma(b)\le L_r^2$. So $g$
is $L_r$-Lipschitz by the Sobolev-to-Lipschitz property and full support. As
$|f(z)-f(x)|\le L_{\max}d(x,z)\le b(z)$ when $d(x,z)\le L_rr/(L_r+L_{\max})$, the local
Lipschitz constant of $f$ at $x$ is at most $L_r$, hence at most $e^{w(x)}$ as
$r\downarrow0$. Integrating along the curves that define $d_w$ gives
$|f(x)-f(y)|\le d_w(x,y)$.

Finally, equivalent form norms give the same polar sets, and since multiplication by
$e^{\pm2w}$ preserves $\mathcal F$ by the bound on $\Gamma(w)$, \eqref{eq:time-change-identities}
identifies the two classes $\mathcal T$.
\end{proof}

\subsection{The Full Test Domain and the RCD Bound}\label{sec:rcd-bound}

We prove that the time-changed space is RCD (\cref{prop:corrected-rcd}).
First we extend curvature inequalities from $\mathcal T$ to the full test
domain by passing to the limit in each variable separately.

\begin{lemma}[Approximation by Test Functions]\label{lem:test-approximation}
Let $(\mathcal E,\mathcal F)$ be a strongly local Dirichlet form on
$L^2(Z,\mu)$, with generator $\Delta$ and heat semigroup $\mathcal P_t$, such that
$\Gamma(\mathcal P_tv)\in L^\infty$ for bounded $v\in L^2$ and $t>0$; define
$\mathcal T$ by \eqref{eq:bounded-test-core}. Every $f\in\mathcal D(\Delta)$
is the limit in $L^2$ of some $f_j\in\mathcal T$ with $\Delta f_j\to\Delta f$ in
$L^2$; if $\Delta f\in\mathcal F$, both convergences also hold in $\mathcal F$.
\end{lemma}
\begin{proof}
For $\alpha>0$, let $h_j$ be $(\alpha-\Delta)f$ truncated at $\pm j$, and
$g_j=(\alpha-\Delta)^{-1}h_j$. As the resolvent is Markovian, $g_j$ and
$\Delta g_j=\alpha g_j-h_j$ are bounded, and they converge to $f$ and $\Delta f$ in $L^2$,
and in $\mathcal F$ if $\Delta f\in\mathcal F$, since $h_j$ then converges in $\mathcal F$.
For $t>0$, $\mathcal P_tg_j\in\mathcal T$: its gradient is bounded by hypothesis, and
$\Delta\mathcal P_tg_j=\mathcal P_t\Delta g_j\in\mathcal F\cap L^\infty$. Strong continuity
gives the result with $f_j=\mathcal P_{t_j}g_j$ for $t_j\downarrow0$ fast enough.
\end{proof}

\begin{lemma}[The Bochner Inequality on the Full Test Domain]\label{lem:full-core}
In the setting of \cref{lem:continuous-time-change}, assume
\eqref{eq:original-reverse-poincare} for the heat semigroup $\mathcal P_t$ of
$(Z,d,\mu)$. Suppose that, for some $K_0\in\R$ and $N>0$,
\begin{equation}\label{eq:core-be}
 \frac12\int_Z\Gamma_w(f)\Delta_w\phi\,d\mu_w
       -\int_Z\phi\Gamma_w(f,\Delta_wf)\,d\mu_w
 \ge K_0\int_Z\phi\Gamma_w(f)\,d\mu_w
             +\frac1N\int_Z\phi(\Delta_wf)^2\,d\mu_w
\end{equation}
for $f\in\mathcal T$ and $0\le\phi\in\mathcal T$.
Then it holds for every
\begin{equation}\label{eq:full-weak-be-domain}
 f\in\mathcal D(\Delta_w),\quad \Delta_wf\in\mathcal F,
 \qquad 0\le\phi\in\mathcal D(\Delta_w)\cap L^\infty,
                  \quad \Delta_w\phi\in L^\infty.
\end{equation}
\end{lemma}
\begin{proof}
\emph{The function $f$.} Fix $0\le\phi\in\mathcal T$. By \cref{lem:test-approximation},
whose hypothesis holds for the original heat flow by \eqref{eq:original-reverse-poincare},
every $f\in\mathcal D(\Delta_w)=\mathcal D(\Delta)$ is the limit of some $f_j\in\mathcal T$
in the graph norm of $\Delta$, hence of $\Delta_w$, and in energy, as $\mathcal E(g,g)=-\int g\Delta_wg\,d\mu_w$. After integration by parts, the left side of
\eqref{eq:core-be} for $f_j$ is
\begin{equation}\label{eq:graph-core-rewrite}
 \frac12\int_Z\Gamma_w(f_j)\Delta_w\phi\,d\mu_w
 +\int_Z\phi(\Delta_wf_j)^2\,d\mu_w
 +\int_Z\Delta_wf_j\,\Gamma_w(f_j,\phi)\,d\mu_w,
\end{equation}
and every term converges as $j\to\infty$: $\Gamma_w(f_j)$ and $(\Delta_wf_j)^2$ converge
in $L^1$, and $\Gamma_w(f_j,\phi)$ in $L^2$, as $\Gamma_w(\phi)$ is bounded. So the
inequality holds for $f$ in the form \eqref{eq:graph-core-rewrite}, and if
$\Delta_wf\in\mathcal F$, then $\phi\Delta_wf\in\mathcal F$ and integration by parts
returns it to the form \eqref{eq:core-be}.

\emph{The test function $\phi$.} For $\phi$ as in \eqref{eq:full-weak-be-domain}, let
$\phi_t=\mathcal P_t\phi$ for the original heat flow. As $\Delta\phi=e^{2w}\Delta_w\phi$ is
bounded, \eqref{eq:original-reverse-poincare} gives $\phi_t\in\mathcal T$, and
\begin{equation*}
 0\le\phi_t\le\|\phi\|_\infty,\qquad
 \|\Delta_w\phi_t\|_\infty=\|e^{-2w}\mathcal P_t\Delta\phi\|_\infty
 \le e^{2\|w\|_\infty}\|\Delta\phi\|_\infty .
\end{equation*}
Along a sequence $t\downarrow0$, $\phi_t\to\phi$ and $\Delta_w\phi_t\to\Delta_w\phi$
almost everywhere, as they converge in $L^2$. The coefficients of $\phi$ and
$\Delta_w\phi$ in \eqref{eq:core-be} are $\Gamma_w(f)$, $(\Delta_wf)^2$ and
$\Gamma_w(f,\Delta_wf)$; they lie in $L^1$, the last because $f,\Delta_wf\in\mathcal F$, so
dominated convergence gives \eqref{eq:core-be} for $\phi$; no bound on
$\Gamma_w(\phi_t)$ is needed.
\end{proof}

\begin{figure}[t]
\centering
\includegraphics[width=\textwidth]{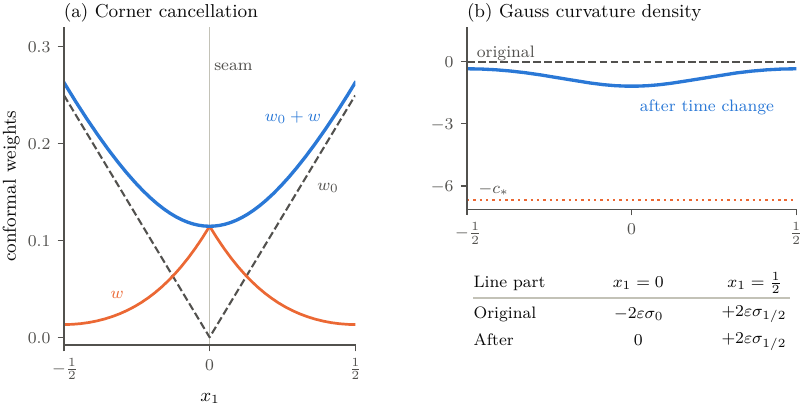}
\caption{The weight $w$ on the torus of \cref{prop:seam} for $\varepsilon=1/2$ and $T=1/20$.
(a) The slope jump of $w$ cancels the corner of the piecewise linear weight $w_0$ at $x_1=0$.
(b) After the time change the curvature density is bounded below by $-c_*$. The table records the singular part separately, with $\sigma_c$ the flat line measure on $\{x_1=c\}$.}
\label{fig:seam-gauge}
\end{figure}

In the proof of \cref{prop:corrected-rcd}, the term $\lambda\Gamma(w)\mu$ in
\eqref{eq:gauge-equation} absorbs the gradient error of the time-change
formula \eqref{eq:twisted-expansion}. \Cref{fig:seam-gauge} shows the weight on the surface of
\cref{prop:seam}.

\begin{theorem}[Tamed Spaces Become RCD after a Time Change]\label{prop:corrected-rcd}
Let $(Z,d,\mu,\kappa)$ be a complete tamed space, let $\alpha\ge0$, and let
$\lambda>\max\{n-2,0\}$ satisfy $\lambda\hat k_\alpha(\kappa)<1$. For the weight $w$ of
\cref{lem:gauge},
\begin{equation}\label{eq:corrected-rcd-general}
 (Z,d_w,\mu_w)\in\RCD\bigl(K-\alpha\hat k_\alpha(\kappa),N_\lambda\bigr),
 \qquad d\le d_w\le\bigl(1-\lambda\hat k_\alpha(\kappa)\bigr)^{-1/\lambda}d,
\end{equation}
where $N_\lambda=n+(n-2)^2/(\lambda-(n-2))$. In particular, let $T>0$, put $a=k_T(\kappa)$ and
\begin{equation*}
 M_n=\max\{1,(n-2)^2\},\qquad N=n+3M_na,
\end{equation*}
and if $n>2$, assume $a\le[6(n-2)]^{-1}$. Let $w$ be the weight at time $T$ if $a>0$, and $w=0$ if
$a=0$. Then
\begin{equation}\label{eq:corrected-rcd}
 (Z,d_w,\mu_w)\in\RCD\!\left(
             K-\frac{4(\log2)a}{T},\,N\right),
 \qquad d\le d_w\le e^{4(\log2)a}d.
\end{equation}
For $n=2$, the dimension parameter $N$ may be replaced by $2$.
\end{theorem}
\begin{proof}
By \cref{lem:gauge}, $w$ satisfies the hypotheses of
\cref{lem:continuous-time-change}, so the Dirichlet form of $(Z,d_w,\mu_w)$ has the Sobolev
space and Cheeger energy of $(Z,d,\mu)$, the measure $e^{2w}\mu$ and the carr\'e du champ
$e^{-2w}\Gamma$. For $u\in\mathcal T$ and bounded $0\le\phi\in\mathcal F$, put
\begin{equation*}
 \Gamma_{2,w}[u,\phi]=-\frac12\int_Z\Gamma_w(\Gamma_w(u),\phi)\,d\mu_w
   -\int_Z\phi\,\Gamma_w(u,\Delta_wu)\,d\mu_w ,
\end{equation*}
the left side of \eqref{eq:core-be} for $f=u$ if $\phi\in\mathcal T$. For $w=0$ it is denoted
$\Gamma_2[u,\phi]$ and equals the left side of \eqref{eq:measure-bochner} tested against $\phi$.

\emph{A polarized Bochner inequality.} Let $\boldsymbol\Gamma_2(f,g)$ be the polarization of
$\boldsymbol\Gamma_2(f)$. The class $\mathcal T$ is an algebra, by the regularity $\Gamma(f)\in\mathcal F$ stated before
\eqref{eq:measure-bochner} and the product rule. For $f_1,f_2,f_3\in\mathcal T$, applying
\eqref{eq:measure-bochner} to $\sum_iq_if_i$ for rational vectors $q$ shows that the matrix of
densities of the measures $\boldsymbol\Gamma_2(f_i,f_j)-K\Gamma(f_i,f_j)\mu
+\widetilde{\Gamma(f_i,f_j)}\kappa-\frac1n\Delta f_i\,\Delta f_j\,\mu$, with respect to a common
dominating measure, is positive semidefinite almost everywhere; so their combination with
coefficients $\xi_i\xi_j$ is nonnegative for bounded continuous $\xi_i$. For $f,g\in\mathcal T$
take $(f_1,f_2,f_3)=(f,g,fg)$ and $\xi=(1+g,f,-1)$, which is continuous by the
Sobolev-to-Lipschitz property. Then $\sum_i\xi_i\,df_i=df$ and
$\sum_i\xi_i\Delta f_i=\Delta f-2c$ with $c=\Gamma(f,g)$, and the product rules for $\Gamma$ and
for the measure-valued generator give
$\sum_{i,j}\xi_i\xi_j\boldsymbol\Gamma_2(f_i,f_j)=\boldsymbol\Gamma_2(f)
-2\{\Gamma(g,\Gamma(f))-\Gamma(f)\Gamma(g)-c^2\}\mu$. Hence
\begin{equation}\label{eq:polarized-bochner}
 \boldsymbol\Gamma_2(f)-K\Gamma(f)\mu+\widetilde{\Gamma(f)}\kappa
 \ge\Bigl\{\frac{(\Delta f-2c)^2}n+2\Gamma(g,\Gamma(f))-2\Gamma(f)\Gamma(g)-2c^2\Bigr\}\mu .
\end{equation}
Tested against a bounded $0\le\phi\in\mathcal F$ with bounded support, \eqref{eq:polarized-bochner}
extends to $g=w$: as $\mathcal T$ is dense in $\mathcal F$ by \cref{lem:test-approximation}, some
$g_j\in\mathcal T$ converge in $\mathcal F$ to a function equal to $w$ near the support of $\phi$,
and as $\Gamma(f)$ is bounded and lies in $\mathcal F$, every term converges.

\emph{The time-changed space.} Let $u\in\mathcal T$, let $0\le\phi\in\mathcal F$ be bounded with
bounded support, and put $\phi_w=e^{-2w}\phi$ and $c=\Gamma(u,w)$. As $\Gamma_w=e^{-2w}\Gamma$,
$\Delta_w=e^{-2w}\Delta$ and $\mu_w=e^{2w}\mu$, the chain rule gives the weak time-change
identity of \cite[Proposition~3.3(4)]{BRRT26},
\begin{align}
 \Gamma_{2,w}[u,\phi]
 ={}&\Gamma_2[u,\phi_w]+\int\Gamma(w,\phi_w\Gamma(u))\,d\mu\notag\\
 &+\int\phi_w\bigl\{2\Gamma(w)\Gamma(u)-2\Gamma(w,\Gamma(u))
                         +2\Delta u\,\Gamma(w,u)\bigr\}\,d\mu .
                         \label{eq:twisted-expansion}
\end{align}
Evaluate its second term by \eqref{eq:gauge-test} with $\eta=\phi_w\Gamma(u)$, and bound its first
by \eqref{eq:polarized-bochner} with $f=u$ and $g=w$, tested against $\phi_w$. The two terms with
$\kappa$ cancel, as both use the same quasi-continuous representative, and so do the terms with
$\Gamma(w,\Gamma(u))$. As $\Gamma(w)\Gamma(u)\ge c^2$, the integrand against $\phi_w\,d\mu$ is then
\begin{align}
 &(K-c_w)\Gamma(u)+\lambda\Gamma(w)\Gamma(u)+\frac{(\Delta u-2c)^2}n+2c\,\Delta u-2c^2\notag\\
 &\qquad\ge(K-c_w)\Gamma(u)+\frac{(\Delta u+(n-2)c)^2}n+(\lambda-n+2)c^2 .\label{eq:drift-integrand}
\end{align}
Minimizing over the value of $c$ bounds the last two terms below by $(\Delta u)^2/N_\lambda$, and
with $\phi_w\,d\mu=e^{-4w}\phi\,d\mu_w$, $K\le0$, $w\ge0$ and $c_w\le\alpha\hat k_\alpha(\kappa)$,
\begin{equation*}
 \Gamma_{2,w}[u,\phi]\ge\bigl(K-\alpha\hat k_\alpha(\kappa)\bigr)\int_Z\phi\,\Gamma_w(u)\,d\mu_w
 +\frac1{N_\lambda}\int_Z\phi(\Delta_wu)^2\,d\mu_w .
\end{equation*}
For bounded $0\le\phi\in\mathcal F$, the products of $\phi$
with $\min\{1,(2-d(o,\cdot)/r)_+\}$, for a fixed $o\in Z$, converge to $\phi$ in $\mathcal F$ as $r\to\infty$; since
$\Gamma_w(u)\in\mathcal F$ and $\Gamma_w(u,\Delta_wu)\in L^2$ by \eqref{eq:gauge-multiplier-bound}, both sides
converge, so this holds for every bounded $0\le\phi\in\mathcal F$. In particular \eqref{eq:core-be} holds with
$K_0=K-\alpha\hat k_\alpha(\kappa)$ and $N=N_\lambda$, and \cref{lem:full-core} extends it to the
domain \eqref{eq:full-weak-be-domain}. By \cref{lem:continuous-time-change}, $(Z,d_w,\mu_w)$
satisfies conditions~(i) and~(ii) of \cref{def:tamed-source}, so the BE-to-RCD implication of
\cref{sec:tamed} proves \eqref{eq:corrected-rcd-general}; the distance bounds follow from
\eqref{eq:gauge-bounds}.

For \eqref{eq:corrected-rcd}, $\lambda=1/(2a)$ exceeds $\max\{n-2,0\}$ when $a\le[6(n-2)]^{-1}$, and
$\lambda\hat k_\alpha(\kappa)\le2/3$ by \cref{lem:gauge}. Hence
$N_\lambda-n=2a(n-2)^2/(1-2a(n-2))\le3M_na$, $\alpha\hat k_\alpha(\kappa)\le c_*$ and
$(1-\lambda\hat k_\alpha(\kappa))^{-1/\lambda}\le3^{2a}\le e^{4(\log2)a}$, and the RCD condition
is monotone in both parameters. If $a=0$, then $\kappa=0$ by \cref{sec:setting}, and
$\BE_2(K,n)$ holds for $(Z,d,\mu)$ itself, so the same implication gives $\RCD(K,n)$. If $n=2$,
then $N_\lambda=2$.
\end{proof}

Before the minimization over $c$, the proof of \cref{prop:corrected-rcd} keeps the dimension $n$
and treats the drift of the weight as a first-order term; \cref{sec:noncompact,sec:sharp-volume} use
this form.

\begin{lemma}[Bochner Inequality with Drift]\label{lem:drift-bochner}
In the setting of \cref{prop:corrected-rcd}, put $\psi=(n-2)w$. For local test functions $u$ on
an open set $U$ of $(Z,d_w,\mu_w)$, the measure $\boldsymbol\Gamma_{2,w}(u)$ of the time-changed
space satisfies, on $U$,
\begin{equation}\label{eq:drift-bochner}
 \boldsymbol\Gamma_{2,w}(u)\ge\bigl(K-\alpha\hat k_\alpha(\kappa)\bigr)\Gamma_w(u)\mu_w
 +\frac1n\bigl(\Delta_wu+\Gamma_w(\psi,u)\bigr)^2\mu_w .
\end{equation}
\end{lemma}

\begin{proof}
Let $u\in\mathcal T$, and let $0\le\phi\in\mathcal F$ be bounded with bounded support. In the proof
of \cref{prop:corrected-rcd}, drop the last term of \eqref{eq:drift-integrand}, which is
nonnegative as $\lambda>n-2$. With $c=\Gamma(u,w)$, one has
$\Delta u+(n-2)c=e^{2w}(\Delta_wu+\Gamma_w(\psi,u))$ and $\Gamma(u)=e^{2w}\Gamma_w(u)$; moreover
$\phi_w\,d\mu=e^{-4w}\phi\,d\mu_w$ and $e^{-2w}(K-c_w)\ge K-\alpha\hat k_\alpha(\kappa)$. So
\eqref{eq:drift-bochner} holds tested against $\phi$. For a local test function $u$ and $\phi$ with
compact support in $U$, take finitely many $u_i\in\mathcal T$ and test cut-off functions $\chi_i$ of the
time-changed space with $u_i=u$ near the support of $\chi_i$ and $\sum_i\chi_i=1$ near the support of
$\phi$. As $\mathcal T$ is an algebra, $\sum_i\chi_iu_i\in\mathcal T$; it equals $u$ near the support
of $\phi$, and both sides depend on $u$ only there.
\end{proof}

\begin{remark}\label{rem:time-change-rank}
In the setting of \cref{prop:corrected-rcd}, the essential dimension of $(Z,d_w,\mu_w)$
equals the almost-everywhere rank of the tangent module of $(Z,d,\mu)$, by
\cite[Corollary~3.10]{BS20} and \cref{lem:continuous-time-change}, and this rank is at
most $n$ by \cite[Proposition~5.14]{Braun24}.
\end{remark}

\subsection{Compactness and the First Betti Number Drop}\label{sec:betti-drop}

This subsection passes to measured limits, proves the bound on the first Betti number
drop in \cref{thm:main}(i), and shows that, at maximal drop \eqref{eq:betti-equality}, the
tangent module has rank $n$ (\cref{cor:rank-saturation}), the input of \cref{sec:volume}.
Measured limits are taken after dividing $\mu$ and $\kappa$ by $\mu(Z)$; by
\eqref{eq:kato-normalisation} this keeps $w$ and the Kato constants.
\begin{theorem}[Bound on the First Betti Number Drop]\label{thm:betti-bound}
Suppose $(Z_i,d_i)$ converge in GH distance to $B$, and $k_T(\kappa_i)\le1/[6(n-2)]$ for all large $i$ if $n\ge3$, or $\sup_ik_T(\kappa_i)<\infty$ if $n=2$.
The time-changed spaces of \cref{prop:corrected-rcd}, normalized to probability measures, have subsequences that converge in the mGH sense. If such a limit has essential dimension $m_w$, then eventually on that subsequence
\begin{equation}\label{eq:betti-rank}
 b_1(Z_i)-b_1(B)\le n_i-m_w\le n-m_w,
\end{equation}
where $n_i$ is the almost-everywhere rank of the tangent module of $(Z_i,d_i,\mu_i)$. Under \eqref{eq:sequence-kato}, the original and time-changed spaces have the same normalized measured limits, all of which have full support and satisfy $\RCD(K,n)$.
\end{theorem}
\begin{proof}
Discard finitely many terms and set $\bar a=\sup_i k_T(\kappa_i)$. By \cref{prop:corrected-rcd} the time-changed spaces lie in a common finite-dimensional RCD class, and their distances lie between $d_i$ and $2^{4\bar a}d_i$. Normalized RCD compactness gives measured subsequential limits with full support. On each such subsequence the identity maps induce, after further extraction, a bi-Lipschitz homeomorphism from $B$ to the limit. Thus the two limits have the same first Betti number.

By \cref{rem:time-change-rank}, the time-changed $Z_i$ has essential dimension $n_i\le n$. If \eqref{eq:betti-rank} fails infinitely often along the chosen subsequence, pass to a subsequence of failures with constant $n_i=n'$. Being homeomorphic to $Z_i$, the time-changed spaces have first Betti number at least $b_1(B)+n'-m_w+1$, so by \cite[Theorem~5]{SRZ23} their limit has $b_1\ge b_1(B)+1$, a contradiction.

Under \eqref{eq:sequence-kato}, $\|w_i\|_\infty\le4(\log2)k_T(\kappa_i)\to0$. The identity maps have distortion tending to zero and the normalized density ratios $e^{2w_i}/(\fint_{Z_i}e^{2w_i}\,d\mu_i)$ converge uniformly to one. Hence the original and time-changed spaces have the same measured limits. For every $\varepsilon>0$ a tail of the time-changed sequence is $\RCD(K-\varepsilon,n+\varepsilon)$ by \cref{prop:corrected-rcd}. Stability \cite[Theorem~3.22]{EKS15} followed by $\varepsilon\downarrow0$ gives $\RCD(K,n)$.
\end{proof}

The bi-Lipschitz identification with an RCD limit gives semi-local simple connectivity of $B$ \cite{Wang23}. As $B$ is compact, the deck action of $\pi_1(B)$ on its universal cover is proper and cocompact, so $\pi_1(B)$, hence $H_1(B;\Z)$, is finitely generated. Thus $b_1(B)$ and $\Tor H_1(B;\Z)$ are finite. The same holds for each $Z_i$, which is homeomorphic to a compact RCD space by a time change at a small scale (\cref{prop:corrected-rcd}).

\begin{corollary}[Full Rank of the Tangent Module]\label{cor:rank-saturation}
Let $(Z_i,d_i,\mu_i,\kappa_i)$ be tamed spaces with common parameters $n,K$ that satisfy \eqref{eq:sequence-kato} at a fixed $T>0$ and converge in GH distance to $B$. Suppose also that $B$ is Reifenberg
flat with vanishing constant in dimension $m$, as in \cref{def:base},
and that \eqref{eq:betti-equality} holds for all sufficiently large $i$. Then the
tangent module of $(Z_i,d_i,\mu_i)$ has rank $n$ almost everywhere for
all sufficiently large $i$.
\end{corollary}
\begin{proof}
By \cref{thm:betti-bound}, every normalized measured limit is RCD
with underlying space $B$. Its metric tangents are $\R^m$ by
\cref{def:base}, so its essential dimension is $m$ (zero for a point).
By \eqref{eq:betti-equality}, equality then holds throughout \eqref{eq:betti-rank}, which forces $n_i=n$ eventually on
every convergent subsequence, hence for all large $i$.
\end{proof}

\subsection{Complete Noncompact Tamed Spaces}\label{sec:noncompact}

On a complete noncompact tamed space with $n\ge3$, $K=0$ and $(n-2)k_\infty(\kappa)<1$, for the
elliptic Kato constant $k_\infty(\kappa)$ of \cref{lem:kato-trace}, the time-changed spaces of
\cref{prop:corrected-rcd} with $\alpha=0$ are $\RCD(0,N_\lambda)$, and \cref{lem:drift-bochner} gives
volume comparison with the exponent $n$ on all covers of the original space. For a complete Riemannian manifold and $\kappa$ the negative part of its Ricci curvature
times the volume measure, $k_\infty(\kappa)=\sup_x\int G(x,y)\,d\kappa(y)$ is the elliptic Kato
constant of \cite{IRV24}, where $G$ is the minimal positive Green function; it is infinite on a
parabolic manifold unless $\kappa=0$. A function $f\in\mathcal F_{\mathrm{loc}}$ is harmonic if
$\int_Z\Gamma(f,\phi)\,d\mu=0$ for every Lipschitz $\phi$ with bounded support. For a fixed
$o\in Z$, let $h_1$ be the dimension of the space of harmonic functions $f$ with
$|f|\le C_f(1+d(o,\cdot))$, including the constants; $h_1$ does not depend on $o$.

\begin{proposition}[Relative Volume Comparison on Covers]\label{prop:noncompact-volume}
Let $n\ge3$, and let $(Z,d,\mu,\kappa)$ be a complete noncompact tamed space with $K=0$ and
$(n-2)k_\infty(\kappa)<1$. Every connected cover $\check Z$ of $Z$, with the lifted length metric
$\check d$ and the lifted measure $\check\mu$, satisfies, for every $\check x\in\check Z$ and $0<r<R$,
\begin{equation}\label{eq:noncompact-volume}
 \frac{\check\mu(B_R(\check x))}{\check\mu(B_r(\check x))}
 \le\bigl(1-(n-2)k_\infty(\kappa)\bigr)^{-\frac{3n-2}{n-2}}\Bigl(\frac Rr\Bigr)^n .
\end{equation}
\end{proposition}

\begin{proof}
Let $\lambda>n-2$ with $\lambda k_\infty(\kappa)<1$, let $w$ be the weight of \cref{lem:gauge} with
$\alpha=0$, and put $W=-\lambda^{-1}\log(1-\lambda k_\infty(\kappa))$. As $\hat k_0(\kappa)=k_\infty(\kappa)$,
\eqref{eq:gauge-bounds} and \cref{prop:corrected-rcd} give $0\le w\le W$ and $d\le d_w\le e^Wd$, and
$(Z,d_w,\mu_w)$ is $\RCD(0,N_\lambda)$. The first paragraph of the proof of \cref{prop:cover-transfer}
uses only the completeness of $Z$: $\check Z$ is proper and complete, and with the lifts
$\check d_w$ and $\check\mu_w$ of $d_w$ and $\mu_w$ it is $\RCD(0,N_\lambda)$. Lifting through evenly
covered charts gives \eqref{eq:drift-bochner} on it, with $K=\alpha=0$ and the lift $\check\psi$ of
$\psi=(n-2)w$, which is continuous and locally Sobolev with $\operatorname{osc}\check\psi\le(n-2)W$.
So the noncompact case of \cref{prop:entropy-volume} gives
\begin{equation*}
 \check\mu_w\bigl(B^{\check d_w}_{e^WR}(\check x)\bigr)
 \le e^{2(n-2)W}\Bigl(\frac{e^WR}r\Bigr)^n\check\mu_w\bigl(B^{\check d_w}_r(\check x)\bigr).
\end{equation*}
As $\check d\le\check d_w\le e^W\check d$ and $\check\mu\le\check\mu_w\le e^{2W}\check\mu$, the balls $B_R(\check x)$
and $B^{\check d_w}_r(\check x)$ lie in $B^{\check d_w}_{e^WR}(\check x)$ and $B_r(\check x)$, so the ratio in
\eqref{eq:noncompact-volume} is at most $e^{2W}$ times the ratio above, that is, at most
$e^{(3n-2)W}(R/r)^n$. Its left side does not depend on $\lambda$; let $\lambda\downarrow n-2$.
\end{proof}

\begin{corollary}[Noncompact Spaces with a Small Elliptic Kato Constant]\label{cor:noncompact}
Let $n\ge3$, and let $(Z,d,\mu,\kappa)$ be a complete noncompact tamed space with $K=0$ and
$(n-2)k_\infty(\kappa)<1$.
\begin{enumerate}[label=\textup{(\roman*)},leftmargin=*,nosep]
\item One has $b_1(Z)\le n-1$, and $b_1(Z)\le n-3$ if $\kappa\ne0$. If $b_1(Z)=n-1$, then $(Z,d)$ is
either a flat Riemannian $n$-manifold with a soul $\T^{n-1}$ or the product $[0,\infty)\times\T^{n-1}$,
for a flat torus $\T^{n-1}$, with $\mu$ a constant multiple of the Riemannian volume.
\item Harmonic functions $f$ of sublinear growth, $R^{-1}\sup_{B_R^d(o)}|f|\to0$ as $R\to\infty$, are constant, and
$b_1(Z)+h_1\le n+1$.
\end{enumerate}
\end{corollary}

For $\kappa=0$, (i) is \cite[Theorem~2]{Ye23}, and for manifolds with nonnegative Ricci
curvature the bound in (ii) is \cite[Corollary~1.4]{PY25}. For $n=2$, a finite $k_\infty(\kappa)$
forces $\kappa=0$: for $\alpha=0$, $(Z,d_w,\mu_w)$ is $\RCD(0,2)$, so $\mu(B_R(o))\le CR^2$ for
$R\ge1$, and the step \emph{The gap} below applies.

\begin{proof}
Fix $o\in Z$, write $b_1=b_1(Z)$, and let $\lambda$, $w$ and $W$ be as in the proof of
\cref{prop:noncompact-volume}.

\emph{Volume growth.} As $(Z,d_w,\mu_w)$ is semi-locally simply connected \cite{Wang23} and has the
topology of $Z$, the maximal abelian cover $\widehat Z$ exists, with deck group $H_1(Z;\Z)$. For an
integer $0\le m\le b_1$, choose deck transformations $g_1,\dots,g_m$ independent in $H_1(Z;\R)$ and a
lift $\hat o$ of $o$, and put $C_g=1+\sum_i\hat d(\hat o,g_i\hat o)$. For $R\ge1$, every point of
$B_R(o)$ has a lift within $R$ of $\hat o$, and its images under $g_1^{j_1}\cdots g_m^{j_m}$,
$0\le j_i\le R$, are at least $R^m$ distinct lifts in $B_{C_gR}(\hat o)$. Integrating these
multiplicities on pieces that project isometrically and applying \cref{prop:noncompact-volume} on
$\widehat Z$ gives
\begin{equation}\label{eq:noncompact-growth}
 \mu(B_R(o))\le CR^{n-m}\qquad(R\ge1).
\end{equation}
Along a ray from $o$, the balls of radius $3^j/4$ about the points at distance $3^j$ are disjoint,
and \cref{prop:noncompact-volume} for $Z$ bounds their measures below by a positive multiple of
$\mu(B_1(o))$, through the concentric balls of radius $2\cdot3^j$. So $\mu(B_R(o))\to\infty$ as
$R\to\infty$, and $m\le n-1$. Hence $b_1\le n-1$, and below $m=b_1$.

\emph{The gap.} Let $b_1\ge n-2$, so that $\mu(B_R(o))\le CR^2$. For $s\ge2$, let $\chi_s$ be one on
$B_s(o)$, zero outside $B_{s^2}(o)$, and $\log(s^2/d(o,\cdot))/\log s$ in between. On each annulus
$B_{2^{j+1}s}(o)\setminus B_{2^js}(o)$ one has $\Gamma(\chi_s)\le(2^js\log s)^{-2}$, so each of the at
most $1+\log_2s$ annuli that meet the support of $\Gamma(\chi_s)$ contributes at most $4C(\log s)^{-2}$
to $\mathcal E(\chi_s,\chi_s)$. By \eqref{eq:kato-trace} with $\alpha=0$,
$\kappa(B_s(o))\le k_\infty(\kappa)\,\mathcal E(\chi_s,\chi_s)$, which tends to zero as $s\to\infty$.
So $\kappa=0$; that is, $b_1\le n-3$ if $\kappa\ne0$.

\emph{Equality.} If $b_1=n-1$, then $\kappa=0$, condition~(iii) of \cref{def:tamed-source} is
$\BE_2(0,n)$, and the BE-to-RCD implication of \cref{sec:tamed} shows that $(Z,d,\mu)$ is
$\RCD(0,n)$; as $n$ is an integer, \cite[Theorem~2]{Ye23} gives the two models.

\emph{Harmonic functions.} The time change keeps the energy and changes distances by a bounded
factor, so $Z$ and $(Z,d_w,\mu_w)$ have the same harmonic functions, with the same growth. By
\cite[Corollary~1.3]{HKX} those of sublinear growth are constant. As
$\mu_w(B_R^{d_w}(o))\le e^{2W}\mu(B_R(o))$, the growth bound \eqref{eq:noncompact-growth} and
\cite[Theorem~1.5]{HKX}, applied on $(Z,d_w,\mu_w)$ with the exponent $n-b_1\le N_\lambda$, give
$h_1\le n-b_1+1$.
\end{proof}

\section{Volume Comparison with the Sharp Exponent}\label{sec:volume}

This section proves relative volume comparison with the sharp exponent $n$ for tamed
spaces of rank $n$ and derives from it the Reifenberg flatness of the maximal abelian covers.
Bishop--Gromov comparison with exponent $N>n$ loses a factor $(R/r)^{N-n}$; with
exponent $n$, almost Euclidean volume at one scale persists at all smaller scales. Rank
$n$, which \cref{cor:rank-saturation} gives at maximal drop and which is a hypothesis elsewhere,
enters through the trace identities of \cref{lem:twisted-bochner}. \Cref{sec:sharp-volume} proves this comparison,
\cref{sec:measure-rigidity} proves the rigidity $\mu=c\HH^n$, and \cref{sec:cover-calculus}
transfers the calculus and harmonic coordinates to covering spaces.
\Cref{sec:cover-flatness} obtains almost maximal volume at one scale from harmonic
coordinates and carries it to all smaller scales; this gives the flatness.

Throughout this section, $(Z,d,\mu,\kappa)$ is a tamed space with generator $\Delta$, and
we keep the notation of \cref{sec:gauges}: for $T>0$, $w$ is the weight at time $T$ of
\cref{lem:gauge}, with $\lambda$, $c_w$ and $c_*$ as there, or $w=0$ and $c_w=c_*=0$ if
$\kappa=0$; $(Z,d_w,\mu_w)$, $\Gamma_w$ and $\Delta_w$ are as in
\cref{lem:continuous-time-change}. Wherever the time-changed space must be RCD, we assume
that $T$ satisfies the hypothesis of \cref{prop:corrected-rcd}. We put
\begin{equation}\label{eq:volume-gauge}
 a=k_T(\kappa),\qquad \psi=(n-2)w,
\end{equation}
and call $\psi$ the drift potential. We write $\Hess_w$ for the Hessian of the
time-changed space, $\tr$ and $\tr_w$ for the traces with respect to the inner product
$\langle\cdot,\cdot\rangle$ of the tangent module and to its time-changed version
$e^{2w}\langle\cdot,\cdot\rangle$, and $|\cdot|$ for the induced pointwise norm of tensors.

\subsection{Comparison from a Bochner Inequality with Drift}\label{sec:sharp-volume}

The Bochner inequality of the time-changed space keeps dimension $n$ up to a first-order
drift (\cref{lem:drift-bochner}), which costs a bounded factor in volume ratios
(\cref{prop:entropy-volume}), giving relative volume comparison with exponent $n$
(\cref{prop:sharp-volume}); rank $n$ adds trace identities (\cref{lem:twisted-bochner}).

\begin{lemma}[Trace Identities in Rank $n$]
\label{lem:twisted-bochner}
Let $Z$ have rank $n$, and suppose that $a$ is small enough for \cref{prop:corrected-rcd}, so
that $\lambda>n-2$.  For $u$ in
$\mathcal T$, which is the same class for both forms by
\cref{lem:continuous-time-change}, one has
\begin{align}
 \tr\Hess u&=\Delta u,\label{eq:original-sharp-trace}\\
 \Hess_wu&=\Hess u-du\otimes dw-dw\otimes du
             +\Gamma(w,u)\langle\cdot,\cdot\rangle,\label{eq:conformal-hessian}\\
 \tr_w\Hess_wu&=\Delta_wu+\Gamma_w(\psi,u).
                         \label{eq:weighted-sharp-trace}
\end{align}
For local test functions $u$ on an open set $U$, the measure
$\boldsymbol\Gamma_{2,w}(u)$ of the time-changed space satisfies, on $U$,
\begin{equation}\label{eq:twisted-bochner}
 \boldsymbol\Gamma_{2,w}(u)\ge
 (K-c_*)\Gamma_w(u)\mu_w+
 \frac1n\bigl(\Delta_wu+\Gamma_w(\psi,u)\bigr)^2\mu_w.
\end{equation}
\end{lemma}

\begin{proof}
By $\BE_2(K\mu-\kappa,n)$ and rank $n$, \cite[Theorem~5.11 and Proposition~5.14]{Braun24} give
the trace identity \eqref{eq:original-sharp-trace}. The product rule
\cite[Proposition~5.32(i)]{Braun24},
\begin{equation}\label{eq:gram-differential}
 d\Gamma(u,v)=\Hess u(\nabla v,\cdot)+\Hess v(\nabla u,\cdot),
\end{equation}
makes $\Gamma(u,v)$ bounded Sobolev for $u,v\in\mathcal T$. The Koszul formula for
$\Gamma_w=e^{-2w}\Gamma$ gives \eqref{eq:conformal-hessian}, whose extra terms lie in $L^2$
as the test gradients are bounded and $dw\in L^2$; taking the trace gives
\eqref{eq:weighted-sharp-trace}.

Inequality \eqref{eq:twisted-bochner} is \cref{lem:drift-bochner}, as
$\alpha\hat k_\alpha(\kappa)\le c_*$ for the weight at time $T$ (\cref{lem:gauge}).
\end{proof}

The drift in \eqref{eq:twisted-bochner} costs only a factor
$\exp(2\operatorname*{ess\,osc}\psi)$ in volume ratios, where
$\operatorname*{ess\,osc}$ is the essential supremum minus the essential infimum. The next proposition
proves this on an RCD space by entropic interpolation, for a drift
potential that is only bounded and Sobolev.

\begin{proposition}[Volume Comparison from a Bochner Inequality with Drift]
\label{prop:entropy-volume}
Let $(X,d_X,\nu)$ be a finite-dimensional $\RCD(K_0,N)$ space.
Suppose $f\in L^\infty(X)$ and, for all local test functions $u$,
\begin{equation}\label{eq:abstract-twisted}
 \boldsymbol\Gamma_2(u)\ge K_1\Gamma(u)\nu
             +\frac1n(\Delta u+\Gamma(f,u))^2\nu,
 \qquad K_1\le0.
\end{equation}
Suppose also that $X$ is compact and $f\in W^{1,2}(X)$, or that $K_0=K_1=0$ and $f$ is
continuous and locally Sobolev. Then, for every $x\in X$ and $0<r<R$,
\begin{equation}\label{eq:entropy-volume}
 \frac{\nu(B_R(x))}{\nu(B_r(x))}
 \le \exp\!\left(2\operatorname*{ess\,osc}f
                         +\frac{|K_1| R^2}{6}\right)(R/r)^n.
\end{equation}
\end{proposition}

\begin{proof}
Take as endpoints probability measures $\rho_0\nu,\rho_1\nu$ with bounded densities
and bounded support.  Use the entropic interpolations of
\cite[Setting~4.1]{GT21}, and write, with $\operatorname{Ent}_\nu$ the relative
entropy and $W_2$ the Wasserstein distance,
\[
 E_\varepsilon(t)=\operatorname{Ent}_\nu(\rho_t^\varepsilon\nu),
 \qquad F_\varepsilon(t)=\int f\rho_t^\varepsilon\,d\nu,
 \qquad L_*=W_2(\rho_0\nu,\rho_1\nu).
\]
For their velocity potentials $\theta_t^\varepsilon$, set
\[
 V_\varepsilon=\int\Gamma(\theta_t^\varepsilon)
                           \rho_t^\varepsilon\,d\nu,
 \quad I_\varepsilon=\int\Gamma(\log\rho_t^\varepsilon)
                           \rho_t^\varepsilon\,d\nu,
 \quad Q_\varepsilon=V_\varepsilon+\varepsilon^2I_\varepsilon/4.
\]
All estimates below are for fixed endpoints.  On the compact space,
\cite[Propositions~4.4 and~4.6]{GT21} give uniformly bounded densities
and uniformly bounded velocity gradients on each compact subinterval
$[t_0,t_1]\subset(0,1)$.  Choose bounded Lipschitz functions $f_j\to f$ in $W^{1,2}$,
truncated at a common bound.  The continuity equation gives
\[
 \frac{d}{dt}\int f_j\rho_t^\varepsilon\,d\nu
        =\int\Gamma(f_j,\theta_t^\varepsilon)
                                     \rho_t^\varepsilon\,d\nu.
\]
The integrals $\int f_j\rho_t^\varepsilon\,d\nu$ converge uniformly in $t,\varepsilon$, by the density
bound and $L^1$ convergence.  The right sides converge in $L^1([t_0,t_1])$,
uniformly in $\varepsilon$, by the gradient bound and strong Sobolev
convergence.  Hence
\begin{equation}\label{eq:sobolev-drift-chain}
 F_\varepsilon'=\int\Gamma(f,\theta_t^\varepsilon)
                    \rho_t^\varepsilon\,d\nu.
\end{equation}
The formula for the second derivative of the entropy
\cite[Proposition~4.8]{GT21}, with
\eqref{eq:abstract-twisted} applied to both potentials, now gives
\begin{equation}\label{eq:entropy-differential}
 E_\varepsilon''\ge-|K_1| Q_\varepsilon
                +\frac1n(E_\varepsilon'-F_\varepsilon')^2.
\end{equation}
Indeed $E_\varepsilon'=-\int\Delta\theta_t^\varepsilon
\rho_t^\varepsilon\,d\nu$; Jensen's inequality yields the displayed
square.  The square for the other potential is nonnegative, and its negative
Fisher-information term is part of $-|K_1|Q_\varepsilon$.

The estimates \cite[(4.26b)--(4.26c), (4.29b)]{GT21} and
\cite[Proposition~5.4 and Corollary~5.9]{GT21}
give
\begin{equation}\label{eq:entropy-compactness-inputs}
 \sup_{\varepsilon,t}|E_\varepsilon(t)|<\infty,\quad
 \sup_\varepsilon\int_0^1Q_\varepsilon\,dt<\infty,\quad
 \varepsilon^2I_\varepsilon\to0\ \text{in }L^1_{\rm loc},\quad
 V_\varepsilon\longrightarrow L_*^2\ \text{in distributions}.
\end{equation}
For the last assertion, strong weighted $L^2$ convergence of the
potential gradients controls the difference of their squares by
Cauchy--Schwarz.  The remaining term pairs the square of the limit gradient
with $\rho_t^\varepsilon-\rho_t$ and tends to zero by weak-star
convergence of the densities and the uniform density bound.  The limit
velocity has energy $L_*^2$ almost everywhere in time.

Fix $\varepsilon$, put $v=-E_\varepsilon'$, and apply
$(v+F_\varepsilon')^2/n\ge2(v+F_\varepsilon')/t-n/t^2$ in
\eqref{eq:entropy-differential}.  This yields
\[
 (t^2v)'\le n+|K_1| Q_\varepsilon t^2-2tF_\varepsilon'.
\]
As $E_\varepsilon$ is bounded and $E_\varepsilon''\ge-|K_1| Q_\varepsilon$
with $Q_\varepsilon$ integrable, $t^2v(t)\to0$ as $t\downarrow0$.  The
interpolation densities are bounded and continuous in time up to the
endpoints, so $E_\varepsilon$ is continuous on $[0,1]$ with
$E_\varepsilon(1)=E_1:=\operatorname{Ent}_\nu(\rho_1\nu)$.
Integrating twice and writing
$\overline F_\varepsilon(t)=t^{-1}\int_0^tF_\varepsilon(s)\,ds$ gives
\[
 E_\varepsilon(t)\le E_1+n\log(1/t)
   +|K_1|\int_0^1s(1-s)Q_\varepsilon(s)\,ds
   +2\overline F_\varepsilon(t)-2\overline F_\varepsilon(1).
\]
Together, the last two terms are at most $2\operatorname*{ess\,osc}f$, since
$F_\varepsilon$ averages $f$ against probability densities.  As $\varepsilon\downarrow0$, the
interpolations converge uniformly in $W_2$ to the geodesic $\rho_t\nu$
\cite[Propositions~5.1 and~5.4]{GT21}.
Lower semicontinuity of the entropy and \eqref{eq:entropy-compactness-inputs},
with the uniform bound on $\int_0^1Q_\varepsilon$ controlling the contribution near the endpoints, give
\begin{equation}\label{eq:entropy-ode-bound}
 \operatorname{Ent}_\nu(\rho_t\nu)
 \le E_1+n\log(1/t)+|K_1| L_*^2/6
                   +2\operatorname*{ess\,osc}f.
\end{equation}

Take normalized restrictions to $B_\delta(x)$ and $B_R(x)$ as
endpoints.  Then $L_*\le R+\delta$, and the intermediate measure is
supported in $B_{tR+2\delta}(x)$.  Jensen's inequality for the entropy and
\eqref{eq:entropy-ode-bound} show
\[
 \nu(B_{tR+2\delta}(x))\ge
 e^{-2\operatorname*{ess\,osc}f-|K_1|(R+\delta)^2/6}
                       t^n\nu(B_R(x)).
\]
For $t<r/R$, first send $\delta\downarrow0$ with
$tR+2\delta<r$, then let $t\uparrow r/R$.  This proves
\eqref{eq:entropy-volume}.

\emph{Noncompact $X$.} Let $K_0=K_1=0$, and let $f$ be continuous and locally Sobolev. Then
$E_\varepsilon$ is continuous on $[0,1]$ and convex, as both terms of the formula for
$E_\varepsilon''$ in \cite[Proposition~4.8]{GT21} are nonnegative at curvature zero
\cite[Lemma~4.7]{GT21}, and $F_\varepsilon$ is continuous, as $f$ is bounded and continuous. The
energy of $f$ was used only for \eqref{eq:sobolev-drift-chain}; we avoid it by linearizing the square
before integrating. Fix $o\in X$ and test cut-off functions $\chi_\ell$, equal to one on $B_\ell(o)$
and supported in $B_{\ell+1}(o)$, with uniformly bounded gradients and Laplacians
\cite[Lemma~A.2]{GT21}. Drop the second term of the formula for $E_\varepsilon''$, test
\eqref{eq:abstract-twisted} for $u=\theta_t^\varepsilon$ against $\chi_\ell\rho_t^\varepsilon$, and use
$z^2/n\ge2z/t-n/t^2$. As $\ell\to\infty$, the tail bounds of \cite[Lemma~4.5]{GT21}, after an
integration by parts in the term with $\Delta\theta_t^\varepsilon$, remove the cut-off from every term,
and the continuity equation tested with $\chi_\ell f$ turns the drift term into $F_\varepsilon'$, in the
sense of distributions on $(0,1)$. This gives $E_\varepsilon''\ge2(F_\varepsilon'-E_\varepsilon')/t-n/t^2$.
So, for $v=-E_\varepsilon'$, the continuous function $t^2v-nt+2tF_\varepsilon-2\int_0^tF_\varepsilon$ is
nonincreasing on $(0,1)$, and it tends to zero at $0$, as convexity gives $t^2v(t)\to0$. Hence
$v\le n/t-2(\overline F_\varepsilon)'$, and integration over $[t,1]$ gives the bound on $E_\varepsilon(t)$
above with $K_1=0$; the limit $\varepsilon\downarrow0$ gives \eqref{eq:entropy-ode-bound}. For the lower
semicontinuity of the entropy when $\nu(X)=\infty$, let $\tilde\nu$ be the normalization of
$e^{-d_X(o,\cdot)^2}\nu$, a finite measure by the Bishop--Gromov inequality. Then $\operatorname{Ent}_\nu$
differs from $\operatorname{Ent}_{\tilde\nu}$, which is weakly lower semicontinuous, by a constant
minus the second moment $\int d_X(o,\cdot)^2$, which is continuous in $W_2$. The preceding paragraph
then applies unchanged.
\end{proof}

\begin{remark}[Bounded Drift on Smooth Manifolds]\label{rem:ww09}
On a smooth manifold with $\Ric+\Hess f\ge0$ and bounded $f$, \cite[Theorem~1.2]{WW09}
bounds the two drift terms of the mean curvature estimate \cite[(2.21)]{WW09} separately,
each by $2\sup|f|/r$, which gives the exponent $n+4\sup|f|$. The sum of the two terms is $-2\bar f'(r)$,
with $\bar f(r)$ the average of $f$ over the radial geodesic segment of length $r$; it
integrates to at most $2\operatorname*{ess\,osc}f$, so the exponent stays $n$, as in
\cref{prop:entropy-volume}.
\end{remark}

Applied to the time-changed space with $f=\psi$, \cref{prop:entropy-volume} gives:

\begin{proposition}[Relative Volume Comparison with Exponent $n$]
\label{prop:sharp-volume}
There are constants $a_*>0$ and $C_n<\infty$, depending only on $n$, such that every
tamed space of rank $n$ satisfies
\begin{equation}\label{eq:sharp-relative-volume}
 \frac{\mu(B_R(x))}{\mu(B_r(x))}
 \le e^{C_n k_{R^2}(\kappa)+C_n|K|R^2}(R/r)^n,
 \qquad 0<r<R,\quad k_{R^2}(\kappa)\le a_*.
\end{equation}
In particular, for each such space there is $c_Z>0$ with
$\mu(B_r(x))\ge c_Zr^n$ for all $x$ and $0<r\le1$.
\end{proposition}

\begin{proof}
Let $a_*=[6(n-2)]^{-1}$ for $n>2$ and $a_*=1$ for $n=2$, so that
\cref{prop:corrected-rcd} applies. Use the weight at time $T=R^2$ in
\cref{lem:twisted-bochner}, and apply
\cref{prop:entropy-volume} with $f=\psi$ and $K_1=K-c_*$.
The ball and measure comparisons give
\begin{align*}
 \frac{\mu(B_R^d(x))}{\mu(B_r^d(x))}
 &\le e^{2\|w\|_\infty}
   \frac{\mu_w(B_{e^{\|w\|_\infty}R}^{d_w}(x))}
        {\mu_w(B_r^{d_w}(x))}\\
 &\le\exp\!\left((3n-2)\|w\|_\infty+
            \frac{(|K|+c_*)e^{2\|w\|_\infty}R^2}{6}\right)(R/r)^n.
\end{align*}
Now $\|w\|_\infty\le4(\log2)k_{R^2}(\kappa)$ and
$c_*R^2=4(\log2)k_{R^2}(\kappa)$.  This proves
\eqref{eq:sharp-relative-volume}.  Fix one small outer
radius $R$ with $k_{R^2}(\kappa)\le a_*$.  Compactness and full support give a positive minimum of the
masses of balls at that radius, by a finite-net argument.  Relative
comparison gives the asserted lower bound at all smaller radii;
decreasing $c_Z$ if necessary handles the remaining radii.
\end{proof}

\subsection{Rigidity of the Reference Measure}\label{sec:measure-rigidity}

The next proposition identifies the measure of an RCD space of essential
dimension $n$ whose trace identity carries a drift $f$, as
\eqref{eq:weighted-sharp-trace} does with $f=\psi$: the measure is $ce^{-f}\HH^n$.
\Cref{prop:sharp-volume} supplies its noncollapsing hypothesis, and
$f=\psi=(n-2)w$ gives $\mu=c\HH^n_d$.

\begin{proposition}[Weighted Reference-Measure Rigidity]
\label{prop:measure-rigidity}
Let $(X,d_X,\nu)$ be a compact connected $\RCD(K_0,N)$ space of essential
dimension $n$.  Suppose
\[
 \inf_{x\in X,\ 0<r<1}\frac{\nu(B_r(x))}{r^n}>0
\]
and, for some $f\in W^{1,2}(X)\cap L^\infty(X)$, the operators of
$X$ satisfy
\[
 \tr\Hess u=\Delta u+\Gamma(f,u)
 \quad\text{for every }u\text{ in the class }\mathcal T\text{ of }X.
\]
Then $\nu=c e^{-f}\HH^n_{d_X}$ for a constant $c>0$.
Consequently every compact tamed space of rank $n$, as in
\cref{prop:sharp-volume}, satisfies
\begin{equation}\label{eq:hausdorff-identification}
 \mu=c\HH^n_d.
\end{equation}
\end{proposition}

\begin{proof}
Approximation by eigenfunctions in the graph norm of $\Delta$ and the
Hessian estimate on RCD spaces extend the trace identity to $\mathcal D(\Delta)$, as an
identity in $L^1$. By the noncollapsing hypothesis and
\cite[Theorem~2.13, Corollary~3.13 and Theorem~4.1]{BGHZ23}, $\HH^n$ is
finite, $\theta=d\HH^n/d\nu$ is bounded and positive almost everywhere, and
\begin{equation}\label{eq:hausdorff-ibp}
 \int\theta\Gamma(\phi,u)\,d\nu=-\int\phi\theta\tr\Hess u\,d\nu
 \quad(\phi\text{ Lipschitz},\ u\in\mathcal D(\Delta)).
\end{equation}
Taking $\phi=1$ gives $\int\theta\Delta u=-\int\langle\theta\nabla f,\nabla u\rangle$.
To justify differentiating $\theta$, let Lax--Milgram supply $\theta_0\in W^{1,2}$ with
\[
 \E(\theta_0,h)+\int\theta_0h\,d\nu
 =\int\theta h\,d\nu+\int\langle\theta\nabla f,\nabla h\rangle\,d\nu.
\]
For $h\in\mathcal D(\Delta)$ this says
$\int(\theta_0-\theta)(h-\Delta h)\,d\nu=0$; surjectivity of $1-\Delta$ gives
$\theta_0=\theta$. Comparing \eqref{eq:hausdorff-ibp} with integration by parts against $\phi\theta$
now yields
$\int\phi\Gamma(\theta,u)=\int\phi\theta\Gamma(f,u)$.
Localize with Lipschitz $\phi$ and use a countable generating family of
gradients of functions in $\mathcal T$ to obtain $\nabla\theta=\theta\nabla f$. Thus
$\theta e^{-f}$ has zero gradient and, by connectedness and the
Sobolev-to-Lipschitz property, is a positive constant. This proves the first assertion.

For a tamed space, bounded metric and measure comparison transfers
the lower bound of \cref{prop:sharp-volume} to $(Z,d_w,\mu_w)$.
Its essential dimension is $n$ by \cref{rem:time-change-rank}, and \eqref{eq:weighted-sharp-trace}
gives $\mu_w=ce^{-(n-2)w}\HH^n_{d_w}$. Cover $Z$ by countably many sets on which $\operatorname{osc}w<\delta$; on each, the local comparison
$d_w(x,y)/d(x,y)\to e^{w(x)}$ of \cref{lem:continuous-time-change} relates the two Hausdorff measures, and letting
$\delta\downarrow0$ gives
\begin{equation}\label{eq:conformal-hausdorff}
 \HH^n_{d_w}=e^{nw}\HH^n_d,
\end{equation}
and with $\mu_w=e^{2w}\mu$ this proves \eqref{eq:hausdorff-identification}.
\end{proof}

In rank $n$, we henceforth divide $\mu$ and $\kappa$ by $c$.  By \eqref{eq:kato-normalisation}, the generator,
the Kato constant and all preceding inequalities are unchanged, and the
reference measure is $\HH^n_d$.

\subsection{Covering Spaces and Harmonic Coordinates}\label{sec:cover-calculus}

The maximal abelian covers in \cref{sec:product} can be noncompact.
\Cref{prop:cover-transfer} lifts the time change, its RCD bound and the Kato
constant to every connected cover, and proves volume comparison on the covers needed
here. \Cref{lem:harmonic-transfer} then transfers harmonic estimates to the original metric.

\begin{proposition}[Lifting to Covering Spaces]\label{prop:cover-transfer}
Let $\pi:\check Z\to Z$ be a connected covering of a compact
tamed space.  Equip it with the lifted length metric and the lifted
measures $\check\mu=\pi^*\mu$ and $\check\kappa=\pi^*\kappa$, and put
$\check w=w\circ\pi$.  Then the cover is proper and complete.  Its time-changed structure is the RCD
covering space of $(Z,d_w,\mu_w)$, and its given and time-changed
Cheeger energies coincide, with equivalent form and generator domains. For every
$t>0$, the Kato constants for the original diffusions satisfy $k_t(\check\kappa)=k_t(\kappa)$.

If $Z$ has rank $n$, the identities and the Bochner inequality of
\cref{lem:twisted-bochner} hold for local test functions on the cover, by
lifting through evenly covered charts.
If, moreover, the cover is compact or is the maximal abelian
cover, \eqref{eq:sharp-relative-volume} holds on it with the Kato constant
of $\kappa$ on $Z$.
\end{proposition}

\begin{proof}
A Cauchy sequence in the lifted length space eventually lies in one
sheet over a small evenly covered neighbourhood of the limit of its
projections, and therefore converges. Local compactness then gives
properness. Subdivision of curves shows that lifting commutes with
the time change. The complete time-changed cover is geodesic
and locally isomorphic to $(Z,d_w,\mu_w)$ as a metric measure space,
hence RCD with the same constants by the local-to-global property
\cite[Theorem~18]{SRZ23}. The local energy identification in
\cref{lem:continuous-time-change} gives $\check\E_w=\check\E$ and
\eqref{eq:time-change-identities} for $\check w$ globally, by exhaustion.

For the Kato constants, lift the conservative diffusion of $Z$ started at $x$ to $\check Z$, from a point $\check x$ over $x$. On each sheet, the
part forms identify the diffusions up to exit, and uniqueness in the Revuz correspondence identifies
the corresponding additive functionals. Subdividing each path on $[0,t]$ into pieces lying in
evenly covered neighbourhoods and using additivity gives
$\mathbb E_{\check x}A_t^{\check\kappa}=\mathbb E_x A_t^\kappa$ for quasi-every $\check x$.
Polarity is local on a countable atlas of sheets; hence the quasi-suprema in
\eqref{eq:kato-norm} agree.

The lift of \eqref{eq:gauge-equation} to $\check Z$ gives, as in the proof of
\cref{lem:gauge},
\begin{equation}\label{eq:gauge-multiplier}
 \int u^2\check\Gamma(\check w)\,d\check\mu\le
 \frac4{\lambda^2}\check\E(u,u)+\frac{2c_*}{\lambda}\|u\|_{L^2(\check\mu)}^2.
\end{equation}
Thus $e^{s\check w}$ is an invertible $W^{1,2}(\check Z)$ multiplier for every fixed $s$,
and the two test classes $\check{\mathcal T}$ agree, even when $\check w$ has infinite
total energy. When $\kappa=0$, these conclusions hold directly
with $\check w=0$.

In rank $n$, localize the identities of \cref{lem:twisted-bochner}
by test cutoffs and a partition of unity on evenly covered charts. On a
compact cover the proof of \cref{prop:sharp-volume} then applies: it uses
only these identities, the lifted weight $\check w$ with its bounds, and
\cref{prop:entropy-volume} on the compact time-changed RCD space. For the
maximal abelian cover $\widehat Z$, whose deck group $H_1(Z;\Z)$ is
finitely generated, as shown for the $Z_i$ in \cref{sec:gauges}, fix an arbitrary $R>0$. The displacement $d(\hat z,g\hat z)$ is invariant under the abelian
deck group, so only finitely many $g\ne0$ move some point by at most $4R$.
The finite-index subgroups $j!\,|\Tor H_1(Z;\Z)|\,H_1(Z;\Z)$ decrease to $\{0\}$ and
eventually contain none of them. Then the quotient map of $\widehat Z$ by such a subgroup is
isometric and measure-preserving on balls of radius $R$ and respects the lifted weights, so
\eqref{eq:sharp-relative-volume} holds on $\widehat Z$ for radii up to $R$.
\end{proof}

As the time change preserves the energy, harmonic approximation transfers from the time-changed space to
the original metric $d$; the next lemma records the consequences used in \cref{prop:cofactor-volume} and in
\cref{sec:product}.

\begin{lemma}[Harmonic Functions and Hessians under the Time Change]\label{lem:harmonic-transfer}
Let $(Z,d,\mu,\kappa)$ be a tamed space of rank $n$ with $\mu=\HH^n_d$, or a
covering space of one with the lifted structures of
\cref{prop:cover-transfer}, and let $w$ be the weight of \cref{lem:gauge}
at a time $T$ allowed by \cref{prop:corrected-rcd},
lifted in the case of a cover.
\begin{enumerate}[label=\textup{(\roman*)},leftmargin=*,nosep]
\item \emph{Harmonic functions.} On every open set $U\subset Z$, the given
and the time-changed forms have the same harmonic functions and the same
space $W^{1,2}_0(U)$. If the energy is coercive on $W^{1,2}_0(U)$, they have
the same Dirichlet replacements. Harmonic functions are local test
functions.
\item \emph{Metric and measure.} The local Sobolev-to-Lipschitz property
holds for $d$. On balls of bounded radius, $(Z,d,\mu)$ is doubling and
satisfies a weak Poincar\'e inequality, with the constants of the
time-changed space up to factors depending on $\|w\|_\infty$.
\item \emph{Gram matrices.} For a locally Sobolev map
$u=(u^1,\ldots,u^l)$, the Gram matrix $G_u$ of \eqref{eq:gram} and its
analogue $G_u^w=(\Gamma_w(u^a,u^b))_{a,b=1}^l$ for the time-changed form
satisfy $G_u=e^{2w}G_u^w$.
\item \emph{Harmonic coordinates.} Let $(Z_i,d_i,\mu_i,\kappa_i)$ be such
spaces with a common constant $K$, let $x_i\in Z_i$ and $r_i>0$ with
$r_i^2|K|+k_{r_i^2}(\kappa_i)\to0$, and let $w_i$ be the weight at
$T=r_i^2$. Let $1\le l\le n$, $A>1$ and $\varepsilon_i\to0$, and let
$f_i:B_{Ar_i}(x_i)\to\R^l$ be maps with $f_i(x_i)=0$ whose images are
$\varepsilon_ir_i$-dense in $B^{\R^l}_{Ar_i}(0)$ and which satisfy
\[
 \bigl||f_i(y)-f_i(z)|-d_i(y,z)\bigr|\le\varepsilon_ir_i
 \qquad(y,z\in B_{Ar_i}(x_i)).
\]
Suppose that $l=n$ (the first case), or that $(Z_i,r_i^{-1}d_i,x_i)$
converges to $(\R^l,0)$ in the pointed Gromov--Hausdorff sense (the second
case). Then, for every $0<s<1$ and all large $i$, there are harmonic
maps $u_i:B_{sAr_i}(x_i)\to\R^l$ with $u_i(x_i)=0$ such that, on the
balls $\mathcal B_i=B_{s^2Ar_i}(x_i)$,
\begin{equation}\label{eq:harmonic-coordinates}
 \begin{gathered}
 \sup_i\max_a\sup_{\mathcal B_i}\Gamma(u_i^a)<\infty,\qquad
 \fint_{\mathcal B_i}|G_{u_i}-I_l|\,d\mu_i\longrightarrow0,\\
 r_i^2\fint_{\mathcal B_i}|\Hess_{w_i}u_i|^2\,d\mu_{w_i}\longrightarrow0,\qquad
 r_i^{-1}\sup_{\mathcal B_i}|u_i-f_i|\longrightarrow0 .
 \end{gathered}
\end{equation}
In particular, $r_i^{-1}\sup_{\mathcal B_i}\bigl||u_i|-d_i(x_i,\cdot)\bigr|\to0$.
\item \emph{Sharp gradient bound.} In the setting of \textup{(iv)}, let
$h_i$ be harmonic functions on $B_{sAr_i}(x_i)$ and let
$\ell:\R^l\to\R$ be an affine function with
$r_i^{-1}\sup_{B_{sAr_i}(x_i)}|h_i-\ell\circ f_i|\to0$. Then
\[
 \limsup_{i\to\infty}\,\sup_{\mathcal B_i}\Gamma(h_i)^{1/2}\le|\nabla\ell| .
\]
\end{enumerate}
\end{lemma}

\begin{proof}
\emph{Item \textup{(i)}.} Equality of energies and equivalent form norms
identify the local weak equations and the closures $W^{1,2}_0$.
Coercivity then gives the same unique Dirichlet replacement by
Lax--Milgram. Coercivity holds, for example, on a ball compactly contained in a
larger connected ball whose complement has positive measure: extend by
zero and use the Poincar\'e inequality. Localizing a harmonic function by a time-changed
test cutoff puts it in $\mathcal T$.

\emph{Items \textup{(ii)} and \textup{(iii)}.} If $\Gamma(f)\le L^2$, the local
Sobolev-to-Lipschitz property of $(Z,d_w,\mu_w)$ and \cref{lem:continuous-time-change}
give $\Lip_d f\le Le^{\operatorname{osc}_U w}$ on small $U$; subdividing minimizing curves
into pieces on which $\operatorname{osc}w<\delta$ and letting $\delta\downarrow0$ recovers $L$. Bounded
metric and measure comparison transfers the doubling property, the Poincar\'e inequality and the fixed-radius
harmonic estimates. The Gram identity follows from \eqref{eq:time-change-identities}.

\emph{Items \textup{(iv)} and \textup{(v)}.} Rescale so that $r_i=1$. It
suffices to prove each assertion along a subsequence of any given
subsequence. The time-changed spaces have lower curvature bounds tending
to zero, dimension parameters tending to $n$, and
$d_i\le d_{w_i}\le(1+o(1))d_i$. With normalized measures, RCD
compactness gives a pointed $\RCD(0,n)$ limit with fully supported
measure, on which the $f_i$ converge to an isometry of its ball of
radius $A$ onto $B^{\R^l}_A(0)$. In the first case this Euclidean
$n$-ball forces essential dimension $n$ \cite{BS20}, so the measure is
$c\HH^n$ \cite[Theorem~1.3]{BGHZ23}; in the second case the limit is
$\R^l$, and the splitting theorem \cite[Theorem~1.4]{Gigli14}, applied
$l$ times, gives $c\mathcal L^l$. Stability of harmonic functions and strong energy
convergence \cite{AH18}, with the gradient estimate
\cite[Theorem~1.1]{Jia14} on the time-changed spaces, give harmonic maps
$u_i$ on $B_{sA}(x_i)$, normalized by $u_i(x_i)=0$, with bounded
gradients, strong Gram convergence and $\sup|u_i-f_i|\to0$ on
$B_{s^{3/2}A}(x_i)$. By item \textup{(iii)} and $\|w_i\|_\infty\to0$,
these are the first, second and fourth assertions of
\eqref{eq:harmonic-coordinates}. For a component $h$ of $u_i$, integrate
the improved Bochner inequality of the time-changed RCD space against a
test cutoff $\phi$ supported in $B_{s^{3/2}A}(x_i)$ with $\phi=1$ on
$\mathcal B_i$. Subtracting the constant limiting energy $c_h$ gives, with
normalized measures,
\[
 \int\phi|\Hess_wh|^2\,d\mu_w
 \le\tfrac12\int(\Gamma_w(h)-c_h)\Delta_w\phi\,d\mu_w
       +o(1)\int\phi\Gamma_w(h)\,d\mu_w=o(1).
\]
The constant integrates to zero against $\Delta_w\phi$. The resulting bound is the third
assertion. For item \textup{(v)}, the same stability gives strong energy
convergence of $h_i$, with $c_h=|\nabla\ell|^2$. Then
$\Delta_w\Gamma_w(h)\ge-o(1)\Gamma_w(h)$ and the local mean-value
estimate for $(\Gamma_w(h)-c_h)_+$ give the sharp interior upper
bound on $\mathcal B_i$. The identity $|Dh|=e^w|D_wh|$ transfers it to $\Gamma(h)$.
\end{proof}

\subsection{Reifenberg Flatness of the Covers}\label{sec:cover-flatness}

This subsection proves the uniform flatness of the covers (\cref{prop:uniform-reifenberg}):
closeness to a Euclidean ball at one scale persists at all smaller scales
(\cref{lem:volume-propagation}). That lemma needs almost maximal absolute volume
of balls. For noncollapsed $\RCD(K,n)$ spaces this follows from volume convergence \cite{DPG18}, but the time-changed spaces are not noncollapsed: their measure is $e^{-(n-2)w}\HH^n_{d_w}$. The next proposition obtains it for sequences normalized at unit scale,
from harmonic coordinates, by pushing forward a Jacobian measure; no
orientation is needed.

\begin{proposition}[Volume Lower Bound from Harmonic Coordinates]
\label{prop:cofactor-volume}
Let $(Z_i,d_i,\HH^n,\kappa_i,x_i)$ be pointed tamed spaces of rank $n$ or covering
spaces of such spaces, possibly rescaled, with weights $w_i$ of
\cref{lem:gauge} at times allowed by
\cref{prop:corrected-rcd}, such that $\|w_i\|_\infty\to0$. Put $v_i=\HH^n(B_1(x_i))$ and
$\nu_i=v_i^{-1}\HH^n$, and let $r_0=1/16$ be the radius of the balls on which the errors
below are measured. Suppose $\nu_i(B_s(x_i))\to s^n$ for every fixed $0<s<1$.
Suppose also that there are harmonic maps
$F_i:B_{1/4}(x_i)\to\R^n$ with $F_i(x_i)=0$ and a common Lipschitz
bound, whose Lipschitz constants on $B_{r_0}(x_i)$ tend to one and which satisfy, with
$I_n$ the $n\times n$ identity matrix,
\begin{align}
 \fint_{B_{r_0}(x_i)}|G_{F_i}-I_n|\,d\HH^n
 +\fint_{B_{r_0}(x_i)}|\Hess_{w_i}F_i|^2\,d\mu_{w_i}&\longrightarrow0,
                                      \label{eq:cofactor-errors}\\
 \sup_{B_{r_0}(x_i)}
       \bigl||F_i|-d_i(x_i,\cdot)\bigr|&\longrightarrow0.
                                      \label{eq:cofactor-radial}
\end{align}
Then $\liminf_i v_i\ge\omega_n$, where $\omega_n$ is the volume of the
unit ball of $\R^n$.
\end{proposition}

\begin{proof}
Suppress the index $i$ temporarily. We work in the time-changed space,
whose harmonic functions are those of the original space (\cref{lem:harmonic-transfer}),
and write $G=G_F^w$ and $\mathcal C=\operatorname{cof}G$.
The polynomial identity $\mathcal CG=(\det G)I_n$ holds also at
singular matrices.  By \eqref{eq:gram-differential} in the time-changed
space, the bounded Gram entries are locally Sobolev and
\[
 |d\mathcal C|\le C(n,\Lip F)|\Hess_wF|.
\]
Define $V_j=\sum_l\mathcal C_{jl}\nabla_wF^l$.  Test the harmonicity of $F^l$ with
$\mathcal C_{jl}$ times bounded compactly supported Sobolev functions,
and apply the product rule.  With the divergence and inner product of the
time-changed space, this proves
\begin{equation}\label{eq:cofactor-identity}
 \operatorname{div}V_j=\sum_l\Gamma_w(\mathcal C_{jl},F^l),\qquad
 \sum_j|\operatorname{div}V_j|\le C|\Hess_wF|,\qquad
 \langle dF^b,V_j\rangle_w=(\det G)\,\delta_{jb}.
\end{equation}

Fix $\tau=r_0/4$, let $\varepsilon_i\downarrow0$ bound the error in
\eqref{eq:cofactor-radial}, and define
\[
 \Omega_i=\{z\in B_{r_0}(x_i):|F_i(z)|<\tau\}.
\]
Then
\begin{equation}\label{eq:cofactor-domain}
 B_{\tau-\varepsilon_i}(x_i)\subset\Omega_i
 \subset B_{\tau+\varepsilon_i}(x_i)\Subset B_{r_0/2}(x_i).
\end{equation}
Choose a Lipschitz cutoff $\xi_i$ equal to one on $B_{r_0/2}(x_i)$ and supported in
$B_{3r_0/4}(x_i)$. For $\varphi\in C_c^1(B^{\R^n}_\tau(0);\R^n)$ extended by zero,
the product $\xi_i\,(\varphi_j\circ F_i)$ agrees with $\varphi_j\circ F_i$ on $\Omega_i$
and vanishes off $\Omega_i$. By \eqref{eq:cofactor-domain}, $(\varphi_j\circ F_i)\,d\xi_i=0$.

The push-forward $\mathfrak m_i=(F_i)_\#((\det G_i)\,\mu_{w_i}\llcorner\Omega_i)$ is a
finite measure supported in $\overline{F_i(\Omega_i)}$. The chain rule and
\eqref{eq:cofactor-identity} give
\begin{align*}
 \int\operatorname{div}\varphi\,d\mathfrak m_i
 &=\int_{\Omega_i}(\det G_i)(\operatorname{div}\varphi)(F_i)\,d\mu_{w_i}\\
 &=\sum_j\int\langle d[\xi_i\,(\varphi_j\circ F_i)],V_{i,j}\rangle_{w_i}\,d\mu_{w_i}\\
 &=-\sum_j\int\xi_i\,(\varphi_j\circ F_i)\operatorname{div}V_{i,j}\,d\mu_{w_i}.
\end{align*}
Thus the distributional gradient of $\mathfrak m_i$ on
$B^{\R^n}_\tau(0)$ is a finite measure. Mollification and compactness for functions of bounded
variation (BV) on $\R^n$ give $\mathfrak m_i=\theta_i\mathcal L^n$ there, with
\begin{equation}\label{eq:cofactor-bv}
 |D\theta_i|(B^{\R^n}_\tau(0))
          \le C\int_{\Omega_i}|\Hess_{w_i}F_i|\,d\mu_{w_i}.
\end{equation}

Normalize before estimating this derivative: put $\bar\theta_i=\theta_i/v_i$.
By Cauchy--Schwarz, \eqref{eq:cofactor-errors}, and the normalized
mass bound on $B_{r_0}(x_i)$, one has
$|D\bar\theta_i|(B^{\R^n}_\tau(0))\to0$.
The inclusions \eqref{eq:cofactor-domain} and the convergence
$\nu_i(B_s(x_i))\to s^n$ imply $\nu_i(\Omega_i)\to\tau^n$.
On the bounded set of positive semidefinite Gram matrices allowed
by the Lipschitz bound, with $G_i=G^w_{F_i}=e^{-2w_i}G_{F_i}$,
\begin{equation}\label{eq:determinant-errors}
 |\det G_i-1|\le C|G_i-I_n|\le C|G_{F_i}-I_n|+C\|w_i\|_\infty.
\end{equation}
It follows, as $e^{2w_i}\to1$ uniformly, that
\[
 \int_{B^{\R^n}_\tau(0)}\bar\theta_i\,dy
       =\int_{\Omega_i}(\det G_i)\,e^{2w_i}\,d\nu_i\longrightarrow\tau^n,
 \qquad (\bar\theta_i)_{B^{\R^n}_\tau(0)}:=\fint_{B^{\R^n}_\tau(0)}\bar\theta_i\,dy
                                          \longrightarrow\omega_n^{-1}.
\]
The Poincar\'e inequality for BV functions on the Euclidean ball gives
$\int|\bar\theta_i-(\bar\theta_i)_{B^{\R^n}_\tau(0)}|\,dy\to0$.
Since $\bar\theta_i$ vanishes off $\overline{F_i(\Omega_i)}$ and its mean stays positive,
\[
 \mathcal L^n(B^{\R^n}_\tau(0)\setminus F_i(\overline\Omega_i))
 \le\bigl((\bar\theta_i)_{B^{\R^n}_\tau(0)}\bigr)^{-1}
       \int|\bar\theta_i-(\bar\theta_i)_{B^{\R^n}_\tau(0)}|\,dy\longrightarrow0.
\]
As $\overline{F_i(\Omega_i)}=F_i(\overline\Omega_i)$ and the Lipschitz
constants tend to one,
\begin{equation}\label{eq:cofactor-absolute-volume}
 \omega_n\tau^n-o(1)
 \le\mathcal L^n(F_i(\overline\Omega_i))
 \le(1+o(1))\HH^n(\overline\Omega_i)
 =v_i\bigl(\tau^n+o(1)\bigr).
\end{equation}
Dividing by the positive factor tending to $\tau^n$ proves
$\liminf v_i\ge\omega_n$.
\end{proof}

Relative comparison and the volume density at almost every point give an upper bound
at every centre, without assuming that $(Z,d,\mu)$ is RCD.

\begin{lemma}[Absolute Upper Volume Bound]\label{lem:absolute-upper-volume}
On every tamed space of rank $n$, its compact covers and its maximal
abelian cover,
\begin{equation}\label{eq:absolute-upper-volume}
 \HH^n(B_R(x))\le
 e^{C_n k_{R^2}(\kappa)+C_n|K|R^2}\omega_nR^n
\end{equation}
at every centre $x$ and every $R>0$ with $k_{R^2}(\kappa)<a_*$, where
$a_*$ and $C_n$ are the
constants of \cref{prop:sharp-volume}.
\end{lemma}

\begin{proof}
By the proof of \cref{prop:measure-rigidity}, the time-changed space is
RCD of essential dimension $n$, and
$\mu_w=e^{2w}\HH^n_d=e^{-(n-2)w}\HH^n_{d_w}$ by
\eqref{eq:conformal-hausdorff}. Hence
$\mu_w(B_r^{d_w}(x))/\omega_nr^n\to e^{-(n-2)w(x)}$ as $r\downarrow0$ at
almost every $x$ \cite[Theorem~2.13]{BGHZ23}. As small balls of the covers are isometric to balls of $Z$, continuity of $w$ and the
local comparison in \cref{lem:continuous-time-change} then imply, at almost every
point of $Z$ and of its covers,
\begin{equation*}
 \frac{\HH^n(B_r(x))}{\omega_nr^n}\longrightarrow1.
\end{equation*}
At such a point let $r\downarrow0$ in
\eqref{eq:sharp-relative-volume}.  These points are dense because
the measure has full support.  Approximate an arbitrary centre $x$
by them and enlarge the outer radius slightly. Subadditivity of
$t\mapsto k_t(\kappa)$, noted after \cref{def:kato}, and $k_t(\kappa)\to0$ as $t\downarrow0$ give right
continuity in time. So the strict inequality $k_{R^2}(\kappa)<a_*$ leaves a margin for
the enlarged radii, and letting the enlargement tend to zero proves
\eqref{eq:absolute-upper-volume} at $x$.
\end{proof}

\begin{lemma}[Almost Euclidean Balls at All Smaller Scales]
\label{lem:volume-propagation}
For each $\varepsilon>0$ there is $\delta=\delta(n,\varepsilon)>0$
such that, on a tamed space of rank $n$, on its compact covers, or on its
maximal abelian cover,
\begin{equation}\label{eq:volume-propagation-input}
 |K|R^2+k_{(8R)^2}(\kappa)<\delta,\qquad
 \dGH(\overline B_{8R}(x),\overline B^{\R^n}_{8R}(0))<\delta R
\end{equation}
imply
\begin{equation}\label{eq:volume-propagation-output}
 \dGH(\overline B_r(x),\overline B^{\R^n}_r(0))
                              <\varepsilon r
 \quad\text{for all }0<r\le R/4.
\end{equation}
\end{lemma}

\begin{proof}
If the assertion fails, there are $\delta_i\downarrow0$, spaces $Z_i$, centres $x_i$, outer
radii $R_i$ and radii $r_i\le R_i/4$ with
$\dGH(\overline B_{r_i}(x_i),\overline B^{\R^n}_{r_i}(0))\ge\varepsilon r_i$.

\emph{Almost maximal volume at scale $R_i$.} Rescale by $R_i^{-1}$ and use the weights of
\cref{lem:gauge} at $T=R_i^2$. The time-changed spaces have $\RCD(0,n)$ limits
whose $8$-balls are Euclidean, hence of essential dimension $n$
\cite{BS20}, so \cite[Theorem~1.3]{BGHZ23} gives $\HH^n(B_s(x_i))/\HH^n(B_1(x_i))\to s^n$.
The first case of \cref{lem:harmonic-transfer} supplies harmonic maps on $B_{1/4}(x_i)$
with the hypotheses of \cref{prop:cofactor-volume}; their Lipschitz constants on
$B_{1/16}(x_i)$ tend to one by the sharp gradient bound of \cref{lem:harmonic-transfer}(v) and the local
Sobolev-to-Lipschitz property. Hence \cref{prop:cofactor-volume} gives
$\HH^n(B_{R_i}(x_i))\ge(1-o(1))\omega_nR_i^n$. Relative comparison gives
$r_i^{-n}\HH^n(B_{4r_i}(x_i))\ge(1-o(1))\omega_n4^n$.

\emph{A limit at scale $r_i$.} Rescale distances by $r_i^{-1}$, keeping the absolute
measures $r_i^{-n}\HH^n$. By \eqref{eq:absolute-upper-volume}, for radii $s$ in every fixed bounded
range and at every centre, the rescaled masses of $s$-balls are at most $(1+o(1))\omega_ns^n$. Indeed, by
\eqref{eq:kato-subadditive},
$k_{(sr_i)^2}(\kappa_i)\le\lceil s^2/16\rceil k_{R_i^2}(\kappa_i)\le\lceil s^2/16\rceil\delta_i$, and
$r_i^2|K|\to0$; so this holds for each fixed $s$ even if $R_i/r_i$ stays bounded. With the
weight at $T=r_i^2$, the norms $\|w_i\|_\infty$, the
rescaled lower curvature bounds and the excess over $n$ of the dimension parameter in
\cref{prop:corrected-rcd} tend to zero. The time-changed unit balls contain the $d$-balls
of radius $e^{-\|w_i\|_\infty}$, whose masses are bounded below by relative comparison with the lower
bound at radius four; the absolute upper bounds control the masses of larger balls. So
measured compactness gives a nonzero full-support pointed $\RCD(0,n)$ limit
$(X_\infty,d_\infty,\nu_\infty,x_\infty)$ with its absolute measure.

\emph{Rigidity of the limit.} The bound $\nu_\infty(B_s(y))\le\omega_ns^n$ at every centre
excludes essential dimensions below $n$, since a positive finite density in such a dimension would make
$\nu_\infty(B_s(y))/s^n$ diverge as $s\downarrow0$. So the limit has essential dimension
$n$, and \cite{BGHZ23} gives $\nu_\infty=c\HH^n$, with $c\le1$ by the density at regular
points. The lower bound at radius four passes to the limit by ball convergence at nearby
radii, so the noncollapsed bound $\HH^n(B_4(x_\infty))\le\omega_n4^n$ \cite{DPG18} forces
$c=1$ and equality at radius four. Maximal-volume rigidity \cite{DPG18} makes
$B_2(x_\infty)$ isometric to the Euclidean ball of radius $2$. Closed unit balls converge
under pointed Gromov--Hausdorff convergence of length spaces, and the time change distorts
distances by factors of at most $e^{\|w_i\|_\infty}\to1$, so the rescaled balls
$\overline B_1(x_i)$ converge to the Euclidean unit ball. This contradicts the failure at
radius one, $\dGH(\overline B_1(x_i),\overline B^{\R^n}_1(0))\ge\varepsilon$ after rescaling.
\end{proof}

The next proposition applies \cref{lem:volume-propagation} at finitely many
fixed scales to obtain uniform Reifenberg flatness of maximal abelian covers, assuming that
their pointed equivariant Gromov--Hausdorff limits \cite{FY92} have Euclidean tangents; \cref{lem:equality-cover}
verifies this hypothesis at maximal drop \eqref{eq:betti-equality}.

\begin{proposition}[Uniform Reifenberg Flatness from Euclidean Tangents of the Cover Limit]
\label{prop:uniform-reifenberg}
Consider tamed spaces $(Z_i,d_i,\mu_i,\kappa_i)$ of rank $n$ with
uniformly bounded diameters, a fixed $K$, and $k_T(\kappa_i)\to0$ for
some $T>0$.  Let $\widehat Z_i$ be their maximal abelian covers with the
lifted metrics and deck groups $H_i=H_1(Z_i;\Z)$.
Suppose every subsequence has a further subsequence converging, in the pointed
equivariant Gromov--Hausdorff sense, to a proper cocompact action $(Y,H)$, where
every tangent at every point of $Y$ is $\R^n$.
Then, for every $\varepsilon>0$, there are $r_\varepsilon>0$ and
$i_\varepsilon$ such that
\begin{equation}\label{eq:uniform-reifenberg}
 \dGH(\overline B^{\widehat Z_i}_r(z),
                  \overline B^{\R^n}_r(0))<\varepsilon r
 \quad(i\ge i_\varepsilon, z\in\widehat Z_i, 0<r\le r_\varepsilon).
\end{equation}
For all sufficiently large $i$, the space $Z_i$ and its covering spaces
are topological $n$-manifolds.
\end{proposition}

\begin{proof}
First fix an equivariantly convergent subsequence and $\varepsilon>0$, and choose
$\delta=\delta(n,\varepsilon)$ from \cref{lem:volume-propagation}.
In a compact region of $Y$ containing limits of fundamental regions,
Euclidean tangents provide, at every centre $y$, a radius $8R_y$ with
Gromov--Hausdorff distance below $\delta R_y$ to the Euclidean ball, $(8R_y)^2<T$, and $|K|R_y^2<\delta/2$. Nearby centres have nearby closed balls
in a proper geodesic space; hence these choices persist with a strict
margin on neighbourhoods of $y$. Take a finite subcover with radii
$R_1,\ldots,R_A$.

For large $i$, equivariant convergence transfers these fixed-radius hypotheses
to every centre of a fundamental region in $\widehat Z_i$, whose Kato constants
are those of $Z_i$; then \cref{lem:volume-propagation} gives
\eqref{eq:uniform-reifenberg} for every $r\le R_a/4$.
Thus $r_\varepsilon=\frac14\min_a R_a$ works uniformly; deck
translations handle all centres, since the quotient diameters are bounded.

If \eqref{eq:uniform-reifenberg} failed for the full sequence, there would be indices, centres and
violating radii tending to zero. An equivariantly convergent further
subsequence satisfies \eqref{eq:uniform-reifenberg} with a fixed $r_\varepsilon>0$, as just proved, a contradiction.
For $\varepsilon\le\varepsilon_n$, \cref{thm:reifenberg} gives
manifold charts on $\widehat Z_i$;
evenly covered charts give them on $Z_i$ and every connected cover.
\end{proof}

\section{Fundamental Groups of Small Spaces}\label{sec:small}

This section proves \cref{thm:maximal-rank,thm:alexandrov}. \Cref{lem:small-margulis,lem:cover-limits}
give virtual nilpotence and the limits of the universal covers; \cref{sec:maximal-rank} treats
maximal Hirsch rank, and \cref{sec:alexandrov} Alexandrov spaces with a small Bochner defect.

\begin{lemma}[Margulis Lemma at the Scale of the Diameter]\label{lem:small-margulis}
For every integer $n\ge2$ there are $\varepsilon_{\mathrm M}>0$ and $C_{\mathrm M}$, depending only
on $n$, with the following property. Let $(Z,d,\mu,\kappa)$ be a tamed space with dimension
parameter $n$ and constant $0$, of diameter at most $D$, with
$k_{D^2}(\kappa)\le\varepsilon_{\mathrm M}$. Then $\pi_1(Z)$ contains a nilpotent subgroup of index
at most $C_{\mathrm M}$ whose nilpotency class and Hirsch rank are at most the tangent-module rank
of $Z$, which is at most $n$.
\end{lemma}

\begin{proof}
After scaling (\cref{sec:tamed}), we may assume $D=1$. Let $\varepsilon_0=\varepsilon_0(n)\le1$ and $C_{\mathrm M}$
be the constants of \cite[Theorem~1.1]{DSZZ} for $\RCD(-1,n+1)$ spaces, and put
$T=(3/\varepsilon_0)^2$. By \eqref{eq:kato-subadditive}, $a:=k_T(\kappa)\le\lceil T\rceil\varepsilon_{\mathrm M}$. For small
$\varepsilon_{\mathrm M}$, \cref{prop:corrected-rcd} applies with $4(\log2)a\le1$ and
$N=n+3M_na<n+1$, and the time-changed space $(Z,d_w,\mu_w)$, with its distance divided by
$\sqrt T$, is an $\RCD(-1,n+1)$ space of diameter at most $e\varepsilon_0/3<\varepsilon_0$. Applied
to a ball that is the whole space, \cite[Theorem~1.1]{DSZZ} shows that $\pi_1(Z)$ contains a
nilpotent subgroup of index at most $C_{\mathrm M}$ with a nilpotent basis of length at most the
essential dimension of $(Z,d_w,\mu_w)$, which equals the tangent-module rank of $Z$ and is at most $n$
(\cref{rem:time-change-rank}). The basis gives a central series with cyclic factors; their number
bounds the nilpotency class and the Hirsch rank.
\end{proof}

\begin{lemma}[Limits of Universal Covers]\label{lem:cover-limits}
Let $(Z_i,d_i,\mu_i,\kappa_i)$ be tamed spaces with dimension parameter $n$ and constant $0$, of
diameter at most $D$, with $a_i:=k_1(\kappa_i)\to0$. Let $\widetilde Z_i$ be the universal covers,
with the lifted structures, deck groups $\mathsf D_i=\pi_1(Z_i)$ and base points $\tilde z_i$. For large $i$:
\begin{enumerate}[label=\textup{(\roman*)},leftmargin=*,nosep]
\item the time-changed spaces $(Z_i,d_{w_i},\mu_{w_i})$ at $T=1$ are $\RCD$ spaces with lower bound
$-4(\log2)a_i$ and dimension parameter $N_i=n+3M_n a_i$, and
$d_i\le d_{w_i}\le e^{4(\log2)a_i}d_i$; the time-changed structures of $\widetilde Z_i$ and of its quotients by subgroups of $\mathsf D_i$ are the
$\RCD$ covering spaces of these spaces;
\item $\mathsf D_i$ has a normal nilpotent subgroup $\mathsf D_i'$ of index at most
$q:=C_{\mathrm M}!$ whose nilpotency class and Hirsch rank are at most $n$.
\end{enumerate}
After passing to a subsequence, the covers $(\widetilde Z_i,\tilde z_i)$, with the actions of
$\mathsf D_i$ and $\mathsf D_i'$ and the measures normalized on unit balls, converge in the pointed
equivariant measured Gromov--Hausdorff sense to the same limit
$(Z_\infty,z_\infty,\mathsf D_\infty,\mathsf D_\infty')$ for the lifts of $d_i$ and for those of $d_{w_i}$. The space $Z_\infty$ is an $\RCD(0,n)$ space isometric to $\R^{m'}\times E$
for an integer $m'\le n$ and a compact space $E$.
\end{lemma}

\begin{proof}
For large $i$, \cref{prop:corrected-rcd} at $T=1$ and \cref{prop:cover-transfer} give (i). As
$k_{D^2}(\kappa_i)\le\lceil D^2\rceil a_i\to0$ by \eqref{eq:kato-subadditive}, \cref{lem:small-margulis} gives a
nilpotent subgroup of $\mathsf D_i$ of index at most $C_{\mathrm M}$ whose nilpotency class and Hirsch
rank are at most $n$; its normal core has index at most $q$ and satisfies the same bounds, which is (ii). By
(i), a subsequence of the time-changed covers converges as stated, by \cite[Proposition~3.6]{FY92} for
the actions and by $\RCD$ compactness for the measures. The
limit is $\RCD(0,n)$, since $N_i\to n$ and the lower bounds tend to zero. The quotients
$\widetilde Z_i/\mathsf D_i'$ cover $Z_i$ with degree at most $q$, so their diameters are bounded and
$\mathsf D_\infty'$ acts cocompactly; the splitting theorem \cite{Gigli14} then gives $Z_\infty=\R^{m'}\times E$
with $E$ compact, as in \cite[Section~4.1]{Wan26}. Finally, the identity maps of $\widetilde Z_i$
are equivariant and $e^{4(\log2)a_i}$-bi-Lipschitz from the lifts of $d_i$ to those of
$d_{w_i}$, and $\mu_{w_i}=e^{2w_i}\mu_i$ with $w_i\to0$ uniformly, so the original covers converge to
the same limit; spheres have measure zero in the limit, so the normalizations agree.
\end{proof}

\subsection{Maximal Rank}\label{sec:maximal-rank}

At maximal Hirsch rank, the covers of spaces whose diameters tend to zero converge to Euclidean
space, as in the proof of \cite[Theorem~5.1]{ZZ24}. The volume comparison with the sharp exponent
then carries the flatness to all smaller scales, through \cref{lem:volume-propagation} and its
extension to covers with residually finite deck group (\cref{lem:rf-covers}). Finally, the singular
fibration theorem of \cite{Hua26}, with a point as base, identifies the space.

\begin{lemma}[Covers with Residually Finite Deck Group]\label{lem:rf-covers}
Let $Z$ be a tamed space of rank $n$, and let $\check Z$ be a connected normal cover of $Z$ with
residually finite deck group, equipped with the lifted structures. Then the conclusion of
\cref{lem:volume-propagation} holds on $\check Z$, with the same constants.
\end{lemma}

\begin{proof}
Fix $R>0$, let $\mathsf D$ be the deck group and $F\subset\check Z$ a compact set that meets every
orbit. The set $S$ of elements of $\mathsf D$ that move some point of $F$ by at most $32R$ is finite,
since $\mathsf D$ acts properly discontinuously, and every element that moves some point of
$\check Z$ by at most $32R$ is conjugate to an element of $S$. As $\mathsf D$ is residually finite,
it has a normal subgroup $\mathsf D_0$ of finite index with $\mathsf D_0\cap S\subset\{1\}$, and
$\mathsf D_0$ then contains no conjugate of an element of $S\setminus\{1\}$. So every element
$h\ne1$ of $\mathsf D_0$ moves every point by more than $32R$. For $\check y,\check z$ in a closed
ball of radius $8R$ in $\check Z$, this gives $\check d(\check y,h\check z)\ge\check d(\check z,
h\check z)-\check d(\check y,\check z)>16R\ge\check d(\check y,\check z)$, so these balls are mapped
isometrically onto the closed balls of the compact cover $\check Z/\mathsf D_0$ of $Z$. Hence
\cref{lem:volume-propagation}, which applies to compact covers with the Kato constants of $Z$
(\cref{prop:cover-transfer}), transfers to $\check Z$.
\end{proof}

\begin{proof}[Proof of \cref{thm:maximal-rank}]
Replacing $\kappa$ by $\kappa+|K|\mu$ gives a tamed space with constant $0$, since
$K\mu-\kappa=-(\kappa+|K|\mu)$, and adds $|K|D^2$ to $k_{D^2}(\kappa)$; so we may assume $K=0$
and, after scaling (\cref{sec:tamed}), $D=1$. Scaling $d$ by $0<r\le1$ and $\kappa$ by $r^{-2}$ then gives a tamed space
of diameter $r$ whose Kato constant at scale $1$ is $k_{1/r^2}(\kappa)\le(r^{-2}+1)k_1(\kappa)$, by
\eqref{eq:kato-subadditive}. Each of the three
assertions holds below a threshold depending only on $n$, and $\varepsilon_*$ is the least of these thresholds.
For $\varepsilon_*\le\varepsilon_{\mathrm M}$, \cref{lem:small-margulis} shows that $\pi_1(Z)$ is
virtually nilpotent, of Hirsch rank at most $n$.

\emph{Maximal rank.} If the second assertion fails, there are such spaces with $K=0$, diameter
$1$ and Kato constants $\bar a_i\to0$ at scale $1$, whose fundamental groups have Hirsch rank $n$ but
which are not homeomorphic to infranilmanifolds. Let $(Z_i,d_i,\mu_i,\kappa_i)$ be these spaces
scaled by $r_i:=\max\{\bar a_i^{1/4},i^{-1/2}\}$. Then $\diam Z_i=r_i\to0$ and
$k_1(\kappa_i)\le(r_i^{-2}+1)\bar a_i\le\bar a_i^{1/2}+\bar a_i\to0$, so \cref{lem:cover-limits} applies
with $D=1$; we use its notation.

\emph{Rank of the tangent module.} For large $i$, \cref{lem:small-margulis} applies to $Z_i$. As the
Hirsch rank does not change under finite index, that lemma bounds the Hirsch rank $n$ of $\mathsf D_i$ by
the tangent-module rank of $Z_i$, which is at most $n$. Hence the tangent-module rank of $Z_i$ is $n$.

\emph{The limit of the covers.} The limit $Z_\infty$ is semi-locally simply connected
\cite[Main Theorem]{Wang23}. As $\diam Z_i\to0$,
\cite[Lemma~3.26, Proposition~3.21 and Remark~3.34]{ZZ24}, applied to the time-changed covers,
bound the Hirsch rank $n$ of $\mathsf D_i$ by the topological dimension $\dim Z_\infty$ for large
$i$, with equality only if $Z_\infty$ is simply connected. The
topological dimension of an $\RCD(0,n)$ space is at most its Hausdorff dimension, hence at most
$n$, so equality holds. As in the part of the proof of \cite[Theorem~5.1]{ZZ24} that concerns the
limit, the limit measure is a multiple of $\HH^n$ \cite[Theorem~3.7]{ZZ24}, which
every isometry preserves, and a connected nilpotent group of isometries acts simply transitively
on $Z_\infty$ \cite[Lemma~3.29]{ZZ24}. So $Z_\infty$ is a nilpotent Lie group with an
invariant metric \cite[Theorem~4.1]{Zam24}, which is Riemannian \cite[Theorem~2]{HN24}.
The group is abelian since the Ricci curvature is nonnegative \cite[Theorem~2.4]{Mil76}, and
hence, being simply connected, $(Z_\infty,z_\infty)$ is isometric to $(\R^n,0)$. Each point $\tilde x$
of $\widetilde Z_i$ lies within $\diam Z_i$ of a translate $g\tilde z_i$, so, for the lifts
$\tilde d_i$ of $d_i$, the ball $\overline B_1(\tilde x)$ is within Hausdorff distance $\diam Z_i$ of the isometric
copy $\overline B_1(g\tilde z_i)$ of $\overline B_1(\tilde z_i)$, and
$\sup_{\tilde x}\dGH(\overline B_1(\tilde x),\overline B^{\R^n}_1(0))\to0$.

\emph{Reifenberg flatness.} Finitely generated nilpotent groups are polycyclic, hence residually
finite \cite{Hir52}, and so are their finite extensions; hence \cref{lem:rf-covers} applies to
$\widetilde Z_i$ with $R=1/8$. For every $\varepsilon'>0$ and large $i$ it gives
$\dGH(\overline B_r(\tilde x),\overline B^{\R^n}_r(0))\le\varepsilon'r$ for all $\tilde x$ and
$r\le1/32$. The same holds for the lifts $\tilde d_{w_i}$ of $d_{w_i}$ with $2\varepsilon'$ in
place of $\varepsilon'$ once $2(e^{4(\log2)a_i}-1)\le\varepsilon'$: as
$\tilde d_i\le\tilde d_{w_i}\le e^{4(\log2)a_i}\tilde d_i$, a $\tilde d_{w_i}$-ball of radius $r$
contains the $\tilde d_i$-ball of radius $e^{-4(\log2)a_i}r$ and lies in the one of radius $r$, so
the two balls of radius $r$ are $(e^{4(\log2)a_i}-e^{-4(\log2)a_i})r$-close in the Gromov--Hausdorff sense. Restricting a $6\varepsilon'r$-approximation between such a closed $\tilde d_{w_i}$-ball and $\overline B^{\R^n}_r(0)$ to the open
ball, which is dense in the closed one, and composing with $v\mapsto(1-8\varepsilon')v$ gives a
map of the open ball to $B_r(0^n)$ with distortion at most $22\varepsilon'r$ and
$22\varepsilon'r$-dense image. As $\diam Z_i<3/32$ for large $i$, the universal cover of a ball of
radius $3/32$ is $\widetilde Z_i$. Hence, for every $\delta>0$ and large $i$, the time-changed spaces
have $(\delta,3/32)$-Reifenberg local covers in the sense of \cite[Definition~1.1]{Hua26}.

\emph{The conclusion.} The time-changed spaces, with their measures normalized to probability
measures, are compact $\RCD(-1,n+1)$ spaces that converge to a point. Fix $\delta$ below the threshold
of \cite[Theorem~1.3]{Hua26}. For large $i$, \cite[Hypothesis~1.2]{Hua26} holds with lower bound
$-1$, $N=n+1$ and $\rho=3/32$, as $(3/32)^2\le1$. With a point as base, \cite[Theorem~1.3]{Hua26}
then shows that along a subsequence the time-changed spaces, hence the spaces $Z_i$, are
homeomorphic to closed infranilmanifolds whose dimension $n$ is the Hirsch rank of their fundamental
groups. This contradicts their choice.

\emph{The case $b_1=n$.} If the last assertion fails, there are such spaces with $K=0$, diameter $1$
and Kato constants $\bar a_i\to0$ at scale $1$, with first Betti number $n$ but none
homeomorphic to $\T^n$. Scaled by $r_i$ as above, they converge to a point and satisfy \eqref{eq:sequence-kato}
with $T=1$ and $K=0$, and \eqref{eq:sequence-mgh} with $B$ a point. So the point case of
\cref{thm:main} makes them homeomorphic to $\T^n$ for large $i$, a contradiction.
\end{proof}

\begin{remark}[Singular Fibrations over General Bases]\label{rem:general-bases}
With the time change, \cite[Theorem~1.3]{Hua26}, used above with a point as base, extends to
collapsing tamed spaces over general bases; we sketch the argument. Let
$(Z_i,d_i,\mu_i,\kappa_i)$ satisfy \eqref{eq:sequence-kato} and \eqref{eq:sequence-mgh}, and
suppose that they have $(\delta,\varrho)$-Reifenberg local covers in the sense of
\cite[Definition~1.1]{Hua26} for the distances $d_i$, with $(|K|+T^{-1})\varrho^2\le1$ and
$\delta\le\delta(n)$. For large $i$, the time-changed spaces of \eqref{eq:corrected-rcd} are
$\RCD$ spaces with dimension parameters at most $n+1$ and distances
$d_i\le d_{w_i}\le e^{4(\log2)k_T(\kappa_i)}d_i$, and they converge to the same limit
(\cref{thm:betti-bound}). Since \cite[Theorem~1.3]{Hua26} allows a dimension parameter larger
than $n$ and any reference measure, and its conclusions are topological or survive this change
of distance, the spaces $Z_i$ fibre over $B$ as in that theorem, with infranilmanifold fibres, once the
time-changed spaces are known to have Reifenberg local covers. For a point base this is
immediate, as above, since both local covers are then the universal cover of the whole space.
Over a general base the local covers of the two distances are covers of different balls; they
can be compared by the argument of \cite[Theorem~5.5]{Hua26}, which uses flatness only at the
centre, together with the completion of local covers in \cite[Proposition~5.2]{Hua26}.
\end{remark}

\subsection{Alexandrov Spaces with a Small Bochner Defect}\label{sec:alexandrov}

This subsection proves \cref{thm:alexandrov} and its smooth version, \cref{cor:alexandrov-smooth}.
After the time change, the limits of the universal covers have the structure derived in
\cite[Section~4.1]{Wan26} under a lower Ricci bound tending to zero. The equivariant maps of
\cite{Wan26} are then built at a small scale on the Alexandrov covers themselves, and the lower
curvature bound turns them into bundle projections through \cref{app:tight}.

\begin{definition}[Bochner Defect]\label{def:bochner-defect}
Let $X$ be a compact connected $n$-dimensional Alexandrov space of curvature at least $-1$, $n\ge2$.
A \emph{Bochner defect} of $X$ is a Radon measure $0\le\kappa\le(n-1)\HH^n$ such that
$(X,d,\HH^n,\kappa)$ is a tamed space with dimension parameter $n$ and constant $0$
(\cref{def:tamed-source}).
\end{definition}

The measure $(n-1)\HH^n$ is always a Bochner defect, as $(X,d,\HH^n)$ is $\RCD(-(n-1),n)$
\cite[Corollary~2.10]{kapovitch2023gluing}; \cref{thm:alexandrov} asks for a small one. On a
closed Riemannian $n$-manifold with $\sec\ge-1$, one has $\Ric_0^-\le n-1$, so $\Ric_0^-\vol_g$ is a
Bochner defect by \cref{lem:manifold-tamed}. On closed manifolds the bundles are smooth, as under
$\Ric\ge-\epsilon(n,D)$ in \cite[Theorem~1.1]{Wan26}.

\begin{corollary}[Smooth Bundles]\label{cor:alexandrov-smooth}
Let $(M,g)$ be a closed connected Riemannian $n$-manifold, $n\ge2$, with $\sec\ge-1$ and
$\diam M\le D$. If $D^2\fint_M\Ric_0^-\,d\vol_g\le\varepsilon_{\mathrm A}(n,D)$, then
conclusions \textup{(i)} and \textup{(ii)} of \cref{thm:alexandrov} hold with smooth bundles and smooth fibres, and for $m=n$ the
manifold $M$ is diffeomorphic to an infranilmanifold.
\end{corollary}

\begin{proof}[Proof of \cref{thm:alexandrov,cor:alexandrov-smooth}]
\emph{Reduction to the first condition.} As noted after \cref{def:bochner-defect}, the corollary
assumes the second condition of \cref{thm:alexandrov}, for $\kappa=\Ric_0^-\vol_g$. With a smaller threshold, this condition
implies the first one. Let $f\le n-1$ be the density of $\kappa$ with
respect to $\HH^n$, so that $k_{D^2}(\kappa)$ is the supremum of $\int_0^{D^2}\mathcal P_sf\,ds$, and let
$0<\tau\le D^2$. For $s\ge\tau$ the Gaussian upper bound of the heat kernel \cite[Theorem~1.2]{JLZ}
and Bishop--Gromov comparison, with $X$ contained in every closed ball of radius $D$, give
$\mathcal P_sf\le C(n,D,\tau)\kappa(X)/\HH^n(X)$, while $\mathcal P_sf\le n-1$ for all $s$. Hence
\begin{equation*}
 k_{D^2}(\kappa)\le(n-1)\tau+C(n,D,\tau)\,D^2\kappa(X)/\HH^n(X).
\end{equation*}
So it suffices to find a threshold $\varepsilon$ for the first condition: for
$\tau=\min\{D^2,\varepsilon/(2(n-1))\}$, the second condition with threshold
$\varepsilon/(2C(n,D,\tau))$ implies the first, and $\varepsilon_{\mathrm A}$ is the smaller of the
two thresholds. Let $k_{D^2}(\kappa)\le\varepsilon$. By \eqref{eq:kato-subadditive}, the same bound
holds at the scale of $\diam X$, and $k_1(\kappa)\le\lceil1/D^2\rceil\varepsilon$. Once
$\varepsilon\le\min\{\varepsilon_{\mathrm M},\varepsilon_*\}$, \cref{lem:small-margulis}
shows that $\pi_1(X)$ is virtually nilpotent, and if $m=n$, \cref{thm:maximal-rank}, with $K=0$,
shows that $X$ is homeomorphic to an infranilmanifold.

Suppose that for some $n$ and $D$ no threshold $\varepsilon$ works. Then there are spaces $X_i$ as in the theorem
with $m<n$, or manifolds as in the corollary, with $k_{D^2}(\kappa_i)\to0$, for which one fixed
conclusion fails; after passing to a subsequence, the Hirsch rank $m$ of $\pi_1(X_i)$ does not
depend on $i$, and $a_i:=k_1(\kappa_i)\to0$.

\emph{The structure of the covers.} The $X_i$ satisfy the hypotheses of \cref{lem:cover-limits};
we use its notation, with $\widetilde X_i$, $\tilde x_i$ and $X_\infty=\R^{m'}\times E$ in place of
$\widetilde Z_i$, $\tilde z_i$ and $Z_\infty$. From here the argument of
\cite[Section~4.1, up to Lemma~4.4]{Wan26} applies: besides the conclusions of
\cref{lem:cover-limits}, it uses the diameter bounds for $X_i$ and $\widetilde X_i/\mathsf D_i'$ and
results of \cite[Section~2]{Wan26}, among them \cite[Theorems~2.19 and~2.20]{Wan26}, none of which
involves the Ricci or regularity hypotheses of \cite[Theorem~A]{Wan26}. This argument gives finite subgroups $\mathsf H_i\le\mathsf D_i'$, normal in
$\mathsf D_i$, which have bounded displacement and converge to a group acting trivially on
$\R^{m'}$, and identifies $\mathsf L_i=\mathsf D_i'/\mathsf H_i$ with a lattice in a simply
connected nilpotent Lie group $\mathsf N_i$ of dimension $m'$; for $m'=0$ this means
$\mathsf D_i'=\mathsf H_i$. The Hirsch rank does not change under passage to finite-index subgroups or quotients by finite normal subgroups,
so $m'=m$. With the lifted length metrics, $\widetilde X_i$ and $\widetilde X_i/\mathsf H_i$ are
complete boundaryless Alexandrov spaces of curvature at least $-1$, by local isometry and
globalization \cite[Theorem~3.2]{burago1992alexandrov}.

\emph{Rank zero.} If $m=0$, then $\mathsf D_i'=\mathsf H_i$ is finite, and
$X_i'=\widetilde X_i/\mathsf D_i'$ is a compact cover of $X_i$ of degree at most $q$ with
finite fundamental group. It is an MCS space (\cref{tm:cor:point}), which gives (i) with a point as
base. As $\pi_1(X_i)$ is finite, it is trivial if it is torsion-free, and (ii) then holds with a point as
base. In the smooth case these fibres are smooth.

\emph{The equivariant maps.} Let $m\ge1$, with $m<n$ unless the $X_i$ are manifolds, and fix
$0<r\le1$. In the metrics multiplied by $r^{-1}$, the covers $\widetilde X_i/\mathsf H_i$ are
$\RCD(-(n-1)r^2,n)$ spaces, and by \cref{lem:cover-limits} they converge equivariantly to
$\R^m\times r^{-1}E'$, where $E'$ is the quotient of $E$ by the limit of the groups $\mathsf H_i$.
This is also the limit of the time-changed quotients, which are $\RCD(-4(\log2)a_i,N_i)$
spaces by \cref{lem:cover-limits}\textup{(i)}, so it is $\RCD(0,n)$ and $E'$ is a point or an $\RCD(0,n-m)$ space \cite{Gigli14}. The
Euclidean coordinates of the limit are harmonic with Gram matrix $I_m$
\cite[Theorems~1.4 and~4.11]{Gigli14}. On rescaled balls of radius $200$ they are approximated by
harmonic maps that converge strongly in $W^{1,2}$ on interior balls \cite[Corollary~4.12]{AH18}, are
equi-Lipschitz \cite[Theorem~1.2]{HKX}, and have mean Gram errors tending to zero
\cite[Theorem~4.4(3)]{AH18}, uniformly in the centre by equivariance and cocompactness. For the
left-invariant metrics of \cite[Lemma~4.2]{Wan26} multiplied by $r^{-1}$, the curvature and its
derivatives tend to zero and the injectivity radius to infinity as $i\to\infty$, since the Lie
algebra structures converge to the abelian one \cite[Theorem~2.19 and the paragraph after
Theorem~2.20]{Wan26}. So for large $i$ the rescaled pair $(\widetilde X_i/\mathsf H_i,\mathsf N_i)$ satisfies \cite[(2.37)]{Wan26} with
$\epsilon=r$, $N=n$ and $k=m$. Starting from these approximations, the extension construction in the proof of
\cite[Lemma~2.36]{Wan26} and \cite[Theorems~2.38 and~2.39]{Wan26} give proper
$\mathsf L_i$-equivariant maps $u_i\colon\widetilde X_i/\mathsf H_i\to\mathsf N_i$, as in the proof of
\cite[Theorem~4.1]{Wan26}. These maps are locally $(\delta_r,m)$-splitting in the
sense of \cite[Section~2.5]{Wan26} and uniformly $\delta_r$-close to the Euclidean components of the
equivariant approximations. Here $\delta_r=\delta_r(n)$, the error of those theorems, enlarged to
also cover the extension of the action below, tends to zero as $r\to0$. If $\pi_1(X_i)$ is torsion-free, then $\mathsf H_i=1$, and
\cite[Lemma~4.5 and the proof of the second part of Theorem~A]{Wan26} extend the action of
$\mathsf L_i$ to a proper and cocompact affine action of $\pi_1(X_i)$ on $\mathsf N_i$, with linear holonomy of
order at most $q$ and preserving suitable left-invariant metrics, and make $u_i$ equivariant for it with
estimates of the same form, included in $\delta_r$. This action is free, since its stabilizers are finite subgroups of the torsion-free group $\pi_1(X_i)$. In the smooth case the maps can be taken smooth
\cite[Remark~2.40]{Wan26}.

\emph{The bundles.} Let $m<n$, let $C_{\mathrm W}(n)$ be the Lipschitz constant of
\cite[Definition~2.26]{Wan26}, let $\eta_1$ be the constant of \cref{tm:thm:main} for the
holonomy bound $q$ and $L_0=2C_{\mathrm W}(n)$, and choose $r$ with $\delta_r\le\eta_1/8$. In
the rescaled metrics the covers have curvature at least $-r^2\ge-1$. For large $i$ the target
metrics satisfy the curvature and chart bounds of \cref{tm:def:setting} by
\cite[Lemma~4.2]{Wan26}, and $\Lip(u_i)\le L_0$ since the covers are length spaces. Composing $u_i$
with the chart at $u_i(x)$ and pairing it with the transverse component of the equivariant
approximation gives maps on $4$-balls of distortion at most $4\delta_r$ plus terms that tend to
zero, hence at most $\eta_1$; moving approximate preimages of points of the $4$-ball by $o(1)$ into
$B_4(x)$ shows that the images of these maps are $\eta_1$-dense. Both hold uniformly in $x$ by equivariance and
cocompactness. \Cref{tm:thm:main}, applied to $\widetilde X_i/\mathsf H_i$ with the group
$\mathsf L_i$, gives a bundle from $X_i'=\widetilde X_i/\mathsf D_i'$, a cover of $X_i$ of
degree at most $q$, onto the nilmanifold $\mathsf L_i\backslash\mathsf N_i$. Its fibres are compact
connected MCS spaces of dimension $n-m$ with fundamental group
$\pi_1(\widetilde X_i/\mathsf H_i)=\mathsf H_i$, and the exact sequence of (i) holds; this is (i).
In the torsion-free case, \cref{tm:thm:main}, applied to $\widetilde X_i$ with the group $\pi_1(X_i)$, gives a bundle
$X_i\to\pi_1(X_i)\backslash\mathsf N_i$ over an infranilmanifold, with simply connected fibres, whose
projection induces the identity of $\pi_1(X_i)$; this is (ii).

\emph{Smooth bundles.} For the corollary, also choose $r$ with $(n-1)r^2\le\epsilon_{\mathrm{sm}}$
and $\delta_r\le\epsilon_{\mathrm{sm}}$, for the threshold $\epsilon_{\mathrm{sm}}(n)$ of
\cite[Theorem~2.30]{Wan26}. After the rescaled source and target metrics are doubled, the maps
$2\exp_{u_i(x)}^{-1}\circ u_i$ are $(\epsilon_{\mathrm{sm}},m)$-splitting on the balls of radius $2$
about $x$, where $\sec\ge-r^2/4$ and $\Ric\ge-(n-1)r^2/4$, so the $u_i$ are submersions
\cite[Theorem~2.30]{Wan26}, as in the smooth case of the proof of \cite[Theorem~4.1]{Wan26}. Their
quotient maps are proper submersions, hence smooth bundles by Ehresmann's theorem. The homotopy
exact sequences of these bundles, whose maps on fundamental groups are the monodromies by equivariance, give the
fibre groups and exact sequences above. For $m=n$, the group $\pi_1(X_i)$ is
torsion-free, since $X_i$ is homeomorphic to an infranilmanifold. The equivariant maps for the full deck
group are then proper local diffeomorphisms onto the simply connected $\mathsf N_i$, hence
diffeomorphisms, which descend to diffeomorphisms $X_i\to\pi_1(X_i)\backslash\mathsf N_i$. In every
case the conclusion holds for large $i$, a contradiction.
\end{proof}

\section{Principal Torus Bundles and Virtual Products}\label{sec:product}
This section completes the proof of \cref{thm:main} at maximal drop: the $Z_i$ are
principal torus bundles over $B$, and finite covers are equivariant products. The torus
directions are visible on the limit $Y$ of the maximal abelian covers: their deck groups
converge to $H\cong\R^k\times\Z^{b_1(B)}\times\mathsf C$ acting freely on $Y$ with
$Y/H=B$, and the orbits of its identity component $H^0\cong\R^k$ play the role of the
fibres. A transverse map from a finite cover of $Z_i$ to a finite cover of $B$ is glued from
splitting maps, and an orbit coordinate from the maximal abelian cover to $\R^k$ turns
the deck transformations into translations. Together they give a finite covering of the
product of that cover of $B$ with a torus $\R^k/\Lambda_i$, and a degree count shows that
this covering is a homeomorphism. \Cref{sec:geometry} identifies the limit action and replaces the
approximately additive coordinates on the deck groups by lattice homomorphisms; \cref{sec:charts} shows that
glued almost harmonic maps are bi-H\"older charts, fixes charts of the base and glues the
two maps; \cref{sec:completion} shows that the covering has degree one, treats a point base and completes the
proof.

\subsection{The Covers and Their Limit Action}\label{sec:geometry}\label{sec:lattice}
We identify the equivariant limit of the maximal abelian covers, which determines the group
$H$, the rank $k$ and the finite group $\mathsf C$ used later
(\cref{lem:equality-cover}); \cref{lem:lattice-labels} then replaces the approximate
group data by homomorphisms.

Limits of covers with their deck groups are taken in the pointed
equivariant Gromov--Hausdorff sense \cite{FY92}. Such a limit
$(X_i,x_i,\mathsf S_i)\to(X,x,\mathsf S)$ comes with
$\varepsilon_i$-approximations $(f_i,\sigma_i,\sigma_i')$, where $\varepsilon_i\to0$: an
$\varepsilon_i$-GH approximation $f_i$ on $B_{1/\varepsilon_i}(x_i)$, and maps
$\sigma_i$ from $\mathsf S_i$ to $\mathsf S$ and $\sigma_i'$ back, compatible with $f_i$ up to
$\varepsilon_i$ and defined on the displacement balls of radius $1/\varepsilon_i$. These are the sets of
elements $g$ with $d(gx_i,x_i)\le1/\varepsilon_i$, or $d(gx,x)\le1/\varepsilon_i$
in the limit. An equivariant tangent of a
space $Y$ with an isometric action of a group $H$, at a point $y$, is a pointed
equivariant limit $(Y_\infty,o,H_\infty)$ of rescalings $(Y,r_j^{-1}d_Y,y,H)$ with
$r_j\downarrow0$.

The threshold of \cref{thm:main}(ii) comes from compactness: we construct the bundles over a common limit of the bases and transport them back. Consider pairs $(Z_i,B_i)$ satisfying the bounds on the base and \eqref{eq:betti-equality} in \cref{thm:main}(ii), with $k_T(\kappa_i)\to0$ and $\dGH(Z_i,B_i)\to0$. For $m>0$, \cite[Theorem~1.1(1)--(2)]{HZ26} gives, after passing to a subsequence, a closed smooth $m$-manifold $B$, diffeomorphisms $\Upsilon_i:B\to B_i$, and Riemannian metrics $g_{B_i}$ inducing $d_{B_i}$ whose pullbacks $\Upsilon_i^*g_{B_i}$ converge in H\"older norms, in particular uniformly, to a H\"older continuous Riemannian metric $g_B$ inducing $d_B$. Hence $\operatorname{dis}(\Upsilon_i)\to0$, where $\operatorname{dis}$ denotes distance distortion. Thus $Z_i\to B$ in GH distance and $b_1(Z_i)-b_1(B)=k$. As noted after \cref{def:base}, $B$ is Reifenberg flat with vanishing constant in dimension $m$. If the $B_i$ are points, take $B$ to be a point and $\Upsilon_i$ the identity. By \cref{thm:betti-bound} a further subsequence satisfies \eqref{eq:sequence-mgh}, and every such limit has essential dimension $m$, since its metric tangents are $\R^m$.

Put $k=n-m$. Enlarge $D$ so that $D>1$ and $\diam Z_i<D$ for all $i$.
Fix base points $p_i\in Z_i$ converging to $p\in B$. On a connected normal cover of
$Z_i$ we fix a lift $\hat p_i$ of $p_i$, and the displacement of a deck
transformation $g$ is $d(g\hat p_i,\hat p_i)$. We use the
normalization $\mu_i=\HH^n$ fixed after \cref{prop:measure-rigidity}
and additive notation for abelian groups, writing their actions as $gz$.

\begin{lemma}[Maximal Abelian Covers in the Rigidity Case]\label{lem:equality-cover}
Let $\widehat Z_i\to Z_i$ be the maximal abelian covers of \cref{prop:uniform-reifenberg},
with lifted metrics and measures, and with deck groups $H_i=H_1(Z_i;\Z)$.
After probability normalization on a fixed ball and passage to a subsequence, the
following hold.
\begin{enumerate}[label=\textup{(\roman*)},leftmargin=*,nosep]
\item \emph{The limit.} The covers, pointed at $\hat p_i$, converge equivariantly to
a pointed proper $\RCD(K,n)$ space $(Y,\hat p)$ with an effective, proper,
measure-preserving action of an abelian group $H$, and
\begin{equation}\label{eq:equality-action}
 Y/H=B,\qquad
 H\cong\R^k\times\Z^{b_1(B)}\times\mathsf C,\qquad H_y=\{0\}\quad(y\in Y),
\end{equation}
where $\mathsf C$ is finite and $H_y$ is the stabilizer of $y$.
\item \emph{Tangents.} Every tangent of $Y$ is $\R^n$, and every equivariant tangent
action is the translation action of a $k$-plane.
\item \emph{Covers of the base.} With $H^0$ the identity component of $H$, the
quotients
\begin{equation*}
 \overline Y=Y/H^0\longrightarrow B,\qquad
 B'=\overline Y/\Z^{b_1(B)}\longrightarrow B
\end{equation*}
are connected normal covers with groups $\Z^{b_1(B)}\times\mathsf C$ and $\mathsf C$,
respectively, and $\mathsf C$ is a quotient of $\Tor H_1(B;\Z)$.
\end{enumerate}
\end{lemma}

\begin{proof}
\emph{The limit action.} By \cref{prop:corrected-rcd,prop:cover-transfer} and semi-local simple
connectivity \cite{Wang23}, the covers exist and are proper geodesic
spaces. The time-changed covers are $(1+o(1))$-bi-Lipschitz to them,
have lower Ricci bounds tending to $K$ and dimension parameters tending
to $n$, and have uniformly bounded covering numbers for balls of bounded radius. Geodesic subdivision shows that $H_i$
is generated by its elements of displacement at most $3D$, a finite set.
Equivariant compactness \cite{FY92} therefore gives a common limit
$(Y,\hat p,H)$ of the original and time-changed covers, with
$Y/H=B$, and measured stability gives $Y\in\RCD(K,n)$. Taking the
effective image makes $H$ a closed abelian
subgroup of $\Isom(Y)$, which is a Lie group by \cite[Corollary~1.2]{Sosa18}. Properness of the action and
compactness of the quotient make $H$ compactly generated, and the structure of such
abelian Lie groups gives
\begin{equation*}
 H=\R^{k_H}\times\Z^{b_H}\times\mathsf C_H,
 \qquad \mathsf C_H\text{ compact}.
\end{equation*}

\emph{Ranks.} We use the argument of
\cite[Proposition~3.1]{HP26}, checking the inputs affected by the time
change. Its rank inequality $b_1(Z_i)=\rank H_i\le k_H+b_H$, for large $i$, uses
three properties of the deck actions, which hold here.
\begin{enumerate}[label=\textup{(\alph*)},leftmargin=*,nosep]
\item \emph{Free proper actions.} As a deck group, $H_i$ acts freely and properly discontinuously on
$\widehat Z_i$.
\item \emph{Bounded generators.} The group $H_i$ is generated by its displacement ball of radius
$3D$, a finite set, as shown above.
\item \emph{Uniform covering numbers on subgroup quotients.} For $0<r<R$ there is
$\mathcal N(R,r)$ such that, for large $i$ and every subgroup $\mathsf Q\le H_i$, each $R$-ball of
$\widehat Z_i/\mathsf Q$ is covered by $\mathcal N(R,r)$ balls of radius $r$. This is the covering
bound above for $\mathsf Q=\{0\}$, and it passes to $\widehat Z_i/\mathsf Q$ because the quotient map is
a submetry, mapping $r$-balls onto $r$-balls.
\end{enumerate}
The group $\Z^{b_H}$ acts on $Y/(\R^{k_H}\times\mathsf C_H)$ properly,
and freely since stabilizers are compact and $\Z^{b_H}$ is torsion-free.
This gives a normal cover of $B$ with deck group $\Z^{b_H}$, hence
$b_H\le b_1(B)$.

\emph{Tangents.} Let $y\in Y$ and $r_j\downarrow0$. After passing to a subsequence,
$(Y,r_j^{-1}d_Y,y,H)$, with the measure $\mu_Y$ of $Y$ normalized on $B_{r_j}(y)$,
converges in the equivariant pointed measured Gromov--Hausdorff sense to an equivariant tangent $(Y_\infty,o,H_\infty)$
\cite{FY92}. Then $Y_\infty\in\RCD(0,n)$, $H_\infty\le\Isom(Y_\infty)$ is closed and abelian as a limit of
$H$, and $Y_\infty/H_\infty=\R^m$. The first three steps of
\cite[Lemma~3.2]{HP26} use exactly these facts: lifting the coordinate
lines of the quotient and identifying their Busemann functions gives
\begin{equation*}
 Y_\infty=\R^m\times Q,
 \qquad H_\infty\cong Q\cong\R^{k'}\times\T^{k''},
\end{equation*}
with $H_\infty$ acting simply transitively on $Q$. For $m=0$ the same argument applies,
starting with $Q=Y_\infty$. Since $Y_\infty\cong\R^{m+k'}\times\T^{k''}$ has
topological dimension at most its Hausdorff dimension, which is at most
$n$, we have $m+k'+k''\le n$. The lattice argument in the
proof of \cite[Proposition~3.1]{HP26} applies to the fixed RCD space
$Y$: choose lattices in $\R^{k_H}$ whose generators move $y$ by at most
the rescaling radius, and apply the rank inequality to the rescaled lattice actions.
This gives $k_H\le k'$. With \eqref{eq:betti-equality}, the rank inequality and $b_H\le b_1(B)$,
\begin{equation*}
 k=b_1(Z_i)-b_1(B)\le k_H+b_H-b_1(B)\le k_H\le k'\le n-m-k''=k-k'',
\end{equation*}
so $k''=0$, $k_H=k'=k$ and $b_H=b_1(B)$.

\emph{Translations and freeness.} At a regular point of $Y$ the tangent is $\R^{n_Y}$, where $n_Y$ is
the essential dimension of $Y$; by the preceding argument it is
homeomorphic to $\R^m\times\R^k=\R^n$. Hence $n_Y=n$, and measure
rigidity gives
$\mu_Y=c\HH^n$ \cite{BGHZ23}. The tangents of $Y$ are therefore
noncollapsed metric cones. The remaining steps of \cite[Lemma~3.2]{HP26}
apply: a
homogeneous cone with a regular vertex is $\R^n$, and the simply
transitive action of the abelian group $H_\infty$ on the second factor consists of
translations. The stabilizer $H_y$ becomes trivial in every tangent;
the no-small-subgroups theorem \cite[Section~3.5]{ZZ24}, applied to
rescalings of this fixed $\RCD(K,n)$ space, gives $H_y=\{0\}$.

\emph{The identity component and the covers.} The argument of \cite[Lemma~3.3]{HP26} uses only these
tangents and their translation actions. It bounds $\dim_{\mathcal H}(H^0y)$ by $k$.
Write $H^0=\R^k\times\T^l$. Freeness and properness give
$H^0y\cong\R^k\times\T^l$, so $l=0$ and $\mathsf C_H=\mathsf C$
is finite. Thus $H/H^0$ acts freely and properly on $\overline Y$, giving the
asserted covers. The monodromy of $\overline Y\to B$ induces a surjection
$H_1(B;\Z)\to\Z^{b_1(B)}\times\mathsf C$. The induced map of free quotients is
a surjection $\Z^{b_1(B)}\to\Z^{b_1(B)}$, hence an isomorphism, so the inverse image
of $\mathsf C$ is $\Tor H_1(B;\Z)$, which maps onto
$\mathsf C$.
\end{proof}

The maps $\sigma_i$ of the equivariant approximations are additive only
approximately, and only on displacement balls. We replace them by
homomorphisms: a surjection $\Pi_i$ onto the deck group of $\overline Y\to B$,
and a homomorphism $\ell_i$ from its kernel onto a lattice in $\R^k$.
The monodromy identity \eqref{eq:small-ball-marking} will determine the
number of sheets of the final product map. \Cref{tab:covers} collects the groups
and covers of this subsection.
\begin{lemma}[Lattice Homomorphisms and Monodromy of Small Balls]\label{lem:lattice-labels}
For the subsequence of \cref{lem:equality-cover}, let
$\mathsf G=H/H^0\cong\Z^{b_1(B)}\times\mathsf C$ be the deck group of
$\overline Y\to B$, and let $\sigma_i:H_i\to H$ be the maps of the
equivariant approximations. For all large $i$ the following hold.
\begin{enumerate}[label=\textup{(\roman*)},leftmargin=*,nosep]
\item \emph{Surjections.} There are surjections $\Pi_i:H_i\to\mathsf G$ such that,
for each $R>0$ and all large $i$, $\Pi_i(g)$ is the class of $\sigma_i(g)$ for every
$g\in H_i$ of displacement at most $R$.
\item \emph{The cover $Z_i'$.} Put
\begin{equation*}
 H_i'=\ker\Pi_i,\qquad
 \mathsf K_i=\Pi_i^{-1}(\Z^{b_1(B)}\times\{0\}),\qquad
 Z_i'=\widehat Z_i/\mathsf K_i.
\end{equation*}
Then $Z_i'\to Z_i$ is a connected normal cover whose deck group
$H_i/\mathsf K_i$ is identified with $\mathsf C$ by $\Pi_i$, so that
$Z_i'/\mathsf C=Z_i$. The groups $H_i'$ have rank $k$ and uniformly
bounded generators, and converge to $H^0$. Moreover,
$(Z_i',\mathsf C)\to(B',\mathsf C)$ equivariantly.
\item \emph{Lattice homomorphisms.} There are homomorphisms
\begin{equation*}
 \ell_i:H_i'\longrightarrow\R^k,\qquad
 \ell_i^{\mathsf K}:\mathsf K_i\longrightarrow\R^k,
 \qquad \ell_i^H:H_i\longrightarrow\R^k
\end{equation*}
extending one another, such that $\Lambda_i=\ell_i(H_i')$ is a full
lattice and $\ell_i^{\mathsf K}(\mathsf K_i)=\Lambda_i$. Let
$\ell:H^0\to\R^k$ be the coordinate of \eqref{eq:equality-action}. On each fixed
displacement ball of $H_i'$, the map $\sigma_i$ takes values in $H^0$ for large $i$,
and $\ell_i-\ell\circ\sigma_i\to0$ uniformly. Elements of $H_i'$ with bounded image
under $\ell_i$ have bounded displacement.
\item \emph{Monodromy of small balls.} Choose $r_{\mathsf G}>0$ so that every nonzero element of
$\mathsf G$ moves every point of $\overline Y$ by at least $3r_{\mathsf G}$. Such a radius exists since the action is free
and proper and $B$ is compact; any positive radius works if $\mathsf G$ is trivial. Then each
fixed $0<s\le r_{\mathsf G}/2$ satisfies, for all large $i$ and all
$x\in Z_i'$,
\begin{equation}\label{eq:small-ball-marking}
 \theta_i^x\bigl(\pi_1(B_s(x),x)\bigr)=H_i',
\end{equation}
where $\theta_i^x:\pi_1(Z_i',x)\to\mathsf K_i$ is the monodromy of
$\widehat Z_i\to Z_i'$.
\end{enumerate}
\end{lemma}

The groups and spaces fit into the following diagrams. Dashed arrows are the maps
$\sigma_i$ of the equivariant approximations, which are not homomorphisms, and wavy
arrows denote equivariant Gromov--Hausdorff convergence as $i\to\infty$:
\[
\begin{tikzcd}[column sep=small]
 0\arrow[r] & H_i'\arrow[r]\arrow[d,dashed,"\sigma_i"'] & H_i\arrow[r,"\Pi_i"]\arrow[d,dashed,"\sigma_i"']
 & \mathsf G=\Z^{b_1(B)}\times\mathsf C\arrow[r]\arrow[d,equal] & 0\\
 0\arrow[r] & H^0\arrow[r] & H\arrow[r] & \mathsf G\arrow[r] & 0
\end{tikzcd}
\qquad
\begin{tikzcd}[column sep=2.4em]
 \widehat Z_i\arrow[rr,"/\mathsf K_i"']\arrow[rrr,bend left=22,"/H_i"]\arrow[d,rightsquigarrow]
 & & Z_i'\arrow[r,"/\mathsf C"']\arrow[d,rightsquigarrow] & Z_i\arrow[d,rightsquigarrow]\\
 Y\arrow[r,"/H^0"]\arrow[rrr,bend right=22,"/H"'] & \overline Y\arrow[r,"/\Z^{b_1(B)}"] & B'\arrow[r,"/\mathsf C"] & B
\end{tikzcd}
\]
In the left diagram the rows are exact and, by~(i) and~(iii), the squares commute on
each displacement ball for large $i$. In the right one the horizontal arrows are
quotient maps, and the wavy arrows are the convergences of \cref{lem:equality-cover}(i),
of \cref{lem:lattice-labels}(ii) and of the underlying metric spaces in \eqref{eq:sequence-mgh}. The lattice homomorphisms of~(iii) extend one
another, and $\ell_i$ approximates the coordinate $\ell$ of the limit:
\[
\begin{tikzcd}[column sep=2.6em,row sep=2.6em]
 H^0\arrow[drr,"\ell"'] & H_i'\arrow[l,dashed,"\sigma_i"']\arrow[r,hook]\arrow[dr,"\ell_i"]
 & \mathsf K_i\arrow[r,hook]\arrow[d,"\ell_i^{\mathsf K}"] & H_i\arrow[dl,"\ell_i^H"]\\
 & & \R^k &
\end{tikzcd}
\]
The triangle on the left commutes up to an error tending to zero on each displacement
ball, and by construction the images are nested:
\[
 \Lambda_i=\ell_i(H_i')=\ell_i^{\mathsf K}(\mathsf K_i)\subset\ell_i^H(H_i)
 \subset|\mathsf C|^{-1}\Lambda_i.
\]
The map $\ell_i^H$ makes the orbit coordinate exactly equivariant,
as stated in \eqref{eq:exact-orbit-equivariance}. Since $\ell_i^H(\mathsf K_i)=\Lambda_i$, it induces a
homomorphism $\chi_i:\mathsf C=H_i/\mathsf K_i\to\R^k/\Lambda_i$, which gives the translations in
\eqref{eq:main-product}.

\begin{proof}
The constructions of \cite[Section~6.1 and Proposition~7.5]{HP26}
apply once their covering and group inputs are checked; no curvature
estimate on the approximating spaces enters them. Here the universal
and maximal abelian covers are proper geodesic spaces by
\cref{prop:cover-transfer}, the quotient diameters and the displacements of
generators are bounded, and the effective limit is the group of
\cref{lem:equality-cover}.

\emph{The surjections $\Pi_i$.} For large $i$ the composition of $\sigma_i$ with the
projection $H\to\mathsf G$ is additive on each fixed displacement ball.
By \cite[Lemma~6.1 and Proposition~6.2]{HP26}, its pullback to the
deck group $\pi_1(Z_i)$ of the universal cover extends from the
radius-$20D$ displacement ball to a homomorphism, as that ball is a determining set
\cite[Definition~59, Lemmas~76 and~78, and Proposition~83]{SRZ23}. The
extension kills commutators and so descends to $\Pi_i:H_i\to\mathsf G$.
Subdivision extends the agreement with $\sigma_i$ to every
displacement ball of fixed radius. Approximate inverses on generators prove
surjectivity and the convergence $H_i'\to H^0$. The argument of
\cite[Lemma~6.3]{HP26} applies, and the surjectivity of $\Pi_i$ onto $\mathsf G$ and
\eqref{eq:betti-equality} give $\rank H_i'=b_1(Z_i)-b_1(B)=k$; quotient convergence, as in
\cite[Corollary~6.4]{HP26}, gives $(Z_i',\mathsf C)\to(B',\mathsf C)$.

\emph{The lattice homomorphisms.} The displacement function
$\|v\|_0=d(v\hat p,\hat p)$ on $H^0=\R^k$ is continuous, proper, and
positive on nonzero vectors since $H$ acts freely. Equivariant convergence gives
approximate additivity of $\ell\circ\sigma_i$ on
$H_i'$ and density of its values in bounded sets, and the preceding paragraph supplies the bounded generating set
of rank $k$. These are all the inputs of \cite[Proposition~7.5]{HP26},
which gives the full lattice, the uniform convergence and the
displacement bound asserted in~(iii). As $\Pi_i$ maps $\mathsf K_i$ onto $\Z^{b_1(B)}\times\{0\}$ with
kernel $H_i'$ and $\Z^{b_1(B)}$ is free, $H_i'$ has a complement $\mathsf F_i$ in $\mathsf K_i$. Let
$\ell_i^{\mathsf K}$ be $\ell_i$ on $H_i'$ and zero on $\mathsf F_i$, and put
$\ell_i^H(g)=|\mathsf C|^{-1}\ell_i^{\mathsf K}(|\mathsf C|g)$, where $|\mathsf C|g\in\mathsf K_i$
since $H_i/\mathsf K_i\cong\mathsf C$. These extensions have
$\ell_i^{\mathsf K}(\mathsf K_i)=\Lambda_i$.

\emph{Monodromy of small balls.} The group $\theta_i^x(\pi_1(B_s(x),x))$ is the stabilizer in
$\mathsf K_i$ of the component of the preimage of $B_s(x)$ in
$\widehat Z_i$ through a lift $\hat x$ of $x$, and
\cite[Lemmas~6.5 and~6.6]{HP26} identify this stabilizer. Their proof
applies here because $H^0$ is connected, $H_i'$ has bounded generators,
and $\mathsf G$ acts freely on $\overline Y$ with a uniform displacement gap.
Translating $\hat x$ into a bounded fundamental region makes the
argument uniform in $x$. To see that $H_i'$ lies in the stabilizer,
subdivide a path in $H^0$ from $0$ to $\sigma_i(g)$, for a generator $g$
of $H_i'$, and approximate its points by elements of $H_i'$. This
writes $g$ as a sum of elements moving $\hat x$ by less than $s/4$, and
geodesics joining the images of $\hat x$ under consecutive partial sums form a
path from $\hat x$ to $g\hat x$ that projects into $B_s(x)$.
Conversely, the stabilizer is generated by elements $g$ represented by
loops of length at most $5s$, which move $\hat x$ by at most $5s$. For
large $i$ the class of $\sigma_i(g)$ in $\mathsf G$ therefore moves a
point of $\overline Y$ by less than $3r_{\mathsf G}$, so it is zero, and
$\Pi_i(g)=0$ by~(i). Hence the
stabilizer is $H_i'$, proving \eqref{eq:small-ball-marking}.
\end{proof}

\begin{table}[t]
\centering
\caption{The groups and covers of \cref{lem:equality-cover,lem:lattice-labels}, for large $i$ and in the limit.}
\label{tab:covers}
\begin{tabular}{@{}lll@{}}
\toprule
 & for large $i$ & in the limit\\
\midrule
maximal abelian cover & $\widehat Z_i$ & $Y$\\
its deck group & $H_i=H_1(Z_i;\Z)$ & $H\cong\R^k\times\Z^{b_1(B)}\times\mathsf C$\\
quotient & $\Pi_i:H_i\to\mathsf G$ & $H\to H/H^0=\mathsf G\cong\Z^{b_1(B)}\times\mathsf C$\\
torus directions & $H_i'=\ker\Pi_i$, of rank $k$ & $H^0\cong\R^k$\\
their coordinate & $\ell_i:H_i'\to\R^k$, $\Lambda_i=\ell_i(H_i')$ & $\ell:H^0\to\R^k$\\
subgroup & $\mathsf K_i=\Pi_i^{-1}(\Z^{b_1(B)}\times\{0\})$ & $\R^k\times\Z^{b_1(B)}\le H$\\
extensions of $\ell_i$ & $\ell_i^{\mathsf K}$ on $\mathsf K_i$, $\ell_i^H$ on $H_i$ & \\
finite cover & $Z_i'=\widehat Z_i/\mathsf K_i$ & $B'=\overline Y/\Z^{b_1(B)}=(Y/\R^k)/\Z^{b_1(B)}$\\
its deck group & $\mathsf C$, with $Z_i'/\mathsf C=Z_i$ & $\mathsf C$, with $B'/\mathsf C=B$\\
\bottomrule
\end{tabular}
\end{table}

\subsection{Charts and Coordinates for the Fibre Bundle}\label{sec:charts}\label{sec:normal-charts}\label{sec:gluing}
The transverse map and the orbit coordinate are glued by partitions of unity from harmonic
maps, such as the splitting maps of \cref{sec:splitting}, and are therefore not harmonic.
We first give a chart criterion for maps with only a bounded weak Laplacian
(\cref{thm:canonical-chart}), then choose smooth coordinates on the base at a fixed scale
(\cref{lem:target-model}) and glue the two maps into a finite covering of a product
(\cref{prop:weak-gluing}).

\begin{theorem}[Almost Harmonic Maps as Bi-H\"older Charts]\label{thm:canonical-chart}
Fix $L\ge1$. There are
$\delta=\delta(n,L)>0$ and
$s_*=s_*(n,L)\in(0,1/1024)$ with the following property.
Let
$(Z,d,\mu,\kappa)$ be a tamed space with dimension parameter $n$ and constant $K$ as in
\cref{def:tamed-source}, or a
complete cover of one with the lifted structures of
\cref{prop:cover-transfer}. Let $x\in Z$ and $r>0$ satisfy
\begin{equation}\label{eq:canonical-hypotheses}
 |K|r^2+k_{r^2}(\kappa)\le\delta,\qquad
 \dGH(\overline B_s(y),\overline B_s^{\R^n}(0))\le\delta s
 \quad(y\in B_r(x),\ 0<s\le r).
\end{equation}
Let $F:B_r(x)\to\R^n$ be continuous, locally Sobolev, and in the local
weak Laplacian domain, with
\begin{equation}\label{eq:canonical-map-hypotheses}
 |DF|_{\mathrm{op}}\le L,\qquad
 |\Delta F|\le\delta/r,\qquad
 \fint_{B_r(x)}|G_F-I_n|\,d\mu\le\delta.
\end{equation}
Then, for
$y_0\in B_{r/64}(x)$ and $y,z\in B_{s_*r/2}(y_0)$,
\begin{equation}\label{eq:canonical-holder}
 \tfrac12(s_*r)^{-1/2}d(y,z)^{3/2}
 \le |F(y)-F(z)|\le Ld(y,z).
\end{equation}
In particular, $F$ is a local homeomorphism on $B_{r/64}(x)$.
\end{theorem}

\begin{proof}
Rescale to $r=1$, so that $|K|+k_1(\kappa)\le\delta$.
By \cref{prop:corrected-rcd}, and on a cover by \cref{prop:cover-transfer}
with the lifted weight (finite total measure is not needed), there is a
continuous weight $0\le w\le C(n)\delta$ for which
\begin{equation*}
 (Z,d_w,\mu_w)\in\RCD(-C(n)\delta,n+C(n)\delta),\qquad
 d\le d_w\le e^{C(n)\delta}d.
\end{equation*}
The time-change identities of \cref{lem:continuous-time-change} give
\begin{equation}\label{eq:canonical-time-change}
 G_F^w=e^{-2w}G_F,\qquad
 \Delta_wF=e^{-2w}\Delta F,\qquad d\mu_w=e^{2w}d\mu.
\end{equation}
Put $N_0=n+1$ and take $C(n)\delta<1$, so that the dimension parameter
is below $N_0$. We apply \cite[Corollary~4.8]{HP23} below. It concerns
spaces whose essential dimension is $n$, the dimension of its Euclidean
model, so we check this first. By \cref{rem:time-change-rank}, applied through \cref{prop:cover-transfer} when $Z$ is a cover, the essential dimension of
$(Z,d_w,\mu_w)$ is the tangent-module rank, which is at most $n$. Since the mean Gram error
is less than one, $G_F$ is invertible on a set of positive measure, so the rank is $n$ there,
hence almost everywhere by constancy of the essential dimension \cite{BS20}.

We next pass from metric to measured Reifenberg flatness. For each
$\gamma>0$, there are $0<s_*<1/1024$ and $\delta_0>0$ such that, for
$\delta\le\delta_0$,
\begin{equation}\label{eq:canonical-measured-control}
 d_{\mathrm{pmGH}}\!\left(
  (Z,s^{-1}d_w,\mu_w/\mu_w(B_s^w(p)),p),
  (\R^n,d_{\mathrm{Euc}},\omega_n^{-1}\HH^n,0)\right)<\gamma
 \quad\left(p\in B_{1/8}(x),\ 0<s\le s_*\right),
\end{equation}
where $d_{\mathrm{pmGH}}$ is a distance metrizing pointed measured
Gromov--Hausdorff convergence, $B_s^w$ denotes a $d_w$-ball and $\omega_n$ is the volume of the Euclidean unit
ball. Indeed, choose $\gamma'$ and $R_\gamma$, depending only on $\gamma$,
so that $\gamma'$-closeness on balls of radius $R_\gamma$ implies
$d_{\mathrm{pmGH}}$-distance less than $\gamma$, and let $\delta'<1/1024$
be the constant of \cite[Lemma~2.2(a)]{HP26} for $\gamma'$, $R_\gamma$ and
$N=N_0$. Put $s_*=\delta'$, and
choose $\delta_0$ with $(1+C(n))\delta_0\le\delta'^2$. For $p\in B_{1/8}(x)$ and $s\le s_*$, the
space $(Z,s^{-1}d_w,\mu_w,p)$ is $\RCD(-\delta',N_0)$; by
\eqref{eq:canonical-hypotheses} at the scale $s/\delta'\le1$ and
$d\le d_w\le e^{C(n)\delta}d$, its ball of radius $1/\delta'$ is
$\delta'$-close to a Euclidean ball, so the lemma applies.

The function $\Psi(\gamma\mid N_0)$ of \cite[Corollary~4.8]{HP23}, used below,
tends to zero as $\gamma\downarrow0$. Fix $\gamma>0$, depending only on $n$, so small
that $\Psi(\gamma\mid N_0)\le1/2$; then
choose $s_*$ from \eqref{eq:canonical-measured-control}. Bishop--Gromov doubling and
\eqref{eq:canonical-time-change} give, uniformly for
$y_0\in B_{1/64}(x)$,
\begin{equation*}
 \fint_{B_{4s_*}^w(y_0)}|G_F^w-I_n|\,d\mu_w
       +s_*\|\Delta_wF\|_{L^\infty(B_{4s_*}^w(y_0))}
 \le C(n,L,s_*)\delta.
\end{equation*}
Decrease $\delta$ so that this is less than $\gamma$ and
$C(n)\delta s_*^2\le\gamma$, giving the rescaled bound
$\RCD(-\gamma,N_0)$.
The local Sobolev-to-Lipschitz property makes $F$ locally
$L$-Lipschitz for $d$. Moreover, $F$ is a regular map in the sense of
\cite[Definition~3.1]{HP23}: on each interior ball, $F$ has bounded
image and the chain rule for $\Delta_w(\phi\circ F)$ gives a bounded
Laplacian for every smooth $\phi$ on $\R^n$.
All centres in $B_{3s_*}^w(y_0)$ lie in $B_{1/8}(x)$, and
$B_{4s_*}^w(y_0)\subset B_1(x)$.
Apply \cite[Corollary~4.8]{HP23} through the rescaling in its proof, using
\eqref{eq:canonical-measured-control}. With
$\alpha=\Psi(\gamma\mid N_0)\le1/2$, it gives
\begin{equation*}
 |F(y)-F(z)|\ge(1-\alpha)s_*^{-\alpha}
                  d_w(y,z)^{1+\alpha}
 \quad(y,z\in B_{s_*}^w(y_0)).
\end{equation*}
Since $d\le d_w\le2d$, this gives the lower bound in
\eqref{eq:canonical-holder} on $B_{s_*/2}(y_0)$; the upper bound follows
from the local Sobolev-to-Lipschitz property along minimizing geodesics
inside $B_{1/32}(x)$.

For $\delta\le\varepsilon_n$, \cref{thm:reifenberg} makes $B_{1/2}(x)$ a
topological $n$-manifold, so injectivity on each $B_{s_*/2}(y_0)$ and invariance of domain make
$F$ a local homeomorphism.
Rescale back to $r$.
\end{proof}

For $m\ge1$, lift the continuous Riemannian metric $g_B$ obtained in \cref{sec:geometry}
and an auxiliary smooth metric to the finite cover $B'\to B$ of
\cref{lem:equality-cover}. The lift of $g_B$ induces $d_{B'}$, and the exponential map
$\exp$ of the auxiliary metric gives the charts. The gluing works at a scale that is a
fixed fraction of $R$; the fraction is chosen before $R$ is made small, so the additive error $E=R\eta(R)$
of \eqref{eq:target-additive} is negligible at that scale.

\begin{lemma}[Equivariant Charts of the Base]\label{lem:target-model}
There are constants $0<c_0\le1$, $C_0>0$ and a function $\eta(R)\to0$ as
$R\downarrow0$ such that for $0<R\le c_0$ the following hold, with $E=R\eta(R)$.
\begin{enumerate}[label=\textup{(\roman*)},leftmargin=*,nosep]
\item \emph{Covering.} There is a finite smooth atlas
$\Theta_a:O_a\to B_{8R}^{\R^m}(0)$ permuted by $\mathsf C$. Its coordinate
$2R$-cores $\Theta_a^{-1}(B_{2R}^{\R^m}(0))$ cover $B'$, and the metric $c_0R$-neighbourhood of each core lies in $O_a$.
\item \emph{Transitions.} On each overlap there is a Euclidean
motion $\mathcal I_{ab}$ such that the transition $\Theta_{ab}$ satisfies
\begin{equation}\label{eq:target-transitions}
 R^{-1}\|\Theta_{ab}-\mathcal I_{ab}\|_\infty
 +\|D\Theta_{ab}-D\mathcal I_{ab}\|_\infty\le\eta(R),
 \qquad \|D^2\Theta_{ab}\|_\infty\le C_0 .
\end{equation}
\item \emph{Distances.} The charts are $(1+\eta(R))$-bi-Lipschitz for $d_{B'}$,
and for $x,y\in O_a$,
\begin{equation}\label{eq:target-additive}
 \bigl|d_{B'}(x,y)-|\Theta_a(x)-\Theta_a(y)|\bigr|\le E.
\end{equation}
\item \emph{Embedding.} There is a smooth $\mathsf C$-equivariant embedding $J_{\mathsf C}$ of
$B'$ in a Euclidean space with a coordinate-permutation action. Its nearest-point
retraction $P$ is defined and equivariant on the $c_0$-tube, and in these charts
\begin{equation}\label{eq:target-retraction}
 |D^l(J_{\mathsf C}\Theta_a^{-1})|\le C_0,\qquad |D^l(\Theta_a P)|\le C_0\qquad(l=1,2).
\end{equation}
\end{enumerate}
\end{lemma}

\begin{proof}
At $p\in B$ choose a frame $e:\R^m\to T_pB$ orthonormal for $g_B$ and use the chart inverse
$u\mapsto\exp_p(eu)$. These frames form a compact set, so the charts and their inverses
exist on a fixed neighbourhood with first and second derivatives bounded in smooth coordinates.
The matrix of $g_B$ is $I_m$ at the origin. By uniform continuity it differs from $I_m$
by at most $\eta_0(R)\to0$ on coordinate balls of radius $40R$, uniformly in $p,e$.
For endpoints in the $8R$-ball the straight coordinate segment has length at most
$(1+C\eta_0(R))16R$. A curve leaving the $40R$-ball has length at least
$(1-C\eta_0(R))32R$ before its first exit. Thus length comparison on the $40R$-ball
gives (iii), also on each lifted chart. The same first-exit bound puts the
$c_0R$-neighbourhood of a $2R$-core in its $8R$-domain.

Choose the centres to form a maximal $R/2$-separated set in $B$ for $d_B$, and lift
all their charts and frames to $B'$. Every $x\in B'$ is within $R/2$ of a lifted centre:
lift a minimizing path from its projection to a nearest centre. The first-exit estimate and (iii)
put $x$ in the corresponding $2R$-core. Each deck map $c$ preserves the lifted auxiliary metric and carries
the chosen frame $e_a$ to $e_b=dc\,e_a$, so $\Theta_b\circ c=\Theta_a$
(\cref{fig:chart-transport}).

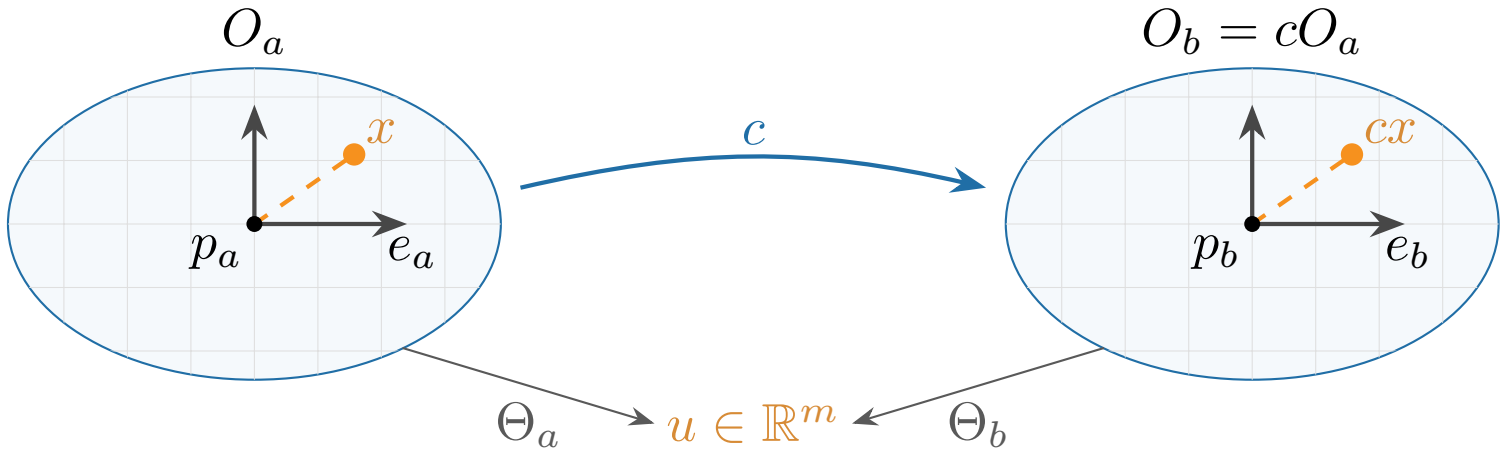
\begin{figure}[htb]
\centering
\begin{tikzpicture}[x=1cm,y=1cm,>=Stealth,every node/.style={font=\small,inner sep=2pt}]
  \foreach \X/\point/\image/\frame in {-3.30/p_a/x/e_a,3.30/p_b/cx/e_b}{
    \begin{scope}[shift={(\X,0)}]
      \filldraw[RoyalBlue!80!black,fill=RoyalBlue,fill opacity=.04] (0,0) ellipse [x radius=1.63,y radius=1.03];
      \begin{scope}
        \clip (0,0) ellipse [x radius=1.63,y radius=1.03];
        \draw[step=.42cm,gray!25,very thin] (-1.7,-1.1) grid (1.7,1.1);
      \end{scope}
      \draw[black!72,thick,->] (0,0)--(1.01,0);
      \draw[black!72,thick,->] (0,0)--(0,.79);
      \draw[BurntOrange,thick,dashed] (0,0)--(.66,.46);
      \fill (0,0) circle[radius=1.5pt];
      \fill[BurntOrange] (.66,.46) circle[radius=2.1pt];
      \node[below left] at (0,0) {$\point$};
      \node[above right,text=BurntOrange!85!black] at (.66,.46) {$\image$};
      \node[below right] at (.80,-.01) {$\frame$};
    \end{scope}
  }
  \draw[RoyalBlue!80!black,thick,->] (-1.54,.24) to[bend left=13]
    node[above] {$c$} (1.54,.24);
  \node[above] at (-3.30,1.05) {$O_a$};
  \node[above] at (3.30,1.05) {$O_b=cO_a$};
  \node[text=BurntOrange!85!black] (u) at (0,-1.32) {$u\in\mathbb R^m$};
  \draw[black!65,->] (-2.32,-.82) to node[below=1pt] {$\Theta_a$} (u.west);
  \draw[black!65,->] (2.32,-.82) to node[below=1pt] {$\Theta_b$} (u.east);
\end{tikzpicture}
\caption{A deck transformation $c$ carries $p_a$ and its frame $e_a$ to $p_b=cp_a$ and $e_b=dc\,e_a$. Thus $x$ and $cx$ have the same coordinate $u$.}
\label{fig:chart-transport}
\end{figure}

On an overlap the two metric matrices at any common point are $I_m+O(\eta_0(R))$.
The transition derivative there is therefore within $C\eta_0(R)$ of an orthogonal
matrix. The second derivative of the transition is uniformly bounded by the smooth chart bounds.
The transition extends over the coordinate segment joining any two points of the
overlap, since the second chart extends to a fixed neighbourhood. Taylor's formula,
with the Euclidean motion that matches the value at the first point and has
that orthogonal matrix as its linear part, gives (ii). Taking $\eta(R)=C(\eta_0(R)+R)$ gives all the preceding bounds.

For (iv) set $J_{\mathsf C}(x)=(J_0(c^{-1}x))_{c\in\mathsf C}$ for a smooth embedding
$J_0$ of $B'$ in a Euclidean space. A deck transformation permutes
the factors of $J_{\mathsf C}$, so the nearest-point retraction onto the compact embedded manifold
is equivariant on a fixed tube. Shrink the tube to lie inside a tubular neighbourhood of this manifold
and use the uniform chart bounds to obtain \eqref{eq:target-retraction}.
\end{proof}

We now glue the two maps, averaging the transverse map in the embedding of
\cref{lem:target-model}(iv) and taking target derivatives in the smooth charts of $B'$.
\Cref{fig:orbit-average,fig:orbit-gluing} show, in a flat model, how the
orbit coordinate is made exactly equivariant and then glued across base
charts.

\begin{proposition}[Equivariant Gluing]\label{prop:weak-gluing}
For every $\tau>0$ there are $R>0$ and $s>0$ such
that, for all sufficiently large $i$, the following hold.
\begin{enumerate}[label=\textup{(\roman*)},leftmargin=*,nosep]
\item \emph{The maps.} There are a $\mathsf C$-equivariant continuous map
$F_i:Z_i'\to B'$, the transverse map, and a continuous map
$\widehat U_i:\widehat Z_i\to\R^k$, the orbit coordinate, such that
\begin{equation}\label{eq:exact-orbit-equivariance}
 \widehat U_i(gz)=\widehat U_i(z)+\ell_i^H(g)
 \qquad(g\in H_i).
\end{equation}
\item \emph{Regularity.} The map $\widehat U_i$ and the coordinate representations of
$F_i$ are locally Lipschitz and belong to the local weak Laplacian domain.
\item \emph{The covering.} The map
\begin{equation}\label{eq:product-cover-map}
 \overline h_i=(F_i,\overline U_i):
 Z_i'\longrightarrow B'\times(\R^k/\Lambda_i),
\end{equation}
where $\overline U_i$ is induced by $\widehat U_i$, is a surjective finite
covering. It is $\mathsf C$-equivariant for the action
$c(b,t)=(cb,t+\chi_i(c))$, with $\chi_i$ induced by $\ell_i^H$.
\item \emph{Approximation.} There are $\mathsf C$-equivariant $\varepsilon_i$-GH
approximations $f_i':Z_i'\to B'$, with $\varepsilon_i\to0$, such that
\begin{equation}\label{eq:transverse-approximation}
 \sup_{Z_i'}d_{B'}(F_i,f_i')\le\tau s.
\end{equation}
\end{enumerate}
\end{proposition}

\begin{proof}
We transfer the orbit-coordinate construction of
\cite[Lemmas~8.4--8.5 and Proposition~8.6]{HP26}. Its analytic inputs
are harmonic approximation and comparison, bounded-gradient and
bounded-Laplacian cutoffs, doubling, and the weak product and chain
rules. Here these are supplied by
\cref{prop:cover-transfer,lem:harmonic-transfer,prop:uniform-reifenberg}.
We construct the transverse map and verify the final Gram estimate
below; the local homeomorphism criterion is
\cref{thm:canonical-chart}.

\emph{Parameters.} We drop the index $i$ from $F_i$, $\widehat U_i$ and $f_i'$. By
\cref{lem:lattice-labels} there are approximately equivariant $\varepsilon_i$-GH
approximations $f':Z_i'\to B'$ with $\varepsilon_i\to0$; keeping their
values on representatives of the free $\mathsf C$-orbits and extending equivariantly makes them
exactly $\mathsf C$-equivariant.
The construction uses the scales
\begin{equation*}
 s_0=c_1s,\qquad r=2\cdot10^4s_0,\qquad s=c_2R,
\end{equation*}
where $s_0$ is the scale of the final Gram estimate, $r$ the scale of the harmonic charts $\Phi$ below,
$s$ the scale of the transverse map and $R$ that of the base charts. Decreasing
$\tau$ only strengthens \eqref{eq:transverse-approximation}, so the parameters can be chosen
in the following order, each after the previous ones:
\begin{enumerate}[label=\textup{(\alph*)},leftmargin=*,nosep]
\item the Gram error $\delta_{\mathcal Z}$ of the final chart $\mathcal Z$, with $C\delta_{\mathcal Z}\le\delta(n,L_{\mathcal Z})$
for the constant of \cref{thm:canonical-chart} and the fixed chart bound $L_{\mathcal Z}$ of
\eqref{eq:full-weak-coordinates};
\item the ratio $c_1$, below both $\delta_{\mathcal Z}$ and the compactness threshold $\delta_F$
of the final Gram estimate;
\item the accuracy $\tau\ll c_1$, small enough after multiplication by the doubling ratios in
\eqref{eq:lift-count-gram};
\item the Gram error $\vartheta\ll\tau$ of harmonic maps, with $2\cdot10^4\vartheta\le\delta_{\mathcal Z}$
and $C\vartheta+\Psi(\vartheta)(1+c_1)\ll\delta_{\mathcal Z}$
for the modulus $\Psi$ of the comparison \eqref{eq:orbit-comparison} of orbit coordinates;
\item the harmonic approximation threshold $\delta_c=\delta_c(n,\vartheta)\in(0,1)$
justified below, then $c_2$ small with $1024c_2/\delta_c\le c_0$;
\item the base scale $R$ from \cref{lem:target-model}, small enough that
$r\le r_{\mathsf G}$, $|K|s^2<\delta_c/2$ and $E/s\ll\min\{\tau,\vartheta,\delta_F,\delta_c,c_1\}$;
\item the index $i$, last, with $\varepsilon_i<\min\{\delta_c s,s_0\}$ and $k_{s^2}(\kappa_i)<\delta_c/2$.
\end{enumerate}
Here $x\ll y$ means $x\le cy$ for a small $c>0$ fixed by the estimates below, and $i$ is so large that the facts quoted below hold at the fixed radii used.

\emph{Local transverse charts.} Put $r_1=256s/\delta_c$ and choose a $\mathsf C$-invariant
separated net of centres $z_j\in Z_i'$. For each $j$,
let $\Theta_j$ be a chart of \cref{lem:target-model} whose
radius-$2R$ core contains $f'(z_j)$, recentred there. The
map $\Theta_jf'$ on $B_{r_1}(z_j)$
has distortion at most $E+\varepsilon_i$ and image
$(4E+5\varepsilon_i)$-dense in $B_{r_1}(0)$: move a point of this ball radially
inward by $3E+4\varepsilon_i$ before using GH density.
\Cref{lem:target-model} keeps these points in one chart.
Uniformly in $j$, these bounds give $\vartheta$-splitting maps $v_j$ within
$C\vartheta s$ of $\Theta_jf'$ on $B_{64s}(z_j)$. Otherwise, take counterexamples for thresholds
$\delta\downarrow0$. Rescaled by $s^{-1}$, they have vanishing curvature
and Kato constants and $O(\delta)$-approximations on $B_{256/\delta}$, hence converge
to $\R^m$ in the pointed Gromov--Hausdorff sense. On the fixed $256$-ball, where the same radial shrinking gives density,
\cref{lem:harmonic-transfer}(iv) gives uniform approximation and vanishing Gram
error on $B_{144}$, hence on $B_{64}$ by doubling. Part~(v), applied to a finite $1/4$-net
of unit linear combinations, gives $|Dv_j|_{\mathrm{op}}\le2$ there, a contradiction.
We choose data for one centre per
$\mathsf C$-orbit and transport them by $\mathsf C$.

\emph{The transverse map.} Cutoffs made from the $v_j$, supported strictly inside their domains, give
a partition of unity $\{\phi_j\}$ with bounded overlap, derivatives
$O(s^{-1})$ and weak Laplacians $O(s^{-2})$. On overlaps,
choose the Euclidean motion in \eqref{eq:target-transitions} to match the value of the transition
at a point of the local overlap. On the $O(s)$-neighbourhood of this point the error is
$O(\eta(R)s)$, with first and second derivatives $O(\eta(R))$ and $O(1)$.
Compared through these Euclidean motions, the harmonic maps then have supremum error
$O((\vartheta+\eta(R))s)$ and interior gradient error $O(\vartheta+\eta(R))$. The local maps $\Theta_j^{-1}v_j$
therefore differ by $O((\vartheta+\eta(R))s)$, their embedded average
lies in the normal tube, and
\begin{equation}\label{eq:weak-transverse-gluing}
 F=P\left(\sum_j\phi_j\,J_{\mathsf C}\Theta_j^{-1}v_j\right)
\end{equation}
is defined; it is $\mathsf C$-equivariant because the data, $J_{\mathsf C}$ and
$P$ are. Since $\sum_jD\phi_j=\sum_j\Delta\phi_j=0$, derivatives
of the partition multiply differences from one reference
map $J_{\mathsf C}\Theta_l^{-1}v_l$, and the remaining second derivatives of
$J_{\mathsf C}\Theta_j^{-1}$ and $\Theta P$ contribute $C$. The weak
product and chain rules and \eqref{eq:target-retraction} therefore give
$|D(\Theta F)|\le2+C(\vartheta+\eta(R))$ and
$|\Delta(\Theta F)|\le C+C(\vartheta+\eta(R))/s$, and the mean
Gram error of $\Theta F$ on $B_s(x)$ is at most $C(\vartheta+\eta(R))$.
As $s=c_2R$ with $c_2$ small, the
parameter choices above give
\begin{equation}\label{eq:transverse-output}
 |D(\Theta F)|\le3,\qquad |\Delta(\Theta F)|\le s^{-1},
 \qquad \fint_{B_s(x)}|G_{\Theta F}-I_m|\le\tau,
\end{equation}
and $d_{B'}(F,f')\le C(\vartheta+\eta(R))s+E\le\tau s$,
which is \eqref{eq:transverse-approximation}.

\begin{figure}[b]
\centering
\includegraphics[width=\textwidth]{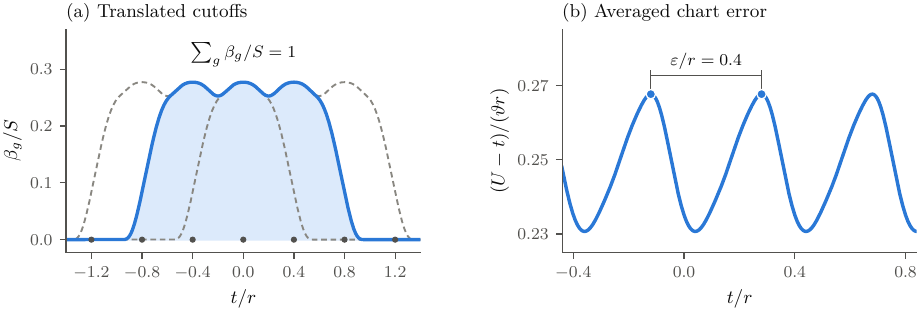}
\caption{The orbit average \eqref{eq:orbit-average} along a lifted fibre, a line on which the deck group acts by translations by multiples of $\varepsilon$.
(a) Three of the weights $\beta_g/S$, above the orbit of a point. (b) The highlighted peaks of $U(t)-t$ are one period apart, $\varepsilon/r=0.4$ on the scaled axis. Thus $U(t+\varepsilon)=U(t)+\varepsilon$.}
\label{fig:orbit-average}
\end{figure}

\emph{Local orbit coordinates.} For $k>0$ we construct the orbit coordinate. The pointwise and
fixed-scale linearizations of
\cite[Lemmas~4.4, 4.6 and~4.9]{HP26} apply directly to the
noncollapsed limit $Y$ of \cref{lem:equality-cover}, whose action is
free and whose tangents are Euclidean. The lower displacement bound
\cite[Lemma~4.2]{HP26} and a finite cover of a compact fundamental
region make the scale uniform, as in the first step of
\cite[Lemma~8.4]{HP26}. Equivariant convergence and harmonic
approximation give, for each $\hat z\in\widehat Z_i$, a harmonic chart
$\Phi=(\Phi',\Phi'')$ on $B_{40r}(\hat z)$, with $\Phi'$ its first $k$
components, and an invertible $k\times k$ matrix $A$, the orbit matrix,
satisfying
\begin{equation}\label{eq:approximate-orbit-translation}
 |\Phi(gz)-\Phi(z)-(A\ell_i(g),0)|\le\vartheta r,
 \qquad g\in H_i',
\end{equation}
when $z$ and $gz$ lie in $B_{5r}(\hat z)$. Every $v\in\R^k$ with
$|v|\le r$ lies within $\vartheta r$ of some $A\ell_i(g)$ with $g\in H_i'$
and $d(g\hat z,\hat z)\le|v|+\vartheta r$. Approximation to the Euclidean model
by \cref{lem:harmonic-transfer}(iv) shows that $\Phi$ has additive distance distortion at most $\vartheta r$
on $B_{20r}(\hat z)$, as in \cite[Lemma~8.4(a)]{HP26}. The Gram error of $\Phi$ is at most
$\vartheta$ on balls of radius at least $s_0$.

\emph{Exact equivariance by averaging.} The averaging step of \cite[Lemma~8.4]{HP26} (\cref{fig:orbit-average}) now uses a cutoff
$\beta$ made from the harmonic chart $\Phi$, equal to one on
$B_{r/2}(\hat z)$ and supported in $B_r(\hat z)$, with gradient bounded
by $C/r$ and weak Laplacian bounded by $C/r^2$.
On $\Omega=H_i'B_{r/4}(\hat z)$ put
\begin{equation}\label{eq:orbit-average}
 \beta_g=\beta\circ g^{-1},\quad S=\sum_g\beta_g,
 \quad u^g=\Phi'\circ g^{-1}+A\ell_i(g),\quad
 U=\sum_g\frac{\beta_g}{S}\,u^g.
\end{equation}
The sums run over $g\in H_i'$, and $S\ge1$ on $\Omega$. Proper
discontinuity makes them locally finite. The orbit-counting
estimate \cite[Lemma~2.8(c)]{HP26} uses only invariance of the measure and
doubling, so the normalized weights satisfy gradient and
weak-Laplacian bounds $C/r$ and $C/r^2$, respectively, after summation over $g$. The gradient
estimate \cite[Theorem~1.1]{Jia14}, applied on the time-changed cover
to differences of translated harmonic charts, and the product rule
therefore give, for every $g_0\in H_i'$ with $\beta_{g_0}(z)>0$,
\begin{equation}\label{eq:orbit-average-estimates}
 |U-u^{g_0}|\le C\vartheta r,\qquad
 |D(U-u^{g_0})|\le C\vartheta,\qquad
 |\Delta U|\le C\vartheta/r.
\end{equation}
Reindexing the sums gives $U(gz)=U(z)+A\ell_i(g)$ for $g\in H_i'$.

\begin{figure}[b]
\centering
\includegraphics[width=\textwidth]{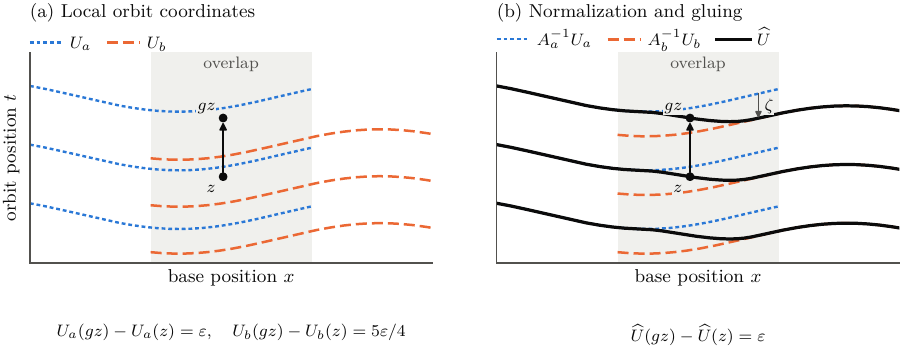}
\caption{From $z$ to $gz$, $U_a$ gains $\varepsilon$ and $U_b$ gains $5\varepsilon/4$, while $A_a^{-1}U_a$, $A_b^{-1}U_b$ and their weighted mean $\widehat U$ all gain $\varepsilon$. On the overlap, $A_b^{-1}U_b-A_a^{-1}U_a$ is constant, so it equals $\zeta_{ba}$ and $\mathcal R=0$ in \eqref{eq:glued-orbit-local-form}.}
\label{fig:orbit-gluing}
\end{figure}

\emph{Gluing the orbit coordinates.} Following \cite[proof of Proposition~8.6]{HP26}
(\cref{fig:orbit-gluing}), use \eqref{eq:transverse-output} and coordinate $60s_0$-balls
$V_a$ of bounded overlap whose $30s_0$-cores cover $B'$. A subordinate partition of unity
has first and second derivatives bounded by $C/s_0$ and $C/s_0^2$. Choose $x_a\in F^{-1}(V_a)$ when
nonempty. GH distortion and $E\ll s_0$ give $F^{-1}(V_a)\subset B_{123s_0}(x_a)$.
Write $\Phi_a,A_a,U_a,\Omega_a$ for the chart data at a lift $\hat z_a$ of $x_a$.
Distinct $\mathsf K_i/H_i'$ translates of $\Omega_a$
are disjoint: if
$g\in\mathsf K_i$ moves a point $\hat y$ by less than $r/2$, a geodesic
from $\hat y$ to $g\hat y$ projects under $\pi:\widehat Z_i\to Z_i'$ to a loop in $B_{r/2}(\pi\hat y)$
with monodromy $g$, so $g\in H_i'$ by \eqref{eq:small-ball-marking}.
Hence $U_a$ extends $\mathsf K_i$-equivariantly to $\mathsf K_i\Omega_a$
by $U_a(gy)=U_a(y)+A_a\ell_i^{\mathsf K}(g)$. For overlapping
balls $V_a$ and $V_b$, the proof of \cite[Lemma~8.5]{HP26} compares the
harmonic charts and tests their orthogonal comparison on a
fixed-radius net of orbit translations; where both are defined, it gives
\begin{equation}\label{eq:orbit-comparison}
 |A_aA_b^{-1}|\le2,\qquad
 |D(U_a-A_aA_b^{-1}U_b)|\le\Psi(\vartheta),
 \qquad \Psi(\vartheta)\longrightarrow0.
\end{equation}
These steps use neither a Hessian bound nor injectivity of $\ell_i$.
The differences $A_a^{-1}U_a-A_b^{-1}U_b$ are $\mathsf K_i$-invariant, so they descend to the overlaps
$F^{-1}(V_a\cap V_b)$. Let $\zeta_{ab}\in\R^k$ be the value of this difference at a chosen point of the overlap if it is nonempty,
and $\zeta_{ab}=0$ otherwise. For $j=a,b$, \eqref{eq:orbit-comparison} bounds
$|D(A_j(A_a^{-1}U_a-A_b^{-1}U_b))|$ by $C\Psi$. Joining points of that overlap by
geodesics of length at most $246s_0$ inside both enlarged domains gives
$|A_j(A_a^{-1}U_a-A_b^{-1}U_b-\zeta_{ab})|\le C\Psi s_0$. With the base partition $\{\varpi_b\}$, the weighted sum
$\widehat U_0=\sum_b(\varpi_b\circ F\circ\pi)A_b^{-1}U_b$ has the local form
\begin{equation}\label{eq:glued-orbit-local-form}
 \widehat U_0=A^{-1}(U+\mathcal R)-\zeta\circ F\circ\pi,
 \qquad
 |\mathcal R|\le\Psi s_0,\quad |D\mathcal R|\le\Psi,\quad
 |\Delta\mathcal R|\le\Psi(s_0^{-1}+s^{-1}).
\end{equation}
Here $U=U_a$, $A=A_a$ and
\[
 \zeta=-\sum_b\varpi_b\zeta_{ba},\qquad
 \mathcal R=\sum_b(\varpi_b\circ F\circ\pi)A_a(A_b^{-1}U_b-A_a^{-1}U_a-\zeta_{ba}).
\]
The weighted differences have gradient $O(\Psi)$ and Laplacian $O(\vartheta/r)$ by
\eqref{eq:orbit-comparison} and \eqref{eq:orbit-average-estimates}, and the product rule gives the
displayed bounds. Averaging $\widehat U_0\circ\hat c-\ell_i^H(\hat c)$ over $c\in\mathsf C$, with
$\hat c\in H_i$ a lift of $c$, gives \eqref{eq:exact-orbit-equivariance}. Comparing each transported chart with the reference chart by
\eqref{eq:orbit-comparison} shows that the average keeps the local form and its bounds after additive constants are
absorbed into $\zeta$. Since
$\ell_i^H(\mathsf K_i)=\ell_i^{\mathsf K}(\mathsf K_i)=\Lambda_i$, the
result descends to $\overline U:Z_i'\to\R^k/\Lambda_i$.
\Cref{fig:product-coordinates} shows how $F$ and $\overline U$ determine the image of a point.

\begin{figure}[htb]
\centering
\begin{tikzpicture}[x=1cm,y=1cm,>=Stealth,line join=round,line cap=round,
    every node/.style={font=\small,inner sep=1.6pt},
    base/.style={RoyalBlue!86!black}, orbit/.style={BurntOrange!85!black}]
  \coordinate (centre) at (2.10,-.22);
  \coordinate (ya) at ($(centre)+(147:1.45)$);
  \coordinate (yb) at ($(centre)+(33:1.45)$);
  \coordinate (w) at ($(ya)!.40!(yb)$);
  \coordinate (p) at ($(centre)!1.45cm!(w)$);
  \draw[base,line width=1.05pt] ($(centre)+(162:1.45)$)
    arc[start angle=162,end angle=18,radius=1.45];
  \draw[black!53,densely dashed] (ya)--(yb);
  \draw[black!80,-{Stealth[length=3.4pt]},line width=.65pt,shorten >=2pt] (w)--(p);
  \foreach \pt in {ya,yb,p}{\fill[base] (\pt) circle[radius=1.8pt];}
  \fill (w) circle[radius=1.6pt];
  \node[below] at ($(ya)+(.06,-.07)$) {$y_1$};
  \node[below] at ($(yb)+(-.05,-.07)$) {$y_2$};
  \node[below] at ($(w)+(0,-.04)$) {$y$};
  \node[base,above] (imagepoint) at (p) {$P(y)=J_{\mathsf C}(b)$};
  \node[base,anchor=east] at (.62,.37) {$J_{\mathsf C}(B')$};
  \node[anchor=west] at (3.84,.61) {$y=\sum_j\phi_j(x)y_j$};
  \draw[black!55] (.55,-.82)--(3.43,-.82);
  \foreach \pos in {.95,2.79}{\fill[orbit] (\pos,-.82) circle[radius=2.0pt];}
  \node[below] at (.95,-.86) {$u$};
  \node[below] at (2.79,-.86) {$u+\ell_i^{\mathsf K}(g)$};
  \draw[orbit,-{Stealth[length=3.6pt]},line width=.65pt]
    (1.02,-.72) to[bend left=17] (2.72,-.72);
  \node[orbit,above] at (1.87,-.53) {$+\ell_i^{\mathsf K}(g)$};
  \draw[black!70,-{Stealth[length=4.0pt]}] (4.08,-.82)--(5.49,-.82);
  \node[above] at (4.79,-.80) {$\bmod\,\Lambda_i$};
  \draw[orbit,line width=1pt] (6.10,-.82) circle[radius=.46];
  \coordinate (t) at ($(6.10,-.82)+(28:.46)$);
  \fill[orbit] (t) circle[radius=2.0pt];
  \draw[base,line width=.75pt] (imagepoint.east) to[out=0,in=180] (3.90,1.23)--(7.30,1.23)
    .. controls (8.12,1.23) and (8.55,.10) .. (9.20,.10);
  \node[base,above] at (5.64,1.23) {$b=F_i(x)$};
  \draw[orbit,line width=.75pt] ($(t)+(.08,0)$)--(7.42,-.60)
    .. controls (8.17,-.60) and (8.60,.10) .. (9.20,.10);
  \node[orbit,below] at (7.45,-.64) {$t=[u]$};
  \draw[black!82,-{Stealth[length=4.5pt]},line width=.75pt] (9.20,.10)--(10.17,.10);
  \begin{scope}[shift={(10.72,.10)}]
    \fill[RoyalBlue!4] (0,.75)--(3.24,.75)
      arc[start angle=90,end angle=-90,x radius=.31,y radius=.75]
      --(0,-.75) arc[start angle=-90,end angle=-270,x radius=.31,y radius=.75]--cycle;
    \draw[base,line width=.72pt] (0,.75)--(3.24,.75) (0,-.75)--(3.24,-.75);
    \foreach \pos in {0,3.24}{
      \draw[base,densely dashed,line width=.48pt] (\pos,.75)
        arc[start angle=90,end angle=270,x radius=.31,y radius=.75];
      \draw[base,line width=.72pt] (\pos,-.75)
        arc[start angle=-90,end angle=90,x radius=.31,y radius=.75];
    }
    \draw[orbit,densely dashed,line width=.66pt] (1.50,.75)
      arc[start angle=90,end angle=270,x radius=.31,y radius=.75];
    \draw[orbit,line width=1pt] (1.50,-.75)
      arc[start angle=-90,end angle=90,x radius=.31,y radius=.75];
    \coordinate (pair) at ({1.50+.31*cos(28)},{.75*sin(28)});
    \fill (pair) circle[radius=2.2pt];
    \draw[black!75,thin] ($(pair)+(.05,.04)$)--(2.35,.96);
    \node[above] at (2.35,.96) {$(b,t)$};
    \node[below] at (1.62,-.85) {$B'\times(\mathbb R^k/\Lambda_i)$};
  \end{scope}
\end{tikzpicture}
\caption{For $x=\pi z$, projecting the weighted average $y$ of the points $y_j=J_{\mathsf C}\Theta_j^{-1}v_j(x)$ gives $b=F(x)$. Replacing the lift $z$ by $gz$ adds the period $\ell_i^{\mathsf K}(g)$ to $u=\widehat U(z)$, so the product map sends $x$ to $(b,[u])$.}
\label{fig:product-coordinates}
\end{figure}
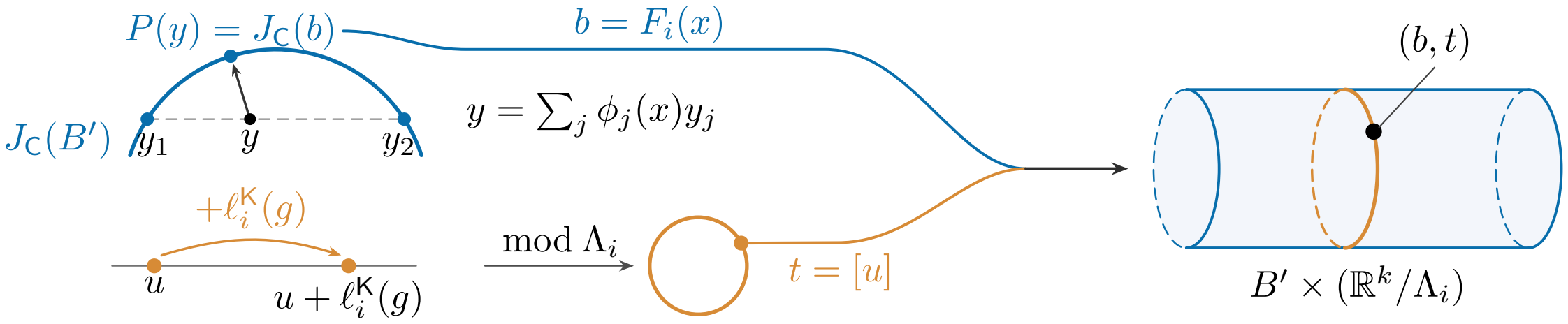

\emph{The Gram estimate.} We verify the remaining analytic input to the product-chart argument
of \cite[Proposition~8.7]{HP26}. Locally put
$u_F=\Theta F\pi$, $\mathcal U=U+\mathcal R$ and
$\mathcal Z=(\mathcal U,u_F)$. Then $(F\pi,\widehat U)$ is obtained
from $\mathcal Z$ by the homeomorphism
$(t,v)\mapsto(\Theta^{-1}v,A^{-1}t-\zeta(\Theta^{-1}v))$.
For $z\in\widehat Z_i$ and
$\mathcal N_{s_0}=\#\{g\in\mathsf K_i:d(gz,z)<2s_0\}$, each point of
$B_{s_0}(\pi z)$ has at most $\mathcal N_{s_0}$ lifts in $B_{s_0}(z)$ and at
least $\mathcal N_{s_0}$ in $B_{3s_0}(z)$. The deck action is free and the
covering preserves the Hausdorff measure of
\cref{prop:measure-rigidity}; integration gives
\begin{equation}\label{eq:lift-count-gram}
 \fint_{B_{s_0}(z)}|G_{u_F}-I_m|
 \le
 \frac{\HH^n(B_{3s_0}(z))}{\HH^n(B_{s_0}(z))}
 \frac{\HH^n(B_s(\pi z))}{\HH^n(B_{s_0}(\pi z))}
 \fint_{B_s(\pi z)}|G_{\Theta F}-I_m|.
\end{equation}
Doubling bounds the ratios after $c_1$ is fixed.

For $k>0$, choose $V_a$ with $F\pi z$ in its $30s_0$-core. By \eqref{eq:transverse-output}
and the local Sobolev-to-Lipschitz property, the $F\pi$-image of a segment from $z$ of length less than $s_0$
has coordinate length less than $3s_0$ up to its first exit, so $F\pi(B_{s_0}(z))\subset V_a$.
Lifting a minimizing geodesic from $x_a$ to $\pi z$ starting at $\hat z_a$ gives a $\mathsf K_i$-translate of $z$ within
$123s_0$ of $\hat z_a$. Replacing $z$ by this translate, we have
$B_{s_0}(z)\subset B_{124s_0}(\hat z_a)\subset B_{r/4}(\hat z_a)\subset\Omega_a$.
Thus \eqref{eq:orbit-average-estimates} applies throughout with $g_0=0$ and $\Phi_z=\Phi_a$.
Since $|Du_F|\le3$ by \eqref{eq:transverse-output},
compactness gives a threshold $\delta_F$ with the following property:
when the Gram errors of $\Phi_z$ and $u_F$, the quantity
$s_0^{-1}\dGH(\overline B_{s_0}(z),\overline B_{s_0}^{\R^n}(0))$
and $s_0|\Delta u_F|$ are all below $\delta_F$, there is a linear
map $Q_F:\R^n\to\R^m$ with orthonormal rows and
\begin{equation*}
 \|u_F-u_F(z)-Q_F(\Phi_z-\Phi_z(z))\|_\infty
 \le\delta_{\mathcal Z}s_0.
\end{equation*}
The choices of $c_1,\tau,\vartheta,R,i$ and \cref{prop:uniform-reifenberg} ensure that these hypotheses hold.
For each $v=(s_0/8)e_j$ in the orbit directions, the element $g$ chosen for $v$ at $\hat z_a$
has $gz\in B_{5r}(\hat z_a)$, by the bound on $d(g\hat z_a,\hat z_a)$. By \eqref{eq:approximate-orbit-translation}
and the distortion of $\Phi_a$, $d(gz,z)\le s_0/8+3\vartheta r<s_0$.
Thus $u_F(gz)=u_F(z)$ and $\vartheta r\le\delta_{\mathcal Z}s_0$ give
$|Q_F(e_j,0)|\le C\delta_{\mathcal Z}$. Testing the equation for the displayed difference against a
cutoff times that difference gives a mean squared gradient error
$C(\delta_{\mathcal Z}^2+\delta_{\mathcal Z}c_1)$, because
$|\Delta u_F|\le s^{-1}=c_1/s_0$. Equations
\eqref{eq:orbit-average-estimates} and
\eqref{eq:glued-orbit-local-form} put the gradient of $\mathcal U$
within $O(\vartheta+\Psi)$ of that of the first $k$ components of $\Phi_z$.
Cauchy--Schwarz and orthonormality of the rows of $Q_F$ yield
\begin{equation}\label{eq:full-weak-coordinates}
 \fint_{B_{s_0/4}(z)}|G_{\mathcal Z}-I_n|\le C\delta_{\mathcal Z},\qquad
 |D\mathcal Z|\le L_{\mathcal Z},\qquad
 |\Delta\mathcal Z|\le C\delta_{\mathcal Z}/s_0,
\end{equation}
with fixed $L_{\mathcal Z}$. For $k=0$, take $\widehat U=0$,
$\Lambda_i=\{0\}$ and $\mathcal Z=u_F$; the same estimate follows
directly from \eqref{eq:lift-count-gram} and
\eqref{eq:transverse-output}, with $L_{\mathcal Z}=3$.

\emph{The covering.} By \cref{lem:equality-cover,prop:uniform-reifenberg}, the cover satisfies
\eqref{eq:canonical-hypotheses} at these centres and scales, its Kato
constants being those of $Z_i$.
\Cref{thm:canonical-chart}, applied to $\mathcal Z$ on $B_{s_0/4}(z)$
with $L=L_{\mathcal Z}$, makes $\mathcal Z$, and
hence $(F\pi,\widehat U)$, a local homeomorphism. By equivariance and discreteness of the fixed lattice
$\Lambda_i$, it descends through the covering maps to the map
\eqref{eq:product-cover-map}. Compactness of $Z_i'$ and connectedness of the codomain make this map a
finite covering onto the codomain, with the asserted
$\mathsf C$-equivariance.
\end{proof}

\subsection{Degree-One Coverings and Virtual Products}\label{sec:degree}\label{sec:completion}
The finite covering of \cref{prop:weak-gluing} is a bundle over the
base. We show that its fibres are connected and that its degree is one, using the
monodromy of small balls and the endpoints of lifted loops, and then complete the proof of
\cref{thm:main}.
\begin{proposition}[Descent to a Product]\label{prop:marked-product}
For every sufficiently small $\tau>0$, the maps of
\cref{prop:weak-gluing} can be chosen so that, for all sufficiently
large $i$, the covering \eqref{eq:product-cover-map} has degree one.
Hence there is a
$\mathsf C$-equivariant homeomorphism
\begin{equation}\label{eq:marked-product}
 Z_i'\cong B'\times\T^k,\qquad
 c(b,t)=(cb,t+\chi_i(c)),\qquad
 \chi_i:\mathsf C\to\T^k
\end{equation}
with $\chi_i$ a homomorphism. Its first projection descends to
a continuous principal torus bundle over $B$. These projections can
be chosen to be $o(1)$-GH approximations as $i\to\infty$.
\end{proposition}

\begin{proof}
Write $\overline h=(F,\overline U)$, suppressing $i$.
Over a contractible coordinate ball $O$, the covering of $O\times(\R^k/\Lambda_i)$
is the product of $O$ with a possibly disconnected covering of the torus. We compute its degree
on one fibre using small-ball monodromy, as in \cite[Theorem~8.8]{HP26}.

\emph{Parameters.} Follow the order in \cref{prop:weak-gluing}. Take
$\tau\le c_1/100$, then choose $c_2\le1$ so that $100c_1c_2\le\min\{c_0,1\}$.
Next take $R\le1$ with $\eta(R)\le1$ and $E<s_0/100$, which is possible since
$E/s_0=\eta(R)/(c_1c_2)\to0$ by \cref{lem:target-model}.
Since $2s_0<r\le r_{\mathsf G}$, take $i$ last so that \eqref{eq:small-ball-marking}
holds at $s_0$ and $\varepsilon_i<s_0/100$. Thus
$e_i:=\varepsilon_i+2\tau s+E<s_0/10$.

\emph{A connected fibre.} Fix $b\in B'$ and $x\in F^{-1}(b)$.
Choose an atlas chart whose $2R$-core contains $b$, translate its
coordinates so that $\Theta(b)=0$, and put
$O_-=\Theta^{-1}(B_{s_0/2}(0))$ and
$O_+=\Theta^{-1}(B_{2s_0}(0))$. Both lie compactly in the chart.
If $F(y)\in O_+$, \eqref{eq:target-additive} gives
$d_{B'}(b,F(y))\le2s_0+E$. GH distortion and \eqref{eq:transverse-approximation} therefore give
$|d_{Z_i'}(x,y)-|\Theta F(y)||\le e_i$.
Conversely, if $d_{Z_i'}(x,y)<s_0$, the same GH comparison gives
$d_{B'}(b,F(y))<s_0+\varepsilon_i+2\tau s<c_0R$.
The margin $c_0R$ in \cref{lem:target-model}(i) puts $F(y)$ in the same lifted
chart as $b$, and \eqref{eq:target-additive}
gives $|\Theta F(y)|<s_0+e_i$. Hence
\begin{equation}\label{eq:whole-fibre-sandwich}
 F^{-1}(b)\subset F^{-1}(O_-)\subset B_{s_0}(x)
 \subset F^{-1}(O_+).
\end{equation}
Contracting $O_+$ to $b$ in the product trivialization (\cref{fig:fibre-degree}) retracts
$F^{-1}(O_+)$ onto $F^{-1}(b)$, fixing the fibre pointwise.
The retraction maps the connected ball $B_{s_0}(x)$ onto $F^{-1}(b)$,
so the fibre is connected. The contraction takes every loop in the ball
based at $x$ to a fibre loop by a homotopy fixing $x$. Hence
\eqref{eq:small-ball-marking} gives
\begin{equation}\label{eq:fibre-marking}
 \theta_i^x(\pi_1(F^{-1}(b),x))\supset H_i'.
\end{equation}

\emph{Degree on this fibre.} Any loop $\gamma$ in $Z_i'$ based at $x$ lifts to a path from
$\hat x$ to $\theta_i^x(\gamma)\hat x$, so
\eqref{eq:exact-orbit-equivariance} gives
\begin{equation}\label{eq:torus-endpoint-marking}
 \overline U_*[\gamma]
 =\ell_i^{\mathsf K}(\theta_i^x[\gamma])\in\Lambda_i.
\end{equation}

\begin{figure}[htb]
\centering
\begin{tikzpicture}[
  x=1cm,y=1cm,>=Stealth,line cap=round,line join=round,
  font=\fontsize{10}{12}\selectfont,every node/.style={inner sep=1.5pt},
  direction/.style={postaction={decorate},decoration={markings,
    mark=at position .56 with {\arrow{Stealth[length=3.3pt]}}}},
  guide/.style={gray!80,thin},period/.style={BurntOrange,line width=1.12pt}
]
  \begin{scope}[shift={(2.92,0)}]
    \tikzset{declare function={
      cx(\t)=.29*cos(\t); cy(\t)=.80*sin(\t);
      reach(\t)=1.32*sqrt(1-(.68*\t/180)^2);
      drift(\t)=.47*(1-cos(\t))+.26*sin(\t);
    }}
    \fill[gray!5] (-2.55,.80)--(2.55,.80)
      arc[start angle=90,end angle=-90,x radius=.29,y radius=.80]
      --(-2.55,-.80) arc[start angle=-90,end angle=-270,x radius=.29,y radius=.80]--cycle;
    \fill[RoyalBlue!17] plot[variable=\t,domain=-90:90,samples=45]
      ({reach(\t)+cx(\t)},{cy(\t)})
      -- plot[variable=\t,domain=90:-90,samples=45]
      ({-reach(\t)+cx(\t)},{cy(\t)})--cycle;
    \foreach \a in {-2.55,2.55}{
      \draw[guide,densely dashed] (\a,.8) arc[start angle=90,end angle=270,x radius=.29,y radius=.8];
      \draw[guide] (\a,-.8) arc[start angle=-90,end angle=90,x radius=.29,y radius=.8];
    }
    \draw[guide] (-2.55,.8)--(2.55,.8) (-2.55,-.8)--(2.55,-.8);
    \foreach \a in {-.64,.64}{
      \draw[gray!85,densely dotted,line width=.6pt] (\a,0) ellipse[x radius=.29,y radius=.8];
    }
    \foreach \sign in {-1,1}{
      \foreach \lo/\hi in {-180/-90,90/180}{
        \draw[RoyalBlue!80,densely dashed,line width=.65pt]
          plot[variable=\t,domain=\lo:\hi,samples=26] ({\sign*reach(\t)+cx(\t)},{cy(\t)});
      }
      \draw[RoyalBlue,line width=.90pt] plot[variable=\t,domain=-90:90,samples=46]
        ({\sign*reach(\t)+cx(\t)},{cy(\t)});
    }
    \draw[black,densely dashed,line width=.75pt] (0,.8)
      arc[start angle=90,end angle=270,x radius=.29,y radius=.8];
    \draw[black,line width=1pt] (0,-.8)
      arc[start angle=-90,end angle=90,x radius=.29,y radius=.8];
    \foreach \lo/\hi in {-180/-90,90/180}{
      \draw[BurntOrange,densely dashed,line width=.85pt] plot[variable=\t,domain=\lo:\hi,samples=28]
        ({drift(\t)+cx(\t)},{cy(\t)});
    }
    \draw[period] plot[variable=\t,domain=-90:90,samples=50] ({drift(\t)+cx(\t)},{cy(\t)});
    \draw[period,-{Stealth[length=3.1pt]}] plot[variable=\t,domain=24:43,samples=10]
      ({drift(\t)+cx(\t)},{cy(\t)});
    \draw[black!85,-{Stealth[length=3pt]},line width=.55pt]
      ({drift(67)+cx(67)-.025},{cy(67)})--({cx(67)+.03},{cy(67)});
    \fill (.29,0) circle[radius=1.9pt];
    \node[below right] at (.35,-.03) {$x$};
    \node[above,text=RoyalBlue] at (-1.64,1.14) {$B_{s_0}(x)$};
    \draw[RoyalBlue,thin] (-1.62,1.12)--(-1.22,.81);
    \node[above] at (-.14,1.14) {$F^{-1}(b)$};
    \draw[thin] (-.08,1.12)--(0,.82);
    \node[above,text=BurntOrange] at (1.0,1.14) {$\gamma$};
    \draw[BurntOrange,thin] (.97,1.12)--(.74,.81);
    \draw[guide,<->] (-.64,-1.03)--(.64,-1.03) node[midway,fill=white,text=black] {$O_-$};
    \draw[guide,<->] (-2.55,-1.41)--(2.55,-1.41) node[midway,fill=white,text=black] {$O_+$};
  \end{scope}
  \begin{scope}[shift={(6.11,0)}]
    \node at (1.98,1.29) {Lift of the fibre loop};
    \draw[gray!65,densely dashed] (3.20,.44).. controls (3.55,.68) and (3.73,.71) .. (3.97,.67);
    \draw[period,direction] (.42,.44).. controls (1.40,1.23) and (2.46,-.22) .. (3.20,.44);
    \foreach \a in {.42,3.20}{
      \draw[gray,densely dotted,->] (\a,.32)--(\a,-.63);
      \fill (\a,.44) circle[radius=1.85pt];
    }
    \node[above left] at (.43,.49) {$\hat x$};
    \node[above] at (3.20,.54) {$g\hat x$};
    \node at (1.80,-.29) {$\widehat U-\widehat U(\hat x)$};
    \draw[guide,->] (.12,-.73)--(3.93,-.73);
    \draw[period,->] (.42,-.73)--(3.16,-.73);
    \fill (.42,-.73) circle[radius=1.65pt];
    \fill[BurntOrange] (3.20,-.73) circle[radius=1.8pt];
    \node[below] at (.42,-.77) {$0$};
    \node[below] at (3.20,-.77) {$\ell_i^{\mathsf K}(g)$};
    \node at (1.90,-1.50) {$g=\theta_i^x[\gamma]$};
  \end{scope}
  \begin{scope}[shift={(10.65,0)}]
    \node at (2.18,1.29) {The finite quotient};
    \foreach \a in {.69,3.65}{
      \filldraw[draw=RoyalBlue,fill=RoyalBlue!8,line width=.8pt]
        (\a,.47) ellipse[x radius=.54,y radius=.26];
    }
    \node[above] at (.69,.77) {$b'$};
    \node[above] at (3.65,.77) {$cb'$};
    \fill[BurntOrange] (.69,.21) circle[radius=2pt];
    \fill[BurntOrange] (4.09,.62) circle[radius=2pt];
    \draw[BurntOrange,->] (1.35,.47)--(2.99,.47) node[midway,above] {$+\chi_i(c)$};
    \draw[guide,->] (.82,.09)--(1.76,-.60);
    \draw[guide,->] (3.53,.09)--(2.60,-.60);
    \filldraw[draw=RoyalBlue,fill=RoyalBlue!8,line width=.8pt]
      (2.18,-.84) ellipse[x radius=.54,y radius=.26];
    \fill[BurntOrange] (2.18,-1.10) circle[radius=2pt];
    \node at (2.18,-1.50) {Fibre over $[b']$};
  \end{scope}
\end{tikzpicture}
\caption{In the thin cylinder, the ball contains the central fibre, and $\gamma$ retracts to a fibre loop with the same monodromy $g$. In rank one, a loop whose period $\ell_i^{\mathsf K}(g)$ generates $\Lambda_i$ gives one sheet. The finite quotient identifies fibres by translations.}
\label{fig:fibre-degree}
\end{figure}
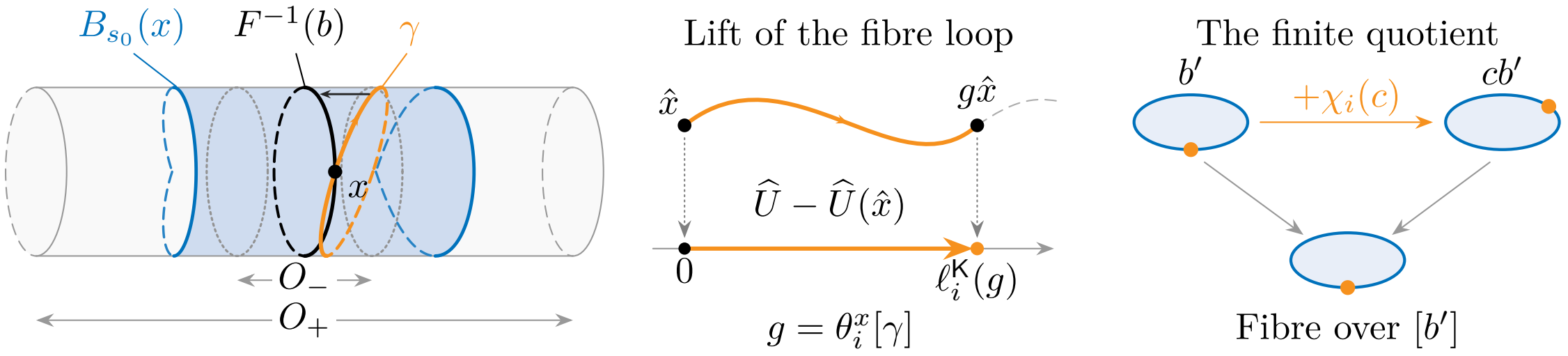

Restricting $\overline h$ over $\{b\}\times(\R^k/\Lambda_i)$ gives the
connected covering $\overline U|_{F^{-1}(b)}$. By \eqref{eq:fibre-marking}
and $\ell_i^{\mathsf K}(H_i')=\ell_i(H_i')=\Lambda_i$, its map on
fundamental groups is surjective, so it has one sheet.
The preimage of $t$ under this covering is exactly the preimage of $(b,t)$ under
$\overline h$. Since the target of $\overline h$ is connected,
$\overline h$ has one sheet everywhere.

\emph{Descent.} Identify $\R^k/\Lambda_i$ linearly with $\T^k$.
Equivariance gives \eqref{eq:marked-product}. Torus translations commute
with $\mathsf C$ and descend to a free action on the quotient, since $\mathsf C$ acts freely on $B'$.
Evenly covered balls trivialize the quotient bundle \cite[Corollary~8.9]{HP26}.
For $\tau_j\downarrow0$, choose $j=j(i)\to\infty$ so slowly that $i$
exceeds the threshold on $i$ of the construction for $\tau_j$ and $\varepsilon_i\le1/j$.
The projections are onto and have distortion at most
$\varepsilon_i+2\tau_js_j\to0$ since $s_j=c_{2,j}R_j\le1$.
Equivariance gives the same bound on the finite quotient.
\end{proof}

\begin{proof}[Proof of \cref{thm:main}]
Part~(i) follows from \cref{thm:betti-bound}.

\emph{The limit base.} For part~(ii), take the common limit $B$ and identifications $\Upsilon_i$ from \cref{sec:geometry}. Under \eqref{eq:betti-equality}, \cref{cor:rank-saturation} shows that the
tangent module has rank $n$,
\cref{prop:sharp-volume,prop:measure-rigidity} identify $\mu_i$ with a
constant multiple of $\HH^n$, and \cref{prop:cover-transfer} supplies
the calculus on covering spaces. The action of
\cref{lem:equality-cover} satisfies the limit hypotheses of
\cref{prop:uniform-reifenberg}. The ensuing geometric bounds and
\cref{thm:canonical-chart} are therefore available in
\cref{prop:weak-gluing,prop:marked-product}.
There, $Z_i'$ and $\mathsf C$ are as in \cref{lem:lattice-labels}, so
that $Z_i'/\mathsf C=Z_i$, and $B'/\mathsf C=B$ by \cref{lem:equality-cover}.
For $m>0$ these propositions prove the stated product and principal
bundle, and a homeomorphism $Z_i\cong B$ if $k=0$; \cref{lem:equality-cover} shows that $\mathsf C$ is a
quotient of $\Tor H_1(B;\Z)$.

\emph{A point base.} If $B$ is a point, the orbit coordinate alone gives the torus. Here $k=n$ and $\mathsf C=\{0\}$ by \cref{lem:equality-cover}, so
$H_i'=\mathsf K_i=H_i$, $Z_i'=Z_i$ and $\ell_i^H=\ell_i$. Run the orbit
construction of \cref{prop:weak-gluing} without a transverse map. Since
$\diam Z_i\to0$, the domain $\Omega=H_iB_{r/4}(\hat z)$ of
\eqref{eq:orbit-average} is eventually the whole cover, so $U$ is global
with $U(gz)=U(z)+A\ell_i(g)$. The translated $n$-component harmonic charts
have small Gram error on balls of radius $s_0$, so
\eqref{eq:orbit-average-estimates} gives \eqref{eq:canonical-map-hypotheses}
with $L=3$ there once $\vartheta$ is small; \eqref{eq:canonical-hypotheses} holds by
\cref{lem:equality-cover,prop:uniform-reifenberg} and
$k_{s_0^2}(\kappa_i)\le k_T(\kappa_i)\to0$. By \cref{thm:canonical-chart},
$\widehat U=A^{-1}U$ is a local homeomorphism, and it descends to a surjective
finite covering $Z_i\to\R^n/\Lambda_i$. As in \eqref{eq:torus-endpoint-marking},
its map on fundamental groups is $\ell_i\theta$, with $\theta:\pi_1(Z_i)\to H_i$
the surjective monodromy; this map is onto $\Lambda_i$, so the covering has degree
one and $Z_i\cong\R^n/\Lambda_i\cong\T^n$.

\emph{The threshold.} Composing the bundle projection $Z_i\to B$ and the covering $B'\to B$ with $\Upsilon_i:B\to B_i$ gives the bundle and the covers over $B_i$, with the same deck action and homomorphism $\chi_i$ in \eqref{eq:main-product}, and adds at most $\operatorname{dis}(\Upsilon_i)=o(1)$ to the distortion. For a point base the distortion is $\diam Z_i\to0$. Thus every sequence of pairs with $k_T(\kappa_i)\to0$ and $\dGH(Z_i,B_i)\to0$ has a subsequence carrying the asserted bundles, with distortion tending to zero. Without a threshold, some sequence of pairs with both quantities tending to zero would carry no such bundle; and if the distortions did not tend to zero in the setting of the theorem, some subsequence would admit only projections of distortion bounded below. Both contradict what we have just shown.
\end{proof}

\section{Examples and Counterexamples}\label{sec:examples}

We first construct a singular curvature measure and verify
\eqref{eq:full-taming} on the full test domain; a non-product torus bundle with such a measure
shows that the finite covers in \cref{thm:main} are needed (\cref{ex:seam-quotient}).
We then prove \cref{cor:lp}, the smooth $L^p$ application,
and give closed manifolds to which \cref{thm:alexandrov} applies although their Ricci
curvature is not almost nonnegative. The remaining examples test the injectivity radius hypothesis in
\cref{thm:main}, the Sobolev-to-Lipschitz property,
and the Kato threshold in \cref{rem:kato-threshold}.

\subsection{Curvature Concentrated on a Hypersurface}
\begin{figure}[htbp]
\centering
\begingroup%
\input{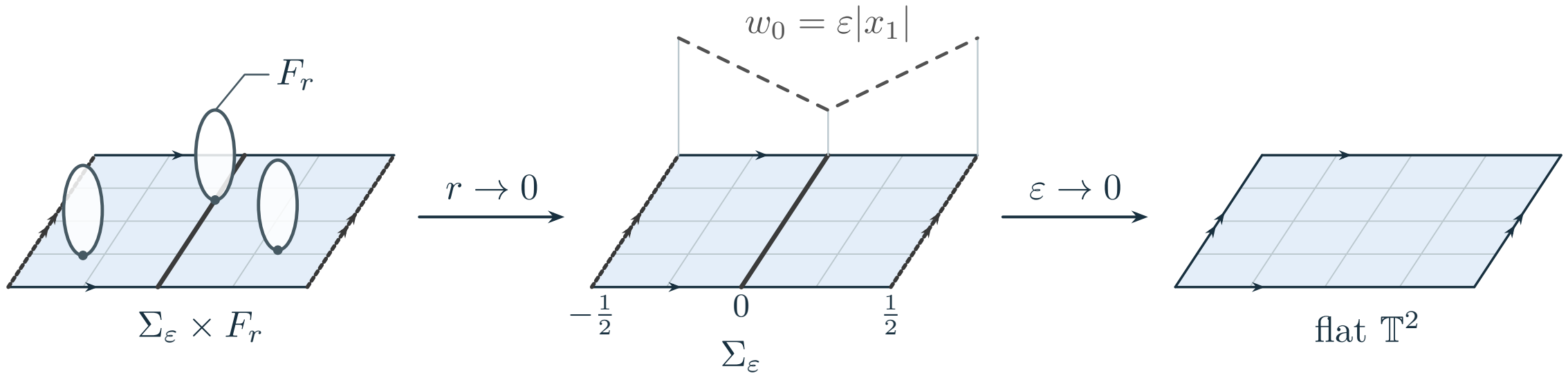}%
\color{exampleInk}%
\begin{tikzpicture}[
    x=1cm,y=1cm,line join=round,line cap=round,
    every node/.style={font=\small,inner sep=1.5pt,text=exampleInk},
    original weight/.style={draw=black!68,dashed,line width=.9pt},
    seam circle/.style={draw=black!77,line width=1.25pt},
    positive circle/.style={draw=black!78,densely dotted,line width=1.05pt},
    edge/.style={draw=exampleInk,line width=.65pt},
    limit arrow/.style={draw=exampleInk,line width=.75pt,-{Stealth[length=4.5pt]}},
    one mark/.style={postaction={decorate},
      decoration={markings,mark=at position .30 with {\arrow{Stealth[length=3.5pt]}}}},
    two marks/.style={postaction={decorate},
      decoration={markings,mark=at position .47 with {\arrow{Stealth[length=3.4pt]}},
        mark=at position .57 with {\arrow{Stealth[length=3.4pt]}}}}]
  \foreach \origin/\showseam in {0/1,5.58/1,11.16/0}{
    \begin{scope}[xshift=\origin cm]
      \begin{scope}[x={(2.86cm,0cm)},y={(.83cm,1.26cm)}]
        \fill[exampleIce] (0,0)--(1,0)--(1,1)--(0,1)--cycle;
        \foreach \u in {.25,.50,.75}{
          \draw[exampleLinegray,line width=.35pt] (\u,0)--(\u,1) (0,\u)--(1,\u);
        }
        \draw[edge,one mark] (0,0)--(1,0);
        \draw[edge,one mark] (0,1)--(1,1);
        \ifnum\showseam=1
          \draw[positive circle,two marks] (0,0)--(0,1);
          \draw[positive circle,two marks] (1,0)--(1,1);
          \draw[seam circle] (.5,0)--(.5,1);
        \else
          \draw[edge,two marks] (0,0)--(0,1);
          \draw[edge,two marks] (1,0)--(1,1);
        \fi
      \end{scope}
    \end{scope}
  }
  \foreach \u/\v in {.18/.24,.50/.66,.82/.28}{
    \begin{scope}[shift={({2.86*\u+.83*\v},{1.26*\v})}]
      \draw[exampleMuted,line width=.90pt,fill=white,fill opacity=.85]
        (0,.43) ellipse[x radius=.185,y radius=.43];
      \fill[exampleMuted] (0,0) circle[radius=1.30pt];
    \end{scope}
  }
  \draw[exampleMuted,line width=.5pt] (1.98,1.69)--(2.26,2.03)--(2.49,2.03);
  \node[anchor=west] at (2.50,2.03) {$F_r$};
  \draw[exampleLinegray,line width=.45pt] (6.41,1.26)--(6.41,2.38)
                                    (7.84,1.26)--(7.84,1.69)
                                    (9.27,1.26)--(9.27,2.38);
  \draw[original weight] (6.41,2.38)--(7.84,1.69)--(9.27,2.38);
  \node[above,text=black!68] at (7.84,2.28) {$w_0=\varepsilon |x_1|$};
  \foreach \pos/\lab in {5.58/-\tfrac12,7.01/0,8.44/\tfrac12}
    \node[below,font=\footnotesize] at (\pos,-.02) {$\lab$};
  \draw[limit arrow] (3.93,.67)--(5.32,.67) node[midway,above=3pt] {$r\to0$};
  \draw[limit arrow] (9.51,.67)--(10.90,.67) node[midway,above=3pt] {$\varepsilon\to0$};
  \node at (1.84,-.38) {$\Sigma_\varepsilon\times F_r$};
  \node at (7.01,-.66) {$\Sigma_\varepsilon$};
  \node at (13.00,-.38) {flat $\mathbb T^2$};
\end{tikzpicture}%
\endgroup%
\caption{The dashed profile is the original weight $w_0$ in \cref{fig:seam-gauge}(a). The central circle carries curvature $-2\varepsilon\sigma_0$, and the dotted edges, identified to a single circle, carry $+2\varepsilon\sigma_{1/2}$. Only the former enters $\kappa$. The loops depict one circle direction of $F_r$.}
\label{fig:seam-collapse}
\end{figure}

The surface $\Sigma_\varepsilon$ below is the time-changed space of the flat torus with the piecewise linear weight $w_0$, as in \cref{lem:continuous-time-change}, so its curvature measure and its diffusion are explicit; \cref{fig:seam-gauge} shows the weight of \cref{lem:gauge} for this surface. Let $x=(x_1,x_2)\in\T^2$ and $0<\varepsilon\le1$, put $w_0(x)=\varepsilon\,d_{\R/\Z}(x_1,0)$,
and let $\Sigma_\varepsilon$ carry the length metric of
$g_\varepsilon=e^{2w_0}(dx_1^2+dx_2^2)$ and the measure
$\mu_\Sigma=e^{2w_0}dx_1dx_2$. Write $\sigma_c$ for the flat line measure on $\{x_1=c\}$. For $k\ge1$ and a fibre scale $r>0$, let
\begin{equation*}
 F_r=(\T^k,r^2|dz|^2),\qquad
 Z_{\varepsilon,r}=\Sigma_\varepsilon\times F_r,\qquad
 \mu=\mu_\Sigma\otimes\mu_F,\qquad
 \kappa=2\varepsilon\sigma_0\otimes\mu_F,
 \quad \mu_F=r^kdz.
\end{equation*}
\Cref{fig:seam-collapse} shows the two scales of this product. The case $k=0$ means the surface alone, with the fibre terms omitted.
Heat kernels $p_t$ are densities of $\mathcal P_t$ with respect to the
reference measure; a superscript names the space.

\begin{proposition}[Singular Curvature on a Hypersurface and Product Collapse]\label{prop:seam}
For $n=2+k$, the following hold.
\begin{enumerate}[label=\textup{(\roman*)},leftmargin=*,nosep]
\item \emph{A tamed space.} The space $Z_{\varepsilon,r}$, with its Cheeger energy, has
the Sobolev-to-Lipschitz property and satisfies the condition $\BE_2(-\kappa,n)$ of
\cref{def:tamed-source}; its reference measure is $\HH^n$.
\item \emph{Kato constants.} Independently of $r$,
\begin{equation}\label{eq:seam-kato}
 k_t^{Z_{\varepsilon,r}}(\kappa)
 =k_t^{\Sigma_\varepsilon}(2\varepsilon\sigma_0)
 \le C\varepsilon(\sqrt t+t),\qquad t>0.
\end{equation}
\item \emph{No constant lower bound.} For each $\varepsilon>0$ the space
$Z_{\varepsilon,r}$ satisfies no $\BE_2(K_0,\infty)$ inequality with finite constant $K_0$.
\item \emph{Collapse at maximal drop.} If $\varepsilon_i\downarrow0$ and $r_i\downarrow0$,
these spaces converge to the flat $\T^2$ and have maximal first Betti number drop $k$.
\end{enumerate}
\end{proposition}

\begin{proof}
\emph{The form.} Continuity of the positive definite metric tensor identifies the Hausdorff measure of its length metric with its Riemannian volume measure: freeze the tensor in a small coordinate neighbourhood and let the oscillation tend to zero. Relaxation of the Euclidean gradient formula gives
\begin{equation}\label{eq:seam-generator}
 \Delta=e^{-2w_0}\Delta_x+r^{-2}\Delta_z,\qquad
 \Gamma(f)=e^{-2w_0}|D_xf|^2+r^{-2}|D_zf|^2,
 \qquad \mathcal D(\E)=W^{1,2}(\T^n).
\end{equation}
This form is strongly local and regular. For fixed $(\varepsilon,r)$ its coefficients and measure are boundedly equivalent to the flat ones. If $\Gamma(f)\le1$, then $f$ has a Euclidean Lipschitz representative, and, by continuity of the metric tensor $g_\varepsilon+r^2|dz|^2$, its mollifications $f_j$ satisfy $|df_j|\le1+o(1)$ for that tensor; integration along curves, followed by uniform convergence, proves that $f$ is $1$-Lipschitz for the metric of $Z_{\varepsilon,r}$. Thus the Sobolev-to-Lipschitz property holds.

\emph{The measure $\kappa$.} The one-dimensional trace estimate, integrated in the remaining variables, gives
\begin{equation*}
 \int_{\{x_1=c\}}|\operatorname{Tr}v|^2\,dx_2\,dz
 \le C\lambda\int|\partial_{x_1}v|^2\,dx\,dz
       +C\lambda^{-1}\int|v|^2\,dx\,dz
\end{equation*}
for small $\lambda>0$. It follows that $\kappa$ charges no set of zero capacity (that is, $\kappa$ is smooth) and that $\operatorname{Tr}v=\widetilde v$ almost everywhere on $\{x_1=c\}$.

\emph{The Kato constants.} If $\mathbf Y$ is the Brownian motion on the flat torus $\T^2$ with generator $\Delta_x$, the diffusion of $\Sigma_\varepsilon$ is $\mathbf X_t=\mathbf Y_{\tau_t}$, where $\tau$ is the inverse of the clock
$s\mapsto\int_0^s e^{2w_0(\mathbf Y_u)}\,du$, the PCAF of $\mathbf Y$ with Revuz measure $\mu_\Sigma$. Since $w_0\ge0$, one has $\tau_t\le t$. The PCAF $A^{\sigma_c}$ of $\mathbf X$ is the local time of $\mathbf Y$ at $\{x_1=c\}$, evaluated at $\tau_t$. To check its normalization, approximate $\sigma_c$ by $v_j\,dx$, whose density relative to $\mu_\Sigma$ is $e^{-2w_0}v_j$; then
\begin{equation*}
 \int_0^t e^{-2w_0(\mathbf X_s)}v_j(\mathbf X_s)\,ds
 =\int_0^{\tau_t}v_j(\mathbf Y_s)\,ds.
\end{equation*}
The heat kernel of the circle satisfies $p_s^{S^1}(x_1,c)\le C(1+s^{-1/2})$. Monotonicity of the local time therefore gives the inequality in \eqref{eq:seam-kato}. The product heat semigroup is $\mathcal P_t^\Sigma\otimes \mathcal P_t^F$, and conservation on the flat fibre gives
\begin{equation*}
 \int p_t((x,z),(x',z'))\,d\kappa(x',z')
 =\int p_t^\Sigma(x,x')\,d(2\varepsilon\sigma_0)(x').
\end{equation*}
Integration in time proves the equality in \eqref{eq:seam-kato}; it holds for every $r$ because $\mu$ and $\kappa$ carry the same fibre measure $\mu_F$.

\emph{Bochner's inequality for smooth functions.} Note that
$\Delta_xw_0=2\varepsilon\sigma_0-2\varepsilon\sigma_{1/2}$ in the sense of distributions. For a function $f(x,z)$, let $H_x(f)$ be the Hessian of $f(\cdot,z)$ for the metric $g_\varepsilon$, written in the coordinates $x$:
\begin{equation*}
 H_x(f)=D_x^2f-dw_0\otimes D_xf-D_xf\otimes dw_0
                  +\langle dw_0,D_xf\rangle I_2.
\end{equation*}
For smooth periodic $f$, direct differentiation on the two strips and the jump of the normal derivative at their boundaries give
\begin{equation}\label{eq:seam-bochner}
 \begin{split}
 \boldsymbol\Gamma_2(f)
 ={}&\bigl(e^{-4w_0}|H_x(f)|^2+r^{-4}|D_z^2f|^2
             +2e^{-2w_0}r^{-2}|D_xD_zf|^2\bigr)\mu\\
 &-\Gamma_\Sigma(f)(\Delta_xw_0\otimes\mu_F),
 \qquad \Gamma_\Sigma(f)=e^{-2w_0}|D_xf|^2.
 \end{split}
\end{equation}
The surface part follows by expanding
$\frac12\Delta_x(e^{-2w_0}|D_xf|^2)-D_xf\cdot D_x(e^{-2w_0}\Delta_xf)$; its singular part, which comes from the jump of the normal derivative, is $-e^{-2w_0}|D_xf|^2\Delta_xw_0$. Each mixed differentiation contributes $e^{-2w_0}r^{-2}|D_xD_zf|^2$. Since $\tr H_x(f)=\Delta_xf$, the matrix trace inequality gives, for $k>0$,
\begin{equation*}
 e^{-4w_0}|H_x(f)|^2+r^{-4}|D_z^2f|^2
 \ge\frac{(e^{-2w_0}\Delta_xf)^2}{2}
       +\frac{(r^{-2}\Delta_zf)^2}{k}
 \ge\frac{(\Delta f)^2}{2+k}.
\end{equation*}
For $k=0$ only the first term is needed. Adding $\widetilde{\Gamma(f)}\kappa$ to \eqref{eq:seam-bochner} makes the singular parts on $\{x_1=0\}$ and $\{x_1=1/2\}$ nonnegative. Hence \eqref{eq:measure-bochner} holds with $K=0$ for every smooth $f$.

\emph{The full test domain.} For fixed $(\varepsilon,r)$,
\begin{equation*}
 \mathcal D(\Delta)=W^{2,2}(\T^n),\qquad
 \{f\in\mathcal D(\Delta):\Delta f\in W^{1,2}\}=W^{3,2}(\T^n).
\end{equation*}
Indeed, with respect to $dx\,dz$ the form has the coefficient matrix
$r^k\operatorname{diag}(I_2,e^{2w_0}r^{-2}I_k)$, which is Lipschitz and elliptic for fixed $(\varepsilon,r)$. Testing the weak equation with second difference quotients gives the $W^{2,2}$ estimate. Differentiating \eqref{eq:seam-generator} gives
$\Delta(\partial_jf)=\partial_j\Delta f+2(\partial_jw_0)e^{-2w_0}\Delta_xf$; its right-hand side is in $L^2$ when $\Delta f\in W^{1,2}$, and the same estimate gives $W^{3,2}$. The reverse inclusions follow directly from \eqref{eq:seam-generator}.

As $K=0$, the operator $\Delta_{2\rho}$ of \eqref{eq:perturbed-form} is the Schr\"odinger operator $\Delta_{2\kappa}=\Delta+2\kappa$ of the form $\E-2\kappa$. By \eqref{eq:seam-kato}, this form is semibounded and has a Feynman--Kac semigroup $S_t$. Every $\phi\in\mathcal D(\Delta_{2\kappa})$ with $\Delta_{2\kappa}\phi\in L^\infty$ is bounded: the Sobolev inequality of $Z_{\varepsilon,r}$, whose constant depends on $(\varepsilon,r)$, makes $\mathcal P_t$ ultracontractive, and the Cauchy--Schwarz inequality in the Feynman--Kac formula gives
\begin{equation*}
 |S_tu(x)|\le
 \bigl(\mathbb E_x e^{4A_t^\kappa}\bigr)^{1/2}\bigl(\mathcal P_t|u|^2(x)\bigr)^{1/2}
 \le C_t\|u\|_2.
\end{equation*}
By \cref{lem:kato-trace}, $S_s$ is also bounded on $L^\infty$ for $0\le s\le t$. The identity
$\phi=S_t\phi-\int_0^tS_s\Delta_{2\kappa}\phi\,ds$ proves the assertion. The form domain of $\Delta_{2\kappa}$ is $W^{1,2}$ by the trace estimate above. Thus for smooth $f$ and every nonnegative $\phi\in\mathcal D(\Delta_{2\kappa})$ with $\Delta_{2\kappa}\phi\in L^\infty$,
\begin{equation*}
 \frac12\int\Gamma(f)\Delta_{2\kappa}\phi\,d\mu
 -\int\phi\Gamma(f,\Delta f)\,d\mu
 \ge\frac1n\int\phi(\Delta f)^2\,d\mu.
\end{equation*}
This follows by pairing \eqref{eq:seam-bochner} with the bounded function $\phi\in W^{1,2}$; the pairing of $\widetilde\phi$ with the measures on $\{x_1=0\}$ and $\{x_1=1/2\}$ is defined by the trace estimate above. For an arbitrary $f\in\mathcal D(\Delta)$ with $\Delta f\in W^{1,2}$, take smooth $f_j\to f$ in $W^{3,2}$. Then $\Delta f_j\to\Delta f$ in $W^{1,2}$, while $\Gamma(f_j)$ and $\Gamma(f_j,\Delta f_j)$ converge in $L^1$. Since $\phi$ and $\Delta_{2\kappa}\phi$ are bounded, every term passes to the limit. This verifies the condition $\BE_2(-\kappa,n)$ of \cref{def:tamed-source}.

\emph{No constant lower bound.} Take $f(x,z)=\sin(2\pi x_2)$. The measure $\boldsymbol\Gamma_2(f)$ has a strictly negative singular part on $\{x_1=0\}$. Pair it with a cutoff in $x_1$ that equals one on $\{x_1=0\}$ and is supported in a strip of width $h$; being smooth and nonnegative, it is an admissible test function. The pairing has a fixed negative leading term and an $O(h)$ absolutely continuous term, while any constant lower bound $K_0\Gamma(f)\mu$ contributes only $O(h)$, a contradiction as $h\downarrow0$.

\emph{Collapse.} The surface and flat distances satisfy $d_0\le d_\varepsilon\le e^{\varepsilon/2}d_0$, and the fibres have diameter $O_k(r)$. Projection sends the normalized measure to $e^{2w_0}dx/\int_{\T^2}e^{2w_0}dx$, which tends to the flat probability measure. Topologically $Z_{\varepsilon,r}=\T^{2+k}$, so $b_1(Z_{\varepsilon,r})-b_1(\T^2)=(2+k)-2=k$.
\end{proof}

Curvature concentrated on a hypersurface also occurs in a non-product torus bundle over the Klein bottle (\cref{fig:klein-bundle}).

\begin{example}[A Non-Product Torus Bundle with Curvature on a Hypersurface]\label{ex:seam-quotient}
Let $k\ge1$, and give $\R^{2+k}$, with coordinates $(x,z)$, the metric
$g_\varepsilon+r^2|dz|^2$ and the measures $\mu$ and $\kappa$ lifted from
$Z_{\varepsilon,r}$. Let $Z$ be the quotient of $\R^{2+k}$ by the group generated by the translations
$T_j(x,z)=(x,z+e_j)$, $1\le j\le k$, and by
\begin{equation*}
 A(x,z)=\bigl(x_1+1,x_2,z+\tfrac12e_1\bigr),\qquad
 R(x,z)=\bigl(-x_1,x_2+\tfrac12,z\bigr).
\end{equation*}
They preserve $w_0$, hence the metric, $\mu$ and $\kappa$, and the group acts freely: its
elements reversing $x_1$ move $x_2$ by a half-integer. Since $A^2T_1^{-1}$ and $R^2$
translate by $(2,0,0)$ and $(0,1,0)$, the space $Z$ is the quotient of
$Z'=\R^{2+k}/(2\Z\times\Z\times\Z^k)$ by a free isometric action of a group of order
four. The proof of \cref{prop:seam} applies verbatim to $Z'$, the same construction with
$x_1\in\R/2\Z$, and items~(i) and~(ii) pass to the quotient: \eqref{eq:full-taming} and
the Sobolev-to-Lipschitz property are tested on lifted functions, and the Kato constants
are computed on the lifted diffusion. So $Z$ is a tamed space with dimension parameter
$n=2+k$ and constant $0$ satisfying \eqref{eq:seam-kato}.

\begin{figure}[htbp]
\centering
\begingroup%
\input{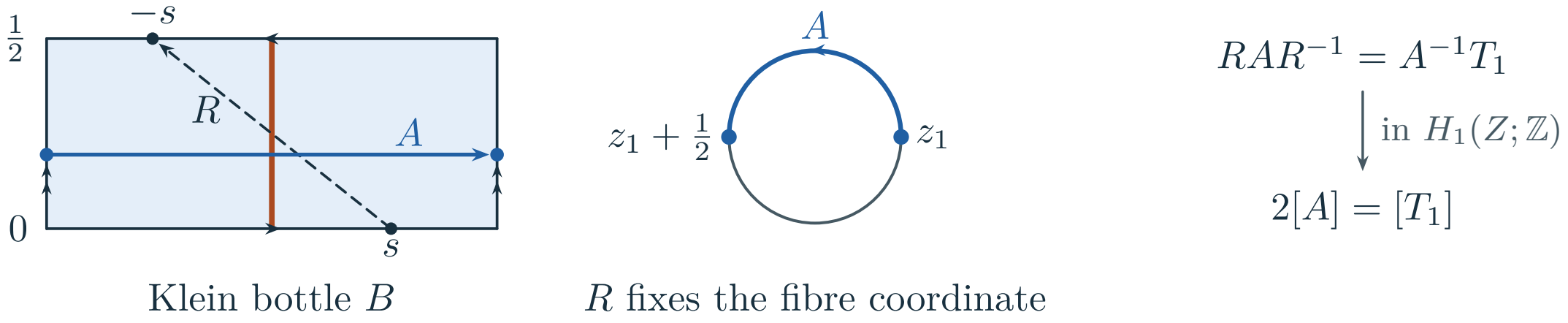}%
\color{exampleInk}%
\begin{tikzpicture}[
    x=1cm,y=1cm,line cap=round,line join=round,
    every node/.style={font=\small,inner sep=1.5pt,text=exampleInk},
    oriented/.style={postaction={decorate},decoration={markings,
      mark=at position .52 with {\arrow{Stealth[length=4pt]}}}},
    paired/.style={postaction={decorate},decoration={markings,
      mark=at position .25 with {\arrow{Stealth[length=3.4pt]}},
      mark=at position .34 with {\arrow{Stealth[length=3.4pt]}}}}]
  \fill[exampleIce] (.44,.25) rectangle (4.52,1.97);
  \draw[exampleOrange,line width=1.45pt] (2.48,.25)--(2.48,1.97);
  \draw[exampleInk,line width=.7pt,oriented] (.44,.25)--(4.52,.25);
  \draw[exampleInk,line width=.7pt,oriented] (4.52,1.97)--(.44,1.97);
  \draw[exampleInk,line width=.7pt,paired] (.44,.25)--(.44,1.97);
  \draw[exampleInk,line width=.7pt,paired] (4.52,.25)--(4.52,1.97);
  \node[anchor=east] at (.33,.25) {$0$};
  \node[anchor=east] at (.33,1.97) {$\tfrac12$};
  \draw[exampleInk,densely dashed,line width=.68pt,-{Stealth[length=4pt]},
    shorten >=2pt] (3.56,.25)--(1.40,1.97);
  \foreach \x/\y in {3.56/.25,1.40/1.97}{
    \fill[exampleInk] (\x,\y) circle[radius=1.6pt];
  }
  \node[above] at (1.40,2.02) {$-s$};
  \node[below] at (3.56,.21) {$s$};
  \node at (1.88,1.33) {$R$};
  \draw[exampleBlue,line width=1.00pt,-{Stealth[length=4.5pt]},shorten >=2pt]
    (.44,.92)--(4.52,.92);
  \foreach \x in {.44,4.52}{\fill[exampleBlue] (\x,.92) circle[radius=1.75pt];}
  \node[above,text=exampleBlue] at (3.72,.94) {$A$};
  \node at (2.48,-.37) {Klein bottle $B$};
  \coordinate (centre) at (7.40,1.08);
  \draw[exampleMuted,line width=.75pt] (centre) circle[radius=.78];
  \draw[exampleBlue,line width=1.2pt,oriented] (8.18,1.08)
    arc[start angle=0,end angle=180,radius=.78];
  \foreach \x in {6.62,8.18}{\fill[exampleBlue] (\x,1.08) circle[radius=2pt];}
  \node[left=2pt] at (6.62,1.08) {$z_1+\tfrac12$};
  \node[right=2pt] at (8.18,1.08) {$z_1$};
  \node[above,text=exampleBlue] at (7.40,1.91) {$A$};
  \node at (7.40,-.37) {$R$ fixes the fibre coordinate};
  \node at (12.36,1.82) {$RAR^{-1}=A^{-1}T_1$};
  \draw[exampleMuted,line width=.65pt,-{Stealth[length=4pt]}]
    (12.36,1.49)--(12.36,.77);
  \node[right=3pt,text=exampleMuted,font=\footnotesize] at (12.36,1.13) {in $H_1(Z;\mathbb Z)$};
  \node at (12.36,.42) {$2[A]=[T_1]$};
\end{tikzpicture}%
\endgroup%
\caption{The glide reflection $R$ reverses the horizontal direction and fixes the fibre coordinate. The lift $A$ of the base translation adds half a period in the first fibre circle, giving $2[A]=[T_1]$ in integral homology, where $T_1$ is translation by one full period.}
\label{fig:klein-bundle}
\end{figure}

The space $Z$ is a principal $\T^k$-bundle over the Klein bottle
$B=\R^2/\langle(x_1+1,x_2),(-x_1,x_2+\frac12)\rangle$ with the metric of $g_\varepsilon$,
and converges in the measured sense to the flat Klein bottle as $\varepsilon,r\to0$, as in \cref{prop:seam}. In $\pi_1(Z)$, the group above, the
translations commute, $R$ commutes with the $T_j$, and $RAR^{-1}=A^{-1}T_1$. Hence
$2[A]=[T_1]$ in
\begin{equation*}
 H_1(Z;\Z)=\pi_1(Z)^{\mathrm{ab}}\cong\Z^{k+1},
\end{equation*}
generated by $[A]$, $[R]$ and $[T_2],\dots,[T_k]$. Thus $b_1(Z)=1+k=b_1(B)+k$, the case
of maximal drop, and $H_1(Z;\Z)$ is torsion-free, whereas $H_1(B\times\T^k;\Z)$
contains $\Tor H_1(B;\Z)=\Z/2$. So $Z$ is not homeomorphic to $B\times\T^k$, and the
finite deck group in \cref{thm:main} is $\Z/2$ here.
\end{example}

\subsection{Smooth Manifolds with Integral Ricci Curvature Bounds}\label{sec:smooth-lp}
We prove \cref{cor:lp}. Closed manifolds with $\kappa=\Ric_K^-\vol_g$ are tamed spaces, and
when $p>n/2$ the normalized $L^p$ norm of
$\Ric_K^-$ bounds the fixed-scale Kato constant of $\kappa$
uniformly under collapse; for $n\ge3$ this also follows from
\cite[Theorem~3.1 and Proposition~5.1]{RS17}.

\begin{lemma}[Closed Manifolds as Tamed Spaces]\label{lem:manifold-tamed}
Let $n\ge2$ and $K\le0$, and let $(M,g)$ be a closed connected Riemannian $n$-manifold. Then
$(M,d_g,\vol_g,\kappa)$, with $\kappa=\Ric_K^-\vol_g$, is a tamed space with dimension parameter
$n$ and constant $K$.
\end{lemma}

\begin{proof}
\emph{The energy and the Kato class.} Smooth approximation and lower semicontinuity identify
the Cheeger energy with $\int|\nabla f|^2\,d\vol_g$ on $W^{1,2}(M)$;
it is strongly local and regular, with generator $\Delta$.
The chart-mollification argument in the proof of \cref{prop:seam} applies to the smooth
metric and gives the Sobolev-to-Lipschitz property. The density $\Ric_K^-$ of
$\kappa$ is continuous and bounded, so $\kappa$ is smooth and
$k_t(\kappa)\le t\|\Ric_K^-\|_\infty\to0$.

\emph{The full test domain.} Put $V=\Ric_K^-+|K|$, the density of
$\rho=\kappa+|K|\vol_g$. Then
$\Delta_{2\rho}=\Delta+2V$ has domain $W^{2,2}(M)$.
For $\phi\ge0$ admissible in \eqref{eq:full-taming}, elliptic bootstrapping in
$\Delta\phi=\Delta_{2\rho}\phi-2V\phi$ gives $\phi\in W^{2,\beta}(M)$
for every $1<\beta<\infty$, hence $\phi$ is bounded. For smooth $f$, Bochner's
formula and $\Ric+Vg\ge(K+|K|)g=0$ give
\begin{equation*}
 \frac12\int\Gamma(f)\Delta_{2\rho}\phi-\int\phi\,\Gamma(f,\Delta f)
 =\int\phi\bigl(|\Hess f|^2+\Ric(\nabla f,\nabla f)+V|\nabla f|^2\bigr)
 \ge\frac1n\int\phi(\Delta f)^2.
\end{equation*}
An $f$ admissible in \eqref{eq:full-taming} lies in $W^{3,2}(M)$ by elliptic regularity. Smooth
approximation in $W^{3,2}(M)$ passes every term to the limit, since $\phi$ and
$\Delta_{2\rho}\phi$ are bounded. Thus \eqref{eq:full-taming} holds.
\end{proof}

\begin{lemma}[Kato Constant of the Ricci Curvature below $K$]\label{lem:lp-kato}
Let $n\ge2$, $p>n/2$, $K\le0$, $D>0$ and $T>0$. There are $\varepsilon_L>0$, depending only on $n,p,K,D$, and $C_L$, depending only on $n,p,K,D,T$, with the following property. If $(M,g)$ is a closed connected Riemannian $n$-manifold with $\diam M\le D$ and
\begin{equation*}
 \delta:=\Bigl(\fint_M(\Ric_K^-)^p\,d\vol_g\Bigr)^{1/p}\le\varepsilon_L,
\end{equation*}
then $\kappa=\Ric_K^-\vol_g$ satisfies $k_T(\kappa)\le C_L\delta$.
\end{lemma}

\begin{proof}
By \cref{sec:setting}, the PCAF of $\kappa$ is $A_t^\kappa=\int_0^t\Ric_K^-(\mathbf X_s)\,ds$, with $\mathbf X$ the diffusion of $(M,g)$, so
$k_T(\kappa)=\sup_x\int_0^T\mathcal P_s\Ric_K^-(x)\,ds$.

\emph{A volume lower bound.} Let $v(r)$ be the model ball volume for Ricci curvature $K$ and
$R=2\max\{D,1\}$. Relative volume comparison
\cite[Theorem~1.1]{PW97}, with curvature parameter $K/(n-1)$ and $B_R(x)=M$, gives
\begin{equation*}
 1-\Bigl(\frac{v(R)\vol B_r(x)}{v(r)\vol M}\Bigr)^{1/2p}
 \le C_{\mathrm{PW}}v(R)^{1/2p}\delta^{1/2},\qquad 0<r<R,
\end{equation*}
where $C_{\mathrm{PW}}$ depends only on $n,p,K,R$. Requiring the right side
to be at most $1/2$ and using $v(r)\ge\omega_nr^n$ yields
\begin{equation}\label{eq:lp-volume}
 \vol B_r(x)\ge c_Vr^n\vol M,\qquad c_V=\frac{2^{-2p}\omega_n}{v(R)},
 \qquad x\in M,\ 0<r<R.
\end{equation}
\emph{A heat kernel bound.} The scale-invariant quantity used in \cite[Theorem~5.5]{DWZ18} therefore satisfies
\begin{equation*}
 k_{\mathrm{DWZ}}(p,r)
 :=\sup_x r^2\Bigl(\fint_{B_r(x)}(\Ric_0^-)^p\Bigr)^{1/p}
 \le c_V^{-1/p}r^{2-n/p}\delta+|K|r^2,
\end{equation*}
by $\Ric_0^-\le\Ric_K^-+|K|$ and Minkowski's inequality. Choose
$r_1\in(0,1]$ so that $|K|r_1^2\le\varepsilon_{\mathrm{DWZ}}/2$,
and then require $c_V^{-1/p}r_1^{2-n/p}\delta\le\varepsilon_{\mathrm{DWZ}}/2$,
where $\varepsilon_{\mathrm{DWZ}}=\varepsilon_{\mathrm{DWZ}}(n,p)$ is
from \cite[Theorem~5.5]{DWZ18}. Applying that theorem to $r_1^{-2}g$,
scaling back and using \eqref{eq:lp-volume} gives
\begin{equation*}
 p_s(x,y)\le\frac{C_{\mathrm{DWZ}}}{\vol B_{\sqrt s}(x)}
 \le\frac{C_{\mathrm{DWZ}}}{c_Vs^{n/2}\vol M},\qquad 0<s<r_1^2.
\end{equation*}
Conservation and H\"older's inequality now give
\begin{equation*}
 \mathcal P_s\Ric_K^-\le\Bigl(\frac{C_{\mathrm{DWZ}}}{c_V}\Bigr)^{1/p}s^{-n/2p}\delta,
 \qquad 0<s<r_1^2.
\end{equation*}
\emph{The Kato constant.} For $s\ge s_0:=r_1^2/2$, the semigroup property bounds
$\mathcal P_s\Ric_K^-$ by $\|\mathcal P_{s_0}\Ric_K^-\|_\infty$. Since $n/2p<1$,
\begin{equation*}
 k_T(\kappa)\le\Bigl(\frac{C_{\mathrm{DWZ}}}{c_V}\Bigr)^{1/p}
 \Bigl(\frac{s_0^{1-n/2p}}{1-n/2p}+Ts_0^{-n/2p}\Bigr)\delta .
\end{equation*}
The two smallness requirements define $\varepsilon_L$; the displayed
coefficient defines $C_L$. Both cited theorems are stated for every $n\ge2$;
for $n=2$, the derivation of the heat kernel bound from
\cite[Corollary~1.5]{DWZ18} can use its dimension-$3$ form, by
H\"older's inequality for averages.
\end{proof}

\begin{proof}[Proof of \cref{cor:lp}]
By \cref{lem:manifold-tamed}, the $(M_i,d_{g_i},\vol_{g_i},\kappa_i)$ are tamed spaces with
dimension parameter $n$ and constant $K$. The GH convergence bounds $\diam M_i$ by some $D$ and
makes $B$ a compact length space, hence connected. By \cref{lem:lp-kato},
$k_T(\kappa_i)\le C_L\delta_i\to0$ for all large $i$.
By \cref{thm:betti-bound}, every subsequence admits a further subsequence with normalized measured convergence to $(B,d_B,\nu)$ for some $\nu$. This gives \eqref{eq:sequence-mgh} on the chosen subsequence.
\end{proof}

\subsection{Ricci Curvature below Zero on Fine Nets}\label{sec:ricci-nets}

\Cref{thm:alexandrov} and \cref{cor:alexandrov-smooth} assume a lower bound on the sectional
curvature and a small Bochner defect, but not the almost nonnegative lower bound on the Ricci
curvature of \cite[Theorem~1.1]{Wan26}. The following manifolds have $\sec\ge-1$ and Ricci curvature
below $-1/2$ at the points of arbitrarily fine nets, while the negative part of the Ricci curvature
has small mean. They are flat tori with many small conformal dips, times closed manifolds with
$\sec\ge0$.

\begin{proposition}[Ricci Curvature below Zero on Fine Nets]\label{prop:ricci-nets}
Let $m\ge2$ and $L>0$, let $(N,g_N)$ be a closed connected Riemannian manifold with $\sec\ge0$, or a
point, and put $n=m+\dim N$. Let $h$ be the flat metric on $\T^m_L=\R^m/L\Z^m$, and
$P_i\subset\T^m_L$ the image of $(L/i)\Z^m$. For every integer $i\ge3$ there is a metric
$h_i$ on $\T^m_L$ such that $g_i=g_N+h_i$ on $M=N\times\T^m_L$ satisfies:
\begin{enumerate}[label=\textup{(\roman*)},leftmargin=*,nosep]
\item $\sec_{g_i}\ge-1$ and $L/2\le\diam(M,g_i)\le\diam N+\sqrt m\,L/2$;
\item at the points of $N\times P_i$, the smallest eigenvalue of $\Ric_{g_i}$ is at most
$-(m-1)/2$, and every point of $M$ lies within distance $\sqrt m\,L/(2i)$ of $N\times P_i$;
\item for every $p\ge1$, $\fint_M(\Ric_0^-)^p\,d\vol_{g_i}\le(m-1)^pe^{m/16}\omega_m i^{-m}$, where
$\omega_m$ is the volume of the unit ball in $\R^m$.
\end{enumerate}
\end{proposition}

By (i) and (iii) with $p=1$, for every $D\ge\diam N+\sqrt m\,L/2$ the manifolds $(M,g_i)$ satisfy the
hypotheses of \cref{cor:alexandrov-smooth} for all large $i$, and (iii) with $p>n/2$ and
\cref{lem:lp-kato} give $k_T(\Ric_0^-\vol_{g_i})\to0$ for every $T>0$. By (ii), however, every $g_i$
has a Ricci eigenvalue at most $-1/2$. For $N$ a point,
\cref{cor:alexandrov-smooth} makes $M$ diffeomorphic to an infranilmanifold. For $N$ a round sphere of
dimension at least two, $\pi_1(M)=\Z^m$ is torsion-free of Hirsch rank $m<n$, and the projection
$M\to\T^m_L$ is a bundle as in \cref{thm:alexandrov}\textup{(ii)}.

\begin{proof}
Fix a smooth nonincreasing $\chi\colon[0,\infty)\to[0,1]$ with $\chi=1$ on $[0,1/3]$ and $\chi=0$ on
$[2/3,\infty)$, and put $f(t)=-\int_t^\infty s\chi(s)\,ds$. Then $f=0$ on $[2/3,\infty)$,
$f(t)=f(0)+t^2/2$ on $[0,1/3]$, $-1/4\le f\le0$, $f'(t)=t\chi(t)\le2/3$ and
$f''=\chi+t\chi'\le1$. Let $r_i=\min\{1,L/i^2\}$; the balls $B_{r_i}(z)$, $z\in P_i$, are
disjoint, as $2r_i<L/i$. Let $u_i$ be $r_i^2f(|x-z|/r_i)/4$ on $B_{r_i}(z)$, in flat coordinates
$x$, and $0$ off these balls, and put $h_i=e^{2u_i}h$.

On $B_{r_i}(z)$ write $u=u_i$, $t=|x-z|/r_i$, and $H$ for the flat Hessian of $u$. Its eigenvalues
are $f''(t)/4$ and $f'(t)/(4t)=\chi(t)/4$, so $H\le h/4$; moreover $|du|=r_i f'(t)/4\le1/4$ and
$-1/16\le u\le0$. For $h$-orthonormal $e_1$ and $e_2$, the formulas for a conformal change of a flat
metric give the sectional curvature
\begin{equation*}
 \sec_{h_i}(e_1,e_2)=-e^{-2u}\bigl(H(e_1,e_1)+H(e_2,e_2)-du(e_1)^2-du(e_2)^2+|du|^2\bigr)
 \ge-e^{1/8}\Bigl(\frac12+\frac1{16}\Bigr)>-1
\end{equation*}
and the Ricci tensor $\Ric_{h_i}=-(m-2)(H-du\otimes du)-(\Delta u+(m-2)|du|^2)h$. At $z$, where
$du=0$ and $H=h/4$, the Ricci tensor is $-\frac{m-1}2h$, with eigenvalue
$-\frac{m-1}2e^{-2u(z)}\le-\frac{m-1}2$ with respect to $h_i$. Off the balls, $h_i$ is flat.

For $g_i$-orthonormal $e_1=x_1+y_1$ and $e_2=x_2+y_2$, with $x_j$ tangent to $N$ and $y_j$ to
$\T^m_L$, the sectional curvature is
$R_{g_N}(x_1,x_2,x_2,x_1)+R_{h_i}(y_1,y_2,y_2,y_1)\ge-|y_1\wedge y_2|^2\ge-1$, and
$\Ric_{g_i}=\Ric_{g_N}\oplus\Ric_{h_i}$ with $\Ric_{g_N}\ge0$. This gives the curvature bounds in (i)
and (ii). Every point of $\T^m_L$ lies within flat distance $\sqrt m\,L/(2i)$ of $P_i$, and
$e^{-1/8}h\le h_i\le h$, so each $h_i$-distance lies between $e^{-1/16}$ times the flat distance and the flat distance itself. This
gives the rest of (ii) and, as $e^{-1/16}\sqrt m/2\ge1/2$, the diameter bounds in (i).

For (iii), $\Ric_0^-$ vanishes off $N\times\bigcup_zB_{r_i}(z)$ and is at most $m-1$, as
$\Ric_{h_i}\ge-(m-1)$. The $i^m$ balls have $h_i$-volume at most $\omega_m r_i^m\le\omega_m L^m i^{-2m}$
each, and $\T^m_L$ has $h_i$-volume at least $e^{-m/16}L^m$; as $g_i$ is a product, this gives (iii).
\end{proof}

\subsection{Insufficiency of Bi-Lipschitz Regularity of the Base}
The next example consists of closed flat manifolds, with $\kappa=0$. The obstruction to rigidity lies entirely in the metric singularities of the base, a bi-Lipschitz sphere of injectivity radius zero.

\begin{example}[The Pillowcase Base]\label{ex:pillowcase}
Let $\T^2=\R^2/\Z^2$ be the square flat torus and let $S^1_{2\varepsilon}=\R/(2\varepsilon\Z)$. The isometric involution
\begin{equation*}
 (x,t)\longmapsto(-x,t+\varepsilon)
\end{equation*}
acts freely on $\T^2\times S^1_{2\varepsilon}$. Its quotient $M_\varepsilon$ is a closed flat three-manifold and converges in the measured sense to $B=\T^2/\{\pm1\}$ with its normalized area as $\varepsilon\downarrow0$. The underlying space of $B$ is $S^2$, with four cone points of angle $\pi$ (\cref{fig:pillowcase}). On first cohomology the involution acts by $-1$ on the classes of the two torus coordinates and by $+1$ on the class of the circle coordinate. The transfer therefore gives
\begin{equation*}
 b_1(M_\varepsilon)=1,\qquad b_1(B)=0,
 \qquad b_1(M_\varepsilon)-b_1(B)=3-2.
\end{equation*}
Every connected finite covering space of $B$ is again $S^2$, whereas every finite cover of $M_\varepsilon$ is aspherical. Thus no finite cover of $M_\varepsilon$ is a product $S^2\times S^1$, whose second homotopy group is $\Z$. There is not even a circle bundle $M_\varepsilon\to S^2$: the homotopy exact sequence would make $\pi_1(M_\varepsilon)$ a quotient of $\Z$, but it contains $\Z^3$ as a subgroup of finite index.

\begin{figure}[htbp]
\centering
\begingroup%
\input{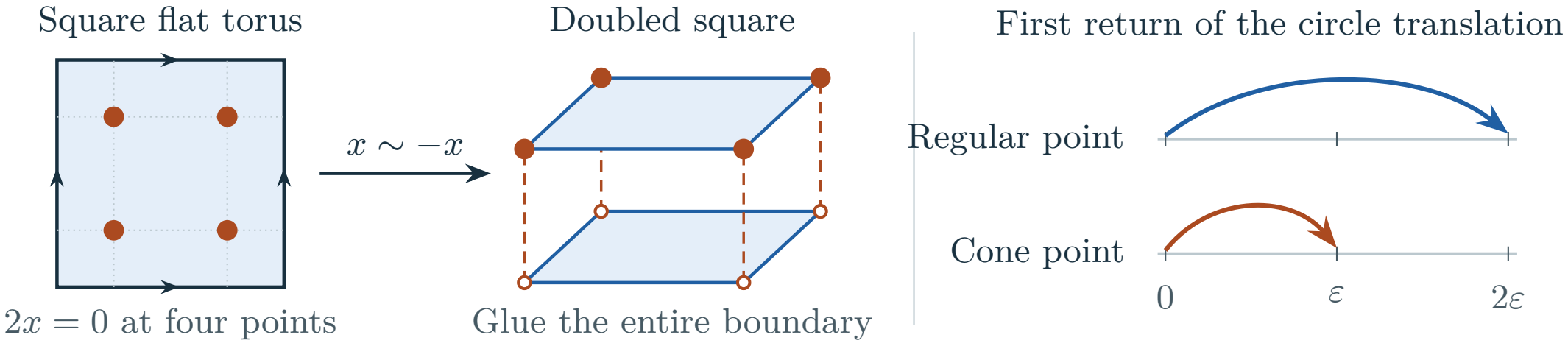}%
\color{exampleInk}%
\begin{tikzpicture}[x=1cm,y=1cm,>=Stealth,
  every node/.style={font=\footnotesize,text=exampleInk},
  fold/.style={draw=exampleOrange,densely dashed,line width=.65pt},
  pin/.style={circle,fill=exampleOrange,inner sep=1.85pt}]
  \filldraw[fill=exampleIce,draw=exampleInk,line width=.85pt] (.30,.10) rectangle (2.34,2.14);
  \foreach \x in {.81,1.83} \draw[exampleLinegray,densely dotted] (\x,.10)--(\x,2.14);
  \foreach \y in {.61,1.63} \draw[exampleLinegray,densely dotted] (.30,\y)--(2.34,\y);
  \foreach \x in {.81,1.83} \foreach \y in {.61,1.63} \node[pin] at (\x,\y) {};
  \foreach \x in {.30,2.34} \draw[exampleInk,->] (\x,.89)--(\x,1.17);
  \foreach \y in {.10,2.14} \draw[exampleInk,->] (1.13,\y)--(1.40,\y);
  \node at (1.32,2.48) {Square flat torus};
  \node[text=exampleMuted] at (1.32,-.23) {$2x=0$ at four points};
  \draw[exampleInk,->,line width=.8pt] (2.66,1.12)--(4.20,1.12)
    node[midway,above] {$x\sim -x$};
  \begin{scope}[shift={(4.50,.14)}]
    \filldraw[draw=exampleBlue,fill=exampleIce,line width=.85pt] (0,0)--(1.97,0)--(2.66,.64)--(.69,.64)--cycle;
    \foreach \x/\y in {0/0,1.97/0,2.66/.64,.69/.64}
      \draw[fold] (\x,\y)--++(0,1.20);
    \filldraw[draw=exampleBlue,fill=exampleIce,line width=.85pt] (0,1.20)--(1.97,1.20)--(2.66,1.84)--(.69,1.84)--cycle;
    \foreach \x/\y in {0/0,1.97/0,2.66/.64,.69/.64} {
      \filldraw[fill=white,draw=exampleOrange,line width=.75pt] (\x,\y) circle (1.55pt);
      \node[pin] at (\x,{\y+1.20}) {};
    }
  \end{scope}
  \node at (5.83,2.48) {Doubled square};
  \node[text=exampleMuted] at (5.83,-.23) {Glue the entire boundary};
  \draw[exampleLinegray] (8.00,-.24)--(8.00,2.39);
  \node at (11.29,2.48) {First return of the circle translation};
  \foreach \y in {.40,1.43} {
    \draw[exampleLinegray,line width=.7pt] (10.19,\y)--(13.42,\y);
    \foreach \x in {10.26,11.80,13.34} \draw[exampleMuted] (\x,{\y-.065})--(\x,{\y+.065});
  }
  \node[anchor=east] at (10.03,1.43) {Regular point};
  \node[anchor=east] at (10.03,.40) {Cone point};
  \draw[exampleBlue,line width=1.15pt,->] (10.26,1.46) .. controls (11.08,2.11) and (12.55,2.11) .. (13.34,1.48);
  \draw[exampleOrange,line width=1.15pt,->] (10.26,.43) .. controls (10.66,.94) and (11.40,.94) .. (11.80,.45);
  \foreach \x/\txt in {10.26/0,11.80/\varepsilon,13.34/2\varepsilon}
    \node[anchor=north,text=exampleMuted] at (\x,.24) {$\txt$};
\end{tikzpicture}%
\endgroup%
\caption{The four points with $2x=0$ descend to the corners of the doubled square. The half-turn in the circle coordinate makes the diagonal action free on $\T^2\times S^1_{2\varepsilon}$. The fibre period is $\varepsilon$ over each corner and $2\varepsilon$ elsewhere.}
\label{fig:pillowcase}
\end{figure}

The pillowcase is bi-Lipschitz to a round sphere: it is a doubled Euclidean square, and a radial bi-Lipschitz map from the square to a disk, followed by a bi-Lipschitz parametrization of a hemisphere, gives the comparison. At each cone point the link is a circle of length $\pi$, which has no pair of directions at distance $\pi$. So no minimizing geodesic ending at a cone point extends beyond it as a minimizing geodesic; that is, each cone point lies in the cut locus $\operatorname{Cut}(p)$ of every other point $p$ \cite[Definition~2.24 and Lemma~2.25(1)]{HZ26}. Hence $\operatorname{inj}(B)=\inf_{p\in B}d_B(p,\operatorname{Cut}(p))=0$. The natural map $M_\varepsilon\to B$ is a Seifert fibration, and $\T^2\to B$ is an orbifold cover.
\end{example}

\subsection{Necessity of the Sobolev-to-Lipschitz Property}
One-point gluings of compact Riemannian manifolds are recorded in \cite[Example~4.14 and Remark~5.16]{Braun24} as Bakry--\'Emery spaces without the Sobolev-to-Lipschitz property. For two flat tori glued at a point, the next proposition shows that condition~(ii) of \cref{def:tamed-source} cannot be dropped, even when the Cheeger energy has a heat kernel and $d$ is its intrinsic metric
\begin{equation}\label{eq:intrinsic-metric}
 d_{\mathcal E}(x,y)=\sup\bigl\{f(x)-f(y):\ f\in\mathcal F\cap C(Z),\
          \Gamma(f)\le1\text{ almost everywhere}\bigr\}.
\end{equation}

\begin{proposition}[Two Flat Tori Glued at a Point]\label{prop:wedge}
For $\varepsilon>0$ let $\T_1$ and $\T_2$ be copies of the flat torus $\R^2/\varepsilon\Z^2$, and let $Z_\varepsilon$ be obtained from them by identifying a point of $\T_1$ with a point of $\T_2$; call this point $o$. Let $d_\varepsilon$ be the length metric on $Z_\varepsilon$ that restricts to the flat metric on each torus, and let $\mu_\varepsilon$ be the sum of the two area measures. Then:
\begin{enumerate}[label=\textup{(\roman*)}]
\item with $n=2$, $K=0$ and $\kappa=0$, the space $(Z_\varepsilon,d_\varepsilon,\mu_\varepsilon)$ has all properties in \cref{def:tamed-source} except the Sobolev-to-Lipschitz property, which fails; its Cheeger energy has a heat kernel, and its intrinsic metric is $d_\varepsilon$;
\item as $\varepsilon\to0$, $Z_\varepsilon$ converges to a point, while $b_1(Z_\varepsilon)=4>2$; thus these spaces satisfy \eqref{eq:sequence-kato} and \eqref{eq:sequence-mgh} and violate \eqref{eqn:b1drop}.
\end{enumerate}
\end{proposition}
\begin{figure}[htbp]
\centering
\begingroup%
\input{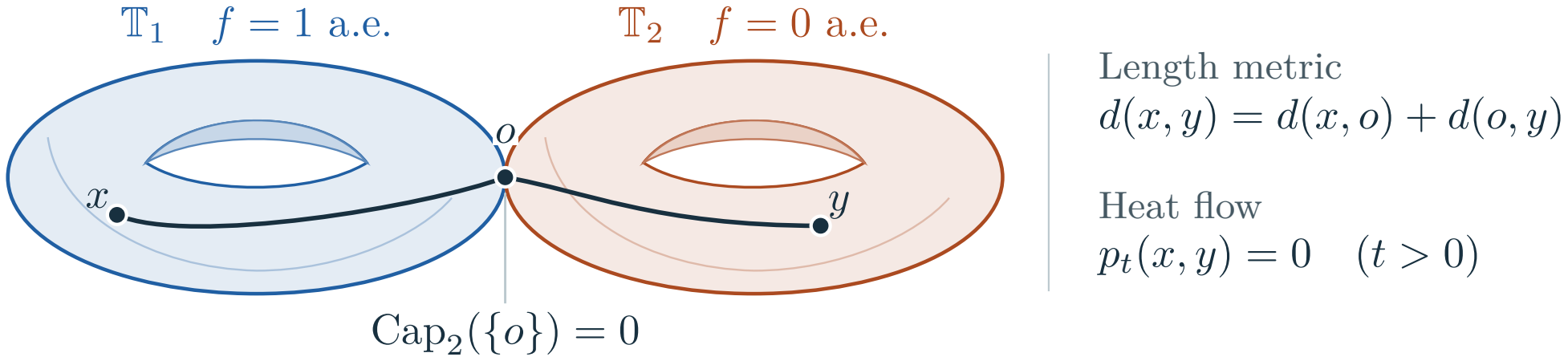}%
\color{exampleInk}%
\begin{tikzpicture}[x=1cm,y=1cm,>=Stealth,
  every node/.style={text=exampleInk,inner sep=1.5pt},font=\small,
  torusshell/.style={line width=.85pt,line join=round}]
  \foreach \xc/\tint in {-2.05/exampleBlue,2.05/exampleOrange}{
    \begin{scope}[shift={(\xc,0)}]
      \path[torusshell,fill=\tint!12!white,draw=\tint]
        (0,0) ellipse [x radius=2.05,y radius=.96];
      \path[draw=\tint,fill=white,line width=.65pt]
        (-.91,.12) .. controls (-.55,.58) and (.56,.58) .. (.91,.12)
        .. controls (.47,-.15) and (-.50,-.15) .. cycle;
      \path[draw=\tint!75,fill=\tint!25!white,line width=.45pt]
        (-.91,.12) .. controls (-.53,.59) and (.55,.58) .. (.91,.12)
        .. controls (.45,.38) and (-.46,.38) .. cycle;
      \draw[\tint!38,line width=.45pt]
        (-1.72,.33) .. controls (-1.63,-.32) and (-.85,-.75) .. (0,-.77)
        .. controls (.72,-.77) and (1.35,-.47) .. (1.61,-.17);
    \end{scope}
  }
  \draw[exampleInk,line width=1.05pt]
     (-3.20,-.31) .. controls (-2.60,-.57) and (-.65,-.24) .. (0,0)
     .. controls (.65,-.11) and (1.23,-.40) .. (2.60,-.40);
  \foreach \p in {(-3.20,-.31),(2.60,-.40),(0,0)}{
    \fill[white] \p circle (2.65pt);
    \fill[exampleInk]   \p circle (1.85pt);
  }
  \node[above left=0pt] at (-3.20,-.31) {$x$};
  \node[above right=0pt] at (2.60,-.40) {$y$};
  \node[fill=white,inner sep=.5pt] at (0,.36) {$o$};
  \node[text=exampleBlue] at (-2.05,1.25) {$\mathbb T_1\quad f=1\ \mathrm{a.e.}$};
  \node[text=exampleOrange] at (2.05,1.25) {$\mathbb T_2\quad f=0\ \mathrm{a.e.}$};
  \draw[exampleLinegray,line width=.55pt] (0,-.13) -- (0,-1.04);
  \node[below=0pt] at (0,-1.05) {$\mathrm{Cap}_2(\{o\})=0$};
  \draw[exampleLinegray] (4.48,-.94) -- (4.48,1.02);
  \node[anchor=west,text=exampleMuted,font=\footnotesize] at (4.83,.89) {Length metric};
  \node[anchor=west] at (4.83,.49) {$d(x,y)=d(x,o)+d(o,y)$};
  \node[anchor=west,text=exampleMuted,font=\footnotesize] at (4.83,-.23) {Heat flow};
  \node[anchor=west] at (4.83,-.65) {$p_t(x,y)=0\quad(t>0)$};
\end{tikzpicture}%
\endgroup%
\caption{Every path between the tori crosses $o$. Since $o$ has zero capacity, their heat flows decouple and the indicator $f=\mathbf 1_{\T_1}$ has zero energy despite its jump at $o$.}
\label{fig:wedge-tori}
\end{figure}

\begin{proof}
\emph{Metric and topology.} For $x\in\T_1$ and $y\in\T_2$ (\cref{fig:wedge-tori}),
$d_\varepsilon(x,y)=d_{\T_1}(x,o)+d_{\T_2}(o,y)$.
Thus $Z_\varepsilon$ is a compact connected length space of diameter
$\sqrt2\,\varepsilon$, and the wedge decomposition of $H_1$ gives
$b_1(Z_\varepsilon)=4$.

\emph{The Cheeger energy.} The point $o$ has zero capacity on each torus. Explicitly, for $r=d_\varepsilon(\cdot,o)$, the cutoff
$\eta_\delta(r)$ that is $0$ on
$r\le\delta^2$, $1$ on $r\ge\delta$ and
$\log(r/\delta^2)/\log(1/\delta)$ in between has energy
$4\pi/\log(1/\delta)$ on the wedge. For smooth functions $g_j$ on the
tori, the functions $\eta_\delta g_j$ fit together into a Lipschitz function
on the wedge, with energy tending to the sum of their Dirichlet energies.
Smooth approximation and the reverse inequality from restriction and
lower semicontinuity therefore identify
\begin{equation*}
 W^{1,2}(Z_\varepsilon)=W^{1,2}(\T_1)\oplus W^{1,2}(\T_2),\qquad
 \E(f)=\sum_{j=1}^2\int_{\T_j}|\nabla f_j|^2.
\end{equation*}
The form is quadratic, strongly local and regular; regularity follows by
uniformly approximating continuous functions agreeing at $o$ by smooth
functions with that same value. Its generator and heat semigroup are
direct sums, and its heat kernel is the torus kernel on each component
and zero between components. As the tori are flat, \cref{lem:manifold-tamed} with
$n=2$ and $K=0$ gives \eqref{eq:full-taming} with $\kappa=0$ on the full test domain of each
torus, and summing gives it on the wedge.

\emph{Failure of the Sobolev-to-Lipschitz property.} A continuous Sobolev function with $\Gamma(f)\le1$ is $1$-Lipschitz on
each torus and hence on the wedge by the distance formula. Conversely,
distance functions are admissible in \eqref{eq:intrinsic-metric}; thus
the intrinsic metric is $d_\varepsilon$. But $\mathbf1_{\T_1}$ has zero
energy and no continuous representative, so the Sobolev-to-Lipschitz
property fails. Finally $k_T(0)=0$, the diameters tend to zero and the
probability measures converge to a Dirac mass. The limit has $m=0$ and
$b_1=0$, giving $4>2=n-m$ as claimed.
\end{proof}

\subsection{Necessity of Small Kato Constants}
Replacing $g$ by $\varepsilon^2g$ turns the Kato constant of $\Ric_0^-$ at
time $t/\varepsilon^2$ into the one at time $t$, so a handle shrunk to a
point keeps its Kato constant. For the complete Euclidean-ended handle
model below, that constant is bounded uniformly in the scale when $n\ge3$;
inserting many small handles raises $b_1$ without bound, illustrating the need for smallness in \cref{rem:kato-threshold}.

\begin{proposition}[Small Handles]\label{prop:handles}
Let $n\ge3$. There are closed connected Riemannian $n$-manifolds $(M_i,g_i)$ and a
constant $C$ with the following properties, where $\kappa_i=\Ric_0^-\vol_{g_i}$.
\begin{enumerate}[label=\textup{(\roman*)},leftmargin=*,nosep]
\item \emph{Bounded Kato constants.} Each $(M_i,d_{g_i},\vol_{g_i},\kappa_i)$ is a tamed
space with dimension parameter $n$ and constant $0$, and $k_T(\kappa_i)\le C(1+T)$ for
all $i$ and all $T>0$.
\item \emph{Unbounded drop.} With probability-normalized measures, the $M_i$ converge
in the measured GH sense to the flat torus $\T^n=\R^n/\Z^n$ with Lebesgue measure, whose
essential dimension is $n$, while $b_1(M_i)-b_1(\T^n)\to\infty$.
\end{enumerate}
In particular \eqref{eqn:b1drop} fails, and the bound $k_T(\kappa_i)\le1/[6(n-2)]$ of
\cref{rem:kato-threshold} cannot be replaced by a uniform bound on $k_T(\kappa_i)$.
\end{proposition}
\begin{proof}
\emph{One handle.} We first build one handle and a bounded supersolution for its curvature. Fix $R_0\ge2$ and a complete Riemannian manifold $(W,g_W)$, diffeomorphic to the connected sum of $\R^n$ with $S^1\times S^{n-1}$, with a compact set $W_0\subset W$ such that $W\setminus W_0$ is isometric to $\{x\in\R^n:|x|>R_0\}$. For instance, perform the connected sum inside the unit ball and interpolate between any metric and the Euclidean one over $\{1<|x|<R_0\}$ by a partition of unity. Through this isometry we write $|x|$ on $W\setminus W_0$. The function $V_W=\Ric_0^-$ of $g_W$ is continuous and vanishes outside $W_0$. Put $\overline V_W=\max V_W$ and $R_1=R_0+1$, and let $W_1=W_0\cup\{R_0<|x|\le R_1\}$, a compact manifold with boundary $\{|x|=R_1\}$. Let $v_0$ solve $-\Delta v_0=\overline V_W$ in $W_1$ with $v_0=0$ on $\partial W_1$. By the maximum principle $v_0\ge0$, so its outer normal derivative satisfies $-c_\nu\le\partial_\nu v_0\le0$ for some $c_\nu\ge0$. Extend $v_0$ by zero and put
\begin{equation*}
 v=v_0+\gamma_0\min\{|x|^{2-n},R_1^{2-n}\},\qquad \gamma_0=\frac{c_\nu R_1^{n-1}}{n-2},
\end{equation*}
where the second term is read as $\gamma_0R_1^{2-n}$ on $W_0$. Green's formula gives, as distributions on $W$,
\begin{equation*}
 -\Delta v=\overline V_W\mathbf 1_{W_1}\vol_{g_W}+\bigl(\partial_\nu v_0+(n-2)\gamma_0R_1^{1-n}\bigr)\sigma\ge V_W\vol_{g_W},
\end{equation*}
where $\sigma$ is the surface measure of $\{|x|=R_1\}$. Thus $v$ is continuous, $0\le v\le C_v$ for some $C_v$, and $v=\gamma_0|x|^{2-n}$ for $|x|\ge R_1$.

\emph{The manifolds.} We insert the handle at each point of a periodic grid (\cref{fig:small-handles}). Let $q_i\ge2$ be integers with $q_i\to\infty$, let $p_1,\dots,p_{q_i^n}$ be the points of $(q_i^{-1}\Z^n)/\Z^n$, and put $r_i=1/(4q_i)$; the balls $B_{2r_i}(p_j)$ are pairwise disjoint. Choose $\varepsilon_i>0$ with
\begin{equation*}
 2R_1\varepsilon_i\le r_i/i,\qquad \varepsilon_i^{n-2}\le r_i^n.
\end{equation*}
Obtain $M_i$ from $\T^n$ by replacing each ball $B_{R_0\varepsilon_i}(p_j)$ by a copy of $(W_0,\varepsilon_i^2g_W)$, glued along flat annuli. Then $M_i$ is a closed connected smooth Riemannian manifold, diffeomorphic to the connected sum of $\T^n$ with $q_i^n$ copies of $S^1\times S^{n-1}$, so $b_1(M_i)=n+q_i^n$ as $n\ge3$. On the $j$th copy of $W_0$ the function $V_i=\Ric_0^-$ of $g_i$ is $\varepsilon_i^{-2}$ times $V_W$ at the corresponding point, and it vanishes elsewhere. By \cref{lem:manifold-tamed} with $K=0$, each $(M_i,d_{g_i},\vol_{g_i},\kappa_i)$ is a tamed space with dimension parameter $n$ and constant $0$.

\begin{figure}[htbp]
\centering
\begingroup%
\input{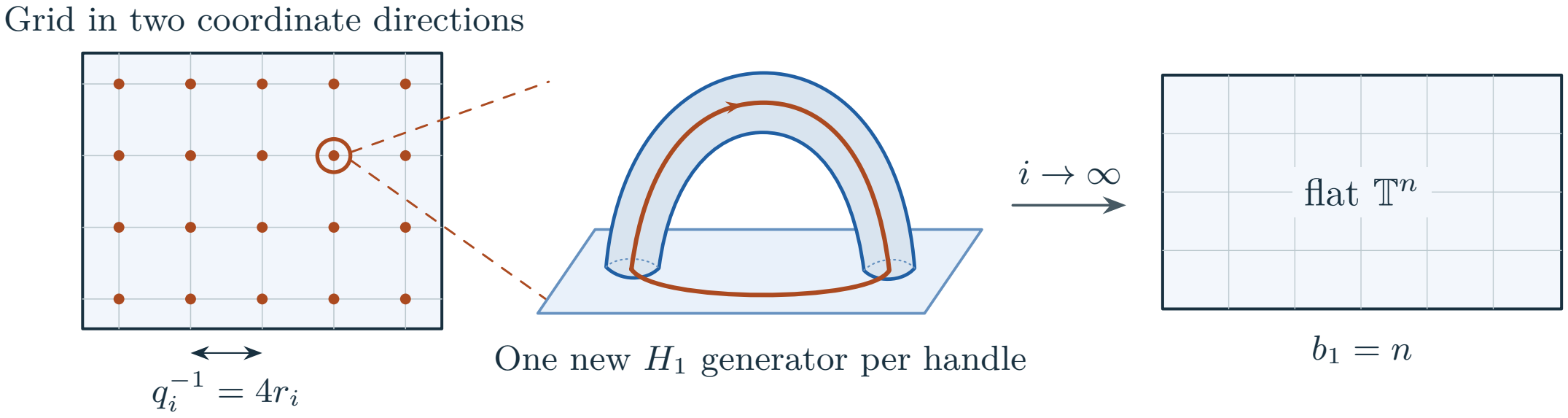}%
\color{exampleInk}%
\begin{tikzpicture}[x=1cm,y=1cm,>=Stealth,line cap=round,line join=round,
    font=\small,text=exampleInk]
\begin{scope}[shift={(.16,.32)}]
  \filldraw[fill=exampleIce!50,draw=exampleInk,line width=.75pt] (0,0) rectangle (3.26,2.50);
  \foreach \h in {0.33,0.98,1.63,2.28,2.93}
    \draw[exampleLinegray,line width=.29pt] (\h,0)--(\h,2.50);
  \foreach \v in {.27,.92,1.57,2.22}
    \draw[exampleLinegray,line width=.29pt] (0,\v)--(3.26,\v);
  \foreach \h in {.33,.98,1.63,2.28,2.93}
    \foreach \v in {.27,.92,1.57,2.22}
      \fill[exampleOrange] (\h,\v) circle (1.4pt);
  \draw[exampleOrange,line width=1pt] (2.28,1.57) circle (.15);
  \draw[exampleInk,<->] (.98,-.22)--(1.63,-.22);
  \node[below=1pt,font=\footnotesize] at (1.305,-.22) {$q_i^{-1}=4r_i$};
\end{scope}
\node[above,font=\footnotesize] at (1.81,2.89) {Grid in two coordinate directions};
\draw[exampleOrange,dashed,line width=.55pt] (2.59,1.92)--(4.39,2.56);
\draw[exampleOrange,dashed,line width=.55pt] (2.59,1.85)--(4.39,.57);
\begin{scope}[shift={(4.29,.2)}]
  \draw[fill=exampleIce!82,draw=exampleBlue!68,line width=.70pt]
    (0,.26) -- (3.51,.26) -- (4.03,1.02) -- (.52,1.02) --cycle;
  \path[fill=exampleBlue!17,draw=exampleBlue,line width=.90pt]
     (.62,.68) .. controls (.72,1.82) and (1.37,2.44) .. (2.05,2.44)
                .. controls (2.72,2.44) and (3.33,1.85) .. (3.42,.67)
                .. controls (3.31,.54) and (3.06,.54) .. (2.96,.65)
                .. controls (2.85,1.49) and (2.50,1.90) .. (2.04,1.90)
                .. controls (1.59,1.90) and (1.20,1.46) .. (1.10,.67)
                .. controls (.98,.55) and (.75,.55) .. (.62,.68) --cycle;
  \draw[exampleBlue!70,densely dotted] (.62,.68) .. controls (.71,.78) and (.99,.78) .. (1.10,.67);
  \draw[exampleBlue!70,densely dotted] (2.96,.65) .. controls (3.08,.77) and (3.32,.78) .. (3.42,.67);
  \draw[exampleOrange,line width=1.15pt,postaction={decorate},
        decoration={markings,mark=at position .29 with {\arrow{Stealth[length=4.2pt]}}}]
    (.85,.66) .. controls (.98,1.67) and (1.44,2.17) .. (2.05,2.17)
              .. controls (2.63,2.17) and (3.07,1.68) .. (3.19,.65)
              .. controls (3.02,.35) and (1.05,.35) .. (.85,.66);
  \node[below,font=\footnotesize] at (2.02,.10) {One new $H_1$ generator per handle};
\end{scope}
\draw[->,exampleMuted,line width=.68pt] (8.60,1.44)--(9.63,1.44);
\node[above,font=\footnotesize] at (9.12,1.5) {$i\to\infty$};
\begin{scope}[shift={(9.96,.50)}]
  \filldraw[fill=exampleIce!45,draw=exampleInk,line width=.75pt] (0,0) rectangle (3.62,2.12);
  \foreach \h in {.60,1.20,1.80,2.40,3.00}
    \draw[exampleLinegray,line width=.25pt] (\h,0)--(\h,2.12);
  \foreach \v in {.53,1.06,1.59}
    \draw[exampleLinegray,line width=.25pt] (0,\v)--(3.62,\v);
  \node[fill=exampleIce!45,inner sep=3pt] at (1.81,1.06) {flat $\mathbb T^n$};
  \node[below=3pt,font=\footnotesize] at (1.81,0) {$b_1=n$};
\end{scope}
\end{tikzpicture}%
\endgroup%
\caption{Two coordinate directions of the grid and one enlarged handle. The highlighted loop gives one new homology generator at each of the $q_i^n$ sites. The handle diameters are $O(\varepsilon_i)$, with $\varepsilon_i/r_i\to0$, so the handles disappear in the metric limit.}
\label{fig:small-handles}
\end{figure}

\emph{The Kato constants.} Fix $i$ and $T>0$, and drop the index $i$. Near $p_j$, the copy of $W_0$ together with $\{R_0\varepsilon<|x-p_j|<2r\}$ is isometric to a region of $(W,\varepsilon^2g_W)$; let $v_j$ be $v$ at the corresponding point. Then $-\Delta v_j\ge V\vol_g$ there, and $v_j=\gamma_0(\varepsilon/|x-p_j|)^{n-2}$ for $r/2\le|x-p_j|\le r$, because $R_1\varepsilon\le r/2$. Let $\phi\in C^\infty([0,\infty))$ satisfy $0\le\phi\le1$, $\phi=1$ on $[0,\frac12]$ and $\phi=0$ on $[1,\infty)$, and let $\phi_j=\phi(|x-p_j|/r)$, extended by $1$ on the copy of $W_0$. On the annulus $r/2\le|x-p_j|\le r$, where $v_j$ is harmonic,
\begin{equation*}
 \bigl|2\langle\nabla\phi_j,\nabla v_j\rangle+v_j\Delta\phi_j\bigr|
 \le C_1\gamma_0\varepsilon^{n-2}r^{-n}\le C_1\gamma_0,
\end{equation*}
with $C_1$ depending only on $n$ and $\phi$. The supports of the $\phi_j$ are disjoint; put $u=\sum_j\phi_jv_j+C_1\gamma_0T$. In
\begin{equation*}
 \Delta(\phi_jv_j)=\phi_j\Delta v_j+2\langle\nabla\phi_j,\nabla v_j\rangle+v_j\Delta\phi_j
\end{equation*}
the first term is at most $-V\vol_g$ near $p_j$, as $\phi_j=1$ on the support of $V$ there, and the other two are supported in the annulus and bounded by $C_1\gamma_0$; moreover, $V=0$ away from the balls $B_r(p_j)$. Hence, as distributions,
\begin{equation*}
 \Bigl(\frac1T-\Delta\Bigr)u\ge V\vol_g.
\end{equation*}
The function $h=\int_0^\infty e^{-s/T}\mathcal P_sV\,ds$ solves $(\frac1T-\Delta)h=V$, so the weak maximum principle gives $h\le u\le C_v+C_1\gamma_0T$. By \cref{sec:setting}, $\mathbb E_xA_t^\kappa=\int_0^t\mathcal P_sV(x)\,ds$, hence
\begin{equation*}
 k_T(\kappa)\le e\sup_{x\in M}\int_0^Te^{-s/T}\mathcal P_sV(x)\,ds\le e\sup_{x\in M}h(x)\le e(C_v+C_1\gamma_0T).
\end{equation*}
This proves the bound in (i), with $C=e\max\{C_v,C_1\gamma_0\}$.

\emph{Convergence and Betti numbers.} Let $f_i\colon M_i\to\T^n$ be the identity off the copies of $W_0$ and map the $j$th copy to $p_j$; its image is $R_0\varepsilon_i$-dense. Let $D_W$ be the diameter of $W_1$ for its own length metric, so that each copy has diameter at most $D_W\varepsilon_i$ in $M_i$. A segment of $\T^n$ meets at most $C_2/r_i$ of the balls $B_{R_0\varepsilon_i}(p_j)$, as these are at least $3r_i$ apart; here $C_2$ depends on $n$. Replacing its pieces inside these balls by paths of length at most $D_W\varepsilon_i$ inside the corresponding scaled copies of $W_1$ gives $d_{g_i}(x,y)\le d(f_i(x),f_i(y))+C_3\varepsilon_i/r_i$, so the diameters of $M_i$ are bounded. Conversely, a minimizing geodesic of $M_i$ has length at most $D_W\varepsilon_i$ between its first entry into a copy and its last exit from it, and between consecutive copies it runs in the flat part over a length at least $3r_i$; replacing the pieces inside the copies by chords of length at most $2R_0\varepsilon_i$ gives $d(f_i(x),f_i(y))\le d_{g_i}(x,y)+C_3\varepsilon_i/r_i$. Here $C_3$ depends on $n$, $R_0$ and $D_W$. As $\varepsilon_i/r_i\le1/(2R_1i)$, the $M_i$ converge to $\T^n$. The copies have total volume at most $\vol(W_0)q_i^n\varepsilon_i^n\le\vol(W_0)q_i^n(4q_i)^{-n^2/(n-2)}\to0$, so the push-forwards under $f_i$ of the probability-normalized volumes converge to Lebesgue measure. The flat torus is $\RCD(0,n)$ with essential dimension $n$ and $b_1(\T^n)=n$, while $b_1(M_i)-n=q_i^n\to\infty$; \eqref{eqn:b1drop} would require $b_1(M_i)-b_1(\T^n)\le0$ eventually.
\end{proof}

\appendix
\crefalias{section}{appendix}
\section{Tight Maps and Equivariant Graphs}\label{app:tight}

This appendix turns an equivariant map that splits off a nilpotent factor on unit balls into an
equivariant bundle projection, without any regularity assumption on the source. Partial inf-convolutions make a
residual of the map tight in the sense of \cite[Definition~8.1.1]{petrunin2007semiconcave}, so that
Perelman's fibration theorem applies; the zero set of the residual gives the bundle of
\cref{tm:thm:main}.

\subsection{Tight Maps and the Morse Theorem}\label{tm:sec:morse}

We set up the calculus on Alexandrov spaces, recall tight maps and the fibration theorem we cite,
and check that products with smooth factors remain boundaryless Alexandrov spaces.

On an Alexandrov space $X$ we write $|xy|=d(x,y)$, $\Sigma_xX$ for the space of directions at $x$,
$T_xX=C(\Sigma_xX)$ for the tangent cone with the pairing
$\langle u,u'\rangle=|u||u'|\cos\angle(u,u')$, and $\uparrow_x^y$ for an element of the set
$\Uparrow_x^y$ of initial directions of shortest paths from $x$ to $y$. Following
\cite[Sections~1.1--1.3]{petrunin2007semiconcave}, a locally Lipschitz function $f$ on an open
subset of a boundaryless Alexandrov space is $H$-concave, $H\in\R$, if
$f(x_t)-Ht^2/2$ is concave along each unit-speed geodesic $t\mapsto x_t$, and semiconcave if it is
locally $H$-concave for some $H$. For semiconcave $f$ the differential
$d_xf\colon T_xX\to\R$ is positively homogeneous, and the gradient $\nabla_xf\in T_xX$ is
characterized by $d_xf(u)\le\langle\nabla_xf,u\rangle$ for all $u$ and
$d_xf(\nabla_xf)=|\nabla_xf|^2$. On spaces of curvature at least $-1$ we use the following rules
\cite{burago1992alexandrov,petrunin2007semiconcave}.
\begin{enumerate}[label=(P\arabic*),itemsep=0pt,topsep=2pt]
\item\label{tm:P1} On a boundaryless space, $|\cdot\,y|^2/2$ is $3$-concave on $B_2(y)$, as
$t\coth t<3$ for $0<t<2$.
\item\label{tm:P2} First variation: $d_x|\cdot\,y|(u)=-\cos\angle(u,\Uparrow_x^y)$ for $x\ne y$
and $u\in\Sigma_xX$, where $\angle(u,\Uparrow_x^y)$ is the least angle from $u$ to $\Uparrow_x^y$.
\item\label{tm:P3} An angle dominates its hyperbolic comparison angle.
\item\label{tm:P4} In dimension at least two the link $\Sigma_xX$ has curvature at least one, so its
triangles have perimeter at most $2\pi$. Geodesic directions are dense in $\Sigma_xX$.
\item\label{tm:P5} If $f$ is $H$-concave, then $f(x_t)\le f(x)+t\,d_xf(\xi)+Ht^2/2$ along each
unit-speed geodesic $t\mapsto x_t$ with $x_0=x$ and initial direction $\xi$; an upper support of
$f$ at $x$ bounds $d_xf$ from above.
\item\label{tm:P6} Product geodesics have constant-speed geodesic components, and cone pairings
add over the factors. If $f_1$ is $H_1$-concave on $X$ and $f_2$ is smooth on a Riemannian manifold with
$\Hess f_2\le H_2$, where $H_1,H_2\ge0$, then $f_1(x)+f_2(v)$ has differential
$d_xf_1+d(f_2)_v$, gradient $(\nabla_xf_1,\nabla f_2(v))$ and concavity bound $H_1+H_2$.
\end{enumerate}

The fibration theorem applies to the tight maps of \cite[Definition~8.1.1]{petrunin2007semiconcave}.

\begin{definition}[Tightness and Regularity]\label{tm:def:tight}
Let $\Omega$ be an open subset of a complete boundaryless Alexandrov space $X$ of dimension
$n\ge1$ with curvature bounded below. A map $\mathbf f=(f_1,\ldots,f_l)\colon\Omega\to\R^l$,
$l\ge1$, is tight if its components are semiconcave and there is $\delta>0$ such that the ordered
derivatives satisfy $d_xf_i(\nabla_xf_j)\le-\delta$ on $\Omega$ for all $i\ne j$. It is regular at $x$ if there is
$\xi\in\Sigma_xX$ with $d_xf_j(\xi)>0$ for all $j$.
\end{definition}

The fibres in the fibration theorem are Perelman's spaces with multiple conical singularities (MCS spaces)
\cite[Definition~4.1]{kapovitch2007perelman}; zero-dimensional MCS spaces are discrete.

\begin{lemma}[Products with Smooth Factors]\label{tm:lem:product}
Let $X$ be a complete connected Alexandrov space of dimension $n\ge1$ and $M$ a complete
connected Riemannian manifold, both of curvature at least $-1$. Then $X\times M$ is a complete
Alexandrov space of curvature at least $-1$ and dimension $n+\dim M$, with tangent cone
$T_xX\times\R^{\dim M}$ at $(x,v)$. It is boundaryless when $X$ is.
\end{lemma}

\begin{proof}
If $M$ is a point, the product is $X$. Otherwise take a small strongly convex closed ball in $M$;
this ball and its double have curvature at least $-1$ \cite[\S13.3(d)]{burago1992alexandrov}. With this ball as
base and $X$ as fibre, the warping function $f\equiv1$ satisfies $f''-f=-1$ on both the ball and
its double. The product therefore has curvature at least $-1$ locally by
\cite[Theorem~2.3]{alexander2016warped}, and by completeness also globally
\cite[Theorem~3.2]{burago1992alexandrov}. Rescaling the product distance gives the tangent
cone and the dimension. The unit link of $T_xX\times\R^{\dim M}$ is the iterated spherical
suspension of $\Sigma_xX$, and suspension preserves empty boundary, since boundary is defined
inductively through links, starting from $S^0$.
\end{proof}

We quote, for tight maps, Perelman's fibration theorem for semiconcave maps \cite{Per-DC}, as stated in
\cite[Theorem~6.2]{mitsuishi2019good}; its local and proper assertions are also
stated, with proofs by reference to Perelman, in \cite[\S8.1, Property~7]{petrunin2007semiconcave}.
As \cite{Per-DC} is unpublished, \cref{tm:rem:perelman} checks the hypothesis of that theorem for tight maps.

\begin{theorem}[Morse Theorem for Tight Maps]\label{tm:thm:morse}
A tight map $\mathbf f\colon\Omega\to O$, with $O\subset\R^l$ open, has at every regular point
an open product chart $\mathcal M\times O'$ over an open set $O'\subset O$, in which $\mathbf f$ is
the projection and $\mathcal M$ is an MCS space of dimension $n-l$. If $\mathbf f$ is proper and
everywhere regular, its image is open and closed in $O$, and $\mathbf f$ is a locally trivial
bundle onto its image with compact MCS fibres.
\end{theorem}

\begin{remark}[Perelman's Regularity Criterion]\label{tm:rem:perelman}
The hypothesis of the fibration theorem is a condition on a recursive pairing \cite[\S6.2]{mitsuishi2019good}. Let
$\mathbf f$ be tight and $y\in\Omega$. Rescaling about $y$ and passing gradient curves to the limit
shows that the ordered derivatives of $(d_yf_j)$ are at most $-\delta$ at every point of $T_yX$, and again on
iterated tangent cones. For $i\ne j$ let $\bar f_i,\bar f_j$ be the restrictions of
$d_yf_i,d_yf_j$ to
$S=\Sigma_yX$. Their pairing is
$[\bar f_i,\bar f_j]_S=\sup_{\xi\in S}((\bar f_i\bar f_j)(\xi)+[d_\xi\bar f_i,d_\xi\bar
f_j]_{\Sigma_\xi S})$,
with differentials
restricted to unit links and the second summand omitted when $\dim S=0$. At
the unit point $(1,\xi)$ of $C(S)$ the tangent cone is $\R\times T_\xi S$, on which the
differential of $r\,\bar f_i(\cdot)$ is $(s,u)\mapsto\bar f_i(\xi)s+d_\xi\bar f_i(u)$. Each
further tangent cone, taken at
the origin of the Euclidean factors and at a unit point of the new cone, keeps these linear terms and
adds one coefficient; after the last choice, on a zero-dimensional link, both functions are linear
on a Euclidean space. Their ordered derivative, at most $-\delta$, is the dot product of their
coefficients, which is the sum that the recursion assigns to these choices. Hence $[\bar f_i,\bar
f_j]_S\le-\delta$.
The other condition, a common increasing direction, is regularity.
\end{remark}

When the base is a point, we apply the local statement on the boundaryless Alexandrov space $X\times\R$
of dimension $n+1$ (\cref{tm:lem:product}) to the projection $X\times\R\to\R$, which is tight with
one component and regular along the positive direction of $\R$; the fibre over $0$ of a
chart at $(x,0)$ is an MCS neighbourhood of $x$ in $X$. This gives the following.

\begin{corollary}[The Fibre over a Point]\label{tm:cor:point}
For $n\ge1$, every compact connected boundaryless $n$-dimensional Alexandrov space of curvature at least
$-1$ is an $n$-dimensional MCS space.
\end{corollary}

\subsection{Partial Inf-Convolutions}\label{tm:sec:infconv}

We regularize in the source variable, keeping the target variable smooth, and then compare the minimum
with a quadratic model and bound ordered derivatives on singular tangent cones. In the first lemma
the Lipschitz bound in the source variable serves only to keep the minimizers inside the admissible ball.

\begin{lemma}[Partial Inf-Convolutions]\label{tm:lem:infconv}
Let $X$ be a complete boundaryless Alexandrov space and $M$ a complete Riemannian manifold,
possibly a point, both of curvature at least $-1$, and give $X\times M$ the product metric. Let
$U\subset X\times M$ be open, $L>0$, $0<\tau\le1/8$ with $L\tau\le1/4$, $H\ge0$, and
$f\colon X\times M\to\R$ continuous. Suppose that, for all $(x,v)\in U$, $y\in B_2(x)$ and
$v'\in B_1(v)$, the function $f(\cdot,v')$ is $L$-Lipschitz on $B_2(x)$, and $f(y,\cdot)$ is smooth on $B_1(v)$
with differential of norm at most $L$ and Hessian at most $H$. For $(x,v)\in U$ put
$h(x,v)=\min_{y\in\overline B_1(x)}(f(y,v)+|xy|^2/(2\tau))$. Then on $U$:
\begin{enumerate}[label=(\roman*),itemsep=0pt,topsep=2pt]
\item the minimum is attained, and every minimizer $y$ at $(x,v)$ satisfies
$|xy|\le2L\tau\le1/2$;
\item $h$ is locally Lipschitz and $(3/\tau+H)$-concave;
\item if $y\ne x$ is a minimizer at $(x,v)$ and $\uparrow_x^y\in\Uparrow_x^y$, then for
$(\xi,\dot v)\in T_xX\times T_vM$
\begin{equation*}
 d_{(x,v)}h(\xi,\dot v)\le-\frac{|xy|}{\tau}\,\langle\xi,\uparrow_x^y\rangle
 +d\bigl(f(y,\cdot)\bigr)_v(\dot v).
\end{equation*}
\end{enumerate}
\end{lemma}

\begin{proof}
A minimizer exists since closed balls in $X$ are compact. Comparison with the competitor $x$
gives $|xy|^2/(2\tau)\le f(x,v)-f(y,v)\le L|xy|$, hence $|xy|\le2L\tau\le1/2$. Near
$(\hat x,\hat v)\in U$, restrict $(x,v)\in U$ to $B_{1/8}(\hat x)\times B_{1/8}(\hat v)$. The
compact set $\overline B_{5/8}(\hat x)$ then contains all minimizers and lies in $B_1(x)$, so it may
replace
$\overline B_1(x)$ in the minimum. By \labelcref{tm:P1}, \labelcref{tm:P6} and the smoothness hypothesis
at $(\hat x,\hat v)$, every competitor indexed by $y\in\overline B_{5/8}(\hat x)$ is
$(3/\tau+H)$-concave there,
with Lipschitz constant at most $1/\tau+L$, and the minimum inherits both bounds. For (iii), a
minimizer $y$ stays admissible near $(x,v)$, so its competitor is an upper support of $h$ at
$(x,v)$. By \labelcref{tm:P5}, \labelcref{tm:P6} and first variation \labelcref{tm:P2}, its
differential bounds $d_{(x,v)}h$, for every $\uparrow_x^y\in\Uparrow_x^y$, since the least angle to
$\Uparrow_x^y$ is at most the angle to $\uparrow_x^y$.
\end{proof}

Completing the square gives the value of the minimum and the position of the minimizers when the
function being regularized is almost linear in an almost splitting chart.

\begin{lemma}[Quadratic Model Comparison]\label{tm:lem:quadratic}
Let $0<\tau\le1/8$ and $0\le\eta\le1/4$. Let $\Pi=(\Pi^\R,\Pi^Z)\colon B_4(x)\to\R^m\times Z$
have distortion at most $\eta$ for the product metric, with $\Pi^\R(x)=0$ and image
$\eta$-dense in the $4$-ball about $\Pi(x)$. Let $\psi\colon\Omega\to\R$ be a function on a set
$\Omega\supset B_1(x)$, let $a\in\R^m$ be a unit vector, and let $c_0\in\R$ and $\epsilon_0\ge0$ be such that
$|\psi(y)-c_0-\langle a,\Pi^\R(y)\rangle|\le\epsilon_0$ for $y\in B_1(x)$. Suppose that
$h=\min_{y\in\Omega}(\psi(y)+d(x,y)^2/(2\tau))$ is attained and that every minimizer lies in
$B_1(x)$. Then for every minimizer $y$
\begin{equation*}
 c_0-\frac\tau2-\epsilon_0-\frac{3\eta}{2\tau}\le h
 \le c_0-\frac\tau2+\epsilon_0+\frac{3\eta+\eta^2}{2\tau},
 \qquad
 d\bigl(\Pi(y),(-\tau a,\Pi^Z(x))\bigr)^2\le4\tau\epsilon_0+6\eta+\eta^2.
\end{equation*}
\end{lemma}

\begin{proof}
For $y\in B_1(x)$, distortion gives $|d(x,y)^2-d(\Pi(x),\Pi(y))^2|\le\eta(2+\eta)\le3\eta$.
Completing the square in $\langle a,\Pi^\R(y)\rangle+|\Pi^\R(y)|^2/(2\tau)$ shows that
$\psi(y)+d(x,y)^2/(2\tau)$ differs by at most $\epsilon_0+3\eta/(2\tau)$ from
$c_0-\tau/2+d(\Pi(y),(-\tau a,\Pi^Z(x)))^2/(2\tau)$. Density supplies $y_*\in B_4(x)$ with
$\Pi(y_*)$ within $\eta$ of $(-\tau a,\Pi^Z(x))$; then $d(x,y_*)\le\tau+2\eta<1$, so $y_*$ is an
admissible comparison point. Evaluation at $y_*$ gives the upper bound, and evaluation at a
minimizer the lower bound. At a minimizer the squared distance is therefore at most
$2\tau(2\epsilon_0+3\eta/\tau+\eta^2/(2\tau))=4\tau\epsilon_0+6\eta+\eta^2$.
\end{proof}

On a singular tangent cone, a gradient need not have an opposite vector. The next estimate recovers
ordered derivative bounds from almost opposite supporting vectors.

\begin{lemma}[Cone Support and Ordered Derivatives]\label{tm:lem:conesupport}
At a point $p$ of an Alexandrov space of dimension at least two, let $(f_j)$ be semiconcave
functions and $Q_j$ nonzero tangent vectors at $p$. Suppose that
$d_pf_j(\xi)\le-\langle\xi,Q_j\rangle+\epsilon_j|\xi|$ for each $j$ and every tangent vector
$\xi$, and that $t_j:=|\nabla_pf_j|\ge|Q_j|-\delta_j>0$, where $\epsilon_j,\delta_j\ge0$ and
$(\delta_j+\epsilon_j)/|Q_j|\le2$. Put $\vartheta_j=\arccos(1-(\delta_j+\epsilon_j)/|Q_j|)$ and
write $\nabla_pf_j=t_j\mathbf n_j$. Then $\angle(\mathbf n_j,Q_j/|Q_j|)\ge\pi-\vartheta_j$, and for $i\ne j$,
\begin{equation*}
 d_pf_i(\nabla_pf_j)\le t_j\Bigl[\frac{\langle Q_i,Q_j\rangle}{|Q_j|}+|Q_i|\vartheta_j+\epsilon_i\Bigr].
\end{equation*}
The lemma covers a smooth coordinate function on a smooth factor, with $Q_j=-\nabla_pf_j$ in that
factor and $\delta_j=\epsilon_j=0$.
\end{lemma}

\begin{proof}
The support bound at $\mathbf n_j$ gives
$|Q_j|-\delta_j\le t_j=d_pf_j(\mathbf n_j)\le-|Q_j|\cos\angle(\mathbf n_j,Q_j)+\epsilon_j$, which proves
the first assertion. With $\angle_{ij}=\angle(Q_i,Q_j)$, so that
$|Q_i||Q_j|\cos\angle_{ij}=\langle Q_i,Q_j\rangle$, the perimeter bound \labelcref{tm:P4} gives
$\angle(\mathbf n_j,Q_i)\le\pi-\angle_{ij}+\vartheta_j$. As cosine is $1$-Lipschitz, this gives
$\cos\angle(\mathbf n_j,Q_i)\ge-\cos\angle_{ij}-\vartheta_j$; if $\pi-\angle_{ij}+\vartheta_j>\pi$, the
same bound follows from $\cos\ge-1$ and $1-\cos\angle_{ij}\le\angle_{ij}$. The support inequality
for $f_i$ at $\mathbf n_j$ and positive homogeneity give the ordered bound. For a coordinate function on a smooth factor, the
gradient has an opposite in the Euclidean factor of the cone, and the support inequality is an
equality.
\end{proof}

\subsection{The Setting and the Relative Position}\label{tm:sec:setting}

We now fix the setting of the appendix and regularize the relative position of the image of the map
with respect to a target point.

\begin{definition}[The Setting]\label{tm:def:setting}
Let $X$ be a complete connected boundaryless Alexandrov space of dimension $n\ge1$ and curvature
at least $-1$, and let $\mathsf D$ be a group acting on $X$ freely, properly discontinuously and
cocompactly by isometries. Let $\mathsf N$ be a simply connected nilpotent Lie group of
dimension $m\ge1$ with a left-invariant metric $g$, on which $\mathsf D$ acts freely, properly
discontinuously and cocompactly by isometries of the form $bv=(be)\,\phi_b(v)$, where
$e$ is the identity and $\phi_b\in\operatorname{Aut}(\mathsf N)$. The linear holonomy
$\mathsf R=\{R_b=d_e\phi_b:b\in\mathsf D\}$ of this action is finite of order at most $q$. Let
$F\colon X\to\mathsf N$ be proper, continuous and $\mathsf D$-equivariant. Identify the Lie
algebra $\mathfrak n=T_e\mathsf N$ with $\R^m$ by a $g_e$-orthonormal basis, let $\log$ be the
inverse of the Lie group exponential, and write $\chi_z(v)=\log(z^{-1}v)$ for the logarithmic chart
centred at $z\in\mathsf N$ and $\varpi(u,v)=\log(v^{-1}u)$ for the relative position of $u$ with
respect to $v$. For $\eta>0$ and a constant $L_0\ge1$ we assume the following.
\begin{enumerate}[label=(S\arabic*),itemsep=0pt,topsep=2pt]
\item\label{tm:S1} $\sec_g\ge-\eta$ and $\Lip(F)\le L_0$.
\item\label{tm:S2} For every $z\in\mathsf N$, $\chi_z(B_8(z))\supset B_7(0)$. In the coordinates
$\chi_z$ on $B_8(z)$, the metric satisfies $|g_{ab}-\delta_{ab}|+|\partial_cg_{ab}|\le\eta$, and $\varpi(u,v)$ differs
from $u-v$ by at most $\eta$ in $C^2$ on $B_8(z)\times B_8(z)$.
\item\label{tm:S3} For every $x\in X$ there are a metric space $Z_x$ and a map $\varphi_x$ on
$B_4(x)$ such that $\Pi_x=(\chi_{F(x)}\circ F,\varphi_x)\colon B_4(x)\to\R^m\times Z_x$ has
distortion at most $\eta$ for the product metric and image $\eta$-dense in the $4$-ball about
$\Pi_x(x)=(0,\varphi_x(x))$.
\end{enumerate}
\end{definition}

Here $\exp$ is a diffeomorphism, so each $\chi_z$ is a global chart. Left translations and the
elements of $\mathsf D$ are isometries, so each $\phi_b$ is an isometric automorphism; hence $R_b$
is orthogonal, $\phi_b(\exp\omega)=\exp(R_b\omega)$ and $R_{bb'}=R_bR_{b'}$. Actions by left
translations correspond to $\mathsf R=\{1\}$. As \labelcref{tm:S1}--\labelcref{tm:S3} persist when $\eta$ increases, after
replacing $\eta$ by $C(m)\eta$ for a constant $C(m)$, we may assume that in each chart of
\labelcref{tm:S2} the metric is $(1+\eta)$-bi-Lipschitz to the Euclidean one and its Christoffel
symbols have norm at most $\eta$. We write $\Pi_x^\R=\chi_{F(x)}\circ F$ for the first component
of $\Pi_x$. The map $F$ is regularized through the following functions.

\begin{lemma}[Relative Position]\label{tm:lem:relpos}
In the setting of \cref{tm:def:setting}, assume $\eta\le1/4$, and let $0<\tau\le1/(8L_0)$ and
$U=\{(x,v)\in X\times\mathsf N:d(v,F(x))<1\}$. For a unit covector $a\in\R^m$ put
\begin{equation*}
 h_a(x,v)=\min_{y\in\overline B_1(x)}\Bigl(\langle a,\varpi(F(y),v)\rangle+\frac{d(x,y)^2}{2\tau}\Bigr)
 \qquad((x,v)\in U).
\end{equation*}
The function $(y,v)\mapsto\langle a,\varpi(F(y),v)\rangle$ satisfies the hypotheses of
\cref{tm:lem:infconv} on $U$ with $L=2L_0$ and $H=5\eta$. Hence every minimizer $y$ lies in
$\overline B_{1/2}(x)$, $h_a$ is $(3/\tau+5\eta)$-concave, and on $U$
\begin{align}
 \bigl|h_a(x,v)-\langle a,\varpi(F(x),v)\rangle+\tau/2\bigr|&\le4\eta/\tau,\label{tm:eq:value}\\
 d\bigl(\Pi_x(y),(-\tau a,\varphi_x(x))\bigr)&\le\sqrt{14\eta}
 \quad\text{for every minimizer }y,\label{tm:eq:min}\\
 \bigl|h_a(x,F(x)\exp\omega)-h_a(x,F(x)\exp\omega')+\langle a,\omega-\omega'\rangle\bigr|
 &\le\eta|\omega-\omega'|\label{tm:eq:omega}
\end{align}
for $|\omega|,|\omega'|<3/4$ in the last inequality.
\end{lemma}

\begin{proof}
First we localize the image of $F$ without using its Lipschitz constant. For $y\in B_4(x)$ the
distortion bound gives $|\chi_{F(x)}(F(y))|\le d(x,y)+\eta<7$. As $\chi_{F(x)}$ is a global chart,
\labelcref{tm:S2} puts $F(y)$ in $B_8(F(x))$, and integration along the coordinate segment gives
\begin{equation}\label{tm:eq:localize}
 d(F(x),F(y))\le(1+\eta)\bigl(d(x,y)+\eta\bigr)\qquad(y\in B_4(x)).
\end{equation}
Fix $(x,v)\in U$ and work in the chart at $F(x)$. For $y\in B_2(x)$ and $v'\in B_1(v)$, both
target arguments $F(y)$ and $v'$ lie in $B_3(F(x))$ by \eqref{tm:eq:localize} and $d(v',F(x))<2$, and shortest
paths joining points of $B_3(F(x))$ stay in $B_6(F(x))$. The chain rule, \labelcref{tm:S1} and
\labelcref{tm:S2} give the source Lipschitz bound $(1+\eta)^2L_0\le2L_0$, the target differential
bound $(1+\eta)^2\le2L_0$ and the target Hessian bound $5\eta$. As $L\tau=2L_0\tau\le1/4$,
\cref{tm:lem:infconv} gives the concavity and puts the minimizers in $\overline B_{1/2}(x)$.

For $y\in B_1(x)$, subtracting the bound of \labelcref{tm:S2} at $u=0$ from that at $u=\Pi_x^\R(y)$
shows that $\langle a,\varpi(F(y),v)\rangle$ and $\langle a,\varpi(F(x),v)+\Pi_x^\R(y)\rangle$ differ by
at most $2\eta$. \Cref{tm:lem:quadratic}, with $\Omega=\overline B_1(x)$ and $\epsilon_0=2\eta$, gives
\eqref{tm:eq:value}, as $2\eta+(3\eta+\eta^2)/(2\tau)\le4\eta/\tau$, and \eqref{tm:eq:min}, as
$8\tau\eta+6\eta+\eta^2\le14\eta$.
Finally, $\chi_{F(x)}(F(x)\exp\omega)=\omega$, so for each competitor $y\in\overline B_1(x)$
the function $\langle a,\varpi(F(y),F(x)\exp\omega)+\omega\rangle$ is $\eta$-Lipschitz in $\omega$
on the ball $|\omega|<3/4$ by \labelcref{tm:S2}; this ball lies over
$U$ since $d(F(x),F(x)\exp\omega)\le(1+\eta)|\omega|<1$. The minimum over the same competitors
keeps this bound, which is \eqref{tm:eq:omega}.
\end{proof}

\subsection{An Equivariant Tight Map}\label{tm:sec:tight}

The holonomy permutes the covectors of the regularized relative position. We lift the covectors
to a labelled family with an obtuse Gram matrix, so that the residual built from them is equivariant, and add
linear terms that make the residual a tight map which is regular everywhere.

Choose $m$ of the unit vertices $\alpha_j$ of a centred regular simplex in $\R^m$, with
$\alpha_1=1$ for $m=1$, and write $\mathbf1$ for the all-ones column of the indicated size. The
Gram matrix of the $\alpha_j$ is $(1+1/m)I-\mathbf1\mathbf1^\top/m$, so they form a basis, and
$\alpha_0=-\sum_j\alpha_j$ is a unit vector with $\langle\alpha_0,\alpha_j\rangle=-1/m$. The next
lemma distinguishes labels with coincident covectors.

\begin{lemma}[A Labelled Equivariant Obtuse Lift]\label{tm:lem:lift}
In the setting of \cref{tm:def:setting} with $\eta\le1/4$, let $0<\tau\le1/(8L_0)$. Label the vectors
$a_{(\pm,R,j)}=\pm R\mathbf e_j$ by $\mathcal I=\{+,-\}\times\mathsf R\times\{1,\ldots,m\}$, where
$(\mathbf e_j)$ and $(\mathbf d_\ell)$ are the standard bases of $\R^m$ and $\R^{\mathcal I}$; equal
vectors keep distinct labels. Put $\bar q=2|\mathsf R|$, and let
$\mathbf A\colon\R^m\to\R^{\mathcal I}$ have rows $a_\ell^\top$. Then
$\mathbf C=\bar qI_{|\mathcal I|}-(2m)^{-1}\mathbf1\mathbf1^\top-\mathbf A\mathbf A^\top$ is positive
semidefinite of rank $|\mathcal I|-m$. With $V=\operatorname{ran}\mathbf C$ and
$\beta_\ell=\mathbf C^{1/2}\mathbf d_\ell$, the vectors $\hat a_\ell=(a_\ell,\beta_\ell)$ form a
basis of
$\R^m\oplus V$ with
\begin{equation}\label{tm:eq:gram}
 \langle\hat a_\ell,\hat a_{\ell'}\rangle=\bar q\delta_{\ell\ell'}-1/(2m),
\end{equation}
and $\mathcal L(\omega,s)=(\langle a_\ell,\omega\rangle+\langle\beta_\ell,s\rangle)_{\ell\in\mathcal I}$
is an isomorphism $\R^m\oplus V\to\R^{\mathcal I}$ with smallest singular value
$\sqrt{\bar q/2}\ge1$. Let
$b\in\mathsf D$ act on labels by $b(\pm,R,j)=(\pm,R_bR,j)$, and put $P_b\mathbf d_\ell=\mathbf
d_{b\ell}$.
Then $P_b$ preserves $V$, $\beta_{b\ell}=P_b\beta_\ell$ and
$\mathcal L(R_b\omega,P_bs)=P_b\mathcal L(\omega,s)$. The residual
$\Xi=(\Xi_\ell)_{\ell\in\mathcal I}$,
\begin{equation}\label{tm:eq:residual}
 \Xi_\ell(x,v,s)=h_{a_\ell}(x,v)+\tau/2-\langle\beta_\ell,s\rangle
 \qquad((x,v)\in U,\ s\in V),
\end{equation}
has semiconcave components and satisfies $\Xi(bp)=P_b\Xi(p)$ for the isometric diagonal action
$b(x,v,s)=(bx,bv,P_bs)$. Its zero set is invariant.
\end{lemma}

\begin{proof}
Summing over signs and over the orthonormal bases $(R\mathbf e_j)_j$ gives
$\mathbf A^\top\mathbf1=0$ and $\mathbf A^\top\mathbf A=\bar qI_m$. On the mutually orthogonal
spaces $\operatorname{col}\mathbf A$, $\R\mathbf1$ and their orthogonal complement, $\mathbf C$ has
the eigenvalues $0$, $\bar q/2$ and $\bar q$, which proves positivity and the rank. As
$\langle\beta_\ell,\beta_{\ell'}\rangle=\mathbf C_{\ell\ell'}$, \eqref{tm:eq:gram} follows. The Gram
matrix $\bar qI_{|\mathcal I|}-(2m)^{-1}\mathbf1\mathbf1^\top$ of the $\hat a_\ell$ has the eigenvalues $\bar q/2$ and $\bar q$, so
the vectors $\hat a_\ell$, $\ell\in\mathcal I$, form a basis of the $|\mathcal I|$-dimensional space $\R^m\oplus V$, and the
singular values of $\mathcal L$ are the square roots of these eigenvalues. The identities
$a_{b\ell}=R_ba_\ell$ and $\mathbf AR_b=P_b\mathbf A$ imply that $\mathbf C$ commutes with
$P_b$, and so does $\mathbf C^{1/2}$, which proves the assertions about $V$, $\beta_\ell$ and
$\mathcal L$.

Equivariance of $F$ gives $(bv)^{-1}F(by)=\phi_b(v^{-1}F(y))$, hence
$\varpi(F(by),bv)=R_b\varpi(F(y),v)$. We substitute $y=by'$ in the defining minimum and use
$\overline B_1(bx)=b\overline B_1(x)$ and $R_b^{-1}a_\ell=a_{b^{-1}\ell}$; this gives
$h_{a_\ell}(bx,bv)=h_{a_{b^{-1}\ell}}(x,v)$. As
$\langle\beta_\ell,P_bs\rangle=\langle\beta_{b^{-1}\ell},s\rangle$, the residual \eqref{tm:eq:residual}
has the asserted transformation law. The diagonal action is isometric and preserves $U\times V$,
since $d(bv,F(bx))=d(v,F(x))$. Each $\Xi_\ell$ is a semiconcave function plus an affine function of
$s$ by \cref{tm:lem:relpos} and \labelcref{tm:P6}; here $h_{-a}$ is formed as a separate
inf-convolution, not as $-h_a$.
\end{proof}

Adding linear terms in a logarithmic chart makes the residual tight; regularity follows from one
direction that increases every component.

\begin{proposition}[An Equivariant Tight Map]\label{tm:prop:tight}
In the setting of \cref{tm:def:setting}, use the data of \cref{tm:lem:lift} and put $c=1/\sqrt{8m}$. There
are constants $\tau\in(0,1/(8L_0)]$ and $\eta_2>0$, depending only on $m$, $q$ and $L_0$, such that,
if $\eta\le\eta_2$, the following holds for every $v_0\in\mathsf N$. On
\begin{equation*}
 \mathcal U_{v_0}=\{(x,v,s)\in X\times\mathsf N\times V:d(v,F(x))<1/2,\ d(v,v_0)<2\}
\end{equation*}
put $\psi^\circ_j=\langle\alpha_j,\chi_{v_0}(v)\rangle$ and
$\psi_\ell=\Xi_\ell+\langle a_\ell+c\alpha_0,\chi_{v_0}(v)\rangle$. Then
$\widehat\Xi_{v_0}=(\psi^\circ_1,\ldots,\psi^\circ_m,(\psi_\ell)_{\ell\in\mathcal I})$ has
semiconcave
components, is tight on $\mathcal U_{v_0}$, and is regular at every point, with tightness and
regularity margins
depending only on $m$ and $q$.
\end{proposition}

\begin{proof}
By \cref{tm:lem:product}, $X\times\mathsf N\times V$ is a complete boundaryless Alexandrov space of
curvature at least $-1$ and dimension $n+|\mathcal I|\ge3$. The constants $C_0,C_1,\ldots$ depend only on $m$
and $q$. By \eqref{tm:eq:gram}, the model rows $\mathbf r^\circ_j=(0,\alpha_j,0)$ and
$\mathbf r_\ell=(a_\ell,c\alpha_0,-\beta_\ell)$ in $\R^m\oplus\R^m\oplus V$ have the inner products
$-1/m$, $-c/m$ and $-1/(2m)+c^2=-3/(8m)$ for distinct smooth, mixed and residual pairs, respectively, and
$|\mathbf r_\ell|^2=\bar q-1/(2m)+c^2$. On
$\mathcal U'=(U\cap(X\times B_6(v_0)))\times V$, \cref{tm:lem:relpos} and \labelcref{tm:S2} give
the concavity bound $3/\tau+C_0\eta$ for $\psi_\ell$ and the Hessian bound $C_0\eta$ for
$\psi^\circ_j$, the
$V$ terms being linear. Fix $p=(x,v,s)\in\mathcal U_{v_0}$. For $\xi\in T_v\mathsf N$ let
$\xi^\natural$ be its coordinate vector in $\chi_{v_0}$, and for $a\in\R^m$ let $a^*$ be the
gradient at $v$ of $\langle a,\chi_{v_0}\rangle$. Then $\langle a^*,\xi\rangle=\langle
a,\xi^\natural\rangle$, and by \labelcref{tm:S2} the dual pairing satisfies
$\langle a^*,a'^*\rangle=\langle a,a'\rangle+O(\eta|a||a'|)$.

\emph{Comparison without a separation assumption.} Put $\theta=(\sqrt{14\eta}+\eta)/\tau$ and
choose minimizers $y_\ell$ for $h_{a_\ell}(x,v)$. By \eqref{tm:eq:min} and distortion,
$|d(x,y_\ell)-\tau|\le\tau\theta$ and
$|d(y_\ell,y_{\ell'})-\tau|a_\ell-a_{\ell'}||\le2\tau\theta$. For fixed $\tau$ and small $\eta$ we have
$\theta<1/2$, so $y_\ell\ne x$; choose $\uparrow_\ell\in\Uparrow_x^{y_\ell}$. By the hyperbolic law
of cosines and Taylor expansion, if a hyperbolic triangle has sides $\tau d_1,\tau d_2,\tau d_3$,
where $d_1,d_2\in[1/2,3/2]$ and $d_3\in[0,3]$, then its angle $\widetilde\angle_{-1}$ opposite the
third side satisfies $\cos\widetilde\angle_{-1}=(d_1^2+d_2^2-d_3^2)/(2d_1d_2)+O(\tau^2)$ uniformly,
since $\sinh(\tau d_1)\sinh(\tau d_2)/\tau^2$ is bounded away from zero; degenerate triangles
are covered by continuity. With angle comparison \labelcref{tm:P3} this gives
$\langle\uparrow_\ell,\uparrow_{\ell'}\rangle\le\langle a_\ell,a_{\ell'}\rangle+C_2(\theta+\tau^2)$;
when $y_\ell=y_{\ell'}$, the bounds $\langle\uparrow_\ell,\uparrow_{\ell'}\rangle\le1$ and
$|a_\ell-a_{\ell'}|\le2\theta$ give the same, so no lower bound on the separation of covectors is
needed. In the product tangent cone put $E_j=(0,\alpha_j^*,0)$ and
$Q_\ell=(\uparrow_\ell,-c\alpha_0^*,\beta_\ell)$. By \eqref{tm:eq:gram}, the dual pairing and the
bound on $\langle\uparrow_\ell,\uparrow_{\ell'}\rangle$, distinct labels satisfy
$\langle Q_\ell,Q_{\ell'}\rangle\le-3/(8m)+C_3(\tau^2+\theta+\eta)$. We choose $\tau\le1/(8L_0)$
with $C_3\tau^2\le3/(32m)$, so that for small $\eta$ this is at most $-3/(16m)$, uniformly even for
coincident covectors thanks to $\beta_\ell$. Also $|Q_\ell|^2=|\mathbf r_\ell|^2+O(\eta)$ and
$\langle E_j,Q_\ell\rangle=c/m+O(\eta)$.

\emph{Upper differential bounds.} \Cref{tm:lem:infconv}(iii) at $y_\ell$ and \labelcref{tm:P6}
apply to every vector $\xi$ of the product tangent cone at $p$; the source coefficient is
$d(x,y_\ell)/\tau=1+O(\theta)$, and by \labelcref{tm:S2} the target covector of the competitor is
$-a_\ell+O(\eta)$ in the chart $\chi_{v_0}$. Cancelling the added $a_\ell$ gives
\begin{equation}\label{tm:eq:upper}
 d_p\psi_\ell(\xi)\le-\langle\xi,Q_\ell\rangle+\bar\epsilon|\xi|,
 \qquad\bar\epsilon=C_4(\theta+\eta).
\end{equation}

\emph{Lower differential bounds.} Let $0<\sigma\le1$, $\tau'=\sigma\tau$, and let
$\mathbf u=(\mathbf u_x,\mathbf u_v,\mathbf u_s)\in\R^m\oplus\R^m\oplus V$ be a unit model vector.
Density in \labelcref{tm:S3} gives $y_{\mathbf u}$ with $\Pi_x(y_{\mathbf u})$ within $\eta$ of
$(\tau'\mathbf u_x,\varphi_x(x))$. Let $v_{\mathbf u}$ have the coordinate
$\chi_{v_0}(v)+\tau'\mathbf u_v\in B_7(0)$, and put $p_{\mathbf u}=(y_{\mathbf u},v_{\mathbf
u},s+\tau'\mathbf u_s)$.
Then $|d(p,p_{\mathbf u})-\tau'|\le C_5\eta$, and for small $\eta$ shortest paths from $p$ to
$p_{\mathbf u}$ stay in $\mathcal U'$: their source and target displacements are at most
$\tau'+C_5\eta$, while by \eqref{tm:eq:localize} the inequalities defining $U$ and $B_6(v_0)$ hold
at $p$ with fixed margins, and $s$ is unrestricted. On $\mathcal U'$, \eqref{tm:eq:value} and
\labelcref{tm:S2} in the chart $\chi_{v_0}$ show that $\psi_\ell(x',v',s')$ differs by $O(\eta/\tau)$ from
$\langle\mathbf r_\ell,(\chi_{v_0}(F(x')),\chi_{v_0}(v'),s')\rangle$; moreover
$\chi_{v_0}(F(y_{\mathbf u}))-\chi_{v_0}(F(x))=\tau'\mathbf u_x+O(\eta)$. So
$\psi_\ell(p_{\mathbf u})-\psi_\ell(p)=\tau'\langle\mathbf r_\ell,\mathbf u\rangle+O(\eta/\tau)$.
Semiconcavity \labelcref{tm:P5} along a shortest path from $p$ to $p_{\mathbf u}$ gives for its
initial direction $\xi_{\mathbf u}$, uniformly in $\ell$ and $s$,
\begin{equation}\label{tm:eq:lower}
 d_p\psi_\ell(\xi_{\mathbf u})\ge\langle\mathbf r_\ell,\mathbf u\rangle-\bar\delta,
 \qquad\bar\delta=C_6\sigma+C_7\eta/(\sigma\tau^2).
\end{equation}

\emph{Gradient lengths and nearly opposite directions.} Write $\nabla_p\psi_\ell=t_\ell\mathbf n_\ell$.
Taking $\mathbf u=|\mathbf r_\ell|^{-1}\mathbf r_\ell$ in \eqref{tm:eq:lower} and applying
\eqref{tm:eq:upper}
at the gradient direction gives $|\mathbf r_\ell|-\bar\delta\le t_\ell\le|Q_\ell|+\bar\epsilon$.
For small $\sigma$ and $\eta$, the identity for $|Q_\ell|$ gives $1\le|Q_\ell|\le\sqrt{2q+2}$,
$1/2\le t_\ell\le2\sqrt{q+1}$, $1/2\le|E_j|\le2$, and $t_\ell/|Q_\ell|=1+O(\bar\delta+\bar\epsilon
+\eta)$. As $||Q_\ell|-|\mathbf r_\ell||\le C_8\eta$, \cref{tm:lem:conesupport} with
$\delta_\ell=\bar\delta+C_8\eta$ and $\epsilon_\ell=\bar\epsilon$, together with $\arccos(1-t)\le2\sqrt t$ for
small $t\ge0$, gives $\angle(\mathbf n_\ell,Q_\ell/|Q_\ell|)\ge\pi-\bar\vartheta$, where
$\bar\vartheta=2\sqrt{\bar\delta+\bar\epsilon+C_8\eta}$.

\emph{Every ordered cross derivative.} The support vector of $\psi^\circ_j$ is $-E_j$, and that of
$\psi_\ell$ is $Q_\ell$. As $c/m=\min\{1/m,c/m,3/(8m)\}$, the dual pairing and the bounds on
$\langle E_j,Q_\ell\rangle$ and $\langle Q_\ell,Q_{\ell'}\rangle$ give the upper bound
$-c/m+C_9(\tau^2+\theta+\eta)$
for the inner product of the support vectors of distinct components. For $\psi^\circ_j$ the support
inequality is exact and $|\nabla\psi^\circ_j|=|E_j|$. The ordered estimate of
\cref{tm:lem:conesupport}, with
\eqref{tm:eq:upper} and the angle bound, gives
$d_pf_1(\nabla_pf_2)\le-c/m+C_{10}(\tau^2+\theta+\eta+\bar\delta+\bar\epsilon+\bar\vartheta)$ for
distinct
components $f_1,f_2$ of $\widehat\Xi_{v_0}$. Choosing $\tau$ small, then $\sigma$ small, then $\eta$
small makes this at most $-c/(2m)$, uniformly in $p$ and the labels.

\emph{A common increasing direction.} The square matrix $\mathbf M$ whose rows are the model rows is
invertible, with inverse norm bounded in terms of $m$ and $q$: the rows
$\mathbf r^\circ_j$ recover $\mathbf u_v$, and subtracting $c\langle\alpha_0,\mathbf u_v\rangle$
from the rows $\mathbf r_\ell$ recovers $\mathcal L(\mathbf u_x,-\mathbf u_s)$. For
$\mathbf u=\mathbf M^{-1}\mathbf1/|\mathbf M^{-1}\mathbf1|$, all model rows evaluate to
$1/|\mathbf M^{-1}\mathbf1|$, which is bounded below in terms of $m$ and $q$ since
$m+|\mathcal I|\le m(2q+1)$. From $p$ to $p_{\mathbf u}$ the smooth components change by $\tau'\langle\alpha_j,\mathbf
u_v\rangle$, so the argument of \eqref{tm:eq:lower} also gives
$d_p\psi^\circ_j(\xi_{\mathbf u})\ge\langle\alpha_j,\mathbf u_v\rangle-\bar\delta$ after enlarging
$C_6,C_7$. Taking $\sigma$ and then $\eta$ smaller makes every differential positive on
$\xi_{\mathbf u}$, with a margin depending only on $m$ and $q$. All choices depend only on $m$ and
$q$, except $\tau\le1/(8L_0)$ and the final bound on $\eta$, which depends on $\tau$.
\end{proof}

\subsection{The Zero Set and Its Descent}\label{tm:sec:graph}

The zero set of the residual is a graph over the source. The tight maps of \cref{tm:prop:tight}
are proper near the graph and make the projection of the graph to $\mathsf N$ a bundle, which descends to the quotients.

\begin{proposition}[The Zero Set of the Residual and the Bundle Map]\label{tm:prop:graph}
In the setting of \cref{tm:def:setting}, let $0<\tau\le1/(8L_0)$. There is $\eta_3=\eta_3(m,q,\tau)>0$
such that, if $\eta\le\eta_3$, the residual $\Xi$ of \cref{tm:lem:lift} has the following
properties.
\begin{enumerate}[label=(\roman*),itemsep=0pt,topsep=2pt]
\item Its zero set in $\{d(v,F(x))<1/2\}$ is a continuous graph $\{(x,G(x),s(x)):x\in X\}$, where
$G(x)=F(x)\exp\omega(x)$, $|(\omega(x),s(x))|<1/32$ and $d(G,F)<1/16$.
\item The maps $G$ and $G_t$, where $G_t(x)=F(x)\exp(t\omega(x))$ for $0\le t\le1$, are
$\mathsf D$-equivariant, with $\omega(bx)=R_b\omega(x)$ and $s(bx)=P_bs(x)$.
\item If $m<n$ and if $\tau$ and $\eta\le\eta_2$ are as in \cref{tm:prop:tight}, then
$G\colon X\to\mathsf N$ is a proper surjective locally trivial bundle with compact MCS fibres of
dimension $n-m$.
\end{enumerate}
\end{proposition}

\begin{proof}
By \labelcref{tm:S2} with $\eta\le1/4$, shortest paths between points of $B_2(z)$ stay in
$B_4(z)$ and segments between points of $\chi_z(B_2(z))\subset B_3(0)$ stay in $B_7(0)$, so
$\chi_z$ and its inverse are $3/2$-Lipschitz there and $\chi_z(B_2(z))\supset B_1(0)$. Hence
$d(v,F(x))<1/2$ gives $v=F(x)\exp\omega$ with $|\omega|<3/4$, and by \eqref{tm:eq:residual}
\begin{equation*}
 \Xi(x,F(x)\exp\omega,s)=-\mathcal L(\omega,s)+r_x(\omega),\qquad
 (r_x)_\ell(\omega)=h_{a_\ell}(x,F(x)\exp\omega)+\tau/2+\langle a_\ell,\omega\rangle.
\end{equation*}
As $\varpi(F(x),F(x))=0$, \eqref{tm:eq:value} and \eqref{tm:eq:omega} give
$|r_x(0)|\le4\sqrt{|\mathcal I|}\,\eta/\tau$ and $\Lip(r_x)\le\sqrt{|\mathcal I|}\,\eta$. Since $\|\mathcal L^{-1}\|\le1$
and $|\mathcal I|\le2mq$, the choice $\eta_3=\min\{1/4,\tau/(512q\sqrt m)\}$ gives
$\|\mathcal L^{-1}\|\Lip(r_x)\le1/4$ and $\|\mathcal L^{-1}\||r_x(0)|\le\epsilon:=4\sqrt{|\mathcal I|}\,\eta/\tau
\le1/64$. So $\mathcal K_x(\omega,s)=\mathcal L^{-1}r_x(\omega)$ is $1/4$-Lipschitz on
$\{|\omega|<3/4\}\times V$ and maps the closed ball of radius $1/8$ into the ball of radius
$\epsilon+1/32\le3/64$. Its fixed point $\hat\omega(x)=(\omega(x),s(x))$ is a zero of $\Xi$ with
$|\hat\omega(x)|\le4\epsilon/3<1/32$. Any other zero $\hat\omega'=(\omega',s')$ with
$|\omega'|<3/4$ is
a fixed point too, so $|\hat\omega(x)-\hat\omega'|\le|\hat\omega(x)-\hat\omega'|/4$, even for
unrestricted $s'$. The estimate
$(3/4)|\hat\omega(x')-\hat\omega(x)|\le|\mathcal K_{x'}\hat\omega(x)-\mathcal K_x\hat\omega(x)|$ gives continuity,
so the graph projects homeomorphically onto $X$, and the chart bounds give
$d(G,F)\le(3/2)/32<1/16$. This proves (i). The
diagonal action of \cref{tm:lem:lift} preserves the zeros of $\Xi$ and the set
$\{d(v,F(x))<1/2\}$, and $b(F(x)\exp\omega)=F(bx)\exp(R_b\omega)$, so uniqueness gives (ii); the
same identity with $t\omega$ gives the equivariance of $G_t$.

For (iii) let $z\in G(X)$. Inverting the simplex matrix with rows $\alpha_j^\top$ recovers
$\chi_z(v)$ from the first $m$ components of $\widehat\Xi_z$, and subtracting
$\langle a_\ell+c\alpha_0,\chi_z(v)\rangle$ from the others recovers $\Xi$. So there is a linear isomorphism
$\mathbf T_z$ of $\R^{m+|\mathcal I|}$ with $\mathbf T_z\widehat\Xi_z=(\chi_z(v),\Xi)$ on $\mathcal U_z$. Let
$O=\mathbf T_z^{-1}(B_1(0)\times B_{1/32}(0))$. On $\widehat\Xi_z^{-1}(O)$ the residual formula gives
$|(\omega,s)|\le(4/3)(|\Xi|+\epsilon)<1/16$, hence $d(v,F(x))<1/8$ and $d(v,z)<3/2$. The inverse
image of a compact subset of $O$ therefore lies in the compact set
$F^{-1}(\overline B_2(z))\times\overline B_{3/2}(z)\times\overline B_{1/16}(0)$, and, since these bounds lie strictly inside those defining $\mathcal U_z$, its limit
points stay in $\mathcal U_z$; thus $\widehat\Xi_z$ is proper over $O$. Its source $\mathcal U_z$ is open in the boundaryless Alexandrov space
$X\times\mathsf N\times V$ of dimension $n+|\mathcal I|$ (\cref{tm:lem:product}), and $\widehat\Xi_z$ is tight and everywhere regular on it by \cref{tm:prop:tight}. By
\cref{tm:thm:morse} it is a bundle onto the connected set $O$, as its open and closed image contains
$\mathbf T_z^{-1}(0,0)$, the image of a graph point whose $\mathsf N$-coordinate is $z$. By the uniqueness in (i), its
restriction to $\mathbf T_z^{-1}(B_1(0)\times\{0\})$ is the whole graph over $\chi_z^{-1}(B_1(0))$,
with compact MCS fibres of dimension $(n+|\mathcal I|)-(m+|\mathcal I|)=n-m$. So $G$ is a locally trivial bundle over
$\chi_z^{-1}(B_1(0))$, and $G(X)$ is open. The $G$-preimage of a compact set is closed in the
compact $F$-preimage of its closed $1/16$-neighbourhood. So $G$ is proper and $G(X)$
is closed; as $\mathsf N$ is connected, $G(X)=\mathsf N$.
\end{proof}

For the descent, $X\to X/\mathsf D$ is a normal covering with deck group $\mathsf D$, as
$\mathsf D$ acts freely and properly discontinuously on the connected space $X$
\cite[Proposition~1.40]{hatcher2002algebraic}. For $x_0\in X$, the monodromy
$\pi_1(X/\mathsf D)\to\mathsf D$ of this covering sends the class of a loop at the image of $x_0$ to the $b$ taking $x_0$
to the endpoint of the lift of the loop from $x_0$; it is onto, with kernel the image of $\pi_1(X,x_0)$.
Likewise $\pi_1(\mathsf D\backslash\mathsf N)\cong\mathsf D$, as $\mathsf N$ is simply connected.
The main result collects the bundle, its descent and the exact sequence of fundamental groups.

\begin{theorem}[Equivariant Bundles from Almost Splitting Maps]\label{tm:thm:main}
For integers $1\le m<n$ and $q\ge1$ and for $L_0\ge1$ there is $\eta_1=\eta_1(m,q,L_0)>0$ with
the following property. In the setting of \cref{tm:def:setting} with $\eta\le\eta_1$, there are a proper surjective
locally trivial bundle $G\colon X\to\mathsf N$ with compact connected MCS fibres of dimension $n-m$
and a continuous map $\omega\colon X\to\R^m$ such that $G(bx)=bG(x)$ for $b\in\mathsf D$,
$d(G,F)<1/16$, and the maps $G_t(x)=F(x)\exp(t\omega(x))$, $0\le t\le1$, form a homotopy from $F$ to $G$
through $\mathsf D$-equivariant maps. Moreover:
\begin{enumerate}[label=(\roman*),itemsep=0pt,topsep=2pt]
\item $G$ descends to a locally trivial bundle $\bar G\colon X/\mathsf D\to\mathsf D\backslash
\mathsf N$ that has fibres homeomorphic to those of $G$ and is homotopic to the map induced by $F$;
\item for $x_0\in X$ and the fibre $X_0=G^{-1}(G(x_0))$, the inclusion $X_0\subset X$ induces an
isomorphism of fundamental groups at $x_0$, and the inclusion of $X_0$ as a fibre of $\bar G$ and
the map induced by $\bar G$ form an exact sequence
\begin{equation*}
 1\longrightarrow\pi_1(X_0,x_0)\longrightarrow\pi_1(X/\mathsf D)\longrightarrow\mathsf D
 \longrightarrow1,
\end{equation*}
whose last map is the monodromy of $X\to X/\mathsf D$ when $\pi_1(\mathsf D\backslash
\mathsf N)$ is identified with $\mathsf D$ by the monodromy of $\mathsf N\to\mathsf D\backslash\mathsf N$ at $G(x_0)$.
\end{enumerate}
\end{theorem}

\begin{proof}
Let $\tau=\tau(m,q,L_0)$ and $\eta_2$ be as in \cref{tm:prop:tight}, let
$\eta_3=\eta_3(m,q,\tau)$ be as in \cref{tm:prop:graph}, and let $C(m)$ be the constant of the
normalization after \cref{tm:def:setting}. Put $\eta_1=\min\{\eta_2,\eta_3\}/C(m)$. Then
\cref{tm:prop:graph} gives $G$, its bundle structure and the equivariant homotopy $G_t$ from $G_0=F$ to $G_1=G$. Around
each point of $\mathsf N$ choose a trivializing open set $O'$ disjoint from its translates $bO'$,
$b\ne1$.
The two covering maps identify $G^{-1}(O')$ homeomorphically with the inverse image under $\bar G$
of the image of $O'$, which gives the charts of $\bar G$ and the fibre homeomorphisms
\cite[Proposition~1.40]{hatcher2002algebraic}; $G_t$ descends by the universal property of quotients. This proves
(i). Since $\mathsf N$ is contractible and $X$ is path connected, the exact homotopy sequence of $G$
shows that $X_0$ is path connected and that the inclusion induces an isomorphism
$\pi_1(X_0,x_0)\to\pi_1(X,x_0)$ \cite[Theorem~4.41 and Proposition~4.48]{hatcher2002algebraic}. As
the fibre of $\bar G$ through the image of $x_0$ is the homeomorphic image of $X_0$, the exact
sequence of the covering $X\to X/\mathsf D$ gives the exact sequence in (ii), with the monodromy as the last map. A lift of a loop
ending at $bx_0$ maps under $G$ to a path ending at $bG(x_0)$, so this map is also the one induced
by $\bar G$.
\end{proof}

\section*{Acknowledgments and Tool Disclosure}
\paragraph{AI-use disclosure.} The author used Anthropic Claude Code and OpenAI Codex as interactive research and writing tools. These tools assisted with exploratory discussion, testing and refinement of ideas, literature and source organization, code development and verification, mathematical error checking, and editorial revision. The author takes full responsibility for the content presented.
\printbibliography[heading=bibintoc]
\end{document}